\documentclass[11pt,reqno]{amsart}
\usepackage[T1]{fontenc}
\usepackage{lmodern,amsmath,amssymb,mathtools}
\usepackage[a4paper,textwidth=6.25in,textheight=8.9in,top=1.1in]{geometry}
\usepackage[expansion=false]{microtype}
\usepackage{tikz}
\usetikzlibrary{arrows.meta}
\usepackage[hidelinks]{hyperref}
\hypersetup{
  pdftitle={Zero-dimensional singular times for parabolic obstacle problems with time-dependent diffusion},
  pdfauthor={Zhouyu Long},
  pdfsubject={Revision R44}
}
\newtheorem{theorem}{Theorem}[section]
\newtheorem{lemma}[theorem]{Lemma}
\newtheorem{proposition}[theorem]{Proposition}
\newtheorem{corollary}[theorem]{Corollary}
\theoremstyle{remark}
\newtheorem{remark}[theorem]{Remark}
\newtheorem{example}[theorem]{Example}
\newcommand{\R}{\mathbb{R}}
\newcommand{\1}{\mathbf{1}}
\newcommand{\tr}{\operatorname{tr}}

\newcommand{\dd}{\,\mathrm d}
\newcommand{\Op}{\mathcal O_*}
\newcommand{\eps}{\varepsilon}
\newcommand{\cL}{\mathcal L}
\newcommand{\pot}{\mathfrak c}
\newcommand{\cP}{\mathcal P}
\newcommand{\cM}{\mathcal M}

\newcommand{\hdim}{\operatorname{dim}_{\rm H}}
\newcommand{\pdim}{\operatorname{dim}_{\rm P}}

\allowdisplaybreaks[1]
\title[Singular times with time-dependent diffusion]{Zero-dimensional singular times for parabolic obstacle problems with time-dependent diffusion}
\author{Zhouyu Long}
\address{Department of Mathematical Sciences, Tsinghua University, Beijing 100084, China}
\email{longzy25@mails.tsinghua.edu.cn}
\subjclass[2020]{35R35,35B65,35K10}
\keywords{Parabolic obstacle problem, Stefan problem, singular times, quasilinear parabolic equations}
\begin{document}
\begin{abstract}
For the one-phase melting Stefan problem with a constant sink and
strictly positive liquid temperature, we prove that the nonempty set
of interior singular times has Hausdorff and packing dimension zero
in every space dimension. For each finite \(P>2\), we cover the
singular set by countably many pieces on which
\(|t-t'|\le C|x-x'|^P\). The main step treats intermediate ranks
\(2\le k<n\).
For pressures with locally bounded spatial Hessian and time derivative,
the estimate extends to space--time dependent diffusion and drift and
pressure-dependent mass, provided the lower bound on the total
thermal source satisfies a divergent integral condition. When the
integral converges, a smooth variable diffusion with constant sink
can produce an interval of singular times. With fixed heat diffusion,
a smooth sink strictly decreasing in time can produce an uncountable
compact set of planar rank-one singular times of upper box dimension
zero. In dimensions \(n\ge2\), we obtain the explicit rank-one forward thin trace
\(a_+(T-Y^{\mathsf T}CY)_+^{3/2}\) and the last-contact law, and we
determine the leading temperature and normal velocity at ranks
\(k\ge2\). At full rank, we obtain the normalized spatial Hessian of
the time remaining until extinction, evaluated away from the singular
point.
\end{abstract}
\maketitle
\raggedbottom

\section{The time-modulus theorem}\label{sec:setup}

In the pressure formulation of the one-phase melting Stefan problem,
the liquid is the positive phase and the time derivative of the
pressure is the temperature. The quadratic blow-up at a singular point
records how many spatial directions are transverse to its zero set.
To control the set of times at which singularities occur, we estimate
time differences between singular points of the same rank and then
cover the time projection.

We work on an open set \(\mathcal U\subset\R^n\times\R\) and consider
\begin{equation}\label{eq:mother-model}
 \begin{gathered}
 B(x,t,u)u_t-L_tu=-G(x,t,u)\1_{\{u>0\}},
 \qquad L_t=A(x,t):D^2+b(x,t)\cdot\nabla ,\\
 u\ge0,\qquad u_t\ge0,\qquad u_t>0\ \text{in }\{u>0\}.
 \end{gathered}
\end{equation}
The coefficients are smooth. We assume that \(A\) is symmetric and
locally uniformly elliptic, that \(0<\lambda\le B\le\Lambda<\infty\) on
the local pressure range, and that \(G(x,t,0)>0\). With \(\theta=u_t\),
the total source in the temperature equation is
\begin{equation}\label{eq:tensor-heat-source}
 \mathcal J_u=A_t:D^2u+b_t\cdot\nabla u-G_t(x,t,u)
 \qquad\text{in }\{u>0\},
\end{equation}
where \(G_t\) denotes the derivative at fixed pressure. Near each free
boundary point we impose the following lower bound in the positive phase.
\begin{equation}\label{eq:tensor-osgood}
 \mathcal J_u\ge-CF(\theta),\qquad
 I(s)=\int_0^s F(q)\,\dd q,\qquad \int_{0^+}\frac{\dd s}{\sqrt{I(s)}}=\infty .
\end{equation}
Here \(F\) is continuous and nondecreasing with \(F(0)=0\). The
integral may be taken over \((0,\delta)\) for any sufficiently small
\(\delta>0\), with integrand \(+\infty\) where \(I=0\). Both \(C\) and
\(F\) may depend on the neighborhood. The same integral appears in
the classical strong minimum principle and compact-support criterion
for semilinear elliptic equations \cite{BBC75,Vazquez84}. In
\eqref{eq:tensor-osgood} it constrains the combined thermal source
along the parabolic solution.

We use the continuous representative of a pressure that is
\(C^{1,1}\) in space and Lipschitz in time, with uniform bounds on compact
interior product cylinders. The equation and \(u_t\ge0\) hold almost
everywhere. Strictly positive temperature refers to the smooth
representative in \(\{u>0\}\). The pressure is therefore nondecreasing
along every vertical segment in an interior product cylinder.
Continuity and \(G(x,t,0)>0\) allow us to bound \(G(x,t,u)\) away
from zero near each free boundary point.

Lemma~\ref{prop:stationary-first} establishes uniqueness of the first
blow-up and distinguishes regular half-quadratics from singular
quadratics. This classification builds on the blow-up and
stratification theory for parabolic obstacle problems
\cite{CPS,Blanchet06,LM}. At a singular point \(a=(x_a,t_a)\), the
blow-up is \(p_a(X)=X^{\mathsf T}Q_aX/2\), with \(Q_a\succeq0\) and
\(A(x_a,t_a):Q_a=G(x_a,t_a,0)\). We denote the stratum of
rank \(k=\operatorname{rank}Q_a\) by \(\Sigma_k\), their union by
\(\Sigma\), and the projection onto the time axis by \(\pi_t\).

\begin{theorem}\label{thm:flat-all}\label{thm:stationary-flat}
Let \(u\) solve \eqref{eq:mother-model} under the above assumptions.
At each interior singular point \(a=(x_a,t_a)\), the positive phase
satisfies the quadratic forward clearing estimate
\[
 B_{r/2}(x_a)\times[t_a+C_a r^2,t_a+\tau_a]\subset\{u>0\}
 \qquad(0<r<r_a)
\]
for suitable \(C_a,r_a,\tau_a>0\), with \(C_a r_a^2\le\tau_a\)
and with the cylinders contained in \(\mathcal U\).

For each finite \(P>2\) and each \(0<\alpha<1\), the interior singular
set has a countable cover by bounded sets \(E\) of a single rank on which
\begin{equation}\label{eq:main-modulus}
 |t_b-t_a|\le C_E|x_b-x_a|^P ,
\end{equation}
where the cover and constants may depend on \(P,\alpha\). On a
rank-\(k\) piece the spatial image is contained in a \(C^{1,\alpha}\)
graph of dimension at most \(n-k\). The cover can be refined so that each
piece has compact closure and spatial projection maps that closure
isometrically onto the Euclidean
closure of its spatial image, with the spacetime metric
\(\max(|x-x'|,|t-t'|^{1/2})\) on the domain.
The full-rank stratum is countable.
\end{theorem}

\begin{corollary}\label{cor:constant-stefan}
Let \(u\) be a locally bounded distributional solution of
\((\partial_t-\Delta)u=-f_0\1_{\{u>0\}}\), \(f_0>0\),
with \(u\ge0\), \(u_t\ge0\),
and \(u_t>0\) in \(\{u>0\}\), in the integrated-temperature
formulation of the melting problem. In every space dimension the
nonempty set of interior singular times has Hausdorff and packing
dimension zero.
\end{corollary}

\begin{corollary}\label{cor:time-dimensions}
Under the hypotheses of Theorem~\ref{thm:flat-all}, the nonempty singular
time set has Hausdorff and packing dimension zero. Thus for almost
every time the interior free boundary has only regular points. The
parabolic Hausdorff and packing dimensions of \(\Sigma_k\) are at most
\(n-k\).
\end{corollary}

\begin{corollary}\label{cor:flat-time-jets}
For each integer \(m\ge1\) and \(0<\alpha<1\), there is a countable
cover of the interior singular set by pieces whose parameter
closures \(K\) in the spatial graph coordinates of
Theorem~\ref{thm:flat-all} are compact. The time function on each
piece extends continuously to \(K\) and has a \(C^{m,\alpha}\)
extension in those parameter variables with all derivatives of
orders \(1,\dots,m\) equal to zero on \(K\).
\end{corollary}

\begin{corollary}\label{cor:mother-flux}
Let \(K,\mathcal E,R\) be smooth functions of \((x,t,s)\) vanishing
at \(s=0\), with \(K_s,\mathcal E_s>0\) on the local nonnegative
pressure range containing zero. For a smooth positive source \(f\)
and a stationary operator \(L_0=A_0(x):D^2+b_0(x)\cdot\nabla\)
with the spatial coefficient bounds of \eqref{eq:mother-model}, consider
\[
 \partial_t\mathcal E(x,t,u)-L_0K(x,t,u)
       =-f(x,t)\1_{\{u>0\}}+R(x,t,u).
\]
Set \(v=K(x,t,u)\), let \(J\) be the inverse of \(K\) in \(s\), and
define \(\mathfrak a=\mathcal E_s/K_s\). Assume \(u\ge0\) and that
\(v\) has the local spatial \(C^{1,1}\) and time Lipschitz bounds,
with \(v_t\ge0\) and \(v_t>0\) in \(\{v>0\}\). Assume that
\begin{equation}\label{eq:enthalpy-transformed-sink}
 \partial_t\!\left[(f+\mathcal E_t-R-\mathfrak a K_t)
                              (x,t,J(x,t,v))\right]\le0
\end{equation}
at fixed \(v\ge0\) near zero. Then the clearing, graph and time
conclusions of Theorem~\ref{thm:flat-all} apply to the singular points
of \(u\).
\end{corollary}

\begin{proof}
By the chain rule,
\[
 \partial_t\mathcal E(x,t,u)
 =\mathfrak a(x,t,u)v_t+\mathcal E_t(x,t,u)
  -\mathfrak a(x,t,u)K_t(x,t,u).
\]
It follows that \(v\) satisfies \eqref{eq:mother-model} with
\(B=\mathfrak a\circ J\) and with \(G\) equal to the expression
differentiated in \eqref{eq:enthalpy-transformed-sink}.
The terms involving \(\mathcal E_t,K_t,R\) vanish at \(u=0\).
Their contribution therefore lies inside the phase indicator, and
\(G(x,t,0)=f\). The mass is bounded above and away from zero on
each compact local cylinder. Since \(L_0\) is stationary, the
fixed-\(v\) derivative condition implies \(\mathcal J_v=-G_t\ge0\)
in the positive phase near contact. This satisfies
\eqref{eq:tensor-osgood} with \(F(s)=s\).

The positive and contact sets of \(u\) and \(v\) coincide. Under
the first parabolic rescaling at \(a\), the multiplier
\(K(x,t,u)/u\), extended smoothly to \(u=0\), converges locally
uniformly to \(K_s(x_a,t_a,0)>0\). Their first blow-ups thus differ
by a positive constant, and the singular ranks agree.
\end{proof}

For \(u_t-L_0K(u)=-f(x,t)\1_{\{u>0\}}\), this applies with
\(\mathcal E(s)=s\) and \(R=0\) if \(f_t\le0\). For
\(K(s)=s+\kappa s^2\) with \(\kappa>0\), the mass is
\(B(v)=(1+4\kappa v)^{-1/2}\).
The exact pressure reparametrization
\(\partial_t K(u)-\Delta K(u)=-f\1_{\{u>0\}}\) corresponds to
\(\mathcal E=K\).

\begin{corollary}\label{cor:mother-scalar-diffusion}
For smooth \(d(x,t),f(x,t),c(x,t)\) with \(d,f>0\) and \(L_0\) as in
Corollary~\ref{cor:mother-flux}, consider
\[
 u_t-d(x,t)L_0u-c(x,t)u=-f(x,t)\1_{\{u>0\}} .
\]
Assume the local spatial \(C^{1,1}\) and temporal Lipschitz bounds,
nonnegativity, and the two temperature sign conditions in
\eqref{eq:mother-model}. If \(\partial_t(f/d)\le0\) and
\(\partial_t(c/d)\ge0\), all its conclusions hold.
\end{corollary}

\begin{proof}
After division by \(d\), the rescaled equation has \(B=1/d\)
and \(G(x,t,s)=(f-cs)/d\). The hypotheses imply \(G(x,t,0)>0\)
and \(G_t=(f/d)_t-s(c/d)_t\le0\) at fixed \(s\ge0\).
The stationary operator \(L_0\) then yields the total thermal
source \(-G_t\ge0\), so Theorem~\ref{thm:flat-all} applies with
\(F(s)=s\).
\end{proof}

In the planar heat equation with a positive, strictly decreasing
sink \(G(x,t)\), Theorem~\ref{thm:uncountable-rank-one-times} constructs
a solution with strictly positive temperature in the liquid phase
whose rank-one singular times contain an uncountable compact set.
Corollary~\ref{cor:uncountable-prescribed-sink} realizes the same
phenomenon for any prescribed positive smooth sink \(q\) in
dimensions \(n\ge2\). The coefficients \(A=a(x,t)I\) and
\(B=a(x,t)\) yield the effective heat sink \(q/a\) after division by
the mass.
For the classical planar problem, countability is known for a
Baire-generic class with bounded domain and zero initial pressure
\cite[Corollary~1.2]{CF}. Countability for every solution in the
classical planar setting remains open.

Convergence of the integral in \eqref{eq:tensor-osgood} permits a
more severe failure. For every such modulus,
Proposition~\ref{prop:tensor-osgood-sharp} constructs a constant-sink
solution with \(B=1\) and \(A=A(x,t)\) for which the singular times
contain an interval. Section~\ref{sec:contact-shear} transfers the
heat-obstacle geometry to a particular nonlinear Hessian law by an
invertible change of variables. With a source bound along the
solution, Theorem~\ref{thm:fully-nonlinear-null-slice} establishes
clearing after a spatially null contact slice for fully nonlinear
scalar equations. Prior work on fully nonlinear parabolic obstacle
problems includes the regular--singular decomposition and Lipschitz
containment of the singular set of Audrito and Kukuljan \cite{AK}.
For parabolic strong maximum principles in viscosity form, see
Da Lio \cite{DaLio04}. For regular free boundaries in fully nonlinear
and inhomogeneous Stefan problems, see \cite{Wang24,FFGL26}.

A linear specialization is
\begin{equation}\label{eq:stationary-model}
 \begin{gathered}
 \mathcal P u=-f\1_{\{u>0\}},\qquad
 \mathcal P=\partial_t-A(x):D^2-b_0(x)\cdot\nabla-c(x,t),\\
 u\ge0,\qquad u_t\ge0,\qquad u_t>0\text{ in }\{u>0\},\qquad
 f>0,\qquad f_t\le0,\qquad c_t\ge0 .
 \end{gathered}
\end{equation}
Here \(B=1\) and \(G=f-cs\). With \(H=\partial_t-\Delta\),
the specialization \(A=I\), \(b_0=0\) reads
\begin{equation}\label{eq:model}
 (H-\pot(x,t))u=-f\1_{\{u>0\}},\qquad \pot=c .
\end{equation}
The source is \(\mathcal J_u=-f_t+c_tu\ge0\). If it is strictly
positive, an interior zero of the nonnegative temperature in the
positive phase contradicts the differentiated equation at that minimum.
We write \(\Op(r^s)\) for a bound \(C_\epsilon r^{s-\epsilon}\) for each
\(\epsilon>0\), including when the bound is in a scaled norm.

\paragraph{Earlier time and dimension estimates.}
For the classical Stefan problem, Figalli, Ros-Oton and Serra proved
\(\dim_{\rm par}\Sigma\le n-1\) in every dimension. The singular times
have Hausdorff dimension zero in dimension two and at most \(1/2\)
in dimension three \cite[Theorems~1.1--1.3 and Corollary~1.4]{FRS}.
They decompose the singular set into \(\Sigma^\infty\), whose time
projection has Hausdorff dimension zero, and a remainder of parabolic
Hausdorff dimension at most \(n-2\). On \(\Sigma^\infty\), the
estimate in \cite[Eq.~(14.10)]{FRS} bounds time differences by
arbitrarily high powers of the spatial separation on localized pieces.
Covering each bounded piece by spatial cubes shows that its time
projection also has packing dimension zero when nonempty.
Colombo established classical quadratic forward clearing and
countable parabolic \((n-2)\)-rectifiability of the remainder, as well
as zero \(\mathcal H^{1/2}\) measure of the time projection in dimension
three and zero Lebesgue measure in dimension four
\cite[Theorems~1.1--1.2, Proposition~6.1 and Lemma~6.4]{Col}.

For each classical solution, Colombo and Figalli proved arbitrary-order
pointwise time flatness and finite-order containing manifolds on the
entire rank-one stratum \cite[Proposition~2.12 and Eq.~(2.14)]{CF}.
Colombo outlined the rank-one argument in his Berlin lecture
\cite{ColBerlin26}.
For fixed \(P\), localizing the radii in the pointwise estimate and
covering the bounded spatial images by cubes yields upper box dimension
at most \(n/P\) on each time image. Thus the rank-one time projection
has packing as well as Hausdorff dimension zero
\cite[Remark~2.16]{CF}. The full-rank layer in dimension two adds
only countably many times. The new classical time estimate in
Theorem~\ref{thm:flat-all} concerns the intermediate ranks
\(2\le k<n\), beginning with \((n,k)=(3,2)\). For those ranks,
Fioravanti, Ros-Oton and Torres-Latorre had obtained local spatial
\(C^1\) manifolds with tangent modulus
\(O(|\log r|^{-\epsilon})\) \cite[Corollary~3.2(d)]{FRTL}.

Mart\'inez and Ros-Oton proved the parabolic Hausdorff dimension
bound \(n-1\) for the heat obstacle problem with a positive Lipschitz
spatial sink and strictly positive temperature
\cite[Theorem~1.1]{MRO}. In the supercooled problem, Engelstein, Kim
and Munoz established arbitrary-order time flatness and a Whitney
extension for a subset of the top stratum that describes jumps
\cite[Eq.~(8.8) of v1]{EKM26}. Version~2 states the zero Minkowski
dimension of the time projection of this subset on compact
subregions \cite[Theorem~1.3 of v2]{EKM26}.

\paragraph{The forward thin profile.}
Carducci, R.~Colombo and Torres-Latorre obtained local \(C^1\)
regularity of the arrival-time graph for the thin Stefan problem
with positive temperature in the upper half-cylinder
\cite[Theorem~1.1]{CCT26}. The positive-part ellipsoidal ansatz also
appears in the stationary fractional obstacle problem. Kitano
determined its exponent and coefficients under positive definite
quadratic forcing \cite[Theorems~1.1--1.2]{Kitano26}, building on
fractional Laplacian formulas for ellipsoids \cite{AJS21}. Here the
initial data arise from the cubic blow-up at a rank-one point of the
thick Stefan problem. Proposition~\ref{prop:rank-one-forward-cubic}
determines the matrix and amplitude of the trace for the causal heat
operator, with zero data before the initial time. The computation uses
the Dirichlet-to-Neumann representation of the fractional heat operator
\cite{NS16,ST17} and a one-dimensional fractional Laplacian identity
\cite{Dyda}. Corollary~\ref{cor:rank-one-fiber-time} relates this
profile to the last contact of the original pressure on frozen normal
fibers.

\paragraph{Temperature and extinction.}
Fioravanti, Ros-Oton and Torres-Latorre investigated extinction at
ranks \(k\ge2\) and obtained local \(C^1\) arrival-time graphs off the
rank-one stratum \cite[Theorems~1.1, 1.3 and~1.4, Proposition~6.1
and Corollary~6.5]{FRTL}. At full rank, the Caffarelli--Friedman
temperature upper bounds \cite{CafFriedman79} read
\(C\exp(-c|\log r|^{1/2-\delta})\) in dimension two and \(C|\log r|^{-2/(n-2)+\delta}\) in higher
dimensions, for small \(\delta>0\). The endpoint \(\delta=0\)
is posed in \cite[Theorem~2.3(iv) and Eqs.~(1.2)--(1.3)]{FRTL}.
Radial melting was studied by Herrero and Vel\'azquez and by
Had\v{z}i\'c and Rapha\"el \cite{HV97,HR19}. The exact full-rank
radius constant obtained below for an isotropic normal quadratic
in dimensions \(n\ge3\) agrees with the classical radial constant
of Kriventsov and Weiss \cite[Theorem~1.1]{KWradial}.

Andreucci, Herrero and Vel\'azquez catalogued possible behaviors
near extinction \cite{AHV01}. For planar inward solidification,
McCue, King and Riley derived formal asymptotics for the ellipse,
its leading scale, and the temperature coefficient
\cite[Section~3, Eqs.~(3.19)--(3.25)]{MKR2}. Their predicted
coefficients agree with the planar formulas of
Theorem~\ref{prop:thermal-asymptotics} and
Corollary~\ref{cor:full-rank-ellipsoid} after normalization.
Their three-dimensional analysis also predicts an ellipsoidal
profile and describes the interface speed and nearby temperature
\cite{MKR3}. Ageno announced, in joint work in progress with
Had\v{z}i\'c and Rapha\"el, convergence to an ellipse for solutions
with an initial interface close to an ellipse
\cite{AgHR26}.

For classical constant-sink pressures with nonnegative temperature,
Corollary~\ref{cor:classical-extinction} establishes the sharp
endpoint at every rank \(k\ge2\). It distinguishes a strictly positive
branch with an exact asymptotic from one in which the temperature
vanishes locally before the singular time. The fixed-heat extension
to variable sinks assumes \(G_t\le C u_t\) along the positive phase
and the local pressure bounds. Under the hypotheses of
Theorem~\ref{thm:flat-all}, Theorem~\ref{prop:thermal-asymptotics}
determines the exact anisotropic constants and
Corollary~\ref{cor:full-rank-ellipsoid} establishes the full-rank
contact profile. At fixed rank the outer temperature coefficient is
largest for an isotropic normal quadratic.
Theorem~\ref{thm:intrinsic-temperature-speed} identifies the
temperature at the contact scale with the derivative of the ellipsoid
profile with respect to its height parameter and determines the
signed normal velocity. At full rank, the time interval from
arrival at a nearby point to extinction has the value and gradient
asymptotics of Corollary~\ref{cor:dynamic-full-rank-arrival}.
Theorem~\ref{thm:full-rank-arrival-hessian} controls its spatial Hessian
away from the singular point and proves its local strict convexity.
A strictly positive frozen thermal source also suffices locally by
Proposition~\ref{prop:strict-frozen-source}.

\paragraph{Outline of the proof.}
We freeze the spatial metric at the singular point. The integral
condition gives lower bounds on the temperature in normal directions,
which allow an exponential pressure change with strictly positive
total thermal source (Proposition~\ref{prop:thermal-seed}). At rank
one we adapt Colombo's frequency argument on a half-line
\cite[Lemma~3.2 and proof of Theorem~3.1]{Col}. The backward cubic
describes the two regular faces that meet at the singular point
\cite[proof of Theorem~1.3]{FRS}
\cite[proof of Theorem~1.2, Step~1]{Col}
\cite[Theorem~2.9 and Corollary~2.11]{CF}. Comparing their positions
and flattened pressures recovers the temperature slopes at their
coincidence, even for the continuations whose temperatures can change
sign. A one-sided Poisson comparison then proves forward clearing
(Lemma~\ref{lem:rank_one_parabolic_clearing}).

The intermediate-rank argument begins with caloric quadratic second
limits and forward clearing. The classical estimates are in
\cite[Prop.~6.7(a)]{FRS} and \cite[Sec.~6.1]{Col}. The stationary
ellipsoid solutions of \cite[Appendix~A, Step~1]{EFW} provide
logarithmic profiles when \(k=2\) and Newtonian profiles when
\(k\ge3\). Gaussian estimates for tangential derivatives identify
the directions in which the rescaled pressure varies least, called
quiet directions below. The estimates control the displacement
between nearby singular points relative to this subspace, and capacity
estimates control the thermal coefficients in its complement.
We compare the resulting derivatives at the two points by spatial
translation and successively restrict to kernels of the coefficients.
A further comparison at the final time of the matching argument
improves the time estimate. When the quiet subspace has dimension at most one, the
zero-dimensional pieces are singletons and the one-dimensional
pieces require only one comparison. Together these cases cover
the entire rank-two stratum in dimension three
(Proposition~\ref{prop:quiet-line-time}).

Sections~2--5 develop the comparison estimates and blow-ups and
settle the rank-one and full-rank cases. Sections~\ref{sec:middle}
and~\ref{sec:matching} treat intermediate ranks, and
Section~\ref{sec:thermal-endpoints} establishes the temperature and
interface asymptotics. Section~\ref{sec:extensions} gives changes
of variables, applications, and counterexamples.

\subsection*{Proofs of the corollaries to Theorem~\ref{thm:flat-all}}
\begin{proof}[Proof of Corollary~\ref{cor:constant-stefan}]
Local estimates for the heat equation with bounded right-hand side
place \(u\) in \(W^{2,1}_p\) for every finite \(p\) and yield a
continuous representative. In the formulation of
\cite[Eq.~(1.1)]{FRS}, the comparison function \(-f_0t\) satisfies
\((\Delta-\partial_t)(-f_0t)=f_0\). The interior pressure bounds
then follow from \cite[Theorem~1]{ALS} on backward cylinders whose
top lies strictly later than the interior time under consideration.
Corollary~\ref{cor:time-dimensions} applies with
\(A=I\), \(b=0\), \(B=1\), and \(G=f_0\).
\end{proof}

\begin{proof}[Proof of Corollary~\ref{cor:time-dimensions}]
A bounded parameter set in \(\R^d\) can be covered by \(O(h^{-d})\)
cubes of side \(h\). We restrict the parameterizations to compact
subpatches to ensure uniform Lipschitz bounds. The time image of the part of \(E\) above any such cube has
diameter \(O(h^P)\) by \eqref{eq:main-modulus}. For \(d=0\) the
estimate holds for singletons. Consequently,
\begin{equation}\label{eq:time-cover-dimension}
 \overline{\dim}_{\mathrm B}\pi_t(E)\le d/P .
\end{equation}
For each fixed \(P\), upper box dimension bounds packing dimension
on each piece. Countable stability therefore bounds the Hausdorff and
packing dimensions of the whole time projection by \((n-1)/P\).
Letting \(P\to\infty\) yields both zero-dimensionality and the
Lebesgue-null exceptional time set. The spatial isometry and countable
stability also yield the parabolic dimension bounds for each stratum.
\end{proof}

\begin{proof}[Proof of Corollary~\ref{cor:flat-time-jets}]
Fix \(P>\max(2,m+\alpha)\). On the compact parameter closure \(K\)
we prescribe the continuous time values and set the positive-order
jets to zero. The Lipschitz parametrization and
\eqref{eq:main-modulus} bound the value remainder by
\(C|y-y'|^P\le C'|y-y'|^{m+\alpha}\) on \(K\). The derivative
remainders vanish, so the Whitney extension theorem
\cite[Chapter~VI, Theorem~4]{Stein} supplies a \(C^{m,\alpha}\)
extension with the prescribed jets.
\end{proof}

\section{Pressure comparison and Gaussian bounds}\label{sec:comparison}

\subsection{Stopped comparison and Gaussian data}
\begin{lemma}\label{lem:stopped-comparison}
Let \(\Omega\) be an open spacetime domain localized in a bounded
cylinder. On a larger spatial ball let \(A\) be symmetric, uniformly
elliptic and bounded by \(\Lambda I\), Lipschitz in \(x\) uniformly
in time and Borel in time. Let \(b,c\) be bounded Borel
coefficients on \(\Omega\). Suppose \(F\) is bounded,
continuous and locally \(W^{2,1}_{n+1}\) in \(\Omega\), and
\[
 (\partial_t-A:D^2-b\cdot\nabla-c)F+d\le g
 \quad\text{a.e. in }\Omega,\qquad d\ge0,
\]
where \(d,g\) are bounded Borel functions. For \((x_1,t_1)\in\Omega\)
and \(t_0<t_1\), let \(X_s\) be the backward diffusion starting at
\(x_1\) with diffusion matrix \((2A(X_s,t_1-s))^{1/2}\) and drift
\(b(X_s,t_1-s)\). Let \(S\) be the first exit time of
\(Z_s=(X_s,t_1-s)\) from \(\Omega\), truncated at
\(T=t_1-t_0\), and let \(J_s=\exp(\int_0^s c(Z_v)\,\dd v)\)
for \(0\le s\le S\). The trace \(F^\partial\) is the upper limit
from within \(\Omega\). Then
\begin{equation}\label{eq:stopped-comparison}
 F(x_1,t_1)+\mathbb E\int_0^S J_s d(X_s,t_1-s)\,\dd s
 \le \mathbb E[J_S F^\partial(X_S,t_1-S)]
     +\mathbb E\int_0^S J_s g_+(X_s,t_1-s)\,\dd s .
\end{equation}
If the path reaches \(t=t_0\) at an interior point, the trace equals \(F\) there.
The forcing contribution is bounded by the time integral of the
sectional \(L^\infty\) norms of \(g_+\), multiplied by \(e^{\|c\|_\infty T}\).
Trace bounds apply at the stopping point, whether on the bottom slice or on any portion of the exit boundary, including horizontal faces of a time-dependent domain.
If exits through an outer side are covered by intervals with elapsed
time at most \(T_j\) and distance at least \(d_j>0\) from \(x_1\), where
\(2\|b\|_\infty T_j\le d_j\), the total weight of these exits is at most
\begin{equation}\label{eq:side-buffer}
 C_n e^{\|c\|_\infty T}\sum_j
       \exp\!\left(-c_n d_j^2/(\Lambda T_j)\right).
\end{equation}
For \(0\le s\le T\) and each fixed \(p\ge1\), the maximal moment satisfies
\[
 \mathbb E\sup_{0\le v\le s}|X_{v\wedge S}-x_1|^p
 \le C_{p,n}\big((\Lambda s)^{p/2}+(\|b\|_\infty s)^p\big).
\]
For a signed equation with equality and \(d=0\) one obtains the
absolute comparison by applying \eqref{eq:stopped-comparison} to both
signs, using the upper trace of \(|F|\) and the forcing \(|g|\).
\end{lemma}

\begin{proof}
Projection onto a closed ball containing the domain extends the
diffusion matrix, and uniform ellipticity ensures that its positive
square root remains spatially Lipschitz. Girsanov's theorem adds the
zero extension of the bounded measurable drift to the drift-free
diffusion. Uniform ellipticity makes the Girsanov
integrand bounded, so its exponential is a martingale on \([0,T]\).
Under the resulting law the path is an It\^o process with bounded
drift and uniformly elliptic bounded covariance. For a containing
ball \(B\) and its spatial exit time \(\tau_B\), the parabolic
occupation estimate \cite[Theorem~2]{KrylovOccupation} gives
\[
 \mathbb E\int_0^{T\wedge\tau_B}|h(Z_s)|\,\dd s
 \le C\|h\|_{L^{n+1}(B\times(t_0,t_1))}
\]
after time reversal. Indeed, take exponent \(n+1\) there on the
integrand supported in \(B\times(0,T)\). The determinant and
discount weights are bounded below on this time interval by the
ellipticity and coefficient bounds. This estimate applies under the
drifted law, so it also permits sectional essential upper bounds
for \(g_+\) in the stopped time integral.

For large \(m\), let \(S_m\) be the first exit time from
\(\{Z\in\Omega:\operatorname{dist}(Z,\Omega^c)>1/m\}\), truncated
at \(T\). For each fixed \(m\), the stopped paths stay in a compact
subset of \(\Omega\), on a neighborhood of which smooth
mollifications \(F_\epsilon\) converge uniformly and in
\(W^{2,1}_{n+1}\). Applying the ordinary It\^o product rule to
\(J_sF_\epsilon(Z_s)\) yields the expectation identity at \(S_m\). By the occupation estimate the integrals of the errors
in its first time and first and second spatial derivatives tend to
zero. This gives the stopped expectation version of the
It\^o--Krylov formula \cite[Theorem~2.10.1]{KrylovDiffusion}.
The sign of the drift term is
\(-J_s(\partial_t-A:D^2-b\cdot\nabla-c)F(Z_s)\), which is at least
\(J_s(d-g)(Z_s)\) for almost every path-time by the same occupation
estimate.

Every path segment ending before \(S\) is compact in \(\Omega\),
so \(S_m\uparrow S\). The path and \(J_s\) are continuous. Reverse
Fatou for the bounded terminal terms gives the upper trace, while
the source and absorption integrals converge by dominated
convergence.

Write \(X_s-x_1\) as its martingale part plus the integrated drift.
The maximal \(p\)-th moment of the stopped martingale is bounded by
\(C_{p,n}(\Lambda s)^{p/2}\), by integrating the coordinate exponential
tail with quadratic variation bounded by \(2\Lambda s\) in each
coordinate. The integrated drift is bounded by \(\|b\|_\infty s\).
An exit in the \(j\)-th interval requires martingale displacement
at least \(d_j/2\) by elapsed time \(T_j\). Some coordinate then
has absolute displacement at least \(d_j/(2\sqrt n)\). Its maximal
exponential martingale bound, using quadratic variation at most
\(2\Lambda T_j\), gives a bound \(2n\exp(-d_j^2/(16n\Lambda T_j))\)
after the union over coordinates. Summing and multiplying by the
potential weight gives \eqref{eq:side-buffer}.
\end{proof}

\subsection{Pressure comparison and normalization}\label{sec:normalized-comparison}

\begin{lemma}\label{lem:mother-kato}
Let \(v_i\ge0\) be strong pressures with the local spatial Hessian and
temperature bounds, and suppose
\[
 a_i(v_i)(v_i)_t-L_i v_i=-f_i\chi_i+S_i(v_i)+R_i,\qquad
 \chi_i=\1_{\{v_i>0\}},\quad L_i=A_i:D^2+b_i\cdot\nabla .
\]
The explicit variables \((x,t)\) on all coefficients, including
\(A_i\) and \(b_i\), are suppressed.
On a fixed compact subcylinder, the coefficients are locally smooth,
the masses are bounded away from zero, and the equations are uniformly
parabolic. We have \(f_i>0\) and \(S_i(x,t,0)=0\). A common
pressure interval contains zero and the ranges of both pressures.
Let
\(\delta_a,\delta_A,\delta_b,\delta_f,\delta_S\) be upper bounds on the
coefficient differences, which may depend on \((x,t)\).
The bound \(\delta_a\) compares masses at the same pressure, and
\(\delta_S\) bounds the difference of \(\partial_s S_i\) on the
pressure range. With \(F=|v_1-v_2|\), one has
\begin{align}
 &(a_1(v_1)\partial_t-L_1+c_{12})F+f_1|\chi_1-\chi_2|\notag\\
 &\qquad\le
 \delta_a |(v_2)_t|+\delta_A |D^2 v_2|
 +\delta_b|\nabla v_2|+\delta_f\chi_2+\delta_S v_2+|R_1-R_2|,
 \label{eq:pressure-kato}
\end{align}
where \(|c_{12}|\lesssim 1+|(v_2)_t|\). The stopped inequality
\eqref{eq:stopped-comparison} holds for \(F\) after division by
\(a_1(v_1)\), with its absorption term and forcing given by
\eqref{eq:pressure-kato}. It applies on any localized comparison
domain. The resulting potential weight and its reciprocal are
bounded above by
\[
 \exp\!\left(C\int_{t_0}^{t_1}
     (1+\|(v_2)_t(\cdot,t)\|_{L^\infty})\,\dd t\right),
\]
with the sectional norms taken on the comparison domain.

For the terminal estimate below we assume uniform coefficient
bounds \(\delta_a,\delta_A,\delta_b,\delta_f,\delta_S\). Suppose \(R_i=0\), \(v_2(z,t_*)=0\), and \(v_2\) is nondecreasing
in time. If \(0<t_*-t_0\le C_0D\), put \(B_D=B_{K\sqrt{D\log(e/D)}}(z)\)
and suppose \(\overline B_D\times[t_0,t_*]\) is in the common cylinder
of coefficient and pressure bounds. Let \(E\) bound the initial
discrepancy on \(B_D\) at \(t_0\). For every fixed \(M>0\),
sufficiently large fixed \(K\), and small \(D>0\),
\begin{equation}\label{eq:mother-terminal-comparison}
 v_1(z,t_*)\lesssim E+(\delta_A+\delta_a+\delta_f)D
                  +\delta_b D^{3/2}+\delta_S D^2+D^M.
\end{equation}
The same right-hand side controls the expected time spent in phase
disagreement before stopping, with a constant depending also on
the positive lower bound of \(f_1/a_1(v_1)\). At an observation point \(z_1\)
with \(|z_1-z|\lesssim\sqrt D\), the occupation bound still holds,
and the bound for \(v_1(z_1,t_*)\) has the additional term
\(C|z_1-z|^2\).
\end{lemma}

\begin{proof}
We subtract the equations with \(a_1(v_1)\partial_t-L_1\) on the left.
The terms involving differences at a fixed state are
\[
 \begin{aligned}
 &(a_2(v_2)-a_1(v_2))(v_2)_t+(L_1-L_2)v_2
        +(f_2-f_1)\chi_2\\
 &\qquad +(S_1(v_2)-S_2(v_2))+(R_1-R_2).
 \end{aligned}
\]
Moving the state differences of \(a_1\) and \(S_1\) to the left
gives the potential
\[
 c_{12}=(v_2)_t\int_0^1\partial_s a_1(v_2+\lambda(v_1-v_2))\,\dd\lambda
        -\int_0^1\partial_s S_1(v_2+\lambda(v_1-v_2))\,\dd\lambda .
\]
The remaining \(S_i\) difference is bounded by \(\delta_S v_2\)
because \(S_1,S_2\) vanish at zero. Put \(w=v_1-v_2\) and
\(\phi_\epsilon(w)=\sqrt{w^2+\epsilon^2}-\epsilon\).
The chain rule gives the differential inequality for
\(\phi_\epsilon(w)\) with the same right-hand side as
\eqref{eq:pressure-kato}, up to \(O(\epsilon\|c_{12}\|_\infty)\).
Here \(|\phi_\epsilon'|\le1\),
\(|\phi_\epsilon-\phi_\epsilon'w|\le\epsilon\), and
convexity makes the second-derivative term nonpositive.
The absorption is
\(f_1\phi_\epsilon'(w)(\chi_1-\chi_2)\ge0\), which converges to
\(f_1|\chi_1-\chi_2|\) because \(w\ne0\) wherever the phases differ.
Passing to the limit gives \eqref{eq:pressure-kato} in the weak
sense, writing the spatial operator in divergence form with
its spatial coefficient derivatives included in the drift.

For the stopped estimate apply Lemma~\ref{lem:stopped-comparison}
to each \(\phi_\epsilon(w)\) after mass division. Its diffusion
coefficient \(A_1/a_1(v_1)\) is uniformly elliptic and spatially
Lipschitz on the localized ball. The drift is \(b_1/a_1(v_1)\)
and the potential is \(-c_{12}/a_1(v_1)\), both bounded Borel.
The spatial Hessian and time derivative bounds ensure that
\(\phi_\epsilon(w)\) belongs locally to \(W^{2,1}_{n+1}\) for each
\(\epsilon>0\). The same path and stopping time apply for all
\(\epsilon\). Uniform convergence for the pressure values and
dominated convergence for the integrals give the stated comparison.

For \eqref{eq:mother-terminal-comparison}, the path stops on the
initial slice or the lateral boundary. Starting at \(z\) or at
\(z_1\) with \(|z_1-z|\lesssim\sqrt D\), the distance to that boundary is at least
\(K\sqrt{D\log(e/D)}/2\) for small \(D\). The drift displacement
over \(C_0D\) is smaller than half this distance. Choose \(K\) in
\eqref{eq:side-buffer} so the Gaussian exponent dominates
\(M\log(e/D)\). The contribution of the bounded lateral data,
including its potential weight, is \(O(D^M)\).
On the backward line at \(z\), the pressure \(v_2\) vanishes by
monotonicity and its spatial gradient vanishes by nonnegativity.
The first and second displacement moments therefore give
\(O(D^{3/2})\) and \(O(D^2)\) for the integrals of its gradient
and value, respectively. The other forcing terms use the
uniform derivative bounds and elapsed time \(O(D)\).
The occupation estimate uses the positive lower bounds of
\(f_1/a_1(v_1)\) and of the weight \(J_s\) on the compact cylinder.
For a start at \(z_1\) the exit distance is still comparable to the
ball radius and the first and second moments about \(z\) are bounded by \(C(\sqrt{s}+|z_1-z|)\) and \(C(s+|z_1-z|^2)\) for small \(D\).
The integrated bounds are unchanged and
\(v_2(z_1,t_*)\lesssim |z_1-z|^2\).
\end{proof}

In the raw equation \eqref{eq:mother-model}, take \(f=G(x,t,0)\)
and \(S(x,t,s)=f(x,t)-G(x,t,s)\) in Lemma~\ref{lem:mother-kato}.
For two pressures with the same law, all coefficient differences
vanish. For translates of the same law by spatial and temporal
distances \(O(h)\) and \(O(h^2)\), their contribution on an age-\(D\)
comparison is \(O(hD)\).

When using a signed difference, one may write the phase term as
\[
 -f_1\chi_1+f_2\chi_2
 =\tfrac12(f_1+f_2)(\chi_2-\chi_1)
   -\tfrac12(f_1-f_2)(\chi_1+\chi_2).
\]
The first term has the sign opposite to \(v_1-v_2\) wherever
the phases differ. The second term is bounded by \(|f_1-f_2|\).

For the parameter equations take \(g=G(x,t,0)\) and \(V=u/g\).
Then in the full cylinder
\begin{equation}\label{eq:mother-normalized}
 a(x,t,V)V_t-LV=-\1_{\{V>0\}}+\Gamma(x,t,V),
 \qquad a(x,t,s)=B(x,t,g(x,t)s),
\end{equation}
where
\[
 \begin{aligned}
 L&=A(x,t):D^2+b^V(x,t)\cdot\nabla,\qquad
 b^V=b+2A\nabla\log g,\\
 \Gamma(x,t,s)&=s\left(\frac{L_tg}{g}-\frac{a(x,t,s)g_t}{g}\right)
                        -\frac{G(x,t,g s)-g}{g}.
 \end{aligned}
\]
This follows by substitution and spatial product differentiation.
In particular \(\Gamma(x,t,0)=0\). On the local cylinders of
Lemma~\ref{lem:tensor-thermal-gauge}, the normalized pressure
is nondecreasing in time. After shrinking such a cylinder, the ratio bound there implies
\(u_t/u\ge|\partial_t\log g|\) in the positive phase, hence
\(V_t=(u_t-u\partial_t\log g)/g\ge0\). The weak time derivative of
\(V\) vanishes almost everywhere on the contact set. Time Lipschitz
continuity and spatial continuity thus ensure that \(V\) is
nondecreasing along every vertical line of the cylinder.
This normalization is identical before and after the exponential
pressure change because both \(u\) and \(g\) are divided by the same
factor. If this factor is \(e^{K(t-t_a)}\), it leaves \(a,b^V\) and
\(L_tg/g\) unchanged. With \(\widetilde g=g/e^{K(t-t_a)}\) the
transformed sink satisfies
\[
 \frac{\widetilde G(x,t,\widetilde g s)}{\widetilde g}
 =\frac{G(x,t,g s)}{g}+Kas .
\]
The change \(-K\) in \(\partial_t\log\widetilde g\) gives
\(+Kas\) in the mass term of \(\Gamma\), canceling the sink change.
The comparison
uses the same normalized law with unit phase sink.
At a regular face the positive-side trace is \(A(x,t):D^2V=1\),
since \(V,\nabla V,V_t\) vanish there.

\subsection{Gaussian data estimates}
\begin{lemma}\label{lem:gaussian-data}
Suppose \(F\) is bounded and
continuous on a fixed physical cylinder centered at the origin, with
\(HF\le C(|x|^a+|t|^{a/2})\) in distributions, \(a\ge0\) fixed. Let
\(K_\sigma\) be the heat kernel and \(0\le\zeta\le1\) a smooth cutoff
compactly supported in the cylinder's spatial section and equal to
one near zero. The
same estimate allows \((H-c)F\le C(|x|^a+|t|^{a/2})\) for
\(F\ge0\) and a bounded potential \(c\) if the initial integral is
multiplied by \(e^{2\|c\|_\infty R^2}\). For fixed
\(A>0\) and sufficiently small \(R\), the data at \(-R^2\) give, for
\(|x|\le AR\) and \(|t|\le R^2/2\),
\begin{equation}\label{eq:heat-old-slice}
 F(x,t)\le \int K_{t+R^2}(x-y)\zeta(y)F(y,-R^2)\,\dd y
          +C_A R^{2+a}+O(e^{-c/R^2}),
\end{equation}
where the cutoff product is extended by zero outside the spatial
section. More generally, for \(x\) in a fixed sufficiently small
ball, the forcing term before imposing \(|x|\le AR\) is bounded by
\(C\sigma(|x|^a+R^a)\), where \(\sigma=t+R^2\) is in the same time
window. Writing \(\gamma_R\) for the density of \(N(0,2R^2I)\), the
dual kernel bound is
\begin{equation}\label{eq:heat-gaussian-dual}
 \|K_\sigma(x-\cdot)\|_{L^2(\gamma_R^{-1}\dd y)}
  =\left(\frac{R^2}{\sqrt{\sigma(2R^2-\sigma)}}\right)^{n/2}
    \exp\!\left(\frac{|x|^2}{4(2R^2-\sigma)}\right),
 \qquad 0<\sigma<2R^2 .
\end{equation}
For the indicated \(x,t\) this bounds the integral by
\(C_A\|\zeta(RX)F(RX,-R^2)\|_{L^2(\gamma)}\), since
\(\sigma/R^2\in[1/2,3/2]\). The upper endpoint \(2R^2\) in the
duality formula is excluded even at \(x=0\), where the squared
integrand is constant in \(y\) at that endpoint.
\end{lemma}

\begin{proof}
For \eqref{eq:heat-old-slice} apply
Lemma~\ref{lem:stopped-comparison} with \(A=I\), \(b=0\), on a fixed
comparison ball contained in \(\{\zeta=1\}\), starting in its
half ball. Mollify the heat inequality on a slightly larger
interior cylinder using a nonnegative kernel. For nonnegative
\(F\) with a bounded potential first replace \(c\) by the constant
\(\|c\|_\infty\). The mollified function \(F_\epsilon\) and the
mollified continuous forcing majorant converge uniformly on the
closed comparison cylinder. The stopped initial term agrees
with the cutoff heat integrand on paths that remain in the ball
until the initial slice. On the side
exit event, both contributions are bounded in absolute value
by \(e^{2\|c\|_\infty R^2}\|F\|_\infty\), using \(c=0\) in the
signed case. Thus replacing the initial integral and including
the lateral trace introduces an error of \(O(e^{-c_0/R^2})\) by \eqref{eq:side-buffer}.
With the constant potential the free heat term from the initial slice has factor
\(e^{\|c\|_\infty\sigma}\), which can be enlarged to
\(e^{2\|c\|_\infty R^2}\) because the initial integrand is nonnegative.
The same bounded exponential factor for the forcing is absorbed
into its constant. On the time window, along an unstopped heat
path the expected forcing at elapsed time \(v\) is at most
\(C(|x|^a+v^{a/2}+R^a)\), giving the stated integrated bound
since \(v\le\sigma\le 3R^2/2\).

For \eqref{eq:heat-gaussian-dual}, the quadratic coefficient after
completing the square is \((2R^2-\sigma)/(4\sigma R^2)\),
with center \(2R^2x/(2R^2-\sigma)\). Gaussian integration and the
square root of the resulting integral give the formula.
\end{proof}

\begin{lemma}\label{lem:gaussian-upper}
Assume the local pressure and coefficient bounds and the frozen
equation \eqref{eq:anchor-inputs} of Lemma~\ref{lem:stationary-freeze}
below, with \(f\ge0\) near the contact point \((0,0)\).
Let \(p_*\) be stationary, \(C^2\), \(O(|x|^2)\), and nonnegative
on a fixed interior ball about the center. Suppose
\(|\Delta p_*-f(x,t)|\le C(|x|^a+|t|^{a/2})\), with \(a=1\) or \(2\).
Put \(E(R)=\|\zeta(R\cdot)(u-p_*)(R\cdot,-R^2)\|_2\), in the
Gaussian \(N(0,2I)\). For every fixed \(A>0\) and small \(R\),
\[
 \sup_{|x|\le AR,\, |t|\le R^2/2}|u-p_*|\le C_A(E(R)+R^{2+a}).
\]
If \(u_t\ge0\) and the pressure equation has a positive sink bounded away from
zero on the larger cylinder, then on smaller cylinders separated
from its backward boundary the temperature is bounded essentially
by \(C_A(R^{-2}E(R)+R^a)\). The bound holds pointwise for a continuous
temperature representative.
\end{lemma}

\begin{proof}
The heat source for \(u-p_*\) is
\(\Delta p_*-f+\mathcal R+f\1_{\{u=0\}}\). On the contact set,
\(u-p_*=-p_*\le0\), so convex approximation of the absolute
value yields \(H|u-p_*|\le|\Delta p_*-f|+|\mathcal R|\) in
distributions. The residual has the required order for both values
of \(a\), and \eqref{eq:heat-old-slice} and its dual kernel bound
yield the pressure estimate. For the temperature estimate we use
the positive sink bound to apply \eqref{eq:thermal-mean-value}
below on backward cylinders of radii comparable to \(R\) whose
time endpoints both lie in the cylinder of the pressure estimate. Since \(\theta\ge0\) and \(p_*\)
is stationary, the time integral of \(\theta\) is the difference
of the pressure excess on those endpoints. Its average is at most
\(C_AR^{-2}(E(R)+R^{2+a})\). The contact value, zero spatial
gradient, spatial \(C^{1,1}\) bound at time zero and time Lipschitz
bound give \(u=O_A(R^2)\) on the buffer. The correction \(\kappa u\)
in \eqref{eq:thermal-mean-value} is thus \(O_A(R^2)\). Since \(a\le2\),
this gives the claimed bound, using the continuous representative
where the temperature trace is taken.
\end{proof}

\section{Temperature and local free boundary estimates}
\subsection{Temperature and spatial slices}\label{sec:temperature}

Write \(\theta=u_t\) and \(\chi=\1_{\{u>0\}}\). The spatial gradient
is jointly continuous by interpolation between the spatial \(C^{1,1}\)
and temporal Lipschitz bounds. The pressure, its first derivatives and
its spatial Hessian vanish almost everywhere on the contact set by
the zero-set property of weak derivatives applied first to the
pressure and then to its spatial gradient. In the positive phase,
interior parabolic regularity applied to the pressure equation in
\eqref{eq:mother-model} yields smoothness. The results below specify
their temperature sign hypotheses separately.

\begin{lemma}\label{lem:slice-growth}
On a spatial ball \(B_d(x_0)\) suppose \(v\ge0\) is continuous up
to the boundary and \(\mathcal L v\ge c>0\) in \(\{v>0\}\), for a
uniformly elliptic spatial operator with bounded coefficients and no
zeroth-order term. If \(v(x_0)>0\), its positive component in the ball
has a closure point \(x_*\in\partial B_d(x_0)\) with
\(v(x_*)\ge\kappa d^2\), whenever
\(\kappa\mathcal L|x-x_0|^2<c\) throughout the ball.
\end{lemma}

\begin{proof}
The maximum of \(v-\kappa|x-x_0|^2\) on the component closure is
positive. The spatial comparison principle excludes the interior of
the component, and on its zero-pressure boundary the difference is
nonpositive. Thus the maximum is attained on the sphere. The argument
also applies to distributional subsolutions with smooth spatial
coefficients, by the weak comparison principle.
\end{proof}

\begin{lemma}\label{lem:temperature-signs}
For a nonnegative solution of the pressure equation in
\eqref{eq:mother-model} with the stated local pressure bounds, the
explicit coefficient derivatives below are taken at fixed pressure.
In \(\{u>0\}\) the temperature satisfies
\begin{equation}\label{eq:mother-temperature}
 (B\partial_t-L_t+B_t+B_s\theta+G_s)\theta=\mathcal J_u .
\end{equation}
If \(\theta\ge0\) and \(\mathcal J_u\ge-C\theta\) in \(\{u>0\}\),
then for a locally bounded \(C_0\)
\[
 \bigl(\partial_t-B^{-1}L_t+C_0\bigr)\theta\ge0
 \qquad\text{in }\{u>0\}.
\]
On a cylinder where \(G\ge g_0>0\), the magnitude \(|\theta|\)
satisfies a local mean-value bound. The constant
\(\kappa\) can be taken to be a fixed multiple of the time Lipschitz
constants of \(A,b\) and of the composites
\(B(x,t,u(x,t)),G(x,t,u(x,t))\), with the multiple controlled by
the local pressure and coefficient bounds. More
precisely, on buffered cylinders of radius \(r\), for every constant
\(a\ge0\),
\begin{equation}\label{eq:thermal-mean-value}
 \mathop{\mathrm{ess\,sup}}_{Q_{r/2}}(|\theta|-a)_+
 \le \frac{C}{|Q_r|}\int_{Q_r}\big((|\theta|-a)_++\kappa u\big).
\end{equation}
\end{lemma}

\begin{proof}
Differentiating in the positive phase yields \eqref{eq:mother-temperature}.
For the upper bound use \(w_h=(u(x,t+h)-u(x,t))/h\) and denote
the time translate of any composite by the superscript \(+\). Then,
with \(P_h=B^+\partial_t-L_{t+h}\),
\[
 P_hw_h=-G^+\frac{\chi^+-\chi}{h}
       -\frac{G^+-G}{h}\chi-\frac{B^+-B}{h}\theta
       +\frac{(L_{t+h}-L_t)u}{h}.
\]
Let \(D\) bound the coefficient errors after division by \(h\).
It can be taken as the sum of the time Lipschitz bound for the
composite \(G\) and those for \(B,A,b\) multiplied by the respective
bounds for \(\theta,D^2u,\nabla u\), using contraction norms for
the matrix term. These errors are bounded by \(D\chi\) because the three unshifted
derivatives vanish almost everywhere on the contact set at time \(t\).
The same computation yields \(P_hu\le-(g_0-|h|D)\chi\).
We restrict to \(|h|D\le g_0/2\) and set \(\kappa=2D/g_0\).

An even nonnegative scalar mollifier of width \(\epsilon\) gives an
even convex approximation \(\Phi_{a,\epsilon}\) of \((|w|-a)_+\).
Its derivative has the sign of \(w\) and magnitude at most one.
Since the phase quotient has the sign of \(w_h\) wherever nonzero,
the chain rule yields \(P_h\Phi_{a,\epsilon}(w_h)\le D\chi\),
including the nonpositive second-derivative term. Thus
\(\Phi_{a,\epsilon}(w_h)+\kappa u\) is a nonnegative strong
subsolution for each fixed \(h,\epsilon\), with an estimate uniform
in \(a\).
After division by \(B^+\), use the local maximum estimate
\cite[Theorem~7.36]{Lieberman} with \(p=1\) and zero forcing.
At an inner point of a two-sided cylinder its backward cylinder
of comparable radius is contained in the buffer. The estimates
are uniform in \(h\) by ellipticity and the bounded scaled drift.
First let \(\epsilon\downarrow0\),
then use the \(L^1_{\rm loc}\) and almost-everywhere limit as \(h\to0\)
to obtain \eqref{eq:thermal-mean-value}. For a terminal time use
\(h<0\) and backward cylinders ending at interior tops increasing to
the terminal slice. This gives the essential bound up to the top;
when a continuous trace is available the bound passes to it.
\end{proof}

\begin{lemma}\label{lem:spatial-slice}
If \(u\) is nondecreasing in time and \(\theta\) is continuous, then on every interior
time slice in spatial distributions,
\[
 L_tu=B(x,t,u)\theta+G(x,t,u)\1_{\{u>0\}}.
\]
\end{lemma}

\begin{proof}
Along earlier times at which the equation holds almost everywhere,
the indicators increase to the indicator of the terminal slice by
continuity and monotonicity,
while the other fields converge locally uniformly. Smoothness of the
spatial coefficients gives the distributional convergence on the left.
\end{proof}
\subsection{Regular charts for the pressure-dependent mass}

The following quotient estimate uses the linear depth bound for
the pressure gradient. Compare \cite{TL} for parabolic boundary
Harnack with forcing.

\begin{lemma}\label{lem:local-gradient-quotient}
Let \(Q_r(P)=B_r(P_x)\times(P_t-r^2,P_t+r^2)\) and let \(\Omega\)
in \(Q_1\) be given by \(d=x_n-\gamma(x',t)>0\), with \(\gamma(0,0)=0\).
Let \(v,w\) be continuous up to the graph, both with zero trace,
and solve \((\partial_t-a:D^2)(v,w)=(f_v,f_w)\) there, strongly
in \(W^{2,1}_{n+1,\mathrm{loc}}\).
Suppose \(|v|\le Md\), \(M^{-1}d\le w\le Md\), and \(a\) is continuous
and uniformly elliptic. There are \(\alpha\in(0,1)\) and \(\delta>0\),
depending only on \(n,M\) and ellipticity, such that if
\[
 [\gamma]_{\operatorname{Lip}_p}+\|a-\bar a\|_\infty
       +\|f_v\|_\infty+\|f_w\|_\infty\le\delta
\]
for a constant matrix \(\bar a\) with the same ellipticity bounds,
then \(v/w\) has bounded parabolic \(C^\alpha(\overline{\Omega}\cap Q_{1/8})\) norm.
The graph seminorm uses \(\max(|x'-y'|,|t-s|^{1/2})\).
\end{lemma}

\begin{proof}
Write \(L=\partial_t-a:D^2\). A field \(H\) with zero graph trace,
\(|H|\le N\), and \(|LH|\le F\) has uniform boundary decay.
Indeed, for \((y,t)\in Q_\vartheta\) with \(\vartheta<b/2\), \(b=1/8\),
compare \(\pm H\) with \(b^{-2}(N+F)\Psi\) by the parabolic ABP principle
\cite[Theorem~1.12]{CabreABP} in the positive portion of
\(\{|x'-y'|<b,\ x_n<b,\ t-b^2<\tau\le t\}\), where
\[
 z=x_n+2\delta,\qquad
 \Psi=Kz-Dz^2+|x'-y'|^2+t-\tau.
\]
There \(z\ge0\), and
\(L\Psi=-1+2Da_{nn}-2\sum_{i<n}a_{ii}\). Choosing \(D\) large
ensures \(L\Psi\ge1\), and we then choose \(K\) so that
\(Kz-Dz^2\ge z\). On the graph \(\Psi\ge0\), and on the rest of the
parabolic boundary \(\Psi\ge b^2\). Its value at \((y,t)\) is
\(O(\vartheta+\delta)\). After recentering and scaling, choose fixed
small \(\vartheta,\delta\) to obtain
\[
 \sup_{\Omega\cap Q_{\vartheta r}(P)}|H|
 \le \tfrac12\sup_{\Omega\cap Q_r(P)}|H|+Cr^2 F
\]
at graph points \(P\). Iterating yields \(|H|\le C d^\eta(N+F)\)
on smaller boxes for some \(\eta>0\). In conjunction with interior
Krylov--Safonov \cite[Theorem~4.1]{KS}, this makes the zero extensions
locally uniformly precompact as the graphs flatten.

Choose \(0<\alpha\) below the interior H\"older exponent. For
\(\|v\|_\infty\le1\) and \(M^{-1}d\le w\le Md\), we claim
that at a fixed small radius \(\rho\) there is \(|c|\le C_0\) with
\begin{equation}\label{eq:local-quotient-step}
 \sup_{\Omega\cap Q_\rho}|v-cw|\le\rho^{1+\alpha}
\end{equation}
whenever the graph seminorm, coefficient oscillation, and source norms
are sufficiently small. Otherwise a sequence with these quantities
tending to zero converges to \(v_*,w_*\) in a flat half-box with
zero traces, and the matrices \(a_j\) converge uniformly to a constant
\(\bar a_*\). On compact interior cylinders the fields have uniform
\(W^{2,1}_{n+1}\) bounds by the constant-coefficient interior estimate
for \(\partial_t-\bar a_*:D^2\). Indeed the right-hand side is
\(f_j+(a_j-\bar a_*):D^2H_j\). The small factor is absorbed by the
interior estimate on nested cylinders, using cutoffs and gradient
interpolation. The uniform coefficient convergence then passes the
equation to the weak limit. A tangential shear preserving \(x_n\)
removes the mixed normal entries of \(\bar a_*\).
To reflect oddly, use the odd part of a smooth test function and
cut it off in a layer of thickness \(\epsilon\) at \(x_n=0\).
The test vanishes to first order there and the boundary decay
gives \(H_*=O(\epsilon^\eta)\) on the layer. The cutoff derivative
terms in the weak identity are \(O(\epsilon^\eta)\) after
integration. Thus the odd extensions solve the constant-coefficient
heat equation in distributions and are smooth, with
\(H_*(x,t)=\partial_nH_*(0,0)x_n+O(|x|^2+|t|)\).
Since \(\partial_n w_*(0,0)\ge M^{-1}\), the ratio of the slopes
gives a bounded \(c\) and error \(C\rho^2\). Choose \(\rho\) with
\(C\rho^2<\rho^{1+\alpha}/2\) and use uniform convergence to conclude.

On a fixed radius-\(1/2\) box centered at any graph point in \(Q_{1/4}\),
normalize \(v,w\) by \(2Mr_0,r_0\) respectively, \(r_0=1/2\).
Then \(\|v\|_\infty\le1\) in rescaled units and the depth bounds for
\(w\) are unchanged. Denote the normalized fields and sources by
\(v^0,w^0\) and \(f_v^0,f_w^0\). Starting with \(c_0=0\), apply
\eqref{eq:local-quotient-step} to
\((r^{-1-\alpha}(v^0-c_jw^0),r^{-1}w^0)\) at \(r=\rho^j\),
with space and time rescaled. The sources are bounded by
\(r^{1-\alpha}(\|f_v^0\|_\infty+|c_j|\|f_w^0\|_\infty)\) and
\(r\|f_w^0\|_\infty\). An output coefficient \(b_j\) gives
\(c_{j+1}=c_j+r^\alpha b_j\). After fixing \(\rho,C_0\), choose
the original smallness bound so it still fits the one-step threshold
when multiplied by \(2+C_0/(1-\rho^\alpha)\). Then
\(|b_j|\le C_0\), \(|c_j|\le C_0/(1-\rho^\alpha)\), and the
smallness conditions persist.
Summing increments and returning to the original units gives
\begin{equation}\label{eq:local-quotient-boundary}
 \sup_{\Omega\cap Q_r(P)}|v-c(P)w|\le C r^{1+\alpha}
 \qquad(0<r\le r_0).
\end{equation}
For graph points \(P,Q\) at distance \(h\), evaluate both bounds at
\(P+2he_n\) to get \(|c(P)-c(Q)|\le Ch^\alpha\).
For an interior point \(Y\) with vertical projection \(P_Y\),
\(|(v/w)(Y)-c(P_Y)|\le C d(Y)^\alpha\). These inequalities give
the quotient bound if the separation \(h\) of two points satisfies
\(h\gtrsim d=\min(d(Y),d(Z))\), since depth and vertical projection
are parabolically Lipschitz. Otherwise work on an interior box at
depth scale \(d\) around the shallower point. For the interior
H\"older exponent \(\sigma>\alpha\), the seminorms of \(v-c(P_Y)w\)
and \(w\) are bounded by \(Cd^{1+\alpha-\sigma}\) and \(Cd^{1-\sigma}\),
respectively, by scaling the equation and using \eqref{eq:local-quotient-boundary}.
As \(w\asymp d\), the quotient difference is at most
\(Cd^{\alpha-\sigma}h^\sigma\le Ch^\alpha\).
\end{proof}

\begin{lemma}\label{lem:mother-chart}\label{lem:flat}\label{lem:r6-varflat}
Let a nonnegative pressure satisfy the pressure equation in
\eqref{eq:mother-model} on a buffered interior cylinder, with the stated
smoothness, ellipticity and positive zero-pressure sink, and with
uniform spatial \(C^{1,1}\) and temporal Lipschitz bounds.
The temperature may have either sign. At an interior center
\((x_*,t_*)\) use a fixed spatial linear change making \(A(x_*,t_*)=I\).
Rescale space by
\(R\), time by \(R^2\), and pressure by \(R^2\). Suppose the rescaled
pressure \(U\) is \(\varepsilon\)-close in supremum norm to
\(F_*(X_n)_+^2/2\) on the buffered box, with \(F_*\) bounded above and
away from zero. There are thresholds \(\varepsilon_*,R_*>0\) such
that, for \(\varepsilon\le\varepsilon_*\) and \(R\le R_*\), the free
boundary in a fixed smaller box at the model plane is a graph
with a uniform \(C_p^{1+\alpha}\) bound for some
\(0<\alpha<1\). The thresholds, the box and \(\alpha\) depend only on the
initial buffers, the ellipticity, positivity and pressure bounds,
and fixed low-order coefficient bounds.

On any fixed strict contraction of that box the graph and the
positive-side pressure in flattened coordinates have uniform
estimates through any prescribed
finite order. Their constants can depend on the order, the contraction
and the coefficient bounds through a sufficiently high finite order.
On the graph,
\[
 D_X^2U=\frac{G_R(X,T,0)}{\nu^{\mathsf T}A_R(X,T)\nu}
          \nu\otimes\nu,\qquad U_T=0
\]
as traces from the positive side. Here \(A_R,G_R\) are the rescaled
coefficient and source, and \(\nu\) is the inner unit normal of the
spatial slice. For each prescribed parabolic derivative order the
positive-side norm of \(U_T\) on a contracted box is bounded by
\(C(\sqrt\varepsilon+R)\), or by \(C(\varepsilon+R^2)\) if
\(U_T\ge0\), with the same finite-order dependence of \(C\).
The spatial cone conclusion holds up to the terminal time of a
buffered backward box. These statements are uniform for translated
solutions with the stated bounds.

In a wholly positive cylinder of radius \(2\rho\), the estimate for the
unscaled pressure in \(\rho\)-scaled norms on the radius-\(\rho\) cylinder
is \(C_j(\|u\|_{L^\infty(Q_{2\rho})}+\rho^2)\) through each prescribed
order \(j\), with the same type of uniformity.
\end{lemma}

\begin{proof}
In rescaled variables write \(BU_T-LU=-G\chi\), where
\(L=A:D_X^2+b\cdot\nabla_X\) and \(\chi=\1_{\{U>0\}}\).
After substitution of \((x_*+RX,t_*+R^2T,R^2S)\), the coefficients
satisfy \(A-I,b=O(R)\), and the explicit spatial derivatives of \(B,G\)
are \(O(R)\). The explicit time derivatives of all coefficients
and state derivatives of \(B,G\) are \(O(R^2)\).
These bounds persist through any further fixed number of derivatives.
The spatial gradient is jointly continuous by interpolation.
Interior regularity ensures smoothness in the positive phase. The weak
first derivatives vanish almost everywhere on the contact set.

To obtain the cone bounds, we first set \(p=F_*(X_n)_+^2/2\). Spatial interpolation yields
\(\|\nabla U-\nabla p\|_\infty\le C\sqrt\varepsilon\) on smaller boxes.

Set \(v=U-p\), \(\chi_p=\1_{\{X_n>0\}}\), \(B_*=B(x_*,t_*,0)\),
and \(G_*=G(x_*,t_*,0)\). The frozen equation is
\[
 B_*v_T-\Delta v=-G_*\chi+F_*\chi_p+E,\qquad |E|\le CR
\]
by the pressure bounds. Test against \(\eta^2 v_T\) for a smooth
interior cutoff \(\eta\). Since \(\chi v_T=v_T\) almost everywhere,
the source term equals \((F_*\chi_p-G_*)v_T\); its integral against
\(\eta^2\) is \(O(\varepsilon)\) by time integration by parts.
Integration by parts writes the Laplacian contribution as
\(\int\eta\eta_T|\nabla v|^2-2\int\eta v_T\nabla\eta\cdot\nabla v\).
The identity follows by interior mollification, since \(v_T,D^2v\)
are bounded. By the gradient bound and Young's inequality these
terms and \(E\) imply \(\|U_T\|_{L^2}\lesssim\sqrt\varepsilon+R\)
on smaller boxes. On a backward box integrate first to an earlier
upper slice and allow the cutoff to be nonzero there. Integration by
parts adds the nonnegative term
\(\frac12\int \eta^2|\nabla v|^2\) on that slice to the left-hand
side. The time integration of the frozen forcing has an extra slice
term of size \(O(\varepsilon)\). The estimate is therefore uniform
as the upper slice tends to the terminal time.

The mean-value estimate \eqref{eq:thermal-mean-value} with correction coefficient
\(O(R^2)\) now yields
\(\|U_T\|_\infty\lesssim\sqrt\varepsilon+R\) on an inner box.
The time Lipschitz bounds here are those of the scaled composites,
for example \(\partial_T B_R(X,T,U)=R^2(B_t+B_sU_T)\).
In the monotone branch \(\int U_T=O(\varepsilon)\) by closeness
to the stationary model, which improves the bound to \(C(\varepsilon+R^2)\).
In particular \(\Delta U=G+BU_T+(I-A):D^2U-b\cdot\nabla U\ge c\)
in the positive phase. Spatial nondegeneracy (Lemma~\ref{lem:slice-growth})
below the model plane and \(U\ge p-\varepsilon\) above it confine
the phase difference to \(|X_n|\le C\sqrt\varepsilon\).
For a terminal-time box use backward time differences in
\eqref{eq:thermal-mean-value}. On each compact subset of the
terminal positive slice, the spatial inequality \(\Delta U\ge c\)
holds on nearby earlier slices. By continuity it also holds in
spatial distributions on the terminal slice, so the same nondegeneracy
argument applies there.

For \(|\sigma|=1\), \(\sigma_n\ge\kappa>0\), and \(\eta=0,\pm1\),
use \(+\) for the shift by \((h\sigma,h\eta)\). Set
\(Z_h=(U^+-U)/h-U\) and \(P_h=B^+\partial_T-L^+\).
On \(\{U>0\}\), the shifted equation yields \(P_hZ_h=G^+(1-\chi^+)/h+G+O(R)\).
The coefficient differences divided by \(h\) are \(O(R)\)
and multiply bounded weak derivatives. Hence \(P_hZ_h\ge c_1>0\).
Nonnegativity of \(U^+\) implies \(Z_h\ge0\) on \(\{U=0\}\).
On \(|X_n|<c\kappa\), \(\partial_\sigma p-p\ge0\), and the
gradient bound and the smallness of \(\|U_T\|_\infty\) give
\(Z_h\ge-C(\sqrt\varepsilon+\|U_T\|_\infty+h)\).
Choose a fixed small backward cylinder about a target
\((X_0,T_0)\) inside the strip. Add
\(c_2(|X-X_0|^2+T_0-T)\) there with small fixed \(c_2>0\).
For sufficiently small values of
\(\varepsilon,R,h\), the sum is a supersolution, nonnegative on
the contact set and on the remaining part of the parabolic
boundary. Comparison at the center and passage to \(h\downarrow0\)
yield \(\partial_\sigma U+\eta U_T\ge U\).
For \(\eta=0\), the argument uses spatial interpolation alone
and the resulting inequality passes to the top of a buffered backward
box by joint continuity of \(\nabla U\).

By the spatial cones and phase separation, the interface is a graph
with slope \(O(\kappa)\). The time cones bound its time Lipschitz
constant by one and imply \(|U_T|\le U_n\). At vertical depth
\(d\), the Hessian bound and vanishing spatial gradient on the
graph imply \(U_n\lesssim d\). For the lower bound we center a
spatial ball of radius \(cd\) at the target spatial point and
move its time back by \(c'd^2\). The spatial slope bound and the
\(O(d^2)\) motion of the graph ensure that the region from that
ball to the target stays a distance comparable to \(d\) inside
the positive phase in the smaller graph box. Integrating
\(\Delta U\ge c\) and using the cone inequalities yields
\(U_n\gtrsim d\) at some point of the sphere. In a buffered positive
cylinder connecting these points, \(U_n\) solves a parabolic equation
with principal matrix \(A/B\) and bounded source \(O(R)\) after
including the drift. The Harnack estimate, with a forcing error of order \(Rd^2\),
yields \(U_n\gtrsim d\) at the target. Thus \(U_T\) and the
spatial derivatives have continuous zero traces.

For the quotient estimates, we choose \(\kappa\) small and
contract once at a fixed parabolic scale so that the graph seminorm
is small. The matrix \(A/B\) is
\(O(R)\)-close to its frozen value \(I/B(x_*,t_*,0)\) in physical
coefficient notation. The equations for \(U_i\) have sources \(O(R)\),
and \(|U_i|\lesssim d\), \(U_n\asymp d\).
Lemma~\ref{lem:local-gradient-quotient} uniformly bounds
\(U_i/U_n\) in \(C^\alpha_p\) up to the graph. Their negatives are
the spatial derivatives of the positive level graph
\(x_n=g_a(x',t)\) where \(U=a>0\). Integration of the linear
depth bound yields \(|g_a-g|\lesssim\sqrt a\), so continuity of the
quotient traces allows us to pass to \(a\downarrow0\) in the
identities integrated along spatial lines. The limiting identities
and the time Lipschitz bound establish \(C_p^{1+\alpha}\)
regularity. These low-order estimates fix the graph box and
the thresholds \(\varepsilon_*,R_*\).

For higher estimates write \(\Theta=U_T\) and \(c=B_S\Theta+G_S\).
In the positive phase the differentiated equations are
\[
\begin{split}
 (B\partial_T-L+c)U_i
 &=A_i:D_X^2U+b_i\cdot\nabla U-B_i^{\mathrm{exp}}\Theta
                                      -G_i^{\mathrm{exp}},\\
 (B\partial_T-L+c)\Theta
 &=A_T:D_X^2U+b_T\cdot\nabla U
    -B_T^{\mathrm{exp}}\Theta-G_T^{\mathrm{exp}} .
\end{split}
\]
Divide by \(B\) and include \(-cU_i/B\) and \(-c\Theta/B\) in the
respective sources. At graph regularity \(C_p^\beta\), starting with
\(\beta=1+\alpha\), the Dirichlet estimate
of \cite[Proposition~5.1 and the proof of Corollary~5.3]{K}
places \(U_i,\Theta\) in \(C_p^\beta\) on a smaller box. In this local
estimate the forcing norm is added to the \(L^\infty\) norm of the
solution on the larger box.
For \(1<\beta<2\), the sources are bounded, so their products with
\(d^{2-\beta}\) are bounded. The principal matrix \(A/B\) has a
uniform modulus of continuity by the pressure bounds and the smooth
law. For \(\beta>2\), the preceding \(C_p^{\beta-1}\) bounds on
\(U_i,\Theta\) give \(D_X^2U\in C_p^{\beta-2}\) and the required
\(C_p^{\beta-2}\) bounds for the coefficients and sources. After the
Dirichlet step, \(D_X^2U\in C_p^{\beta-1}\), and smooth composition now
gives \(C_p^{\beta-1}\) bounds for the coefficients and sources. As
\(U_n\asymp d\), equivalent to parabolic boundary distance, the
lower bound and the coefficient and source regularities required in
\cite[Theorem~1.3]{K} hold. That theorem yields \(C_p^\beta\) traces for both quotients
\(U_i/U_n\) and \(\Theta/U_n\).
The identities on positive level graphs are
\(\partial_i g_a=-U_i/U_n\) and \(\partial_tg_a=-\Theta/U_n\).
The quotient traces compose with the \(C_p^\beta\) graph.
On a positive vertical offset graph use the spatial chain rule,
and the time chain rule when \(\beta>2\). For the time H\"older
estimate of order \(\gamma/2\), \(1<\gamma<2\), at fixed \(X'\),
we compare at the larger of the two heights. The spatial
derivative bound and the graph's time modulus bound the increments
on the vertical segments by \(C|T-S|^{\gamma/2}\). The quotient
norm yields the same bound for the time increment at the common
height. For orders below one
use the parabolic Lipschitz bound of the graph. The recursive
parabolic H\"older norms then give bounds independent of the offset,
which pass to the trace. Integrating the level graph
identities along spatial and time lines and letting \(a\downarrow0\)
improves the graph to
\(C_p^{\beta+1}\). Each gain uses a positive buffer, by rescaling
boundary cylinders and using interior estimates away from the graph.
Finitely many intermediate boxes fit between the initial box and
any fixed strict contraction. This gives every prescribed finite
order there with the original thresholds.

Retain \(B_T^{\mathrm{exp}}+c\) on the left of the temperature
equation. The pressure estimates bound the flattened coefficient
norms uniformly and control the source by \(O(R^2)\) through each fixed order. Dirichlet
estimates with zero trace then give \(C(\|\Theta\|_\infty+R^2)\),
yielding the stated rates.
Differentiating the zero spatial gradient along the face makes
the boundary Hessian purely normal. The phase equation determines
its coefficient.

Finally, in a wholly positive \(2\rho\)-cylinder divide the pressure by
\(M=\|u\|_{L^\infty(Q_{2\rho})}+\rho^2\). The rescaled source is
bounded by \(C\rho^2/M\) and the smooth laws are evaluated at
\((x_*+\rho X,t_*+\rho^2T,MU)\). Explicit differentiation in space, time or pressure introduces
a factor of \(\rho\), \(\rho^2\) or \(M\), respectively.
Since \(\rho^2/M\le1\) and \(M\) is bounded above by the local
pressure and cylinder bounds, the scaled laws have uniform
finite-order bounds. The interior H\"older estimate for bounded solutions controls
the modulus of \(U\) uniformly, hence also those of the evaluated
coefficients and source. Interior Schauder estimates on nested
cylinders bound the scaled norms. Restoring \(M\) proves the
asserted bound.
\end{proof}
\subsection{Frozen coordinates and classification}\label{sec:stationary}

\begin{lemma}\label{lem:stationary-freeze}
Let \(a=(x_a,t_a)\) be a free boundary point of a nonnegative
pressure satisfying the equation in \eqref{eq:mother-model} with
the local pressure bounds. Center the chart at \(a\). Its spatial
coordinates are geodesic normal coordinates for the metric
\(B(x,t_a,0)A(x,t_a)^{-1}\), fixed for all times in the chart.
There is a time-independent positive
multiplier \(m\) with \(m(0)=1\) such that \(u=mv\) satisfies the
same form of pressure equation.
Put \(B_a(x)=B(x,t_a,0)\) in these coordinates and
\(f(x,t)=G(x,t,0)/(m(x)B_a(x))\). Then
\begin{equation}\label{eq:anchor-inputs}
\begin{gathered}
 Hv=-f\1_{\{v>0\}}+\mathcal R,\qquad
 |\mathcal R|\le C(|x|^2+|t|),\\
 A_{\rm eff}-I=O(|x|^2+|t|),\qquad
 |\nabla_x A_{\rm eff}|\le C(|x|+\sqrt{|t|}),\\
 b_{\rm eff}=O(|x|+|t|),\qquad F_{\rm eff}-f=O(|x|^2+|t|),
\end{gathered}
\end{equation}
where \(A_{\rm eff},b_{\rm eff},F_{\rm eff}\) are the evaluated diffusion,
drift and sink after dividing the gauged equation by its mass. The
residual vanishes almost everywhere on the contact set. Before division by the
new mass the total thermal source of the gauged equation is
\(\mathcal J_u/(mB_a)\). In particular, a lower bound
\(\mathcal J_u\ge-Cu_t\) transfers to the gauged problem.
\end{lemma}

\begin{proof}
Write the spatial operator divided by \(B_a\) as
\(\overline L_t=A^a(x,t):D^2+d(x,t)\cdot\nabla\).
At \(t=0\), the normal coordinates give \(A^a(x,0)=I+O(|x|^2)\).
Take \(m(x)=\exp(-d(0,0)\cdot x/2)\).
Conjugation by \(m\) gives drift \(d+2A^a\nabla\log m\), which
vanishes at \((0,0)\). Absorb the resulting zeroth-order coefficient
\(c^a(x,t)=m^{-1}\overline L_t m\) into the new net sink
\[
 S(x,t,s)=\frac{G(x,t,m(x)s)}{m(x)B_a(x)}-c^a(x,t)s.
\]
This uses \(v\1_{\{v>0\}}=v\). The new mass is
\(J(x,t,s)=B(x,t,m(x)s)/B_a(x)\). The term \(c^a_t v\) in \(-S_t\)
combines with the differentiated transformed matrix and drift to give
\(m^{-1}(\partial_t\overline L_t)(mv)\). Subtracting \(G_t/(mB_a)\)
thus gives \(\mathcal J_u/(mB_a)\). The coordinate change, \(m\),
and \(B_a\) are time independent.
At the reference point \(v\) and its spatial first jet vanish, so
\(v\lesssim |x|^2+|t|\) and \(|\nabla v|\lesssim\sqrt v\) by the
pressure bounds and nonnegativity. In particular
\[
 J(x,t,v)-1=O(|t|+v),\qquad
 |\nabla_x[J(x,t,v)]|\lesssim |t|+v+|\nabla v|.
\]
After division by \(J\), the effective sink is \(S/J\) evaluated
at \(v\). The time changes of the smooth matrix and drift are
\(O(|t|)\), and the spatial derivative of the matrix changes by
\(O(|t|)\). Subtract the resulting equation from the fixed heat equation.
The matrix and drift bounds, the Hessian bound and \(S(x,t,0)=f\)
give the residual estimate. Its
vanishing on the contact set follows from the zero-set derivative property.
\end{proof}

\begin{lemma}\label{prop:stationary-first}
Assume the pressure equation in \eqref{eq:mother-model}, the stated
pressure and coefficient bounds, \(u\ge0\), \(u_t\ge0\), and positivity
of \(G\) near contact. Each free boundary point has a unique first blow-up
on compact two-sided parabolic boxes. It is a stationary half-quadratic or a nonzero
stationary quadratic. The temperature is continuous and has zero
trace on the contact set.
\end{lemma}

\begin{proof}
In the gauge of Lemma~\ref{lem:stationary-freeze} the effective fixed
heat source is \(f-\mathcal R\), with oscillation \(O(|x|+|t|)\)
about its positive value at the origin. For each small \(r\),
choose a point \((x',t')\) in the positive phase with
\(|x'|<r/2\) and \(|t'|<\delta r^2\). There
\(\Delta v=v_t+f-\mathcal R\ge c>0\), so that applying
Lemma~\ref{lem:slice-growth} on \(B_{r/2}(x')\) yields
\(\sup_{B_r}v(\cdot,t')\ge c_2r^2\). The time Lipschitz bound
controls the change to \(-2\delta r^2\) by its Lipschitz constant
times \(3\delta r^2\). For fixed small \(\delta\), the supremum
at that earlier time is at least \(c_2r^2/2\), so the backward
limit is nontrivial.

Blanchet established uniqueness of singular blow-ups for
variable-source parabolic obstacle problems and applied it to
variable coefficients \cite{Blanchet06}. In the present setting, we verify
the pointwise hypotheses of \cite[Theorem~1.2 and Corollary~3.5]{LM}
by localizing \(v/f(0,0)\) with a nonnegative smooth
spatial cutoff \(\zeta\) supported strictly inside the chart, equal to one
near zero and positive in the interior of its support. After a
fixed parabolic shrink, extend by zero in space on the backward slab.
The cutoff terms vanish almost everywhere where the localized
pressure vanishes. The bounded effective source becomes
\((\zeta(f-\mathcal R)+2\nabla\zeta\cdot\nabla v+v\Delta\zeta)/f(0,0)\).
Its centered \(L^p\) and Gaussian \(L^p\) moduli are \(O(r)\) by the
source oscillation at the origin and the exponentially small
Gaussian tails of the cutoff terms. In the Gaussian test the
spatial and temporal terms of \(|x|+|t|\) contribute \(O(r)\)
and \(O(r^2)\), respectively, after taking the \(p\)-th root.
Both centered Dini conditions therefore hold.
The backward classification gives the half-quadratic
and polynomial models of \cite[Lemmas~6.2 and~6.3]{CPS}. Time
monotonicity and nonnegativity at \(x=0\) for backward times
force the polynomial's time coefficient to vanish.

The rescalings are locally uniformly precompact on two-sided boxes,
with bounded \(W^{2,1}_p\) norms for finite \(p\). Every limit \(V\)
satisfies \(HV=-f(0,0)\) on compact subsets of the positive phase by weak
convergence. Its derivatives \(\partial_tV,D^2V\) vanish almost everywhere
on the contact set by the zero-set derivative property applied to \(V\) and its
spatial gradient. Thus \(HV=-f(0,0)\1_{\{V>0\}}\). If \(P\) agrees with
\(V\) on negative times, then \(H|V-P|\le0\) by Kato's inequality. Comparison from
a negative slice with quadratic growth gives \(V=P\) also forward.
The lateral contribution on balls of radius \(R\) tends to zero
as \(R\to\infty\) by the Gaussian exit estimate and the quadratic
growth bound. For a quadratic limit, if \(x=\Phi(X)\), the frozen
Hessian is \(D\Phi(0)^{\mathsf T}Q_aD\Phi(0)\), by the zero first
jet and \(m(0)=1\). Since
\(D\Phi(0)D\Phi(0)^{\mathsf T}=A(a)/B(a,0)\), the frozen trace
identity gives \(A(a):Q_a=G(a,0)\), with the same rank.
Uniqueness at singular points follows from \cite[Corollary~3.5]{LM}.
At a half-quadratic subsequence, the chart and positive-side Taylor
expansion in Lemma~\ref{lem:mother-chart} give uniqueness. Its
regularity argument applies before classification.

The averages of the rescaled temperatures tend to zero, being time
endpoint differences of rescalings that tend to a stationary pressure.
The pressure term in \eqref{eq:thermal-mean-value} is \(O(r^2)\).
This gives zero contact trace and, with interior regularity,
continuity of the temperature.
\end{proof}

\subsection{The Hessian bound}

\begin{lemma}\label{lem:covariant-semiconvex}
Under the hypotheses of Lemma~\ref{prop:stationary-first}, assume
that the positive-phase temperature is strictly positive and
\(\mathcal J_u\ge-C\theta\) in the positive phase. Set
\(g_*(x,t)=B(x,t,0)A(x,t)^{-1}\).
On compact interior cylinders near contact,
\[
 \nabla^2_{g_*}u\succeq-C\theta g_*
 \quad\text{almost everywhere}.
\]
The constant may depend on the temperature lower bound on the compact
subsets of the positive phase used in the local comparison.
In the Euclidean constant-mass case this reads
\begin{equation}\label{eq:semiconvex}
 D^2u\succeq-C\theta I .
\end{equation}
In the gauge at an anchor it implies
\begin{equation}\label{eq:stationary-coordinate-hess}
 D^2v\succeq-C(v_t+|x|^2+|t|)I .
\end{equation}
\end{lemma}

\begin{proof}
Put \(B_0=B(x,t,0)\), \(q=B(x,t,u)/B_0-1\).
Division by \(B_0\) gives mass \(1+q\) and spatial operator
\(\Delta_{g_*}+\widetilde b\cdot\nabla\).
On a compact interior neighborhood choose \(h\) below the uniform
normal-coordinate radius so all endpoints lie in a fixed larger buffer.
Transport an orthonormal frame at \(x\) by
\(e_i'=-g_*^{-1}(\partial_tg_*)e_i/2\). Denote differentiation along
this transport by \(D_t\), use the horizontal fields \(H_i\) of the
Levi-Civita connection of \(g_*(t)\), and set
\[
 F_{\pm h}=\exp_x^{g_*(t)}(\pm he_1),\qquad
 d_h=h^{-2}(u(F_h,t)+u(F_{-h},t)-2u(x,t)).
\]
Use signed radial length \(r\), and write \(P_r\) for parallel transport
from \(x\) to \(F_r=\exp_x^{g_*(t)}(re_1)\). The horizontal variation
fields \(J_i(r)=dF_r(H_i)\) have Jacobi data \(J_i(0)=e_i\) and
\(\nabla_rJ_i(0)=0\). Thus \(P_r^{-1}J_i(r)=e_i+O(r^2)\), giving
\(\sum_iJ_i\otimes J_i=g_*^{-1}(F_r,t)+O(r^2)\). For the horizontal
tension \(\tau_r=\sum_i\nabla_{H_i}(dF_r(H_i))\), the base projections
of the horizontal integral curves are geodesics at \(r=0\). Hence
\(\tau_0=0\) and \(P_r^{-1}\tau_r=rV+O(r^2)\) for a bounded vector \(V\).
The corresponding drift error is
\[
 P_r^{-1}\big(dF_r(\widetilde b^{\,H})-\widetilde b(F_r,t)\big)
 =-r\nabla_{e_1}\widetilde b+O(r^2).
\]
In fixed local coordinates the endpoint velocity is
\(D_tF_r=re_1'+O(r^2)\), with the same first-order expansion after
transport back to \(x\). Each odd first-order term thus pairs with
\(P_h^{-1}\nabla u(F_h,t)-P_{-h}^{-1}\nabla u(F_{-h},t)=O(h)\).
The resulting numerator errors are \(O(h^2)\), using only the spatial
Hessian bound. These chain rules hold weakly since the endpoint maps
are submersions. In particular \(D_t d_h=\delta_h^2\theta+O(1)\).

Write \(q=uQ_0(x,t,u)\) with
\(Q_0(x,t,z)=B_0^{-1}\int_0^1 B_s(x,t,az)\,\dd a\).
This gives bounded spatial second differences of \(q\). With subscripts
\(\pm\) denoting the endpoints, the product rule reads
\[
 \delta_h^2(q\theta)=q\delta_h^2\theta+\theta\delta_h^2q
 +h^{-2}\sum_\pm(q_\pm-q)(\theta_\pm-\theta).
\]
The first term is \(qD_t d_h+O(1)\) and the second is bounded.
Let \(\rho\) be parabolic distance to contact capped by the buffer.
In the uncapped case use a contact point within parabolic
distance \(2\rho\). Its zero spatial jet, the spatial Hessian
bound, and time Lipschitz continuity give \(u=O(\rho^2)\) on
cylinders of size \(O(\rho)\) about the base point. Nonnegativity
and the spatial Hessian bound give the corresponding gradient
bound in an interior buffer.
When \(h\le c\rho\), on an interior cylinder at scale \(\rho\) we have
\(u\lesssim\rho^2\), \(|\nabla u|\lesssim\rho\) by the pressure bounds,
also in the capped case by enlarging constants. Thus
\(|\nabla q|\lesssim\rho\). The interior gradient estimate for
\eqref{eq:mother-temperature} gives \(|\nabla\theta|\lesssim\rho^{-1}\)
after scaling and applying \(W^{2,1}_p\) with \(p>n+2\). The principal
coefficients have uniform scaled H\"older bounds and the lower terms
are bounded. Each cross term is bounded by
\(Ch^{-2}(\rho h)(h/\rho)\). For \(h>c\rho\) with uncapped distance,
the base and both endpoints have parabolic distance \(O(h)\) to the
same contact point, so all three \(q\) values are \(O(h^2)\). If the
distance is capped, \(h\) is bounded below by a fixed buffer scale and
the same bound follows from boundedness of \(q\). The temperature
bound then controls the cross terms.

The sink \(G(x,t,u)/B_0\) has bounded spatial second differences.
Omitting an endpoint sink at contact improves the lower bound in
the positive phase of the unshifted pressure. The preceding estimates therefore yield
\[
 \widetilde P d_h\ge-C,\qquad
 \widetilde P=(1+q)D_t-\sum_i H_i^2-\widetilde b^{\,H},
\]
there, while \(d_h\ge0\) on the contact set. Divide the original
differentiated equation \eqref{eq:mother-temperature} by \(B_0\)
and lift it to obtain \((\widetilde P+C_0)\theta\ge0\)
there for some \(C_0\ge0\). Uniform continuity and positivity of
the zero-pressure sink give one backward radius \(\varrho\) and
a pressure threshold for the center so that \(G/B_0\ge g_0>0\)
and \(C_0u\le g_0/2\) throughout these cylinders. With top center
\((x_*,t_*)\), set \(Q=d_{g_*(t)}(x,x_*)^2+t_*-t\).
Its operator image is uniformly bounded and \(Q\ge q_0>0\)
on the artificial parabolic boundary. Since \(\widetilde P u=-G/B_0\)
in the positive phase, \((\widetilde P+C_0)(\eta Q-u)\ge g_0/4\) for small
fixed \(\eta>0\). The second differences satisfy \(d_h\ge-C_d\)
uniformly in \(h\). Take \(c_2/c_1\) small relative to the
strict source margin, with \(c_2 C_d\le c_1\eta q_0/4\), so that
\(\Psi_h=\theta+c_1(\eta Q-u)+c_2d_h\) is a strict supersolution,
nonnegative on the contact set and the part of the parabolic boundary where
\(u\le\eta Q/2\). On the rest of the boundary, \(u\ge\eta q_0/2\)
and \(\theta\) has a positive minimum by compactness. After fixing
the ratio \(c_2/c_1\), take \(c_1\) small relative to that minimum
to obtain \(\Psi_h\ge0\) there too.

If \(\Psi_h\) is negative, adding a small \(\epsilon/(t_*-t)\)
keeps a negative minimum in the interior of the bundle above the
positive phase, away from the top and the parabolic boundary. In a
coordinate cylinder about this minimum, a small multiple of the
squared spacetime distance raises the parabolic boundary values
strictly above it while preserving the strict supersolution
inequality. For fixed \(h\), the endpoint maps have bounded second
weak derivatives in the spatial and frame variables on this compact
box. An ellipticity regularization smaller than the strict margin
divided by the resulting derivative bound preserves the inequality
and makes the operator uniformly parabolic. A negative
constant strictly between the minimum and the parabolic boundary
values is a subsolution, since \(C_0\ge0\). Comparing with it excludes
the negative minimum. By continuity the comparison holds at the top,
where it gives \(d_h\ge-\theta/c_2\) at the center. On compact regions
above the pressure threshold, use the bounded second difference and the
positive minimum of \(\theta\). Let \(h\to0\).

Apply it also to the gauged equation, whose phase condition follows
from Lemma~\ref{lem:stationary-freeze}. Its smooth moving reference
metric has the same frozen slice at the reference point. In the frozen normal
coordinates its Christoffel symbols are \(O(|x|+|t|)\), so the gradient
term is bounded by \(C(|x|^2+|t|)\). This gives
\eqref{eq:stationary-coordinate-hess}.
\end{proof}

\begin{corollary}\label{cor:gradient-temperature-hessian}
Under the hypotheses of Lemma~\ref{lem:covariant-semiconvex}, on
the same compact interior cylinders near contact one has
\[
 |\nabla u|\le C\theta,\qquad D^2u\succeq-C\theta I
 \quad\text{almost everywhere}.
\]
The constants may depend on the same type of positive-phase
temperature lower bounds as in that lemma.
\end{corollary}

\begin{proof}
Write \(P=B\partial_t-L_t+C_1\), evaluating \(B\) at \(u\).
By \eqref{eq:mother-temperature} and the relative source bound,
a sufficiently large constant \(C_1\ge0\) gives \(P\theta\ge0\).
For a constant unit vector \(e\), spatial differentiation gives
\[
 Pu_e=A_e:D^2u+b_e\cdot\nabla u-G_e
       -(B_e+B_su_e)\theta+(C_1-G_s)u_e .
\]
Here \(B_e,G_e\) are spatial derivatives at fixed pressure. The
right side is bounded uniformly in \(e\). As in the preceding
proof, take a fixed small backward cylinder of radius \(r\)
with top center \((x_*,t_*)\) of sufficiently small pressure.
Then \(Pu=-G+C_1u\le-g_0/2\) in the positive phase for some \(g_0>0\).
With \(Q=|x-x_*|^2+t_*-t\), choose \(\eta>0\) small so that
\(P(\eta Q-u)\ge g_0/4\).

For \(k\) sufficiently large, the functions
\[
 A_1\theta\pm u_e+k(\eta Q-u)
\]
are strict supersolutions for every \(A_1\ge0\). On the contact set their
values are nonnegative by the zero traces of \(u\), \(\nabla u\) and
\(\theta\). On the artificial parabolic boundary one has
\(Q\ge r^2\). Where \(u\le\eta Q/2\), increase \(k\) so that
\(k\eta r^2/2\) dominates \(|u_e|\). On the remaining boundary a
uniform positive lower bound for \(\theta\) follows by compactness
and \(u\ge\eta r^2/2\). Take \(A_1\) large enough to dominate
\(|u_e|+ku\) there. To apply the minimum principle in the positive phase,
observe that a negative value below the top would persist after adding a
small \(\epsilon/(t_*-t)\), and its negative minimum would be
interior, contradicting the strict supersolution inequality.
Continuity gives the bound at the top center, where \(Q=0\),
hence \(|u_e|\le A_1\theta\). On compact sets above the pressure
threshold the gradient bound follows from the positive minimum of
\(\theta\).

The ordinary Hessian differs from the covariant Hessian by
\(\Gamma(g_*)\nabla u\), with \(\Gamma(g_*)\) bounded locally.
The gradient estimate and Lemma~\ref{lem:covariant-semiconvex}
give the Euclidean bound.
\end{proof}

\paragraph{Dependence of the Hessian bound on the temperature.}
In the Euclidean constant-mass case, take \(0<\varepsilon\le1\),
\(a(y)=1-y^2\), and \(s=z+\varepsilon t\) on the fixed cylinder
\(|y|,|z|,|t|<1/8\). Set
\[
 u_\varepsilon=\left(\frac{a(y)s^2}{2}-\frac{s^3}{6}\right)
                   \1_{\{s>0\}},\qquad
 f_\varepsilon=a(y)-s-s^2-\varepsilon\left(a(y)s-\frac{s^2}{2}\right).
\]
The pressure and its first jets vanish along \(s=0\), so differentiation
in the positive phase gives the distributional equation
\((\partial_t-\Delta)u_\varepsilon=-f_\varepsilon\1_{\{s>0\}}\).
Since \(|s|<1/4\) and \(a(y)\ge63/64\), the smooth source has
\(f_\varepsilon\ge109/256\) and
\(\partial_t f_\varepsilon=-\varepsilon[1+2s+\varepsilon(a(y)-s)]<0\).
The spatial \(C^{1,1}\) and temporal Lipschitz bounds for the pressure,
and all fixed-order source bounds, are uniform in \(\varepsilon\).
In the positive phase,
\((u_\varepsilon)_t=\varepsilon(a(y)s-s^2/2)>0\) and
\((u_\varepsilon)_{yy}=-s^2\). At \((y,z,t)=(0,s_0,0)\),
for any fixed \(0<s_0<1/8\), the ratio
\(- (u_\varepsilon)_{yy}/(u_\varepsilon)_t
=s_0/[\varepsilon(1-s_0/2)]\) diverges as \(\varepsilon\downarrow0\).
Thus the uniform pressure and source bounds alone cannot control
the Hessian constant on a fixed interior cylinder.

\begin{lemma}\label{lem:mother-anchor}\label{thm:curved-one-point}
Suppose \eqref{eq:mother-model} satisfies the pressure and temperature
assumptions and \(\mathcal J_u\ge-Cu_t\) in the positive phase near the reference point.
At a singular point use \((v,f)\) from Lemma~\ref{lem:stationary-freeze},
and rotate into tangent--normal coordinates. In rank \(k\ge2\) the conclusions of
Proposition~\ref{prop:higher-clearing} hold in this gauge, including
\(v(0,\sigma)\ge c_\eta\sigma^{1+\eta}\) for every \(\eta>0\).
In rank one with \(n\ge2\), the conclusions of
Proposition~\ref{prop:sharp-rank-one}, Theorem~\ref{thm:cubic-limit}
and Lemma~\ref{lem:rf-cubic} hold, with the two strictly positive
limiting thermal slopes.
\end{lemma}

\begin{proof}
Apply the frozen and Hessian estimates, the temperature inequalities
of Lemma~\ref{lem:temperature-signs}, and the first blow-up classification.
The frequency identities and their contact pairings use the fixed
heat equation in \eqref{eq:anchor-inputs}. The temperature barriers use the effective coefficients there.
Write \(p(X)=X^{\mathsf T}QX/2\) for the first quadratic. Its spine is
the linear space \(\ker Q\). To study convergence of the normalized
second blow-ups away from this space, first rescale the height of
\(v\) by \(r^2\). The new state argument is \(r^2v_r\), so the interior
part of Lemma~\ref{lem:mother-chart} gives uniform finite-order
bounds on buffered positive subsets in these coordinates. Taylor
expansion of the smooth laws in \((rX,r^2T,r^2v_r)\), with these
bounds on \(v_r\), gives \(A_{\rm eff}-I=O(r^2)\),
\(r b_{\rm eff}=O(r^2)\) and \(F_{\rm eff}-f(0,0)=O(r)\) in each
fixed scaled norm. Here the drift includes the derivative scaling.
The stationary quadratic has zero time derivative, so the excess
equation has forcing \(O(r)\) in these norms. If the unscaled excess
amplitude is \(E(r)\), the normalized forcing is \(O(r^3/E(r))\).
The subcubic lower bound for \(E(r)\) in the second blow-up argument
precedes use of this estimate. When \(n\ge2\) and the
rank is one, the bounded smooth-source residual, Hessian and temperature
estimates establish the hypotheses of the Gaussian subcubic and cubic tests and of the two-sided temperature bound.
The sharp cubic
rate and separator use signed heat comparison with the same
\(O(|x|^2+|t|)\) residual. The phase estimates use the lower
temperature inequality from \eqref{eq:mother-temperature}.
\end{proof}
\subsection{Reduction of the temperature source}\label{sec:tensor-thermal}

For a nonnegative nondecreasing \(F\), the bounds
\[
 \tfrac{s}{2}F(s/2)\le I(s)\le sF(s)
\]
show that the tests with denominators \(\sqrt{I(s)}\) and
\(\sqrt{sF(s)}\) are equivalent. The latter is the criterion in
V\'azquez's strong minimum principle for semilinear elliptic
equations \cite{Vazquez84}. Here it governs barriers for the
temperature. Let \(\zeta\) be a smooth nonnegative probability density
supported in \((1,2)\). The envelopes
\begin{equation}\label{eq:tensor-envelope}
 F_\pm(s)=\int_1^2\zeta(a)F(a^{\pm1}s)\,\dd a
\end{equation}
are smooth for \(s>0\) by convolution in \(\log s\).
They are nondecreasing and lie between \(F(s)\) and its dilation
by \(2\) or \(1/2\). Either integral test is preserved.

At a free boundary point we translate to the origin and use a fixed
linear spatial change of coordinates so that \(A(0,0)/B(0,0,0)=I\). The stationary first
profile of Lemma~\ref{prop:stationary-first} satisfies \(p\asymp Z^2\),
where \(Z=|z|\) in the \(k\) normal variables at a singular point,
and \(Z=(x\cdot\nu)_+\) and \(k=1\) at a regular point with a half-quadratic blow-up.
The temperature \(\theta=u_t\) has zero contact trace. Put
\(a=A/B(x,t,u)\) and \(\widehat b=b/B(x,t,u)\) in these coordinates.
In the positive phase, \eqref{eq:mother-temperature} reads
\[
 (\partial_t-a:D^2-\widehat b\cdot\nabla+c)\theta=\mathcal J_u/B,
 \qquad c=(B_t+B_s\theta+G_s)/B.
\]
Fix a nonnegative constant \(C_0\ge\sup c\) in a small buffered patch
and let \(\mathcal P=\partial_t-a:D^2-\widehat b\cdot\nabla+C_0\).
If \(M=\|\mathcal J_u/B\|_\infty\) is taken in the positive phase of this
patch, then \(\mathcal P\theta\ge-M\). The coefficient and pressure
bounds make \(M\) finite.

For \(t<0\) let \(\rho=(|x|^2-t)^{1/2}\). For fixed \(d>0\),
the first blow-up ensures positivity in \(Z\ge d\rho>0\) near
the free boundary point. For \(1<\beta<2\) and sufficiently small
\(d>0\), set \(\Phi=Z^\beta-d^\beta\rho^\beta\). We call the portion of
\(\{\Phi>0\}\) over a single component of \(\{p>0\}\) a normal cap.
On this set,
\begin{equation}\label{eq:thermal-cap}
 \mathcal P\Phi\le-c_d Z^{\beta-2},\qquad
 |\nabla\Phi|_{a}^{2}\gtrsim \Phi^{2-2/\beta}.
\end{equation}
Indeed \(\Delta Z^\beta=\beta(\beta+k-2)Z^{\beta-2}\),
the principal coefficient error is relative \(o(1)\), and
\(|\mathcal P\rho^\beta|\lesssim\rho^{\beta-2}\le Z^{\beta-2}\).
The normal radial derivative is at least
\(\beta(1-d^\beta)Z^{\beta-1}\). Shrinking the patch absorbs
the lower-order terms.

\begin{proposition}[One-scale temperature criterion]\label{prop:thermal-seed}
Assume the pressure equation in the first line of \eqref{eq:mother-model} and the
coefficient and pressure bounds of Theorem~\ref{thm:flat-all},
with \(u\ge0\) and \(u_t\ge0\).
For each connected component \(C\) of \(\{p>0\}\) choose a vector
\(\xi_C\in C\) of length \(1/2\) in the normal variables and set
\(s_C(r)=\theta(r\xi_C,-3r^2)\) in the normalized coordinates.
There are \(r_0,\Gamma>0\) such that the following are equivalent.
\begin{enumerate}
 \item For each \(C\), some \(R_C\in(0,r_0)\) satisfies
 \(s_C(R_C)>\Gamma M R_C^2\).
 \item \(\limsup_{r\downarrow0}s_C(r)/r^2=+\infty\) for every \(C\).
 \item \(s(r)/r^2\to+\infty\) for \(s(r)=\min_C s_C(r)\).
 \item \(\theta/u\to+\infty\) at the reference point through the positive phase.
\end{enumerate}
Under these conditions the exponential pressure change
\(u=e^{K(t-t_a)}v\) with a sufficiently large fixed \(K\) gives
\(v_t>0\) and \(\mathcal J_v\ge c_K>0\) in the positive phase locally.
It preserves the operator \(L_t\), contact set, pressure regularity,
first blow-up type and rank. Also
\(V=u/G(x,t,0)=v/\widetilde G(x,t,0)\) is nondecreasing in time
locally, where \(\widetilde G\) is the transformed sink.
\end{proposition}

\begin{proof}
On the \(R\)-scale any fixed compact collection of targets in
\(C\) separated from the spine, at normalized times separated from
\(-3\) by a positive forward gap, satisfies the lower bound
\begin{equation}\label{eq:thermal-seed-harnack}
 \theta(x,t)\ge c_H s_C(R)-C_H M R^2.
\end{equation}
To see this, connect the scaled spatial points to \(\xi_C\)
by paths in \(C\) inside a fixed compact subset of \(\{p>0\}\).
The normal directions connect on a sphere when \(k\ge2\), and on
the given side when \(k=1\). Take a finite cover by buffered
positive cylinders along these paths with times increasing
from the observation time to the target. The stationary first
blow-up ensures positivity there for small \(R\).
The scaled temperature equation has bounded drift and potential
and source of magnitude at most \(MR^2\). In each cylinder, a scalar time barrier bounds the error from
comparison with the homogeneous solution with the same parabolic
data by \(O(MR^2)\).
The homogeneous Harnack inequality \cite{KS} and a finite chain
yield \eqref{eq:thermal-seed-harnack}, with uniform constants on
the target set.

On the bottom and lateral faces of \(B_R\times(-R^2,0)\) in
\(\{\Phi>0\}\), the targets have \(Z\ge dR\). Thus
\eqref{eq:thermal-seed-harnack} gives \(\theta\ge c s_C(R)\)
there when \(s_C(R)>\Gamma MR^2\) and \(\Gamma\) is large.
On the cap over \(C\), compare with
\(w=\varepsilon s_C(R)R^{-\beta}\Phi\) for fixed small
\(\varepsilon>0\). It vanishes on the cone face and
\(\mathcal Pw\le-c\varepsilon s_C(R)R^{-2}\le-M\) by
\eqref{eq:thermal-cap} with \(\Gamma\) increased. At the
observation points for \(r\ll R\), \(\Phi\gtrsim r^\beta\)
for small fixed \(d\). Therefore
\(s_C(r)\gtrsim s_C(R)(r/R)^\beta\).
Applying this on each component proves (3) from (1), even with
different triggering radii. Condition (2) implies (1).

For a target \((x_*,t_*)\in B_r\times[-r^2,r^2]\) in the positive phase,
put \(Q=|x-x_*|^2+t_*-t\) on its backward \(r\)-cylinder. For
a fixed small \(\eta>0\), \(\mathcal P(u-\eta Q)\le-c_0<0\)
in the positive phase since \(\mathcal Pu=-G/B+C_0u\).
Set \(W=\kappa[s(r)/r^2](u-\eta Q)\).
On its artificial parabolic boundary, \(Q\ge r^2\), so \(W>0\)
implies \(u>\eta r^2\).
By convergence to the two-sided first blow-up, the scaled spatial
coordinates of these boundary points lie in a compact subset of
\(\{p>0\}\), and their scaled time coordinates lie in \([-2,1]\). By \eqref{eq:thermal-seed-harnack} and (3) the
temperature there is at least \(c s(r)\). Since \(u\lesssim r^2\),
choosing \(\kappa>0\) small ensures \(W\le\theta\) on this boundary.
It also holds on \(W=0\). In \(\{W>0\}\),
\(\mathcal P(W-\theta)\le-c_0\kappa s(r)/r^2+M<0\)
for small \(r\). Comparison yields \(\theta/u\ge\kappa s(r)/r^2\)
at the target and proves (4). This in turn implies (3) because
\(u(r\xi_C,-3r^2)\asymp r^2\).

With \(m=e^{K(t-t_a)}\), the new coefficients are
\(\widetilde B=B(x,t,mv)\) and
\(\widetilde G=G(x,t,mv)/m+K\widetilde Bv\).
Differentiating at fixed pressure yields the identity
\begin{equation}\label{eq:tensor-source-gauge}
 m\mathcal J_v=\mathcal J_u+K(G-uG_s)-KuB_t-K^2u^2 B_s .
\end{equation}
Since \(\mathcal J_u\ge-\Lambda M\), first choose \(K\) with
\(KG(a,0)/2>\Lambda M+1\). Then shrink the neighborhood so that
\(G-uG_s-uB_t-Ku^2B_s\ge G(a,0)/2\) and the ratio in (4)
exceeds \(K+\sup|g_t/g|\), where \(g=G(x,t,0)\).
This yields the strict source bound and \(v_t=(\theta-Ku)/m>0\). For
\(g=G(x,t,0)\), \(V_t=g^{-1}(\theta-u g_t/g)\) is nonnegative
near the reference point by the same ratio and the zero jets on the contact set.
The multiplier is smooth and positive, and its rescalings tend
to positive constants at every anchor in the neighborhood.
\end{proof}

\begin{proposition}[Backward cone source test]\label{prop:cone-thermal-source}
Assume the pressure equation in \eqref{eq:mother-model}, the
coefficient and pressure bounds of Theorem~\ref{thm:flat-all},
\(u\ge0\), \(u_t\ge0\), and \(u_t>0\) in the positive phase. Let \(F\) satisfy the integral test
in \eqref{eq:tensor-osgood}. In the normalized coordinates, suppose
on \(Z>d_0\rho\), \(t<0\), sufficiently near the reference point,
\[
 \mathcal J_u/B\ge-CF(\theta)-\lambda(\omega)\theta/Z^2,
 \qquad \omega=z/|z|.
\]
For \(k\ge2\), assume \(\lambda\ge0\) is smooth on \(S^{k-1}\)
and the lowest eigenvalue of \(-\Delta_{S^{k-1}}+\lambda\)
is less than \(2k\). For \(k=1\), assume the constant on each
relevant side is less than \(2\) and nonnegative.
If \(d_0>0\) is sufficiently small, the conditions and
conclusions of Proposition~\ref{prop:thermal-seed} hold.
\end{proposition}

\begin{proof}
Write \(\mu\) for the eigenvalue and choose \(1<\beta<2\)
with \(\beta(\beta+k-2)>\mu\). At rank one use the largest of the
side constants to choose \(\beta\), and use the individual side
constant for \(\mu\) in the computation on that side. Let
\(0<\phi\le1\) be the positive angular eigenfunction, or set
\(\phi=1\) on a rank-one side. The cap
\(\Phi=Z^\beta\phi-d^\beta\rho^\beta\), with small fixed
\(d\ge d_0\), satisfies \eqref{eq:thermal-cap} with
\(\mathcal P_\lambda=\mathcal P+\lambda/Z^2\) in place of
\(\mathcal P\). Indeed
\[
 (\Delta_z-\lambda/Z^2)(Z^\beta\phi)
 =\bigl[\beta(\beta+k-2)-\mu\bigr]Z^{\beta-2}\phi .
\]
In \(\mathcal P_\lambda\Phi\) the term
\(-d^\beta\lambda\rho^\beta/Z^2\) is nonpositive. The
remaining errors are absorbed as in \eqref{eq:thermal-cap},
using \(\inf\phi>0\) for the principal sign and choosing
\(d^\beta\le\inf\phi/2\) for the normal radial derivative.
The cap lies in the assumed cone since \(\phi\le1\).
On the observation ray at time \(-3r^2\) one has \(\rho/Z=\sqrt{13}\),
so \(d<(\inf\phi)^{1/\beta}/\sqrt{13}\) includes that ray with
a fixed positive margin.

Let \(f=F_+\) from \eqref{eq:tensor-envelope} and, for \(a_0>0\),
solve
\[
 h'=\sqrt{a_0^2+K_1 h^{2-\beta}f(h^\beta)},\qquad h(0)=0 .
\]
The bound
\(h''\ge\tfrac12K_1(2-\beta)h^{1-\beta}f(h^\beta)\)
follows from \(f'\ge0\). At \(a_0\downarrow0\) the positive
integrands in the inverse integral increase to their limit.
With \(q=h^\beta\), that limit near zero is
\(\frac{1}{\beta\sqrt{K_1}}\int_{0^+}\dd q/\sqrt{q f(q)}=\infty\).
At each fixed positive height the inverse time therefore tends
to infinity, so \(h\) tends to zero uniformly on each fixed
bounded interval.
Put \(\varphi(s)=h(s^{1/\beta})^\beta\). With
\(\xi=s^{1/\beta}\),
\[
 \beta s^{2-2/\beta}\varphi''(s)
 =h^{\beta-1}h''+(\beta-1)h^{\beta-2}h'(h'-h/\xi)
 \gtrsim_\beta K_1 F(\varphi(s)).
\]
The second term is nonnegative by convexity of \(h\), so
\(\varphi\) is convex and \(\varphi\ge a_0^\beta s\).
In the chain rule for \(\mathcal P_\lambda\varphi(\Phi)\),
the potential \(C_0+\lambda/Z^2\) multiplies
\(\varphi(\Phi)-\Phi\varphi'(\Phi)\le0\).
For sufficiently large \(K_1\) we have
\(\mathcal P_\lambda\varphi(\Phi)+CF(\varphi(\Phi))\le0\).
The corresponding supersolution inequality for \(\theta\)
holds on the cap. The temperature has positive minimum on
the compact part of the bottom and side of a fixed cylinder
in the closed cap. Taking \(a_0\) small orders the data there,
and \(\varphi(\Phi)=0\) on the cone face. On a cap truncated at
time \(-\eta<0\), \(Z>d\rho\ge d\sqrt\eta\), so the angular
potential is bounded. Monotonicity of \(F\) permits comparison
on every such cap. Hence at the observation points
\(s_C(r)\gtrsim r^\beta\), so the criterion holds.
\end{proof}

For sharpness of the angular threshold, let
\(p(z)=z^{\mathsf T}Qz/2\) for \(Q>0\) with trace one in the
normal variables. Set \(q=(1-ct)^{-1}\) with \(c>0\), and take
\(u=qp\), \(B=q^{-1}\), \(A=q^{-1}I\), \(b=(c/2)(z,0)\),
and \(G=1\). Then \(A:D^2u=1\), \(Bu_t=b\cdot\nabla u\) and
\[
 \mathcal J_u/B=-cq^2=-\frac{1}{p(\omega)}\frac{\theta}{Z^2}.
\]
Indeed \(p(\omega)\) is the positive eigenfunction with eigenvalue
\(2k\) for \(\lambda=1/p(\omega)\), by \(\Delta_z p=1\).
The contact plane persists and \(\theta/u=cq\) stays bounded.
For \(k=1\) the coefficient is \(2\) on both sides. For anisotropic
\(Q\) the supremum of \(\lambda\) exceeds \(2k\), and multiplying
\(\lambda\) by a factor slightly below one lowers the eigenvalue
strictly while keeping its supremum above \(2k\).

\begin{lemma}\label{lem:tensor-thermal-gauge}
Under \eqref{eq:tensor-osgood}, at each free boundary point
\(\theta/u\to+\infty\) through the positive phase. The pressure change
and the local conclusions of Proposition~\ref{prop:thermal-seed}
hold at that anchor.
\end{lemma}

\begin{proof}
Apply Proposition~\ref{prop:cone-thermal-source} with \(\lambda=0\).
Since \(B\) is bounded below, the global positive-phase lower
bound in \eqref{eq:tensor-osgood} gives the required cone inequality.
\end{proof}

\begin{proposition}\label{prop:strict-frozen-source}
Assume the coefficient and pressure bounds of
Theorem~\ref{thm:flat-all} and the pressure equation in the first line of
\eqref{eq:mother-model}, with \(u\ge0\) and \(u_t\ge0\).
Let \(a=(x_a,t_a)\) be an interior singular anchor with first
quadratic Hessian \(Q_a\). If
\[
 \sigma_a=A_t(a):Q_a-G_t(a,0)>0,
\]
then \(u_t/u\to+\infty\) in the positive phase at \(a\). An exponential
pressure change gives positive temperature and strictly positive
total thermal source in the positive phase near \(a\).
Theorem~\ref{thm:flat-all} consequently applies locally to the
singular set of \(u\). For \(k\ge2\), the temperature asymptotics
and interface laws of Theorems~\ref{prop:thermal-asymptotics}
and~\ref{thm:intrinsic-temperature-speed} hold at \(a\). At full
rank \(k=n\ge2\), so do the contact profiles and arrival-time
conclusions of Corollaries~\ref{cor:full-rank-ellipsoid}
and~\ref{cor:dynamic-full-rank-arrival} and
Theorem~\ref{thm:full-rank-arrival-hessian}.
\end{proposition}

\begin{proof}
On each fixed backward cone \(Z\ge d\rho>0\), the rescaled
pressures converge in spatial Hessian by interior estimates on
buffered positive boxes. The normalized surface \(\rho=1\),
\(Z\ge d\), \(t\le0\) is compact and the first profile is positive there.
Convergence to the two-sided first blow-up ensures a fixed positive neighborhood of
each point, including points at \(t=0\). Thus \(\mathcal J_u\to\sigma_a>0\)
uniformly there, and \(\mathcal P\theta\ge c>0\) near the
anchor in this cone. Fix a small cap from \eqref{eq:thermal-cap}.
On the bottom and side of a small fixed cylinder its closure
lies in a slightly wider cone of strict forcing, with the
inequality extending by continuity to the lateral points at \(t=0\).
A zero of \(\theta\) there would be an interior local minimum in the positive phase,
contradicting \(\mathcal P\theta>0\). A small positive multiple
of the cap therefore compares to \(\theta\) on the outer faces
and vanishes on the cone face. By \eqref{eq:thermal-cap} it
compares throughout the cap. This gives \(s_C(r)\gtrsim r^\beta\)
on each component and Proposition~\ref{prop:thermal-seed}
gives the exponential gauge.
The gauge preserves the contact and singular sets, so the time
and graph conclusions transfer. It preserves the first quadratic
Hessian at \(a\) and the zero-pressure mass and sink on the whole
anchor-time slice. The frozen chart, spatial multiplier and normalized
Hessian can therefore be chosen the same in both laws.
On fixed multiples of the
backward diffusion cylinders, \(u_t=m(v_t+Kv)\) differs from
\(v_t\) by the factor \(1+O(r^2)\) and an additive \(O(r^2)\).
The latter is negligible at the temperature scales of
\eqref{eq:thermal-outer-exact}. The full-rank shape and pressure
profile transfer by the unchanged contact set and \(m\to1\).
In the inner boxes write \(P=B_av/(g_a\ell_a^2)\), where
\(B_a=B(x_a,t_a,0)\) and \(g_a=G(x_a,t_a,0)\).
The additive temperature correction in inner units is \(K\tau P\).
The profile and chart estimates bound \(P\) and its first inner
spatial derivatives, giving an \(O(\tau)\) error in the same norms.
The gauge preserves the interface
velocity and arrival-time graph exactly.
\end{proof}

\section{One-point expansions and forward clearing}
\subsection{Temperature caps and forward clearing}\label{sec:clearing}

Near a singular point translated to \((0,0)\), we write
\(x=(y,z)\) in tangent--normal coordinates and set
\(\rho=(|x|^2+(-t)_+)^{1/2}\). The temperature comparison uses \(\mathcal P=\partial_t-A:D^2-b\cdot\nabla-c\), where
\(A-I=O(|x|^2+|t|)\) and \(b,c\) are bounded.
This includes the effective temperature operator in the frozen
coordinates of Lemma~\ref{lem:mother-anchor}.

\begin{lemma}\label{lem:cap}
Suppose the positive sets of the pressure are nested forward in time
and the pressure has a stationary quadratic first blow-up \(p(z)\)
of normal rank \(k\), with \(p(z)\ge c|z|^2\) in the normal variables.
Assume the continuous temperature is nonnegative, strictly positive
in the positive phase, and satisfies \((\mathcal P+C_0)\theta\ge0\)
there for some constant \(C_0\).
If \(k\ge2\), for each \(0<\beta<1\) there are
constants \(c_1,\delta,\tau>0\) such that for small \(r\)
\[
 \theta(x,t)\ge c_1 r^\beta
 \quad\text{if }r/2\le|x|\le r,\quad |z|\ge\delta r,\quad -r^2\le t\le\tau.
\]
If the rank is one and the backward contact set satisfies
\(|z|\le C\rho^\gamma\) for some \(1<\gamma<2\), the same bound holds
with \(\beta=1\) on each of the two normal caps.
\end{lemma}

\begin{proof}
We compare with the supersolution \(e^{C_0t}\theta\) for
\(\mathcal P\). For \(k\ge2\) the barrier is
\(\Phi=|z|^\beta-d^\beta\rho^\beta\). On \(\{\Phi>0\}\),
\[
 \mathcal P|z|^\beta
   =-\beta(\beta+k-2)|z|^{\beta-2}
       +O\big((\rho^2+t_++|z|)|z|^{\beta-2}\big),\qquad
 |\mathcal P\rho^\beta|\le C_\beta\rho^{\beta-2}.
\]
Since \(|z|\le\rho\), choosing \(d>0\) sufficiently small and
shrinking the spatial radius and both time bounds ensures
\(\mathcal P\Phi\le0\). These inequalities hold across \(t=0\)
in distributions because \(\rho\) is continuous and piecewise smooth
where \(\rho>0\). For \(t\le0\), convergence to the first blow-up on
\(\{|X|^2-T=1,\ |Z|\ge d\}\) implies that
\(\{\Phi\ge0,\ \rho>0\}\) lies in the positive phase. Forward
monotonicity preserves this inclusion for later times. The bottom and lateral boundary on which \(\Phi\ge0\)
have a positive minimum of \(\theta\), while \(\Phi=0\) on the
internal face. Comparison then yields \(\theta\gtrsim\Phi\), which proves the
claimed bound for \(\delta>\sqrt2d\).

At rank one the comparison function on each side is
\(\Phi=Z+a Z^\gamma-B\rho^\gamma\), with \(Z=\pm z>0\). We
choose \(B>4C\) and then take \(a\) large enough that
\(-a\gamma(\gamma-1)A_{zz} Z^{\gamma-2}\) dominates the
\(O(B\rho^{\gamma-2})\) contribution. The terms from drift and
potential tend to zero relative to \(Z^{\gamma-2}\) on the
shrinking cylinders. Shrink also so that \(aZ^{\gamma-1}\le1\).
Then \(\Phi\ge0\) with \(\rho>0\) implies
\(Z\ge B\rho^\gamma/2>C\rho^\gamma\), and the same comparison
applies on each side. The lower bound on the cap follows from
\(\Phi\ge\delta r-O(r^\gamma)\).
\end{proof}

In frozen coordinates, \eqref{eq:anchor-inputs} gives
\(H(p-u)= f\1_{\{u>0\}}-f(0,0)-\mathcal R\le C(|x|+t)\) for \(t\ge0\).
\subsection{Gaussian frequency and higher-rank clearing}\label{sec:frequency}

We adapt the second blow-up and clearing arguments for the classical
Stefan problem in \cite[Proposition~6.7]{FRS} and
\cite[Section~6]{Col} to the residual in the frozen heat equation
\eqref{eq:anchor-inputs}.

Set \(G(X)=(4\pi)^{-n/2}e^{-|X|^2/4}\) and
\(\mathcal A=-2\Delta_X+X\cdot\nabla_X\), acting on \(L^2(G)\).
This is self-adjoint with nonnegative integer spectrum, with the
usual Hermite polynomial eigenspaces. All Gaussian norms in this
section use the density \(G\). At a singular point translated to
\((0,0)\), let \(p\) be the first quadratic and choose a nonnegative
homogeneous quadratic form
\[
 p_*(x)=\tfrac12 x^{\mathsf T}Q_*x,\qquad
 Q_*=Q_*^{\mathsf T}\succeq0,\qquad \tr Q_*=f(0,0).
\]
Set
\[
 w=\zeta(u-p_*),\qquad g_r=w(r\cdot,-r^2),\qquad
 Y_r=r\partial_rg_r,\qquad F_r=-2r^2Hw(r\cdot,-r^2)
\]
for a fixed smooth nonnegative cutoff \(\zeta\) equal to one
near the origin. The chain rule is \(Y_r=\mathcal A g_r+F_r\).

For fixed self-adjoint \(B\), let \(Y=r\partial_r U=BU+\mathbf F\),
\(J=\|U\|^2\), \(\phi=\langle U,BU\rangle/J\), and \(D=(r/2)\partial_r\).
Differentiation yields
\begin{equation}\label{eq:radial-identities}
 D\log J=\phi+\frac{\langle U,\mathbf F\rangle}{J},\qquad
 D\phi=\frac{\langle Y-\phi U,Y-\phi U-\mathbf F\rangle}{J}.
\end{equation}
For constant \(d\) the same computation yields
\[
 D\big(r^{-2d}\langle U,(B-d)U\rangle\big)
 = r^{-2d}\langle Y-dU,Y-dU-\mathbf F\rangle.
\]
For our Gaussian fields these identities follow by finite Hermite
projection, using square integrability in the operator domain and
of the radial derivative on compact intervals of positive radii.

\begin{lemma}\label{lem:radial-control}
In \eqref{eq:radial-identities} assume \(J\ge r^{2\gamma}\),
\(\phi\ge d\) for a constant \(d\), and split
\(\mathbf F=\mathbf F_K+\mathbf F_0\). For some \(\eta>0\) suppose
\[
 \langle U,\mathbf F_K\rangle\ge0,\qquad
 \langle Y-dU,\mathbf F_K\rangle\le Cr^{2\gamma+\eta},\qquad
 \|\mathbf F_0\|\le Cr^{\gamma+\eta}.
\]
Then \(\phi\to\ell\in[d,\gamma]\), \(J\le Cr^{2\ell}\), and
\(\log J/\log r\to2\ell\). The ratios \(J(ar)/J(r)\) converge
locally uniformly to \(a^{2\ell}\) for \(a>0\). For every \(\delta>0\),
\(J(R)/J(r)\le C_\delta(R/r)^{2\ell+\delta}\) for small \(0<r<R\).
Also \(\|Y-\phi U\|/\sqrt J\in L^2(\dd r/r)\).
\end{lemma}

\begin{proof}
Since \(\phi\ge d\), replacing \(d\) by \(\phi\) improves the
contact bound. Young's inequality for \(\mathbf F_0\) yields
\[
 D\phi\ge\frac{\|Y-\phi U\|^2}{2J}-Cr^\eta,
 \qquad b=\frac{\langle U,\mathbf F\rangle}{J}\ge-Cr^\eta .
\]
Thus \(\phi+Cr^\eta\) is nondecreasing and bounded below, so
\(\phi\to\ell\ge d\). Integration gives the defect bound, hence
\(b=\langle U,Y-\phi U\rangle/J\in L^2(\dd r/r)\).
The lower bounds \(\phi+b\ge\ell-Cr^\eta\) in the height identity
give \(J\le Cr^{2\ell}\), so \(\ell\le\gamma\).
On logarithmic intervals the contribution of \(b\) is bounded by
its \(L^2\) norm there times the square root of the interval length.
The same identity therefore gives the logarithmic limit and fixed
ratios. On \([r,R]\), absorb the square-root error into
\(C_\delta+(\delta/2)\log(R/r)\) and take \(\phi\le\ell+\delta/4\).
\end{proof}

\begin{lemma}\label{lem:freq}
For each \(2<\gamma<3\), put
\[
 U=(g_r,r^\gamma),\quad B=\mathcal A\oplus\gamma,\quad
 J=\|U\|^2,\quad \phi=\langle U,BU\rangle/J .
\]
Then \(\phi(r)\to\ell\in[2,\gamma]\) as \(r\downarrow0\), and
\[
 J(r)\le Cr^{2\ell},\qquad
 \frac{J(ar)}{J(r)}\longrightarrow a^{2\ell}
 \quad\text{locally uniformly for }a>0.
\]
For each \(\delta>0\) and \(0<r<R\) small,
\[
 \frac{J(R)}{J(r)}\le C_\delta(R/r)^{2\ell+\delta}.
\]
The Gaussian height without the auxiliary scalar also satisfies
\[
 r^{-4}\|g_r\|^2+Cr\ge\|p-p_*\|^2 .
\]
\end{lemma}

\begin{proof}
In scaled variables,
\[
 F_r=-2r^2\zeta f\1_{\{u=0\}}+F_r^0,
 \qquad\|F_r^0\|\le Cr^3 .
\]
The smooth contribution uses
\(|f(rX,-r^2)-f(0,0)|\le C(r|X|+r^2)\). The term
\(r^2\zeta\mathcal R\) has Gaussian norm \(O(r^4)\) by
\eqref{eq:anchor-inputs}, and the cutoff terms are exponentially small.
On the contact set, \(g_r=-\zeta p_*\) has the favorable sign in
the height pairing. The vanishing of \(u\) and its weak first
derivatives almost everywhere on that set, together with the
homogeneity of \(p_*\), yields
\(Y_r-2g_r=-(x\cdot\nabla\zeta)p_*\) there.

For \(\mathcal W=r^{-4}\langle g_r,(\mathcal A-2)g_r\rangle\),
the constant-\(d\) identity with \(d=2\) gives \(D\mathcal W\ge-Cr^2\):
the contact pairing is exponentially small by the cutoff derivative,
and the smooth pairing is bounded by Young's inequality.
Since \(p-p_*\) is harmonic homogeneous of degree two,
the first blow-up gives \(\mathcal W(0+)=0\) by Gaussian \(H^1\)
convergence from the pressure bounds. Hence \(\mathcal W\ge-Cr^2\)
and \(J(\phi-2)=r^4\mathcal W+(\gamma-2)r^{2\gamma}\ge0\) for small \(r\).
The same contact pairings and smooth forcing bound verify
Lemma~\ref{lem:radial-control} with \(d=2\) and \(0<\eta\le3-\gamma\).
Without the extra scalar,
\[
 D(r^{-4}\|g_r\|^2)=\mathcal W+r^{-4}\langle g_r,F_r\rangle\ge-Cr,
\]
using \(\|g_r\|\le Cr^2\) and the favorable contact pairing.
Integration from zero proves the asserted height comparison.
\end{proof}

\begin{lemma}\label{lem:second-limit}
Use \(p_*=p\) and assume that \(\ell<\gamma\) in
Lemma~\ref{lem:freq}. From each sequence of radii decreasing to zero
one can extract a subsequence such that
\[
 v_r(X,T)=\frac{(u-p)(rX,r^2T)}{E(r)},\qquad E(r)=\|g_r\|,
\]
converges on compact subsets away from the spine for \(T<0\), with
interior derivatives there. It converges, with the physical cutoff, in Gaussian \(L^2\) of any
fixed width and polynomial weight at every fixed negative time.
The limit \(q\) is parabolically homogeneous of degree \(\ell\).
Its slice \(v=q(\cdot,-1)\) has Gaussian norm one and belongs to
Gaussian \(H^1\). In the weak Gaussian sense
\((\mathcal A-\ell)v\) is a nonnegative measure supported on the
spine. At rank one the trace of \(v\) on the spine is nonnegative.
\end{lemma}

\begin{proof}
By Lemma~\ref{lem:radial-control}, \(\log J/\log r\to2\ell\). Thus
\(r^\gamma=o(\sqrt J)\),
\(E(r)\sim\sqrt J\), and \(r^3/E(r)\to0\).
For \(\lambda=-T\) in a compact interval of positive times
measured backward from the singular time, we compare from the
slice \(-R^2\), where \(R=Kr\) with \(K^2>2\sup\lambda\).
The heat comparison for \(|u-p|\) is taken on a fixed interior
ball with observation points in its concentric half ball. Before restricting
\(|x|/R\) in \eqref{eq:heat-old-slice}, the force contributes
\(CR^2(|x|+R)\) by the heat kernel first moment. The lateral term
is \(O(e^{-c/R^2})\). The Gaussian dual bound and \(E(Kr)\lesssim_KE(r)\)
therefore give
\[
 |v_r(X,-\lambda)|\lesssim_K
       \exp\bigl(|X|^2/(4K^2)\bigr)
       +\frac{r^3(1+|X|)}{E(r)}
       +\frac{e^{-c/R^2}}{E(r)} .
\]
Outside this fixed physical half ball, \(E(r)^{-1}\lesssim r^{-3}\)
and boundedness of the cutoff pressure give a polynomial bound
on \(\zeta(rX)|v_r(X,-\lambda)|\), since \(|X|\gtrsim r^{-1}\).
Taking \(K\) large supplies domination for any prescribed Gaussian
width and polynomial weight. On each compact similarity box separated
from the spine, the first blow-up guarantees positivity for small \(r\).
On such boxes use the actual divided equation with spatial operator
\(L_{\mathrm{eff}}=A_{\mathrm{eff}}:D^2+b_{\mathrm{eff}}\cdot\nabla\)
and sink \(F_{\mathrm{eff}}\). The normalized excess solves the
scaled equation with forcing
\(r^2(L_{\mathrm{eff}}p-F_{\mathrm{eff}})(rX,r^2T)/E(r)\).
The unnormalized rescaled pressure \(r^{-2}u(rX,r^2T)\) has
uniform fixed-order interior estimates on compact positive
subsets. Indeed, the scaled coefficients are smooth compositions
with its state multiplied by \(r^2\), so uniform Hölder bounds
and interior Schauder iteration apply. Consequently
\eqref{eq:anchor-inputs} gives
\(L_{\mathrm{eff}}p-F_{\mathrm{eff}}=O(r)\) in every fixed-order
scaled norm on those subsets. The forcing tends to zero at rate
\(O(r^3/E(r))\), and the interior estimates give subsequential
convergence with derivatives.

The spine has zero Lebesgue measure, so dominated convergence gives
the slice convergence and the unit norm.
The slice gradient bound follows directly from bounded \(\phi\)
and \(E(r)^2\sim J(r)\). At rank one the trace in the weighted
Sobolev space on the plane is weakly continuous. The approximating
cutoff traces are nonnegative, so the limiting trace is nonnegative.

For \(a\) in a compact interval of positive radii, the defect integral
of Lemma~\ref{lem:radial-control} and the fixed ratio bounds give
\[
 \int \left\|\frac{Y_{ar}-\ell g_{ar}}{E(r)}\right\|^2\frac{da}{a}
 \longrightarrow 0 .
\]
Since \(Y_{ar}=a\partial_a g_{ar}\), the limit satisfies
\(a\partial_a[q(aX,-a^2)]=\ell q(aX,-a^2)\) in distributions.
The slice limits identify the homogeneous representative. Moreover
\(Hv_r\) is the sum of a nonnegative contact contribution and a
bounded error tending to zero in \(L^\infty\) on compact sets.
The local boundedness and
convergence away from the spine give convergence in distributions,
so \(Hq\ge0\) and is supported on the spine. By substituting the
homogeneous representation \(q(X,T)=(-T)^{\ell/2}v(X/\sqrt{-T})\),
this is exactly the asserted distributional sign and support
for \((\mathcal A-\ell)v\). Multiplication by the positive
Gaussian density preserves that measure sign.
\end{proof}

\begin{lemma}\label{lem:quadratic-shape}
If \(\ell=2\) in Lemma~\ref{lem:second-limit}, then \(q\) is a caloric
quadratic and in tangent-normal coordinates \((y,z)\), \(k=\dim z\),
\begin{equation}\label{eq:q}
 q(y,z,T)=AT+\tfrac12 y^{\mathsf T}B y+\tfrac12\nu|z|^2,
 \quad A=\tr B+k\nu,\quad -CAI\le B\le\nu I,\quad A,\nu\ge c>0.
\end{equation}
\end{lemma}

\begin{proof}
Test the weak Gaussian equation with \(h(z)=|z|^2-2k\), using
nonnegative expanding compact cutoffs. Since \((\mathcal A-2)h=0\),
the cutoff tests tend to zero on the equation side by weighted
\(H^1\) convergence. On the spine \(h=-2k\), so monotone convergence
gives zero total mass. The integer spectrum and homogeneity give
\(q(X,T)=X^{\mathsf T}SX/2+AT\), with \(A=\tr S\).
For every \(p_*\) as in Lemma~\ref{lem:freq}, expand the last
inequality of that lemma around \(p-p_*\) and divide by
\(E(r)/r^2\). Since \(E(r)/r^2\to0\) and \(r^3/E(r)\to0\),
the limit is
\[
 \langle p-p_*,q(\cdot,-1)\rangle\ge0.
\]
Cutoff tails were suppressed here by the Gaussian growth bounds.
Writing \(Q=D^2p\) and \(Q_*=D^2p_*\), this pairing is
\(2\tr((Q-Q_*)S)\). Choosing \(Q_*=f_0 e\otimes e\) for a top
eigenvector of \(S\) forces the image of \(Q\) into that eigenspace.
In the tangential and normal splitting, \(S=\operatorname{diag}(B,\nu I_k)\)
and \(B\le\nu I\). Monotonicity gives \(A\ge0\), and the
Hessian estimate in \eqref{eq:stationary-coordinate-hess}, rescaled
and passed to the limit off the spine, gives \(B\ge-CA I\);
the additive error has size \(O(r^4/E(r))=o(1)\).
Thus \(A\le n\nu\) and \(k\nu\le(1+C(n-k))A\). Since the
squared Gaussian norm of the limiting slice is \(2\tr(S^2)=1\),
these inequalities bound \(A,\nu\) away from zero.
\end{proof}

\begin{proposition}\label{prop:higher-clearing}
At a singular point of rank \(k\ge2\), write \(a(r)=E(r)/r^2\)
for the Gaussian height in Lemma~\ref{lem:second-limit} divided by
\(r^2\). Then \(a(r)\to0\), \(a(r)\ge c_\eta r^\eta\) for all
\(\eta>0\), and \(a(\rho r)/a(r)\to1\) locally uniformly for
\(\rho>0\). Every limit in that lemma has the form \eqref{eq:q}.
There are \(C,c>0\) such that, for small \(r\) and \(1\le R\le cr^{-1/2}\),
\[
 \sup_{|X|\le R,\,-R^2\le T\le0}
 \bigl(r^{-2}|(u-p)(rX,r^2T)|+\theta(rX,r^2T)\bigr)
 \le CR^C a(r).
\]
Moreover \(u(x,r^2/2)\ge cE(r)\) on \(|x|\le cr\). In particular,
\(u(x,r^2)\ge cr^2a(r)\) on a possibly smaller ball, and
\(u(0,\sigma)\ge c_\eta\sigma^{1+\eta}\) for each \(\eta>0\).
The resulting
forward clearing implies the local bound \(|t_b-t_a|\le C|x_b-x_a|^2\)
for pairs of singular points whose earlier member is in a piece
with common clearing constants.
\end{proposition}

\begin{proof}
Integrate Lemma~\ref{lem:cap} on a fixed normal-positive box
between times \(-r^2\) and \(-r^2/2\). Since \(p\) is stationary,
\(E(r)+E(r/\sqrt2)\ge c_\beta r^{2+\beta}\) for every
\(\beta>0\) small. The height bound of Lemma~\ref{lem:freq}
forces \(\ell=2\), and hence we can apply Lemma~\ref{lem:second-limit}.

The first blow-up gives \(a(r)\to0\), and the height ratios with
\(\ell=2\) give slow variation and the subpower lower bound.
For the polynomial bounds, apply Lemma~\ref{lem:gaussian-upper}
at radius \(4Rr\) and use the polynomial ratio in Lemma~\ref{lem:freq}
to compare its height to \(E(r)\). The terms \((Rr)^3/r^2\)
and \(Rr\) are bounded by \(CR^3a(r)\) since \(r=o(a(r))\).

Every limit has the form \eqref{eq:q} by Lemma~\ref{lem:quadratic-shape}.

We apply signed heat comparison to \(p-u\) from the slice \(-r^2\)
up to time \(r^2/2\), at points \(rX\). The forcing contributes at
most \(O(r^3)\) because \(H(p-u)\le C(|x|+|t|)\) by
\eqref{eq:anchor-inputs}. After division by \(E(r)\), the heat
integral from \(-r^2\) converges along each convergent subsequence to
\(-q(X,1/2)\), uniformly on bounded sets by the dual Gaussian
kernel bound in Lemma~\ref{lem:gaussian-upper}. The positive lower
bound on \(A\) and the Hessian bound make the limit strictly negative
on a fixed small ball. A subsequence argument therefore yields
\(u(x,R^2/2)\ge cE(R)\) on \(B_{cR}\) at all sufficiently small
\(R\). At the center, \(R=\sqrt{2\sigma}\) and
\(a(R)\ge c_{2\eta}R^{2\eta}\) yield the lower height at time
\(\sigma\).

Monotonicity extends positivity to the remainder of a fixed time
interval. With \(R=r/(2c)\), the ball \(B_{r/2}\) clears within
time \(O(r^2)\). Returning to physical coordinates changes the
radius by a fixed Lipschitz factor. For centers separated by
\(h>0\), we apply the resulting estimate at the earlier point with
\(r=3h\). If \(h=0\), we let \(r\downarrow0\).
\end{proof}
\subsection{The homogeneity gap and the contact slab}\label{sec:gap}

The following half-line test adapts Colombo's argument for the
classical equation \cite[Lemma~3.2]{Col} to the Gaussian normalization
used here.

\begin{lemma}\label{lem:half-line-sign}
For \(2<\ell<3\) there is a smooth solution \(h\) on \([0,\infty)\) of
\[
 -2h''+zh'=\ell h,\qquad h(0)h'(0)>0 ,
\]
with \(h,h'\) of polynomial growth.
\end{lemma}

\begin{proof}
Let \(a=3-\ell\in(0,1)\) and define
\[
 g(z)=\int_0^\infty t^{a-1}e^{-t^2-zt}\,dt,\qquad z\ge0.
\]
Integration by parts gives \(\mathcal A_zg=-ag\).
By the raising-operator commutator, \(h_j=(z-2\partial_z)^jg\)
satisfies \(\mathcal A_z h_j=(j-a)h_j\). At zero,
\(h_{j+1}(0)=-2h_j'(0)\) and \(h_{j+1}'(0)=(j+1-a)h_j(0)\).
The signs start at \((+,-)\) and reach \((-,-)\) at \(j=3\).
Take \(h=h_3\). Differentiation under the integral gives
\(|g^{(k)}(z)|\lesssim_k (1+z)^{-a-k}\), hence polynomial growth.
\end{proof}

At rank one, for \(p_*=p\) or \(P\) as in Section~\ref{sec:cubic},
suppose \(|u-p_*|\lesssim r^\gamma\) and \(\theta\lesssim r^{\gamma-2}\)
on an enlarged backward box, \(2<\gamma\le3\). Then on the smaller box
\begin{equation}\label{eq:rank-one-gradient}
 |\nabla(u-p_*)|\lesssim r^{\gamma-1},\qquad
 \{u=0\}\subset\{|z|\lesssim r^{\gamma-1}\}.
\end{equation}
For the tangential derivative, \eqref{eq:stationary-coordinate-hess}
yields \(\partial_{ee}(u-p_*)\gtrsim-r^{\gamma-2}\). The identity
\(\Delta p_*=f(0,0)+O(r)\) and the inequality
\(f\1_{\{u>0\}}\le f\) in \eqref{eq:anchor-inputs} yield the reverse
one-sided bound \(\partial_{zz}(u-p_*)\lesssim r^{\gamma-2}\).
Continuity extends the bounds to each spatial slice. The corresponding
one-dimensional Taylor inequalities at displacements \(\pm r\) imply
the gradient estimate. On the contact set, \(u_z=0\) and
\(|(p_*)_z|\gtrsim |z|\) then imply the slab inclusion.

\begin{proposition}\label{prop:rank-one-subcubic}
Assume \(n\ge2\) and that the rank at the origin is one, with
\(p=f(0,0)z^2/2\). For each \(\varepsilon>0\), on small
backward cylinders,
\[
 \sup_{B_r\times[-r^2,0]}|u-p|\le C_\varepsilon r^{3-\varepsilon},
 \qquad
 \{u=0\}\cap(B_r\times[-r^2,0])
            \subset\{|z|\le C_\varepsilon r^{2-\varepsilon}\}.
\]
\end{proposition}

\begin{proof}
We first prove that the frequency of Lemma~\ref{lem:freq} is
saturated at each truncation \(\gamma\in(2,3)\). Otherwise
Lemma~\ref{lem:second-limit} gives a slice \(v\) of norm one in
Gaussian \(H^1\), with nonnegative plane trace and
\(\mu=(\mathcal A-\ell)v\ge0\) supported on \(z=0\).
Here \(\mu\) is understood as a Gaussian weighted measure.

If \(2<\ell<3\), we test the weak equation with the even extension
\(h(z)=h_+(|z|)\) of the half-line profile in
Lemma~\ref{lem:half-line-sign}, using spatial cutoffs. Self-adjointness yields
\[
 h_+(0)\,\mu(\R^n)
 = -4h_+'(0)\int_{z=0} v(y,0)G(y,0)\,dy .
\]
To justify the pairing, smooth compactly supported cutoffs of
\(h\) uniformly and in Gaussian \(H^1\), then pass to the limit
by \(H^1\) convergence and monotone convergence against \(\mu\).
The distribution \((\mathcal A-\ell)h\) is the
jump \(-4h_+'(0)\delta_{\{z=0\}}\), paired with the continuous
Gaussian \(H^1\) trace. Since \(h_+(0)h_+'(0)>0\) and both
measures are nonnegative, \(\mu=0\). The integer Gaussian spectrum
then contradicts a normalized eigenfunction with \(2<\ell<3\).

If \(\ell=2\), Lemma~\ref{lem:quadratic-shape} gives
\(q(0,-1)=-A<0\), contradicting the nonnegative plane trace.
For every \(2<\gamma<3\), saturation and Lemma~\ref{lem:gaussian-upper}
now give the height and temperature bounds used in
\eqref{eq:rank-one-gradient}. Take \(\gamma\) arbitrarily close to three.
\end{proof}
\subsection{Sharp third-order behavior at rank one}\label{sec:cubic}

Assume \(n\ge2\). Translate a rank-one point to \((0,0)\), write \(x=(y,z)\) with
\(z\in\R\) normal to the spine, and put \(f_0=f(0,0)\).
Let
\[
 p=\tfrac12 f_0z^2,\qquad
 P=p+\tfrac12 z^2D_y f(0,0)\cdot y
        +\tfrac16 (\partial_z f)(0,0)z^3.
\]
On a fixed sufficiently small ball \(P\ge0\), with zero set \(\{z=0\}\),
and \(\Delta P-f=O(|x|^2+|t|)\). We use a radial cutoff \(\zeta\)
supported in that ball and equal to one on a smaller ball. Write
\(G_r(x)=(4\pi r^2)^{-n/2}e^{-|x|^2/(4r^2)}\).

\begin{proposition}\label{prop:sharp-rank-one}
On fixed backward similarity cylinders at a rank-one point,
\[
 |u-P|\le Cr^3,\qquad |\nabla_x(u-P)|\le Cr^2,\qquad
 0\le u_t\le Cr .
\]
In particular, the contact set in \(B_r\times[-r^2,0]\) lies in
\(\{|z|\le Cr^2\}\).
\end{proposition}

\begin{proof}
By Proposition~\ref{prop:rank-one-subcubic}, at time \(-r^2\)
contact on the cutoff support satisfies
\(|z|\le C_\delta(r+|y|)^{2-\delta}\), after absorbing the normal
coordinate using smallness of the support. Normal integration gives
\[
 \int_{\{u(\cdot,-r^2)=0\}\cap\operatorname{supp}\zeta}
     |z|^2G_r(x)\,dx\le C_\delta r^{5-3\delta}.
\]
Use the notation of Section~\ref{sec:frequency} with \(w=\zeta(u-P)\)
and \(3<\gamma<7/2\), with forcing \(F=(-2r^2Hw(r\cdot,-r^2),0)\).
The contact part is \((-2r^2\zeta f\1_{\{u=0\}},0)\), with
nonnegative pairing with \(U\). On the contact set \(Y\) has first component
\(O(|z|^2)\) in physical variables since the first jets of \(u\)
vanish. The contact moment above bounds its pairing with the
contact part by \(Cr^{7-3\delta}\). The noncontact forcing has
Gaussian norm \(O(r^4)\), including the cutoff terms and
\(r^2\zeta\mathcal R\) by \eqref{eq:anchor-inputs}. Thus
Lemma~\ref{lem:radial-control} applies with \(d=0\) and small \(\eta>0\).
The almost-cubic bound yields \(J\le C_\delta r^{6-2\delta}\)
by Gaussian integration on enlarging boxes. Hence \(\ell\ge3\).
The rank-one barrier of Section~\ref{sec:clearing} bounds the
temperature below by \(cr\) on fixed rescaled boxes off the normal
plane, on both sides and between the times \(-r^2\) and \(-r^2/2\).
Integrating this bound yields
\(\|g_r\|_2+\|g_{r/\sqrt2}\|_2\ge cr^3\). Together with
\(J\le Cr^{2\ell}\), this implies \(\ell\le3\), so \(E(r)\le Cr^3\).

Lemma~\ref{lem:gaussian-upper} with \(p_*=P\) and \(a=2\) extends
the height estimate to a cylinder and bounds \(\theta\) above by
\(Cr\). The gradient and contact-slab estimates then follow from
\eqref{eq:rank-one-gradient}.
\end{proof}

\begin{theorem}\label{thm:cubic-limit}
At each rank-one point there is a unique parabolically homogeneous
cubic \(q\) such that
\[
 r^{-3}(u-P)(rX,r^2 T)\longrightarrow q(X,T)
\]
locally uniformly for \(T\le0\). The normal-odd part of \(q\) is a
caloric polynomial. The even part is
\[
 |z|\left(\beta T-y^{\mathsf T}By+
                     \frac{\beta+2\operatorname{tr}B}{6}z^2\right),
 \qquad B\succeq0.
\]
If the time derivative of the odd part is \(\ell z\), then
\(\beta>|\ell|\).
\end{theorem}

\begin{proof}
Put \(r=e^{-s}\) and \(v_s(X)=r^{-3}w(rX,-r^2)\).
The chain rule gives
\(\partial_s v=(3-\mathcal A)v+2r^{-1}Hw(rX,-r^2)\).
The forcing is the sum of a bounded error of Gaussian norm \(O(r)\)
(including \(2r^{-1}\zeta\mathcal R\)) and a contact term of size \(O(r^{-1})\) supported on
\(\{|z|\le Cr(1+|y|)^2\}\) in rescaled coordinates. The support
inclusion follows from the sharp slab at radius comparable to
\(r(1+|X|)\), absorbing the normal contribution inside the small
physical support.

Use the odd part \(v^o\) and the folded even part
\(\widetilde v=\operatorname{sgn}(z)v^e\). With \(j_s(y)=v_s(y,0)\ge0\),
the folded field jumps by \(2j_s\), while its first normal
derivatives agree. Its equation has the additional distributional source
\(-4j_s\partial_z\delta_{\{z=0\}}\) in the forcing, which pairs with
an odd test \(\eta\) as \(4\int j_s\partial_z\eta(y,0)G_1(y,0)\,dy\).

For \(0<h\le1\) the normal Mehler kernel of \(e^{-h\mathcal A}\)
against Lebesgue measure is
\[
 M_h(z,b)=(4\pi a_h)^{-1/2}
       \exp\!\left(-\frac{(b-e^{-h}z)^2}{4a_h}\right),
 \qquad a_h=1-e^{-2h}.
\]
The change of variables \((b-e^{-h}z)/\sqrt{a_h}\) in the unweighted
\(L^2(dz)\) norm of the derivative gives
\(\sup_b\|\partial_bM_h(\cdot,b)\|_{L^2(G_z)}\lesssim h^{-3/4}\).
This bounds the smoothed jump by \(Ch^{-3/4}\|j_s\|_{L^2(G_y)}\)
using the Gaussian \(L^2\) contraction in the tangential variables.
The contact term in each odd equation has zero integral on every
normal fiber. Subtract \(M_h(z,0)\) from the kernel and use the
first absolute moment of the contact term on that fiber, bounded by
\(Cr(1+|y|)^4\) from the support and size bounds above. After
tangential contraction, the full forcing \(F_s\) in either odd
equation therefore satisfies
\[
 \|e^{-h\mathcal A}F_s\|_2
    \lesssim h^{-3/4}\bigl(r+\|j_s\|_{L^2(G_y)}\bigr)
 \qquad (0<h\le1).
\]

The fields are bounded in Gaussian \(L^2\) by
Proposition~\ref{prop:sharp-rank-one}. If \(d=n-1\), the odd
degree-three Hermite polynomial
\[
 \eta=z(|y|^2-2d)-(2d+1)(z^3/6-z)
\]
has normal derivative \(1+|y|^2\) on the plane. Pairing it with
the folded equation gives
\[
 \frac{d}{ds}\langle\widetilde v_s,\eta\rangle=4p(s)+O(e^{-s}),\qquad
 p(s)=\int (1+|y|^2)j_s(y)G_1(y,0)\,dy .
\]
Thus \(p\in L^1(ds)\). Let \(Q_s\) be the homogeneous caloric
extension of the degree-three projections, unfolded by parity.
The contact first moment gives \(O(r)\) in the pairing with
each odd cubic Hermite test, and its plane derivative bounds the
jump pairing by \(Cp(s)\). Hence
\(\|\partial_s Q_s\|_{\rm coeff}\lesssim p(s)+e^{-s}\).
Thus \(Q_s\) converges. The sharp height gives \(j_s(y)\le C(1+|y|)^3\)
on larger similarity balls, and boundedness of the cutoff pressure
gives the same bound outside the physical localization.
By Cauchy--Schwarz, \(\|j_s\|_{L^2(G_y)}^4\le Cp(s)\).
Put \(F_G(s)=\|v_s-Q_s(\cdot,-1)\|_2\).
On the modes above degree three and for lags \(h\ge1\), the
unit-time Mehler estimate is followed by the spectral decay of
\(e^{(3-\mathcal A)(h-1)}\). The same unit-time estimate bounds
each forcing coefficient of degree below three, where boundedness
determines the modes by integration from infinity. Variation of
constants then yields, for any fixed large \(s_0\),
\begin{equation}\label{eq:cubic-duhamel}
 \begin{aligned}
 F_G(s)&\le Ce^{-(s-s_0)}+
 C\int_{s_0}^\infty K(s-\sigma)
      (e^{-\sigma}+ \|j_\sigma\|_{L^2(G_y)})\,d\sigma,\\
 K(v)&=e^{-|v|}\big(1+\1_{\{v>0\}}v^{-3/4}\big).
 \end{aligned}
\end{equation}
The forcing bound \(e^{-s}+\|j_s\|_{L^2(G_y)}\) is bounded and in
\(L^4(ds)\). The convolution tends to zero by H\"older's inequality
away from the kernel singularity and the small \(L^1\) mass of the
kernel near zero. Also \(e^{|v|/2}K(v)\) is integrable, as needed in
Lemma~\ref{lem:rf-cubic}. Thus \(v_s\) converges to the limit of \(Q_s\).
Rescaling gives the limit on each negative similarity slice;
the sharp gradient and temperature bounds give local uniform
convergence up to \(T=0\).
The limit is caloric off the plane, and \(Hq\ge0\) in distributions
by the sign of the contact source and the vanishing remainder.
The normal jump encodes precisely the density
\(-2(\beta T-y^{\mathsf T}By)\), so letting \(T\uparrow0\)
gives \(B\succeq0\). The relation for the normal cubic coefficient
is the ordinary heat equation on each side. Finally, integrating
the rank-one lower bound \(\theta\ge cr\) on either side between
two fixed negative similarity times and passing to the limit gives
\(\beta+\ell>0\) and \(\beta-\ell>0\).
\end{proof}
\subsection{Cubic convergence and contact separation}

At a rank-one singular point in dimension \(n\ge2\), use the coordinates and
polynomials \(p_2=p,P,q\) of Section~\ref{sec:cubic}.
Write \(Q^-_r=B_r\times[-r^2,0]\).

\begin{lemma}\label{lem:rf-cubic}
The limiting cubic \(q\) of Theorem~\ref{thm:cubic-limit} satisfies
\begin{equation}\label{eq:rf-cubic}
 \|u-P-q\|_{L^\infty(Q^-_r)}\le Cr^4\log(e/r),\qquad
 q_t=\lambda z+\beta|z|,\quad \beta-|\lambda|\ge c.
\end{equation}
There is a separating contact graph over a fixed smaller horizontal
ball at scale \(R\) for ages in \([CR^3\log(e/R),cR^2]\). Its height
and spatial slope are \(O(R^2)\) and \(O(R)\), respectively.
\end{lemma}

\begin{proof}
To construct a contact separator, let \(Q\) have caloric polynomial branches, with the same form as \(q\),
bounded coefficients, \(B_Q\succeq0\) and \(\beta_Q\ge c_0>0\). Write
\[
 Q=z(J_Q+d_Qz^2)+|z|(K_Q+c_Qz^2),\qquad
 K_Q=\beta_Q T-y^{\mathsf T}B_Qy,\quad
 c_Q=(\beta_Q+2\tr B_Q)/6,
\]
where \(J_Q(y,T)\) has parabolic degree two. Write
\(A_0(X)=(P-p_2)(X)/z^2\), which extends as a linear polynomial.
In similarity coordinates \(X=(y,z)\), set
\[
 a_\pm=\frac{f_0}{2r}+A_0(X)+(d_Q\pm c_Q)z,\qquad
 l_\pm=z+\frac r{f_0}(J_Q\pm K_Q),\qquad
 M_{r,Q}=\sum_\pm a_\pm(l_\pm)_\pm^2.
\]
Since \(K_Q\le0\) for \(T\le0\), the active branches are
disjoint. Expanding their squares gives
\[
 a_\pm l_\pm^2=r^{-3}P(rX)+z(J_Q\pm K_Q)+(d_Q\pm c_Q)z^3+O(r)
\]
on fixed boxes, also with \(O(r)\) heat residual after the displayed
terms. The cubic branch is caloric. Where its side differs from
the sign of \(z\), one has \(|z|\le Cr\) and both the model and
expansion are \(O(r)\). The zero first jets of the squares and
\(\Delta P=f(0,0)+D_xf(0,0)\cdot x\) give
\begin{gather*}
 \|M_{r,Q}-r^{-3}P(r\cdot)-Q\|_\infty\le Cr,\qquad
 H M_{r,Q}=-r^{-1}f(rX,r^2T)\1_{\{M_{r,Q}>0\}}+O(r).
\end{gather*}
By homogeneity, \(M_Q(x,t)=r^3M_{r,Q}(x/r,t/r^2)\)
is independent of \(r\) and nonnegative on a fixed small backward box.
At the radius \(|x|+\sqrt{|t|}\) these bounds give its error from
\(P+Q\) of order four and its residual in the heat obstacle equation
of order two.

Suppose \(e=\|r^{-3}(u-P)(r\cdot,r^2\cdot)-Q\|_{L^\infty(Q^-_1)}\).
Fix \(|y_0|\le1/2\), \(T_0=-\mu\), \(0<\mu\le1/2\).
In the backward box
\[
 |y-y_0|<b,\quad |z|<a,\quad T_0-b^2<T\le T_0
\]
choose \(b>0\) small fixed and \(a\ll b\), with the box contained
in \(Q^-_1\). Replace \(K_Q\) in \(l_\pm\) by
\(K_Q+\beta_Q\mu/4\), which is at most \(-3\beta_Q\mu/4\) in
the box. Denote the resulting model by \(\widehat M\) and the sum
of its two unweighted squares by \(S\). The extra linear term in
the branch expansion is caloric, so the \(O(r)\) source residual
persists. Moreover \(\widehat M\ge M_{r,Q}\) since the two active
squares increase. For a fixed \(D>n+1\), define
\[
 \mathcal B=\widehat M+\eta
    (|y-y_0|^2+T_0-T-D S),\qquad \eta=\kappa\mu.
\]
This is nonnegative since \(a_\pm-\eta D>0\).
On an active branch, \(HS=-2+O(r)\), so \(D>n+1\)
provides a barrier margin of order \(\eta\). For \(\mu\ge Cr\)
it absorbs the \(O(r)\) residuals and yields
\[
 H\mathcal B\ge -r^{-1}f(rX,r^2T)+r^{-1}|\mathcal R(rX,r^2T)|.
\]
The inequality also holds in the gap, where
\(H\mathcal B=-(2n-1)\eta\) and \(f\ge c>0\).
The matching first jets produce no interface terms.

On the tangential and bottom faces, \(DS\le b^2/2\) yields
a barrier margin of \(\eta b^2/2\). On \(z=\pm a\) the signed
shift of order \(r\mu\) and amplitude of order \(r^{-1}\) give
a strict excess of order \(a\mu\) for the shifted square. For
small fixed \(\kappa\), it dominates the term of order
\(\kappa a^2\mu\).
Consequently \(\mathcal B\ge r^{-3}u(rX,r^2T)\) on the parabolic
boundary when \(\mu\ge C(e+r)\). On the set where the pressure
exceeds \(\mathcal B\) it is positive and its heat source is
dominated by \(H\mathcal B\). Comparison yields contact on the
shifted gap at \((y_0,T_0)\). The midpoint
\(-rJ_Q(y_0,T_0)/f_0\) is at physical distance \(O(r^2)\) from
\(z=0\), so spatial \(C^{1,1}\) and nonnegativity give
\begin{equation}\label{eq:rf-plane-value}
 u(ry_0,0,-r^2\mu)\le Cr^4,\qquad
 |y_0|\le\tfrac12,\quad C(e+r)\le\mu\le\tfrac12 .
\end{equation}

We next estimate the error by comparison from an earlier slice.
We keep \(Q_s,F_G,p,j_s\) and \eqref{eq:cubic-duhamel} from
Theorem~\ref{thm:cubic-limit}, and put
\(m_s=\int_s^\infty\int j_\sigma(y)G_1(y,0)\,\dd y\,\dd\sigma\).
For a unit tangential vector \(\xi\), the folded equation paired
with \(z((y\cdot\xi)^2-2)\) reads
\[
 -16\,\partial_s(\xi^{\mathsf T}B_s\xi)
 =4\int j_s(y)((y\cdot\xi)^2-2)G_1(y,0)\,dy+O(r).
\]
Here the moments are two in the normal variable and eight for the
tangential quadratic covariance. Integrate using \(j_s\ge0\) and
\(B_s\to B\succeq0\) to get \(B_s\succeq-C(m_s+r)I\).
Add \(C(m_s+r)I\) to \(B_s\) and adjust its associated \(z^3\)
coefficient to get \(Q_s^\sharp\). Since \(\beta_s\to\beta>0\),
these cubics are admissible in the separator for large \(s\).

Define
\[
 F(s)=\|r^{-3}(u-P)(r\cdot,r^2\cdot)-Q_s\|_{L^\infty(Q^-_1)} .
\]
By \eqref{eq:pressure-kato} with common sink \(f\),
\(H|u-M_{Q_s^\sharp}|\le C(|x|^2+|t|)\).
Apply \eqref{eq:heat-old-slice} from age \(4r^2\), using the
Gaussian remainder, model error \(O(r)\), coefficient correction
and \(\|\partial_sQ_s\|_{\rm coeff}\lesssim p(s)+r\) to get
\begin{equation}\label{eq:rf-compact-old}
 F(s)\le C\left(F_G(s-\log 2)+m_s+r+
                      \int_{s-\log 2}^s p(v)\,dv\right).
\end{equation}

To close the trace estimate, define
\(\mathcal Ea(s)=\sup_{v\ge s_0}e^{-|s-v|/2}a(v)\).
This envelope is idempotent and the kernels in
\eqref{eq:cubic-duhamel} have a finite exponential moment at \(1/2\).
Bounded initial intervals contribute \(O(\sqrt r)\). On any fixed tangential disk,
\eqref{eq:rf-plane-value} at a fixed larger scale, with \(Q=q\),
gives \(j_s\le C_Rr\) for large \(s\). Off that disk, writing
\(L=2(1+|y|)\), evaluate the discrepancy at scale \(Lr\). The zero
plane traces of \(P,Q_{s-\log L}\) give
\(j_s(y)\le L^{7/2}\mathcal E F(s)\) if \(Lr\le e^{-s_0}\);
the polynomial trace bound beyond that range contributes \(O(r^N)\)
in Gaussian norms for any \(N\). Thus
\(\|j_s\|_2+p(s)\le C_Rr+\delta_R\mathcal EF(s)\) with
\(\delta_R\to0\). Apply the envelope to
\eqref{eq:cubic-duhamel} and \eqref{eq:rf-compact-old}; absorb
\(C\delta_R\mathcal EF\) for a fixed large \(R\). This gives
\begin{equation}\label{eq:rf-envelope}
 \mathcal EF(s)\lesssim A_s,\qquad A_s=\mathcal E m(s)+\sqrt r .
\end{equation}

At \(v=s-\log(4L)\), the separator with \(Q_v^\sharp\) applies
at normalized age \((4L)^{-2}\) if \(L^2 A_v\le c\), and then
\(j_s(y)\lesssim rL^4\). The envelope shift allows
\(L\le c A_s^{-2/5}\), and the Gaussian tail with the polynomial
trace bound gives \(p(s)\lesssim r+A_s^2\).

Choose a maximizing \(v\le s\) for \(\mathcal E m(s)\),
which exists by continuity and monotonicity. Then
\(\mathcal E m(t)=e^{-(t-v)/2}m_v\) on \([v,s]\), by the shift
inequality and the candidate \(v\). Integrate \(-m'\le p\)
to get \(m_v-m_s\lesssim e^{-v}+m_v^2\). Absorb the quadratic term at
large \(v\), with bounded \(v\) contributing \(O(\sqrt r)\) after the
envelope weight. Thus \(A_s\lesssim m_s+\sqrt r\) and
\(-m'(s)\lesssim r+m_s^2\).

To enlarge the disk put \(\mu=m_s+r^{2/5}\) and \(L_*=a\mu^{-1/2}\)
for fixed small \(a>0\). On \([s-\log(4L_*),s]\) one has
\(m_v\le2\mu\), since the backward integral of the differential
bound while \(m_v\le2\mu\) is
\(O(rL_*+\mu^2\log(4L_*))=o(\mu)\).
For \(L\le L_*\), \(v=s-\log(4L)\), this gives
\(L^2A_v\lesssim L^2\mu+\sqrt r\,L^{5/2}\lesssim a^2+a^{5/2}\).
Consequently \(j_s\lesssim rL^4\) on the larger disk.
Outside, use the Gaussian tail if \(m_s\le r^{2/5}\), and the
weight in \(p(s)\) if \(m_s>r^{2/5}\), where \(L_*^{-2}\lesssim m_s\).
The resulting bound is
\[
 -m'(s)\le Cr+C m_s p(s).
\]
Integrate to infinity and absorb \(C m_s\int_s^\infty p\) to get
\(m_s\lesssim r\). Now \(L_*\gtrsim r^{-1/5}\), and the trace and
Gaussian tail give \(p(s)+\|j_s\|_2\lesssim r\).
Equation~\eqref{eq:cubic-duhamel} gives \(F_G(s)=O(r(1+s))\), and
integration of the coefficient derivative gives \(Q_s-q=O(r)\).
Equation~\eqref{eq:rf-compact-old} yields \eqref{eq:rf-cubic}.
Finally the separator with \(Q=q\) at scale \(R\) has midpoint
\(-J_q(y,t)/f_0\) in physical coordinates, on the stated age range.
Its quadratic height and linear slope give the contact graph.
\end{proof}
\subsection{The rank-one profile after the singular time}\label{sec:rank-one-forward}

In the frozen coordinates and pressure normalization of
Theorem~\ref{thm:cubic-limit}, let \(B_{\mathrm{cub}}\) be the
tangential matrix of the even cubic. For \(X=(Y,Z)\) write
\[
 v_r(X,T)=r^{-3}\big(u(rX,r^2T)-P(rX)\big),\qquad
 g(Y,T)=\beta T-Y^{\mathsf T}B_{\mathrm{cub}}Y .
\]
Extending the two polynomial branches of \(q\) to \(T>0\) gives a
continuous function \(q_{\rm ext}\) with zero thin trace and
\(Hq_{\rm ext}=-2g\,\delta_{\{Z=0\}}\), by the jump of its normal
derivative. On \(B_{\delta/r}\times[0,T_*]\) with fixed small \(\delta>0\),
\eqref{eq:anchor-inputs} and the definition of \(P\) give
\begin{equation}\label{eq:rank-one-forward-sink}
 H v_r=r^{-1}f(rX,r^2T)\1_{\{u(rX,r^2T)=0\}}
            +O\big(r(|X|^2+T)\big),\qquad v_r(Y,0,T)\ge0 .
\end{equation}

For a boundary datum \(h\) extended by zero for \(T\le0\), let \(W\)
be its zero-initial-data heat extension to \(Z>0\). We use data
with bounded time Lipschitz and spatial \(C^{1,1/2}\) norms on bounded
time strips, including a bound on \(h\) itself. The
Dirichlet-to-Neumann formula for the square root of the heat
operator \cite{NS16,ST17} reads
\begin{equation}\label{eq:rank-one-half-flux}
 -\partial_Z W(Y,0+,T)=\mathcal D h(Y,T)
  :=\frac{1}{2\sqrt{\pi}}\int_0^\infty
     \frac{h(Y,T)-e^{q\Delta_Y}h(Y,T-q)}{q^{3/2}}\,\dd q .
\end{equation}
The extension kernel is \(Ze^{-Z^2/(4q)}e^{q\Delta_Y}/(2\sqrt{\pi}\,q^{3/2})\).
Its scalar part integrates to one in \(q\). After subtracting
\(h(Y,T)\) inside the integral and dividing by \(Z\), the numerator
is \(O(q+q^{3/4})\) near zero by the zero first moment of the spatial
heat kernel. Dominated convergence yields the flux identity, and
the same estimate bounds \(|W(Y,Z,T)-h(Y,T)|\) by \(C_* Z\) on
bounded time strips.
Even reflection gives \(H W^{\rm even}=2\mathcal D h\,\delta_{\{Z=0\}}\).

\begin{lemma}\label{lem:rank_one_parabolic_clearing}
Let \(n\ge2\) and let \(u\) be the continuous nonnegative pressure
in the frozen coordinates of a rank-one singular point. Assume that its
positive sets are nested forward in time, that the fixed heat
equation in \eqref{eq:anchor-inputs} holds with positive \(f\) and
\(|\mathcal R|\le C(|x|^2+|t|)\), and that the sharp cubic height
bound of Proposition~\ref{prop:sharp-rank-one} and the backward
cubic limit of Theorem~\ref{thm:cubic-limit}, with \(\beta>0\),
hold. Then quadratic forward clearing holds at the singular point in the sense
of Theorem~\ref{thm:flat-all}.
\end{lemma}

\begin{proof}
For the comparison we take \(D=T-b|Y|^2\) with
\(b>\|B_{\mathrm{cub}}\|/\beta\), and set \(h(Y,T)=A D_+^{3/2}\)
for \(A>0\). For \(q>0\), Jensen's inequality for the spatial
Gaussian kernel yields
\[
 e^{q\Delta_Y}h(Y,T-q)\ge
 A\big(D-[1+2b(n-1)]q\big)_+^{3/2}.
\]
For \(D>0\) we use this bound in \eqref{eq:rank-one-half-flux}.
Scaling the integration variable by \(D/[1+2b(n-1)]\) and
integrating by parts then yields
\[
 \mathcal D h\le A\Gamma(5/2)\sqrt{1+2b(n-1)}\,D\le\beta D\le g
\]
when \(A\) is sufficiently small.

Set \(Q_-=q_{\rm ext}+W^{\rm even}\). Its thin source is
\(2(\mathcal D h-g)\delta_{\{Z=0\}}\), nonpositive where its trace
\(h\) is positive. On \(\{Z=0,\ Q_->v_r\}\) one has \(h>0\).
Thus \eqref{eq:rank-one-forward-sink} and the positive-part Kato
inequality give
\[
 H(Q_--v_r)_+\le C_{T_*}r(1+|X|^2).
\]
For the measure pairing, first mollify \(Q_--v_r\) on interior
positive-time cylinders and apply smooth convex approximations to the
positive part with derivative zero on \((-\infty,0]\). For each fixed
approximation, the mollified difference and the derivative of the
approximation converge locally uniformly, and the mollified source
measures converge weakly with bounded local total variation. The
thin source selected in the limit is nonpositive and the actual
contact source enters with a minus sign. Taking the positive-part
limit proves the asserted distributional inequality.

At \(T=0\) the positive part tends to zero locally uniformly by
Theorem~\ref{thm:cubic-limit}, and it is bounded by
\(C(1+|X|^3)\) on \(B_{\delta/r}\) by
Proposition~\ref{prop:sharp-rank-one} applied at radius comparable to
\(r(1+|X|)\). The lateral value on that ball is \(O(r^{-3})\) by
the local pressure bound and the polynomial growth of \(Q_-\).
Heat comparison gives \(v_r\ge Q_--o(1)\) on fixed bounded sets
in \(0\le T\le T_*\). Indeed, extend the nonnegative initial data
by zero and take their heat average. It tends uniformly to zero
on compact sets by Gaussian tail bounds for polynomial data.
The heat average of the forcing integrates to \(O(r)\) there,
and the lateral exit weight is \(O(e^{-c/r^2})\) by
\eqref{eq:side-buffer}. For the distributional comparison begin
at a positive time, mollify inside the forward strip as in the
proof of \eqref{eq:heat-old-slice}, and then send the starting
time to zero at fixed \(r\) using the continuous initial trace.

Take \(T_*=K>b+1\). At time \(K\) the trace of \(Q_-\) is bounded
below on \(|Y|\le1/2\), hence \(Q_-\) is positive with a uniform lower
bound in a fixed strip about that disk. Since \(P\ge0\), this gives
\(u(rX,Kr^2)>0\) in the strip. On the remainder of \(B_{1/2}\),
\(P(rX)\gtrsim r^2\) dominates the \(O(r^3)\) lower error from
\(v_r\ge Q_--o(1)\). Forward nesting gives positivity at later times
in the working neighborhood. The positive pressure multipliers
preserve the positive sets. The time-independent spatial chart is
locally bi-Lipschitz, so a fixed enlargement of the spatial scale
transfers the clearing bound to the physical ball, changing only
the quadratic time constant.
\end{proof}

In the proof of Theorem~\ref{thm:flat-all}, the pressure change from
Lemma~\ref{lem:tensor-thermal-gauge} preserves the nesting and gives
the temperature and source hypotheses of Lemma~\ref{lem:mother-anchor}.
The latter supplies the two backward estimates in the frozen
coordinates, and Lemma~\ref{lem:stationary-freeze} gives the
fixed heat equation there.

For \(\xi\sim N(0,I_{n-1})\) and a symmetric matrix \(C\succeq0\), put
\[
 a=1+2\xi^{\mathsf T}C\xi,\qquad
 M(C)=\mathbb E\sqrt a,\qquad
 N(C)=\mathbb E\frac{\xi\xi^{\mathsf T}}{\sqrt a}.
\]

\begin{proposition}\label{prop:rank-one-forward-cubic}
Let \(n\ge2\) and let the origin be a rank-one singular point. Then
\[
 v_r(X,T):=r^{-3}\big(u(rX,r^2T)-P(rX)\big)\longrightarrow Q(X,T)
 \quad\text{locally uniformly for }T\ge0.
\]
The limit is the unique continuous solution of polynomial spatial
growth on bounded time strips with initial value \(q(X,0)\) and
\[
 HQ=\lambda(Y,T)\delta_{\{Z=0\}},\quad
 Q(Y,0,T)\ge0,\quad \lambda\ge0,\quad \lambda Q(Y,0,T)=0,
 \qquad X=(Y,Z),
\]
where \(\lambda\) is locally bounded. Let \(C\succeq0\) be the unique
solution of
\begin{equation}\label{eq:rank-one-forward-matrix}
 \frac{B_{\mathrm{cub}}}{\beta}=C+\frac{2CN(C)C}{M(C)} .
\end{equation}
Then \(Q\) is parabolically homogeneous of degree three and
\begin{equation}\label{eq:rank-one-forward-trace}
 Q(Y,0,T)=a_+(T-Y^{\mathsf T}CY)_+^{3/2},
 \qquad a_+=\frac{4\beta}{3\sqrt{\pi}\,M(C)} .
\end{equation}
In particular, as \(\tau\downarrow0\),
\[
 u(0,\tau)=a_+\tau^{3/2}+o(\tau^{3/2}),\qquad
 u_t(0,\tau)=\tfrac32 a_+\sqrt{\tau}+o(\sqrt{\tau}).
\]
If \(B_{\mathrm{cub}}=0\), then \(C=0\), \(\lambda=0\) and
\(a_+=4\beta/(3\sqrt{\pi})\).
\end{proposition}

\begin{proof}
At order \(s=1/2\), Theorem~\ref{thm:causal-ellipsoid} determines
the matrix \(C\), its bounds
\(B_{\mathrm{cub}}/(2\beta)\preceq C\preceq B_{\mathrm{cub}}/\beta\),
and the trace in \eqref{eq:rank-one-forward-trace}.

Let \(h(Y,T)\) be the right-hand side of \eqref{eq:rank-one-forward-trace},
extended by zero for \(T\le0\), and let \(W\) be its heat extension
from \eqref{eq:rank-one-half-flux}.

Write \(D=T-Y^{\mathsf T}CY\), \(b=2\sqrt{2}\,Y^{\mathsf T}C\xi\)
and \(d_\xi=b^2/(4a)\).
By Theorem~\ref{thm:causal-ellipsoid}, \(\mathcal D h\ge g\)
with equality for \(D\ge0\). To quantify the reaction outside the
thin the positive phase set, use the change \(q=w^2\) in that proof and
the half-Laplacian formula
\[
 (-\partial_x^2)^{1/2}(1-x^2)_+^{3/2}
   =\tfrac32\big(1-2x^2+2|x|\sqrt{(x^2-1)_+}\big).
\]
The exterior part follows from the Hilbert transform of
\(-3x\sqrt{(1-x^2)_+}\).
For \(D=-d<0\), the excess \(\mathcal D h-g\) is
\(\tfrac{3\sqrt{\pi}}4a_+\) times the expectation of
\(\sqrt a\,[2\sqrt{d d_\xi}+(\sqrt d-\sqrt{d_\xi})_+^2]\).
This follows from the exterior term in the half-Laplacian formula
when \(d_\xi>d\). When \(d_\xi\le d\) the interval profile vanishes.
Consequently \(Q=q_{\rm ext}+W^{\rm even}\) satisfies the stated
thin problem, with \(\lambda=2(\mathcal D h-g)\) and
\begin{equation}\label{eq:rank-one-forward-reaction-bound}
 \max\{2\beta d,6a_+|CY|\sqrt d\}\le\lambda(Y,T)
 \le6a_+|CY|\sqrt d+2\beta d
 \qquad(d=Y^{\mathsf T}CY-T>0).
\end{equation}
The square-root term in the expectation gives \(6a_+|CY|\sqrt d\);
the remaining term is bounded above by \(2\beta d\).
The whole bracket equals \(d+d_\xi\) for \(d_\xi\le d\) and
is at least \(2d\) for \(d_\xi>d\). Thus its expectation against
\(\sqrt a\) is at least \(dM(C)\), giving the other lower bound.
The extension and \(q_{\rm ext}\) have the required growth and are
parabolically homogeneous of degree three.

To prove uniqueness, consider the positive part
\((Q_1-Q_2)_+\) of the difference of two solutions. Wherever its
thin trace is positive, \(Q_1>0\) and the first thin measure
vanishes. Kato's inequality for measure sources then makes
\((Q_1-Q_2)_+\) a heat subsolution with zero initial data. To
justify the inequality, we mollify the difference on interior time
strips and use smooth convex approximations of the positive part
whose derivatives vanish on \((-\infty,0]\). Local uniform convergence
permits passing through the pairing with the finite measures before
taking the positive-part limit. Expanding-ball comparison gives zero
by the polynomial growth bound. Interchanging the solutions gives
uniqueness.

We next compare \(Q\) with the rescaled pressure on the same
expanding balls using \eqref{eq:rank-one-forward-sink}.
The contact slab at \(t=0\) from Proposition~\ref{prop:sharp-rank-one},
applied at radius comparable to \(r(1+|X|)\), and nesting give
\(|Z|\lesssim r(1+|X|^2)\) on the contact set. On the rescaled contact set \(v_r=-r^{-3}P(rX)\le0\), whereas
\(v_r\ge0\) on the thin plane. The normal estimate for \(W-h\)
and the cubic formula give
\(v_r-Q\le\eta_r:=Cr(1+|X|^2)^2\) on the contact set. Applying
Kato's inequality to each difference yields
\begin{equation}\label{eq:rank-one-forward-kato}
 H(v_r-Q-\eta_r)_+\le C_*r(1+|X|^2),\qquad
 H(Q-v_r)_+\le C_*r(1+|X|^2).
\end{equation}
The first inequality uses the barrier on actual contact and the
nonpositive sign of \(-\lambda\,\delta_{\{Z=0\}}\), with
\[
 H\eta_r=-Cr\big(4n+4(n+2)|X|^2\big).
\]
The second uses \(Q=0\le v_r\) on the support of the thin measure.
The initial data converge locally by Theorem~\ref{thm:cubic-limit}
and have uniform cubic growth by the sharp backward height estimate.
The heat comparison on \(B_{\delta/r}\) makes the initial contribution
tend to zero by Gaussian domination. Polynomial lateral data have
exponentially small weight. This proves \(v_r\to Q\).

Since \(a_+>0\), the original pressure is positive near \((0,1)\)
in similarity coordinates. There the actual divided equation for
\(v_r\) has forcing
\(r^{-1}(L_{\mathrm{eff}}P-F_{\mathrm{eff}})(rX,r^2T)\).
The choices of the quadratic and cubic terms of \(P\) cancel the
constant and linear spatial source. The bounds of
\eqref{eq:anchor-inputs} and the interior estimates for
\(r^{-2}u(rX,r^2T)\) bound the forcing by \(O(r)\) in fixed scaled
interior H\"older norms. Parabolic interior estimates give time
derivative convergence at \((0,1)\). Differentiating
\(Q(0,T)=a_+T^{3/2}\) gives the center asymptotics.
\end{proof}

\begin{remark}
In dimension one, add one dummy coordinate with diffusion coefficient
\(B(x,t,0)\) and zero drift. The lifted pressure is independent of that
coordinate and the thermal source is preserved. The cubic has
\(B_{\mathrm{cub}}=0\), so the center asymptotics follow with
\(a_+=4\beta/(3\sqrt{\pi})\).
\end{remark}

\section{Rank-one and full-rank conclusions}
\begin{lemma}\label{lem:compact-graph}
Let a bounded spacetime set satisfy \eqref{eq:main-modulus} with
\(P>2\). Suppose its spatial image is a restriction of a local
\(C^{1,\alpha}\) graph over a \(d\)-plane, or that it has assigned
\(d\)-planes \(Q_x\) satisfying
\begin{equation}\label{eq:graph-jets}
 |P_{Q_x^\perp}(y-x)|\le C|y-x|^{1+\alpha},
 \qquad
 \|P_{Q_y}-P_{Q_x}\|\le C|y-x|^\alpha .
\end{equation}
Then the set has a countable refinement with the graph and completion
properties of Theorem~\ref{thm:flat-all}. The spatial graph can retain
any given local smooth extension, and in the secant case its
tangent equals \(Q_x\).
\end{lemma}

\begin{proof}
By the time modulus the spatial projection is injective. In the
secant case localize to planes close to a fixed \(d\)-plane \(V\)
and to pairs with \(C|y-x|^\alpha\le1/4\). Then
\(\|P_{Q_x}-P_V\|\le1/4\) and \eqref{eq:graph-jets} give
\(|P_{V^\perp}(y-x)|\le|y-x|/2\), so \(q=P_Vx\) is bi-Lipschitz.
Write \(x=q+g_0(q)\) and let \(A_x\) be the slope of \(Q_x\) over
\(V\). On this plane patch the map from projection to slope is
Lipschitz, and \(P_{V^\perp}-A_xP_V\) annihilates \(Q_x\).
Thus \(\|A_y-A_x\|\lesssim |q'-q|^\alpha\) and
\[
 |g_0(q')-g_0(q)-A_x(q'-q)|\lesssim |q'-q|^{1+\alpha}.
\]
These estimates extend to the parameter closure and give the
Whitney graph \cite[Chapter~VI, Theorem~4]{Stein}. When \(d=0\) the patch is a
singleton. When a containing graph is already given, we restrict to convex
compact subsets of its open chart domain. The graph parametrization
is Lipschitz on each such subset.
In both cases refine the spatial diameter so that
\(C|x-y|^{P-2}\le1\) in the time estimate. The time function
on the spatial image extends uniquely to its Euclidean closure by
\eqref{eq:main-modulus}. This extended graph is exactly the ambient
closure of the refined piece. On it \(|t-t'|^{1/2}\le|x-y|\), so
the spatial projection is an isometry for the indicated metric.
\end{proof}
\subsection{Quadratic clearing and the initial covering}\label{sec:geometry}

\begin{proposition}\label{prop:geometry}
Suppose each \(a\in S\subset\Sigma_k\) has quadratic forward clearing,
meaning \(B_{r/2}(x_a)\times[t_a+C_a r^2,t_a+\tau_a]\subset\{u>0\}\)
for \(C_a,\tau_a>0\) and all sufficiently small \(r>0\). Then \(S\) is covered by
countably many pieces with spatial images restricted to Lipschitz
graphs of dimension \(n-k\) and time modulus \(C|x-x'|^2\). In
particular,
\[
 \dim_{\rm par,H}S,\ \dim_{\rm par,P}S\le n-k,
 \qquad \hdim\pi_t S,\ \pdim\pi_t S\le(n-k)/2 .
\]
\end{proposition}

\begin{proof}
Localize \(C_a\le C_0\), the admissible radii \(0<r<r_0\) and
the clearing time horizon \(\tau_a\ge\tau_0>0\). Use product patches
of spatial diameter less than \(r_0/4\) and temporal diameter
less than \(\tau_0\). For ordered anchors \(t_a\le t_b\) at
distinct spatial points, clearing with \(r=4|x_a-x_b|\) implies
\(t_b-t_a<16C_0|x_a-x_b|^2\). At a common spatial point,
clearing at arbitrarily small radii implies equality of the times.
Nesting gives \(u(x_b,t_a)=0\). After localizing the positive
eigenvalues of \(D^2p_a\) away from zero, uniform first-quadratic
approximation at \(t_a\) gives
\[
 |P_{(\ker D^2p_a)^\perp}(x_b-x_a)|
 \le C\sqrt\delta\,|x_b-x_a|
\]
on pieces with quadratic error at most \(\delta|x_b-x_a|^2\).
Take \(\delta\) small and localize the kernels to a small patch
about a fixed \((n-k)\)-plane. Projection onto this plane gives a
Lipschitz graph, and the time estimate makes the parameter map
bi-Lipschitz in the parabolic metric. The box estimate
\eqref{eq:time-cover-dimension} and countable stability give the bounds.
\end{proof}

\begin{lemma}\label{lem:null-slice-smoothing}
Assume the pressure equation in \eqref{eq:mother-model} with the
local pressure and coefficient bounds, \(u\ge0\), and \(u_t\ge0\). If the
contact slice at \(t_0\) has zero measure in the spatial section
of an interior product patch, the pressure is smooth at later
interior times in the patch and satisfies \(Bu_t-L_tu=-G\) there.
\end{lemma}

\begin{proof}
Nesting confines each later contact slice in the same spatial section
to the original null set. By Fubini the spacetime contact set at later
times has zero measure there, so the equation holds almost everywhere
with the full sink.
After division by \(B\), the composed coefficients are initially
H\"older by the pressure bounds. Interior Schauder estimates and
bootstrap give smoothness and the pointwise equation.
\end{proof}

\begin{lemma}\label{lem:null-contact-slice}
Suppose \(u\) solves \eqref{eq:mother-model} in an interior product
patch \(\Omega\times I\) under the pressure and temperature assumptions
and \eqref{eq:tensor-osgood} near contact.
If \(\{u(\cdot,t_0)=0\}\cap\Omega\) has
measure zero for some \(t_0\in I\), then \(u\) is positive throughout
\(\Omega\) at every later time in \(I\).
\end{lemma}

\begin{proof}
Lemma~\ref{lem:null-slice-smoothing} gives the smooth equation
on the later patch. Any later zero \(a\) is a free boundary
point because the positive phase is dense. Apply Lemma~\ref{lem:tensor-thermal-gauge}
at \(a\) on a neighborhood contained in the later-time smooth patch
to obtain a smooth gauged pressure \(v\) with nonnegative
temperature and strictly positive total thermal source on
positivity. The differentiated equation and the strict lower bound
for \(\mathcal J_v\) therefore hold at \(a\) by continuity.
Here \(v_t=0\) is an interior minimum of this nonnegative temperature,
so its time and spatial first derivatives vanish and its spatial
Hessian is nonnegative. The left side of
\eqref{eq:mother-temperature} is nonpositive there, a contradiction.
\end{proof}

\begin{corollary}\label{cor:mother-null-slice}
The singular times arising from contact points whose contact
slice has locally zero spatial measure form a countable set.
On an interior product patch with a convex spatial section and
convex contact slices, there is at most one singular time.
\end{corollary}

\begin{proof}
Choose a rational product patch within each local neighborhood
of zero contact measure. In each patch Lemma~\ref{lem:null-contact-slice}
allows at most one time of this type. For the convex case,
at any singular time the contact slice has empty interior:
segments from a singular point to an interior contact ball
would imply that its nonzero quadratic vanishes on an open cone.
A convex slice with empty interior has measure zero, so the
same lemma excludes another singular time.
\end{proof}

\begin{proposition}\label{prop:full-rank}
Under the assumptions of Lemma~\ref{lem:null-contact-slice},
the full-rank stratum is countable.
Every full-rank anchor immediately clears a fixed spatial
neighborhood. In dimension one a sufficiently small interior
product cylinder about a singular point contains no second singular
point.
\end{proposition}

\begin{proof}
A positive definite first quadratic isolates the singular point in its
contact slice. Lemma~\ref{lem:null-contact-slice} gives the asserted
clearing on a small ball. Localize the balls' radii from below and
use countably many interior product patches of smaller spatial
diameter. Two full-rank anchors in one refined piece at different
times contradict clearing from the earlier one and forward nesting
on the common patch. Two at equal times contradict isolatedness.

In one dimension, shrink a fixed cylinder about the given anchor
so \(|bu_x|\le\inf G/2\), using continuity and the vanishing first
spatial jet. The equation yields
\(Au_{xx}=Bu_t+G-bu_x\ge0\) in the positive phase. The weak Hessian
vanishes almost everywhere on the contact set. Thus every spatial slice
is convex, by continuity from almost every slice. A singular point
is isolated in its slice by the first quadratic. Convexity implies that it is the only zero in the interval, so Lemma~\ref{lem:null-contact-slice}
excludes every later zero there. Applying this to the earlier of
any two candidate singular slices excludes different-time pairs.
At a common time the convex slice itself has at most one zero.
\end{proof}

\begin{corollary}\label{cor:low-dimension}
In dimension one the singular set is locally discrete in spacetime.
In dimension two its time image is the union of the rank-one time
image and a countable full-rank time image.
\end{corollary}

\begin{proof}
Apply Proposition~\ref{prop:full-rank} and the classification of
Lemma~\ref{prop:stationary-first}.
\end{proof}
\subsection{Continuation of the rank-one faces}\label{sec:mother-rank-one}

\begin{lemma}\label{lem:mother-auxiliary}
In a spatial ball at initial time \(t_0\), let \(w\) be Lipschitz,
\(0\le w\le M\), with constant boundary value \(M\).
Assume the smoothness and ellipticity conditions of
\eqref{eq:mother-model}, with \(0<\lambda\le B\le\Lambda\) and
\(G\ge0\) on the pressure range. Suppose \(w\) dominates a
nonnegative stationary \(C^{1,1}\) function \(\underline w\)
with side value \(M\) and
\(L_t\underline w\ge G(x,t,\underline w)\1_{\{\underline w>0\}}\)
almost everywhere in the ball at each time. There is a nonnegative
strong solution of the pressure equation (the first line of
\eqref{eq:mother-model}) taking values in \([0,M]\), with initial
data \(w\) and constant lateral value \(M\). The continuation may have
temperature of either sign. On compact interior cylinders its spatial
\(C^{1,1}\) and temporal Lipschitz bounds are uniform in the local
pressure and coefficient bounds and the interior buffers. The
dependence of these estimates on the source is through upper
bounds on its absolute value and on its derivatives.
\end{lemma}

\begin{proof}
Solve \(BU_t-L_tU=-G\beta_\eps(U)\) with side value \(M\),
where the smooth penalty satisfies \(0\le\beta_\eps(s)\le\1_{\{s>0\}}\)
and \(\beta_\eps=1\) on \([\eps,M]\). Use smooth initial approximations
in \([0,M]\) converging uniformly to \(w\), with side value \(M\).
For fixed \(\eps\) the scalar quasilinear Dirichlet construction
\cite[H\"older gradient estimates and existence theorems]{Lieberman}
gives solutions continuous on the parabolic closure and smooth in
the interior. In this case one can divide by the mass, extend the
laws smoothly with bounded coefficients and positive mass, and
freeze the state in the diffusion, drift and reaction in a linear
Dirichlet solver. The maximum principle and boundary H\"older
estimate for the linear problem bound the image in a fixed H\"older
space, since the forcing is bounded and the parabolic boundary data
are compatible in value. The compact fixed point in a smaller
H\"older exponent then solves the penalized equation. Continuity of
the solver in that exponent follows by interior linear estimates
and the common boundary modulus, which identify any subsequential
limit by linear Dirichlet uniqueness. Interior Schauder estimates
give smoothness. At a fixed point the constants
\(0,M\) are lower and upper barriers, giving \(0\le U\le M\).
Two initial barriers
\(\widetilde w\pm(2\eta+C_\eta(t-t_0))\), with
\(\|\widetilde w-w\|_\infty<\eta\) and
\(\lambda C_\eta\ge\sup_t\|L_t\widetilde w\|_\infty+\|G\|_\infty\),
give the initial trace in the limit.
The stationary subsolution is a lower barrier for the penalized
equation since \(G(x,t,s)\beta_\eps(s)\le G(x,t,s)\1_{\{s>0\}}\).
With initial approximation error \(\eta\), use
\(\underline w-\eta e^{C_\eps(t-t_0)}\), taking
\(\lambda C_\eps\ge \|\partial_s(G\beta_\eps)\|_\infty\)
on the pressure range. Letting \(\eta\downarrow0\) at fixed \(\eps\) gives
\(\underline w\le U\le M\), hence the lateral trace uniformly
in \(\eps\). Only barrier values in \([0,M]\) matter in these
comparisons.

After mass division the bounded forcing gives uniform interior
H\"older bounds and then \(W^{2,1}_p\) bounds for finite \(p\) on
smaller cylinders, since the composed coefficients are uniformly H\"older.
Take a locally uniform and weak \(W^{2,1}_p\) limit, first as the
initial approximation is removed at fixed \(\eps\) and then as
\(\eps\downarrow0\). The barriers identify the initial and lateral traces
in both limits. On compact positive subsets the penalty in the second
limit is eventually one. Both first derivatives and the spatial Hessian
of the limit vanish almost everywhere on the contact set, by application of
the Sobolev level-set property to the pressure and then its spatial
gradient. Thus the limit \(u\) satisfies the strong obstacle equation.

Write \(M_j(r)=\sup_{Q_r(a_j)}u_j\) for a sequence of pressures and
contact points violating a uniform quadratic bound. The cylinders
are symmetric in time and have a fixed outer radius \(r_0\) inside
the buffer. Choose \(D_j\to\infty\) below the violating ratios and
take the largest \(r_j\le r_0\) with \(M_j(r_j)=D_jr_j^2\).
Since the pressures are uniformly bounded, \(r_j\to0\), and for
\(1\le R\le r_0/r_j\) we have \(M_j(Rr_j)\le R^2M_j(r_j)\).
The rescalings by \((r_j,r_j^2,M_j(r_j))\) have unit supremum on
\(Q_1\) and forcing bounded by \(C/D_j\). On every fixed rescaled
cylinder the unscaled heights tend uniformly to zero by the uniform
H\"older bound at contact. The evaluated mass therefore freezes along
with the spatial coefficients. Interior compactness and the divided
equation give a nonnegative entire constant-coefficient caloric limit
vanishing at the origin, with unit supremum on \(Q_1\) and quadratic
growth. Interior heat estimates on expanding cylinders make this limit
a polynomial of parabolic degree at most two. Nonnegativity for all
times removes the time term, and the harmonic minimum principle
contradicts the unit supremum.

At a positive point use a backward positive cylinder with radius a
fixed fraction of the backward parabolic distance to contact, capped
by the interior buffer. When contact determines the radius, a comparable
symmetric cylinder about a nearest past contact point controls its
height by the quadratic bound. When the buffer determines it, use the
pressure bound. In either case, after division by the radius squared,
the rescaled pressure is bounded. Interior estimates for the smooth
positive-phase law on this cylinder bound \(u_t,D_x^2u\) at its top
center. Together with the almost-everywhere contact identities these
give the stated spatial and temporal bounds.
\end{proof}

\begin{proposition}\label{prop:mother-rank-one}
For \(n\ge2\), the rank-one stratum admits a countable cover by pieces
whose spatial images lie in smooth hypersurface graphs. On each piece
and for every finite \(P>2\) one has
\[
 |t_a-t_b|\le C_P|x_a-x_b|^P,
\]
with \(C_P\) depending on the piece and on \(P\).
\end{proposition}

\begin{proof}
For the classical equation, Colombo and Figalli obtained the
two-face construction and arbitrary finite orders of flatness in
\cite[Theorem~2.9 and Proposition~2.12]{CF}. To carry out the
comparison here, we localize the estimates at the singular points
and the coefficient bounds on bounded interior pieces, with the
normals near a common \(n_0\). We fix the exponential multiplier
from Lemma~\ref{lem:tensor-thermal-gauge} on each neighborhood, so
the restricted pressures and their continuations solve a common
equation in physical coordinates.
The spatial charts centered at the singular points are used for the local
estimates, and the comparisons of different continuations are
made in the common physical coordinates.
The clearing from Lemma~\ref{lem:rank_one_parabolic_clearing} and
Proposition~\ref{prop:geometry} give the quadratic time bound and
bi-Lipschitz spatial projection onto \(n_0^\perp\).

Write \(\nu_a\) for the physical unit normal oriented toward \(n_0\),
and \(\Phi_a\) for the frozen spatial chart with \(\Phi_a(x_a)=0\).
Orient its frozen normal coordinate \(z\) so that
\[
 D(z\circ\Phi_a)(x_a)X=\lambda_a(\nu_a\cdot X),\qquad
 \lambda_a=\left(\frac{B(x_a,t_a,0)}
 {\nu_a^{\mathsf T}A(x_a,t_a)\nu_a}\right)^{1/2}.
\]
This follows from the frozen normalization
\(D\Phi_a(x_a)A(x_a,t_a)D\Phi_a(x_a)^{\mathsf T}=B(x_a,t_a,0)I\).
In these coordinates the pressure is
\(u(x,t)=m_a(\Phi_a(x))v(\Phi_a(x),t-t_a)\), with \(m_a(0)=1\)
as in Lemma~\ref{lem:stationary-freeze}.

To construct the auxiliary faces, set \(R_s=s\log(e/s)\). The separator of Lemma~\ref{lem:rf-cubic}
at scale \(R_s\) exists at ages from \(CR_s^3\log(e/R_s)=o(s^2)\)
to \(cR_s^2\). The physical image of the midpoint of the two
shifted roots in the separator proof is at height
\(O(|x-x_a|^2+|t-t_a|)\) over the tangent plane at the singular point. On the open separator
window this cut lies in the interior of the contact strip. Each split,
extended by zero across the cut, is locally either the original
pressure or zero and has the same strong pressure law. These separating surfaces are continuous in time. A spatial point that is
in the positive phase cannot cross one while the separator persists, so
each restricted pressure is nondecreasing in time on that interval.

At \(t_0=t_a-Ks^2\) for a fixed large \(K\), work on a ball of
radius \(R\asymp R_s\) in the separator region. Replace each
restricted initial pressure by its maximum with \(C_0(|x-x_a|-R/2)_+^2\).
The collar is a stationary subsolution for the full time interval:
in its positive region the radial Hessian is \(2C_0\), the
tangential Hessian is nonnegative and the drift term is \(O(C_0R)\).
For large fixed \(C_0\) its lateral boundary value \(M=C_0R^2/4\) dominates
the restricted pressure, and for small \(s\) it lies in the constitutive range.
Lemma~\ref{lem:mother-auxiliary} provides continuations
\(u_{a,s}^{\pm}\) bounded by \(M\), on this ball with time interval
\([t_a-Ks^2,t_a+Ks^2]\).

All comparisons below use \(O(s^2)\) time intervals and a ball
of radius comparable to \(R_s\), buffered inside the construction
ball. Its side is at distance \(\gtrsim R_s\) from the observation
box. For an auxiliary reference at least \(cs^2\) after its start,
apply the interior bounds of Lemma~\ref{lem:mother-auxiliary} on
buffered cylinders with space, time and pressure scales
\((s,s^2,R_s^2)\). The rescaled pressure is bounded and the source
is multiplied by \(s^2/R_s^2\), so
\(\|(u_{a,s}^{\pm})_t\|_\infty\lesssim 1+R_s^2/s^2\)
throughout the comparison cylinder. Its contribution to the
time-integrated potential in Lemma~\ref{lem:mother-kato} is
\(O(s^2+R_s^2)\), so the lateral exit bound remains
\(O(e^{-cR_s^2/s^2})\). For comparison from the initial slice take
the auxiliary as \(v_1\) in that lemma and use the model or original
split as \(v_2\). The potential then uses the bounded reference
temperature. Start at \(t_0+\varepsilon\) to obtain Lipschitz diffusion
on the buffered ball, with ellipticity, drift and potential bounds in
the stopped estimate independent of \(\varepsilon\). Pass to the
initial trace. We use the general comparison with the potential on
both sides of the singular time.

The physical normal Hessian of the comparison half-quadratic is
\[
 q_a=f(0,0)\lambda_a^2=
 \frac{G(x_a,t_a,0)}{\nu_a^{\mathsf T}A(x_a,t_a)\nu_a}.
\]
With \(h_a=q_a((x-x_a)\cdot\nu_a)_\pm^2/2\) for the corresponding
side, its residual in the pressure law is
\[
 \big(G(x,t,h_a)-q_a\nu_a^{\mathsf T}A(x,t)\nu_a
          -b(x,t)\cdot\nabla h_a\big)\1_{\{h_a>0\}} .
\]
On \(B_{R/3}(x_a)\) the initial difference is
\(O((|x-x_a|+s)^3)\) by the cubic expansion, including the sides'
mismatch where the half-quadratic is \(O((|x-x_a|+s)^4)\).
With this stationary reference the coefficient forcing is
\(O(|x-x_a|+s)\), since the temporal contrast in \(A\) is
\(O(s^2)\) on the comparison interval. The first and third displacement
moments over \(O(s^2)\) from Lemma~\ref{lem:stopped-comparison} control the
source integral and initial contribution by \(O(s^3)\).

The comparison bounds the height by \(O(s^2)\) on a fixed
enlargement of the \(s\)-box. We rescale there by \((s,s^2,s^2)\)
in space, time and pressure. The interior estimates in
Lemma~\ref{lem:mother-auxiliary} yield uniform spatial \(C^{1,1}\)
and time Lipschitz bounds on the smaller chart box. The rescaled
continuations are \(O(s)\)-close to their half-quadratics. The low-order thresholds
of Lemma~\ref{lem:mother-chart} fix a common upper scale \(s_0\).
For \(0<s\le s_0\) we obtain graphs \(g_{a,s}^\pm\)
over \(n_0^\perp\), quadratic lower growth and, on a fixed
contraction in rescaled units, bounds through every fixed
derivative order. The constants depend on the order and the
coefficient bounds on the compact neighborhood.

We next compare the derivatives of the two faces by comparing the
pressures from a common earlier slice. In the region where the initial
data were left unchanged, the restricted pressure and its continuation
solve the same equation with common initial data. The comparison gives
exponential agreement on smaller \(R_s\)-balls while the separator
persists. For \(s_1,s_2\in[s,2s]\), \(|x_a-x_b|\le s/A\), choose
the common slice \(t_c=t_a-Ks^2/2\). Taking \(A\) large for the
quadratic time bound puts both ages in \([3Ks^2/8,5Ks^2/8]\)
and makes \(t_c\) at least \(3Ks^2/8\) later than both starts.

For the upper split, if \(A_c=A(x_a,t_c)\), the image of \(+n_0\)
in the normalized spatial coordinates has unit normal component
\[
 \frac{\nu_a\cdot n_0}
 {\lvert A_c^{1/2}\nu_a\rvert\,\lvert A_c^{-1/2}n_0\rvert}.
\]
This has a common positive lower bound by ellipticity and the
localization of the normals, and the same holds at \(b\).
Fix the cone threshold below this bound. At \(t_c\) apply the
terminal-slice spatial cone of
Lemma~\ref{lem:mother-chart} to each restricted pressure at a scale
\(\varepsilon_0 R_s\) with \(\varepsilon_0>0\) fixed small.
The enlarged spatial region lies within the domain of the restricted pressure.
The backward buffer remains in the separator interval since its
oldest age is at most \(5Ks^2/8+C_{\rm buf}^2\varepsilon_0^2R_s^2\).
The half-quadratic error there is \(O(R_s^3)\) by the cubic bound.
Splitting across the separator preserves that error since the
separator and the tangent plane at the singular point differ by \(O(R_s^2)\).
The rescaled error tends to zero for fixed \(\varepsilon_0\).

In the common coordinates, take \(B_{bR_s}(x_a)\) contained in
both regions with unchanged initial data by fixing \(b\) small. The restricted pressures
are defined on that ball from their respective starts to \(t_c\),
and the auxiliary pressures are defined there at least through
\(t_a+4c_*^2s^2\) for \(c_*\) small. On this ball the separating graphs at
\(t_c\) have heights bounded by
\(C(|x_a-x_b|+\delta bR_s+R_s^2)\) relative to the plane through
\(x_a\) with normal \(n_0\), where the normals are localized within
\(\delta\) of \(n_0\). Choose \(b\) within the cone boxes and the
regions with unchanged initial data, then choose \(\delta\) small and \(s\) small so
that the vertical segments between the separating graphs lie in both cone boxes.
A positive point between the separating graphs would belong to the upper
restricted pressure on the lower separating surface. Its value cannot decrease along
\(+n_0\) up to the higher graph by the terminal-slice cone. This
contradicts the zero value at the higher graph. Hence the original
splits agree on the common ball at \(t_c\). The auxiliary pressures
already agree exponentially with these restricted pressures there, and
the comparison of solutions to the same equation from \(t_c\) gives exponential agreement of
the two continuations through the overlapping two-sided \(s\)-boxes.
Choose a fixed \(c_*>0\) so that both charts contain the horizontal
comparison box
\[
 |y-y_a|<2c_*s,\qquad |t-t_a|<4c_*^2s^2,
 \qquad y_a=P_{n_0^\perp}x_a.
\]
By increasing \(A\) and shrinking the boxes, this box is strictly
later than \(t_c\) and the center shifts fit the chart buffers.
The phase confinement in Lemma~\ref{lem:mother-chart} places each
face within \(O(s^{3/2})\) of the tangent plane at its singular point, since the
rescaled half-quadratic error is \(O(s)\). Relative to the fixed
horizontal plane through \(x_a\), its height is bounded by
\(C(|x_a-x_b|+\delta c_*s+s^{3/2})\). Take \(A\) large and
\(\delta,s_0\) small enough that the two faces and the segment
between them lie in the inner half of a common vertical collar
of height comparable to \(s\) inside both charts. Choose \(c_*\)
also small enough that the depth points used below stay in this
collar. At the face farther into the common
positive side, quadratic lower growth of the other pressure bounds
the squared gap. The height difference is therefore exponentially
small. Compare also the flattened pressures
\[
 W_{a,s}^\pm(y,d,t)
 =u_{a,s}^\pm\bigl(y+(g_{a,s}^\pm(y,t)\pm d)n_0,t\bigr),
 \qquad 0\le d<c_*s.
\]
Their sup difference is controlled by the physical pressure
difference plus the graph difference times a spatial Lipschitz
bound, hence is exponentially small. For each \(j\), interpolate
the exponential height bounds for both the graphs and \(W^\pm\)
with the uniform \(C^{2j+2}\) bounds in the scaled variables
\((y/s,d/s,t/s^2)\), on smaller boxes up to \(d=0\). The rectangular
depth interval permits one-sided interpolation at zero. Returning to physical units multiplies a derivative of spatial
order \(k\) and time order \(l\) by \(s^{-k-2l}\). The exponential
bound absorbs these fixed powers of \(s^{-1}\), so the physical
\(C^j\) differences for both the graphs and the flattened pressures
are \(O_j(e^{-c_jR_s^2/s^2})\).

Summing dyadically at a fixed center from \(s_0\) bounds both
\(g_{a,s}^\pm\) and \(W_{a,s}^\pm\) uniformly in physical \(C^j\)
on the nested inner boxes. At the singular point the same sum
determines the limiting jets of \(g_{a,s}^\pm\) at
\(z_a=(y_a,t_a)\) and of \(W_{a,s}^\pm\) at \((y_a,0,t_a)\),
including the depth derivatives. Comparing an arbitrary scale with
its adjacent dyadic scale gives \(O_j(e^{-c_j\log^2(e/s)})\) errors
in these jets. In particular the errors are \(O(s^N)\) for any
fixed order \(N\). Write \(J_\alpha^\pm(z_a)\) for the limiting
face jets. For nearby singular points we compare at
\(s=A|x_a-x_b|\). By the quadratic time bound and the choice of
\(A\), the joining segment lies in the inner box at scale \(s\).
Along that segment, dyadic summation at a fixed center starting
from \(s_0\) uniformly bounds the physical derivatives through
each fixed order. Taylor expansion along the segment and
comparison at \(z_b\), followed by passage to the limiting jets,
yield
\[
 \left|J_\alpha^\pm(z_b)-
   \sum_{|\beta|\le m-|\alpha|}
     \frac{J_{\alpha+\beta}^\pm(z_a)}{\beta!}
     (z_b-z_a)^\beta\right|
 \le C_m|z_b-z_a|^{m+1-|\alpha|}\qquad (|\alpha|\le m).
\]
Here \(|z_b-z_a|\asymp s\) by the bi-Lipschitz spatial projection.
The uniform jet bounds cover the remaining separated pairs.
The estimates extend to the compact closure, so Whitney's extension
theorem \cite[Theorem~I]{Whitney} yields smooth extensions \(g^\pm\).
The half-quadratic limits and uniform chart bounds imply equality
of the heights and spatial gradients at each singular point, where
the first quadratic has kernel equal to the common spatial tangent.

To relate the time coordinate to coincidence of the faces, let
\(\theta_s^\pm=(u_{a,s}^\pm)_t\). In flattened coordinates it
equals \(\partial_t W_{a,s}^\pm\mp(\partial_t g_{a,s}^\pm)
\partial_d W_{a,s}^\pm\). It vanishes at \(d=0\) and has uniformly
bounded physical derivatives by the preceding comparison of flattened pressures.
Let \(x_s^\pm\) be the face point over \((y_a,t_a)\) and take its
normal \(\nu_s^\pm\) oriented toward \(n_0\). The zero trace gives
\(\nabla_x\theta_s^\pm(x_s^\pm,t_a)=\gamma_s^\pm\nu_s^\pm\), with
bounded \(\gamma_s^\pm\). The half-quadratic limit and the chart
bounds give \(x_s^\pm=x_a+o(s)\), \(\nu_s^\pm\to\nu_a\).

Choose fixed open similarity boxes on the two sides, strictly inside
the chart and with \(\pm(\nu_a\cdot X)\ge c_1>0\) and
\(-c_2<T<-c_3<0\). For small \(s\) their physical ages lie inside
the separator window since \(R_s^3\log(e/R_s)=o(s^2)\). On those boxes,
physical Taylor expansion in flattened coordinates gives
\[
 s^{-1}\theta_s^\pm(x_a+sX,t_a+s^2T)
   =\gamma_s^\pm(\nu_a\cdot X)+o(1).
\]
Indeed, for \((y,d,t)\) in this box, the flattened temperature
equals \(d\,\partial_d\theta_s^\pm(y_a,0,t_a)+O(s^2)\), with
\(\partial_d\theta_s^\pm=\pm\gamma_s^\pm(\nu_s^\pm\cdot n_0)\)
at the base face. The rescaled depth is
\(d/s=\pm(\nu_a\cdot X)/(\nu_a\cdot n_0)+o(1)\).

On these boxes the comparison of solutions to the same equation gives exponential
agreement with the restricted pressure. Let \(P_a=(m_a P)\circ\Phi_a\)
be the stationary term in physical coordinates, and let
\(q_{\mathrm{cub},a}^\pm\) be the two cubic branches in frozen coordinates.
Lemma~\ref{lem:rf-cubic} gives
\[
 s^{-3}\bigl(u_{a,s}^{\pm}(x_a+sX,t_a+s^2T)
              -P_a(x_a+sX)\bigr)\longrightarrow Q_a^\pm(X,T),
 \qquad Q_a^\pm(X,T)=q_{\mathrm{cub},a}^\pm(D\Phi_a(x_a)X,T).
\]
In the cubic limit the pressure multiplier tends to one.
If \(\ell_a,\beta_a\) are the frozen cubic coefficients in
Theorem~\ref{thm:cubic-limit}, then
\(\partial_T Q_a^\pm=\lambda_a(\ell_a\pm\beta_a)(\nu_a\cdot X)\)
on the respective sides. Comparing distributional time derivatives
with the temperature expansion gives
\(\gamma_s^\pm\to\lambda_a(\ell_a\pm\beta_a)\).

Differentiate the zero trace of the pressure's \(n_0\)-directional
derivative along each face and use the Hessian trace from
Lemma~\ref{lem:mother-chart}. In the limiting jets this gives
\[
 g_t^+=-\frac{\lambda_a(\ell_a+\beta_a)}{q_a(\nu_a\cdot n_0)},\qquad
 g_t^-=\frac{\lambda_a(\beta_a-\ell_a)}{q_a(\nu_a\cdot n_0)}.
\]
Their difference is strictly negative since \(\lambda_a,\beta_a>0\).
Thus locally the two graphs coincide at a smooth time \(t=T(y)\).
The equality of the spatial slopes implies \(\nabla T=0\) at the horizontal
projections of all anchors in that piece. Their spatial images lie in
the smooth graph \(y\mapsto y+g^+(y,T(y))n_0\).

Separate the points at which every positive-order derivative of \(T\)
vanishes from those with a first nonzero derivative of order \(j\ge2\).
For each \(j\), split the finite-order subset using the multi-indices
\(\alpha\) of length \(j-1\) with \(\nabla D^\alpha T\ne0\).
Every resulting subset lies in the regular zero hypersurface of
\(D^\alpha T\), which is covered by countably many smooth charts.
The restriction of \(T\) remains critical on the selected points.
Repeat in each chart. The parameter dimension drops at every
restriction, and zero-dimensional patches give singletons. This
gives a countable cover with all positive-order derivatives of the
restricted time vanishing at the selected points. Refine to convex
parameter cubes compactly contained in buffered domains with
Lipschitz chart inverses. Taylor expansion at any prescribed finite
order on each such patch gives the stated modulus in physical
distance. The choices of hypersurfaces and patches are independent
of that order.
\end{proof}

\begin{corollary}\label{cor:rank-one-tangential-dimension}
Write \(B_{\mathrm{cub}}\) for the tangential matrix of the even cubic
in Theorem~\ref{thm:cubic-limit}. For \(1\le j\le n-1\), the rank-one
anchors with \(\operatorname{rank} B_{\mathrm{cub}}\ge j\) admit
a countable cover whose spatial images lie in smooth
\((n-1-j)\)-dimensional manifolds. The same number bounds the parabolic
Hausdorff and packing dimensions of this set. In particular, the
rank-one singular points with positive definite \(B_{\mathrm{cub}}\) are countable.
\end{corollary}

\begin{proof}
Use one of the local coincidence charts in Proposition~\ref{prop:mother-rank-one}
before the derivative-order refinement. Set \(F=g^+-g^-\) and let
\(R_aY=Y+(D_y g^+(a)Y)n_0\) be the common tangential lift of a
horizontal vector \(Y\) at the reference point. In the frozen chart \(\Phi_a\)
used above, denote the tangential coordinates of
\(D\Phi_a(x_a)R_aY\) by \(L_aY\). This defines a linear isomorphism
of the tangent parameter spaces.

Differentiate the zero trace of \(\partial_{n_0}u_{a,s}^\pm\)
twice along the approximate faces and pass to their limiting jets.
The resulting formula is
\[
 D_y^2 g^\pm(a)[Y,Y']
 =-\frac{(D_x^3 u^\pm)_a[n_0,R_aY,R_aY']}
 {q_a(\nu_a\cdot n_0)^2},
\]
where the numerator denotes the limiting positive-side jet.
To identify it, on a fixed past normal-positive box take three
distributional spatial derivatives of the scaled cubic convergence
used in the proof of Proposition~\ref{prop:mother-rank-one}.
The physical fourth spatial derivative and first time derivative
of the third spatial derivative are uniformly bounded by the preceding derivative estimates for the flattened pressures.
Paths in flattened coordinates from this box to the face at the reference point
point have spatial length \(O(s)\) and time variation \(O(s^2)\).
Each approximate third derivative therefore varies by \(O(s)\). Thus the
cubic derivative determines the limiting jet there. In the difference
of the two jets the stationary term cancels. The cubic branch
difference has the term \(-2z\,y^{\mathsf T}B_{\mathrm{cub}}y\).
Its derivative on \((n_0,R_aY,R_aY')\) is
\(-4\lambda_a(\nu_a\cdot n_0)B_{\mathrm{cub}}[L_aY,L_aY']\).
Only the differential of the chart acts on this cubic difference.
The face velocity formulas in Proposition~\ref{prop:mother-rank-one}
give \(F_t(a)=-2\lambda_a\beta_a/[q_a(\nu_a\cdot n_0)]\).
Implicit differentiation, using \(D_yT(a)=0\), yields
\[
 D_y^2T(a)=\frac{2}{\beta_a}L_a^{\mathsf T}B_{\mathrm{cub}}L_a .
\]

Where this Hessian has rank at least \(j\), choose \(j\) components
of \(D_yT\) with independent differentials. Their common zero set
locally contains the parameters of the singular points of the piece and has
codimension \(j\). Lift it by \(y\mapsto y+g^+(y,T(y))n_0\).
Countably many such patches and the time estimate in
Proposition~\ref{prop:mother-rank-one} give the dimension and
countability assertions.
\end{proof}
\subsection{Quantitative rank-one comparisons}\label{sec:rank-one-precision}

\begin{corollary}\label{cor:rank-one-fourth-order}
For \(n\ge2\), at a rank-one singular point in the same normalization,
\[
 \sup_{B_r\times[-r^2,0]}|u-P-q|\le C r^4 .
\]
The forward convergence in Proposition~\ref{prop:rank-one-forward-cubic}
has rate \(O(r)\) on each fixed similarity box. In particular the
center remainders in that proposition are \(O(\tau^2)\) and \(O(\tau)\),
respectively.
\end{corollary}

\begin{proof}
For the backward estimate we use the signed continuations from
Proposition~\ref{prop:mother-rank-one} at scale \(s=Lr\). Their
construction uses the logarithmic estimate of Lemma~\ref{lem:rf-cubic}.
We fix \(L\) large enough that their inner chart boxes contain a
fixed enlargement of \(B_r\times[-r^2,0]\), and apply the spatial
chart and pressure change for \(u\) to both continuations. The
resulting graphs \(g_s^\pm\) lie over the frozen tangent plane and
retain their uniform smooth bounds in physical coordinates.
Transversal graph reparametrization and the chain rule transfer
the fixed-order convergence of the flattened pressure and graph
jets established in that proposition.

The flattened pressures have a factor \(d^2\) for the vertical
depth \(d=\pm(z-g_s^\pm)\) into the corresponding side. Indeed, if
\(W_s^\pm\) denotes the flattened pressure in the frozen chart,
its value and first depth derivative vanish at \(d=0\), and
\[
 W_s^\pm(y,d,t)=d^2 H_s^\pm(y,d,t),\qquad
 H_s^\pm(y,d,t)=\int_0^1(1-\alpha)
     \partial_{dd}W_s^\pm(y,\alpha d,t)\,\dd\alpha .
\]
Thus the depth jets used for \(H_s^\pm\) have the same convergence.
At the reference point the limiting graph value and spatial slope in the
frozen chart are zero. For \(|y|+|z|\lesssim r\) and \(|t|\lesssim r^2\),
expand \(g_s^\pm\) to second order in \(y\) and first order in the
physical time \(t\), with error \(O(r^3)\). Expand \(H_s^\pm\) to
first order in \(y,d\), with error \(O(r^2)\). At these orders one
can replace all coefficients by the limiting jets, since \(s=Lr\)
and the jet errors are \(O(s^N)\) for every fixed \(N\).
Multiplying by \(d^2\) gives a degree-three branch polynomial up to
\(O(r^4)\). On a fixed past normal-positive similarity box
exponential comparison with \(u\) and its backward cubic limit
identify this polynomial with \(P+q^\pm\), where \(q^\pm\) is the
polynomial giving \(q\) on the corresponding side.
The leading quadratic term of each continuation is \(f_0z^2/2\).
At parabolic degree three the term linear in \(z\) comes from
\(-f_0z\) times the degree-two graph height, since the other
flattened Taylor terms are divisible by \(z^2\). The even cubic
therefore gives
\[
 g_s^+(y,t)-g_s^-(y,t)
 =\frac{2}{f_0}\big(y^{\mathsf T}B_{\mathrm{cub}}y-\beta t\big)+O(r^3).
\]
Both graph heights are \(O(r^2)\). It follows that the sum
\(v=u_{a,s}^++u_{a,s}^-\) differs from \(P+q\) by \(O(r^4)\)
also where the signs of \(z\) and of the graph depths disagree.
Indeed, on \(|z|\le Cr^2\) both the sum and the polynomial expression
are \(O(r^4)\).

The overlap of the two positive sides for \(t\le0\) lies in the
strip \(|z-g_s^+(y,t)|\le Cr^3\) and in \(t\ge-Cr^3\), by
\(B_{\mathrm{cub}}\succeq0\) and \(\beta>0\).
Away from overlap the sum satisfies the same strong equation as
\(u\). Its residual in overlap is bounded uniformly by the
pressure, coefficient and derivative bounds. The pressures and their
first spatial jets vanish on their faces, so the residual has no
boundary contribution.
On the earlier comparison slice \(t_*=-C R_s^3\log(e/R_s)\), still within the
separator range by choosing \(C\) large enough, \(v\) and \(u\)
agree up to \(O(\exp(-cR_s^2/s^2))\) on a buffered ball of radius
comparable to \(r\). The same comparison holds at earlier times
in the target cylinder. From \(t_*\) onward apply
Lemma~\ref{lem:mother-kato}, taking \(v_1=v\), \(v_2=u\).
The total comparison length is at most
\(|t_*|=O(r^3\log^4(e/r))\), so the lateral exit contribution on the larger ball is
\(O(\exp(-cr^2/|t_*|))\). Both errors are smaller than every
power of \(r\).

To estimate the residual, consider the stopped diffusion backward from an
observation time \(t\le0\). Along the path let \(Z_\sigma\) be the
signed vertical height above \(g_s^+(\cdot,t-\sigma)\), stopped at
exit. It\^o's formula gives bounded drift, and its quadratic
variation density before exit is bounded above and away from zero.
The lower bound follows from ellipticity and the unit vertical
component of the height gradient. The residual contributes only
during the first \(t_{\rm strip}=Cr^3\) units of backward time. Stop
at the minimum of \(t_{\rm strip}\), the time to that earlier slice, and
the lateral exit time.
For \(\psi_r(Z)=\sqrt{Z^2+r^6}\), one has \(|\psi_r'|\le1\) and
\(\psi_r''\gtrsim r^{-3}\) on \(|Z|\le Cr^3\).
The expected absolute increment of the height stopped by
\(t_{\rm strip}\) is \(O(\sqrt{t_{\rm strip}}+t_{\rm strip})\) by
its bounded quadratic variation density and drift. It\^o's formula
up to that stop therefore bounds the expected occupation time in
the strip by \(Cr^3(\sqrt{t_{\rm strip}}+t_{\rm strip})=O(r^{9/2})\).
The potential factor in the stopped
comparison is bounded. Combining the comparison and branch Taylor
estimates proves the backward bound.

For the forward rate, the backward bound yields an initial error \(Cr(1+|X|^4)\) for
\eqref{eq:rank-one-forward-kato}. The same heat comparison and its
Gaussian moments now give error \(O(r)\) on compact forward boxes.
On compact neighborhoods of the thin region \(T>Y^{\mathsf T}CY\),
the forward estimate ensures positivity near the thin plane and
the thin reaction of \(Q\) vanishes. Subtract the heat equation for
\(Q\) from the actual divided equation for \(v_r\) there.
On fixed similarity boxes, \(U_r=r^{-2}u(rX,r^2T)\) is uniformly
bounded by the pressure expansion and time Lipschitz bound. Its
spatial gradient and time derivative are uniformly bounded by
nonnegativity, the Hessian bound and the temperature bound.
Taylor expansion of the smooth laws in \((x,t,u)\), with
\((x,t,u)=(rX,r^2T,r^2U_r)\), therefore gives the orders in
\eqref{eq:anchor-inputs} also in scaled interior H\"older norms.
In particular the diffusion difference and the scaled drift are
\(O(r^2)\), and the sink differs from its affine spatial part by
\(O(r^2)\). The latter part cancels with \(\Delta P\), while
diffusion and drift errors acting on \(r^{-3}P(rX)\) are \(O(r)\).
Thus the forcing in the equation for \(v_r-Q\) is \(O(r)\) in
these norms and interior estimates give \(\partial_T(v_r-Q)=O(r)\).
At the center this proves the two stated remainder bounds.
\end{proof}

\begin{corollary}\label{cor:rank-one-fiber-time}
For \(n\ge2\), in the same rank-one normalization, let \(t_{\rm last}(y)\)
be the last contact time on a fixed small
normal segment over \(y\) in the unscaled frozen coordinates, within
a fixed small time interval about zero.
Uniformly for \(Y\) in compact tangential windows,
\[
 t_{\rm last}(rY)=r^2Y^{\mathsf T}CY+O(r^{8/3}).
\]
\end{corollary}

\begin{proof}
Take the normal segment to be \(|z|\le\delta\) for fixed small
\(\delta>0\) in the frozen coordinates, within a closed time
interval in the working neighborhood. Fix a compact tangential
window \(K\), and put
\(\mathcal T(Y)=Y^{\mathsf T}CY\) and \(d=M r^{2/3}\), where \(M\)
will be chosen large. At nonnegative times any contact
on the segment has \(|Z|\lesssim r(1+|Y|^2)\). This follows from
\(|Z|\lesssim r(1+|X|^2)\) by absorbing the normal quadratic term
on the small physical segment. On such a scaled contact point
we have \(v_r=-P_r\le0\), where \(P_r=r^{-3}P(rX)\). On the
fixed similarity window the normal variation of \(Q\) is
bounded by \(C|Z|\), by the cubic formula and
\eqref{eq:rank-one-half-flux}. At \(T=\mathcal T(Y)+d\) the
comparison would therefore give \(v_r\ge a_+d^{3/2}-C_Kr>0\)
for \(M\) large. Nesting excludes contact on that fiber at this
time and all later times in the working interval.

If \(\mathcal T(Y)<2d\), use the backward separator of
Lemma~\ref{lem:rf-cubic} at physical scale \(R=L_Kr\), with \(L_K\)
large enough to cover \(rK\) by its smaller horizontal ball.
The separator point on each fiber has physical height \(O_K(r^2)\)
and lies on the specified segment for small \(r\). Its scaled
time is \(-O_K(r\log(e/r))\), which suffices for the lower bound.
Otherwise let \(T_0=\mathcal T(Y)-d\), \(\Lambda_Y=|CY|+\sqrt d\), and
\(\ell=\epsilon d/\Lambda_Y\) with small fixed \(\epsilon>0\).
Here \(T_0\ge d\) and \(\ell\le\epsilon\sqrt d\). On a fixed buffered
cylinder of radius \(\ell\) about \((Y,0,T_0)\) all times are
positive and the change in \(\mathcal T(Y')-T\) from \(d\) is
\(O(|CY|\ell+(1+\|C\|)\ell^2)\). In particular
\(\mathcal T(Y')-T\asymp d\) and \(|CY'|+\sqrt d\asymp\Lambda_Y\)
for small fixed \(\epsilon\). By \eqref{eq:rank-one-forward-reaction-bound},
\(\lambda\asymp\Lambda_Y\sqrt d\) on this cylinder. In this strict
thin contact region the two normal restrictions \(Q^\pm\)
extend calorically across \(Z=0\) by odd reflection. Their height
on the reflected boxes is \(O(\ell)\) by the zero thin trace,
the cubic formula, and \eqref{eq:rank-one-half-flux}.
Interior heat estimates on contracted boxes and the depth Taylor
formula give \(\kappa_\pm=\partial_ZQ^\pm(Y',0,T)=O(1)\) and
\(E_\pm=(Q^\pm-\kappa_\pm Z)/Z^2=O(\ell^{-1})\) in each fixed
\(\ell\)-scaled \(C^j\) norm needed below, on both sides of \(Z=0\).

Write \(P_r=f_0Z^2/(2r)+A_0(X)Z^2\).
Increase \(\kappa_+\) and decrease \(\kappa_-\) by the constant
\(c\Lambda_Y\sqrt d\) chosen at the center, with \(c>0\) fixed
and small. Denote the shifted slopes by \(\widetilde\kappa_\pm\).
As \(\kappa_+-\kappa_-=-\lambda\), the two active regions of
\[
 \widehat M=\sum_{\pm}
 \left(\frac{f_0}{2r}+A_0+E_\pm\right)
 \left(Z+\frac r{f_0}\widetilde\kappa_\pm\right)_\pm^2
\]
are disjoint. The shifted square model is pointwise at least the
unshifted model because the coefficients are positive and the
slope changes increase each active depth in absolute value.
On each active branch its square differs from
\(P_r+Q^\pm+(\widetilde\kappa_\pm-\kappa_\pm)Z\) by \(O(r)\)
in the scaled norms. Indeed the square terms left over have bounded
factors \(Z(A_0+E_\pm)\) and \(r(A_0+E_\pm)\), since
\(\ell\gtrsim_K d\gg r\). The slope shifts are constant on the
comparison box, so the added linear term is caloric.
The unshifted model is within \(O(r)\) of \(r^{-3}u(rX,r^2T)\)
by the forward bound in Corollary~\ref{cor:rank-one-fourth-order}.
Between the sign plane and a model face, \(|Z|=O(r)\) and
both the model and \(P_r+Q\) have height \(O(r)\).

Rescale this cylinder by \((\ell,\ell^2)\) and divide heights by
\(d^{3/2}\). The square expansion and \(HQ^\pm=0\) give the model
heat source \(-f\ell^2/(rd^{3/2})+O(r/d^{3/2})\) on its active
branches. Its vanishing first jets on the faces exclude interface
measures. By \eqref{eq:anchor-inputs}, the rescaled actual pressure
has this same leading source on its positive set, with error
\(O(r\ell^2/d^{3/2})\).
On the normal sides the shifts have gained
\(\asymp\ell\Lambda_Y\sqrt d\asymp d^{3/2}\) in the unnormalized model.
As in the separator of Lemma~\ref{lem:rf-cubic}, add a small
fixed multiple \(\eta\) of \(|Y''|^2-T''-D_0 S''\), where the
top time is \(T''=0\), \(D_0>n+1\), and
\[
 S''=\sum_\pm
   \left(Z''+\frac{r}{f_0\ell}\widetilde\kappa_\pm\right)_\pm^2
\]
with the slopes pulled back to the normalized box. Choose the
normal width small compared to the tangential width and then fix
\(\eta>0\) small. The sum of the square model and the barrier correction is nonnegative,
since the leading square coefficients satisfy
\(\ell^2/(rd^{3/2})\gtrsim_K\sqrt d/r\to\infty\).
The bottom and tangential sides have a positive barrier margin and
the normal sides retain the gain from the shifts.
On active branches \(H S''=-2+O(r/\ell)\) by the scaled derivative
bounds for the slopes. The correction's heat source there is bounded below
by \(\eta(2D_0-(2n-1)+O(r/\ell))\). In the gap its heat source is
bounded while \(f\ell^2/(rd^{3/2})\to\infty\). After the box and
barrier constants have been fixed, take \(M\) large so
\(r/d^{3/2}=M^{-3/2}\) is small relative to the equation and boundary
margins. Wherever the actual pressure exceeds the nonnegative
barrier it is positive, and its heat source is at most the
barrier's source both on active branches and in the gap. Heat
comparison gives the upper bound by the barrier, including at
the top slice. At the top time and center tangential coordinate,
the midpoint of the model faces lies at \(Z=O(r)\) and the
barrier there has height zero. This yields contact on the prescribed
fiber at \(T_0\). In both cases the contact set is nonempty and closed
on the product of the compact fiber and the chosen closed time interval,
so its last time is attained.
\end{proof}

\section{Contact profiles and quiet directions}\label{sec:middle}

The comparison between singular points in Section~\ref{sec:matching}
uses two features of the local geometry. First, the contact mass
determines the scale of the ellipsoid that approximates each normal
fiber. The moments of these ellipsoids then control the change of the
pressure in tangent directions. We use this distinction to identify
directions with rapidly decaying translation differences and to
obtain regular free-boundary charts in the remaining directions.

\subsection{Gaussian normalization and contact mass}\label{sec:base}

We work near a singular point of rank \(2\le k<n\) in the normal
coordinates of Lemma~\ref{lem:mother-anchor}. The pressure and source
after the change of variables, divided by \(f(0,0)\), are denoted
by \(u\) and \(f\). We use coordinates \(X=(y,z)\) tangent and normal
to \(T=\ker Q=\{z=0\}\), so that \(p=p(z)\) and \(\Delta p=1\).
The parabolic rescaling and the Gaussian excess are
\[
 U_r(X,t)=r^{-2}u(rX,r^2t),\qquad
 a(r)=\|\zeta(rX)(U_r(X,-1)-p(X))\|_{L^2(\gamma)},\qquad
 \gamma=N(0,2I).
\]
Here \(0\le\zeta\le1\) is a fixed smooth radial spatial cutoff equal to
one near the origin and supported in the interior coordinate ball.
The later comparisons between singular points use the original
normalization in physical coordinates.

In similarity variables we write \(s=-2\log r\),
\(U_s=U_r(\cdot,-1)\), \(Z_s=U_s-p\), and \(\chi_s=\1_{\{U_s=0\}}\).
The Gaussian generator \(\cL=\Delta_X-X\cdot\nabla_X/2\) acts as
multiplication by \(-j/2\) on the range of \(\Pi_j\), the
\(L^2(\gamma)\) projection onto Hermite polynomials of degree \(j\).
The normal quadratic moment \(N_s\) and the contact mass \(\mu_s\) are
\[
 N_s=\frac{1}{4k}\int\zeta(rX) Z_s(|z|^2-2k)\,\dd\gamma,\qquad
 \mu_s=\int\zeta(rX)\chi_s\,\dd\gamma.
\]
By Proposition~\ref{prop:higher-clearing}, the normalized excess on
the slice has Gaussian \(L^2\) subsequential limits of the form
\eqref{eq:q} at time \(-1\). Its pairing with
\((|z|^2-2k)/(4k)\) is \(\nu\), since the Gaussian variance of
\(|z|^2\) is \(8k\). The uniform bounds on \(\nu\) imply
\(N_s\asymp a(r)>0\) for large \(s\). We set \(L_s=\log(1/N_s)\).

\begin{lemma}\label{lem:mass}\label{lem:r6-curved-mass}
For all sufficiently large \(s\), the contact mass and the normal
coefficient satisfy
\[
 \begin{array}{c|c|c}
  & \mu_s & \text{decay of }N_s \\ \hline
 k=2 & \asymp N_s/L_s & L_s\asymp\sqrt{s} \\
 3\le k<n & \asymp N_s^{k/2} & N_s\asymp s^{-2/(k-2)}.
 \end{array}
\]
For each fixed \(B>0\), \(N_{s'}/N_s\to1\) uniformly for
\(|s'-s|\le B\log s\), with comparable contact masses on that
window. The constants and the threshold for \(s\) may depend on the
singular point and \(B\). On \(|X|\le s^B\) one has
\[
 u_t(rX,-r^2)\le C_B N_s,\qquad |Z_s(X)|\le C_B N_s(1+|X|)^2,
\]
and contact points there satisfy
\begin{equation}\label{eq:fibers}
 |z|\le C_B\sqrt{N_s}(1+|y|).
\end{equation}
If \(k=2\), for each \(|y|\le s^B\) the contact area in \(|z|<1\)
is at most \(C_B(N_s/L_s)(1+|y|^2)\).
\end{lemma}

\begin{proof}
For the upper mass bound, write \(a=a(r)\), \(\theta_s=u_t(rX,-r^2)\),
and \(f_s=f(rX,-r^2)\). By Proposition~\ref{prop:higher-clearing},
\(\theta_s+|Z_s|\le Ca(1+|X|)^M\) for \(1+|X|\le c r^{-1/2}\),
for some fixed \(M\). The fixed heat residual and the Hessian bound
imply the following relations on the slice at time \(-r^2\).
\begin{equation}\label{eq:gaussian-slice-residual}
 \Delta U_s=\theta_s+f_s(1-\chi_s)+R_s,\qquad
 |R_s|\le Cr^2(1+|X|^2),\qquad
 D^2U_s\succeq -C(\theta_s+r^2(1+|X|^2))I.
\end{equation}
On \(\{U_s>0\}\) these relations hold classically, with
\(R_s=-\mathcal R(rX,-r^2)\) for the normalized residual.
On any fixed slice, spatial \(C^{1,1}\) regularity and the vanishing
of the spatial gradient on the contact set imply that the spatial
Hessian vanishes almost everywhere on that set. The continuous
temperature also vanishes there, so the relations hold with \(R_s=0\).

For \(\delta>0\) with \(M\delta<1/2\), the subpower lower bound on
\(a\) ensures \(2a^{-\delta}\le c r^{-1/2}\) for large \(s\).
On \(|X|\le2a^{-\delta}\) we have \(|Z_s|\le Ca^{1/2}\). Since
\(Z_s=-p\) on the contact set and \(p\ge c|z|^2\), it follows first
that \(|z|\le Ca^{1/4}\) and then, by the polynomial growth bound, that
\[
 |z|^2\le Ca(1+|y|)^M.
\]
The Gaussian tail with \(|X|>a^{-\delta}\) is \(O(a^m)\) for every
fixed \(m>0\). For \(k\ge3\), integrating the resulting fiber volume
against the tangential Gaussian yields \(\mu_s\lesssim a^{k/2}\).

For \(k=2\) use the following fiber estimate at either height
window. If the unit normal disk has \( |Z_s|+\theta_s+|f_s-1|+
r^2(1+|X|^2)\le M_s(y)\) and contact lies in \(|z|\le\eta<1\), then
\[
 |\{z:|z|<1,\ U_s(y,z)=0\}|
       \lesssim M_s(y)/\log(1/\eta).
\]
Indeed, \eqref{eq:gaussian-slice-residual} and the lower bound for
\(\Delta_y U_s\) imply \(\Delta_z Z_s\le CM_s(y)-c\chi_s\) on
\(\{U_s>0\}\). The zero-set property on the fiber also yields
\(\Delta_z Z_s=-1\) almost everywhere on \(\{U_s=0\}\). We pair
the inequality with the truncated Dirichlet kernel
\((2\pi)^{-1}\log(1/\max(|z|,\eta))\). It has bounded integral,
equals \((2\pi)^{-1}\log(1/\eta)\) on the contact set, and its pairing
with \(-\Delta_z Z_s\) is the difference between the averages of \(Z_s\)
on the circles of radii
\(\eta\) and \(1\). Those averages are bounded by \(M_s(y)\).

For \(|y|\le a^{-\delta}\), this estimate applies with
\(M_s(y)=Ca(1+|y|)^M\) and \(\eta=Ca^{1/4}\). Gaussian integration,
including the tail, yields \(\mu_s\lesssim a/\log(1/a)\).

For the lower bound we use that the time coefficient of the limiting
polynomial in \eqref{eq:q} is bounded below by a fixed positive
number and that its spatial coefficients are bounded above. Let
\(\varphi\) be a nonnegative smooth probability density
supported in a tangential ball small enough that the tangential
quadratic term at time \(-1\) is less than one quarter of this lower
bound. The normal quadratic term on \(|z|=\rho\) obeys the same
bound for any sufficiently small fixed \(\rho>0\). By compact
convergence off \(T\) and a subsequence argument,
\(Z_s(y,z)\le-c_0a\) on
\(\operatorname{supp}\varphi\times\{|z|=\rho\}\) for large \(s\).
The constant \(c_0>0\) is uniform in this range of \(\rho\), while
the threshold for \(s\) may depend on the radius. We hold \(\rho\)
fixed as \(s\to\infty\) and use \(Z_s(y,0)\ge0\).

Let \(G_\rho\) be the positive Dirichlet Green function of
\(-\Delta_z\) in the normal ball with pole at its center, so that
\(\int_{B_\rho^k}G_\rho=\rho^2/(2k)\). Pairing the difference
between the center value and the spherical average with \(\varphi\),
the Green identity and \eqref{eq:gaussian-slice-residual} yield
\[
 \begin{split}
 c_0a
 &\le \int\varphi(y)\int_{B_\rho^k}G_\rho(z)(-\Delta_z Z_s)\,\dd z\,\dd y \\
 &\le C\int\varphi(y)\int_{B_\rho^k}G_\rho(z)\chi_s\,\dd z\,\dd y
                   +C_\varphi a\rho^2+Cr\rho^2.
 \end{split}
\]
In this estimate the term \(-\theta_s\) is nonpositive and the
bounded errors \(1-f_s-R_s\) contribute \(O(r\rho^2)\) on the fixed
box. For the \(\Delta_yU_s\) term, integrate twice in \(y\) against
\(\varphi\). The result is
\(\int(\Delta_y\varphi)(y)\int G_\rho(z)Z_s(y,z)\,\dd z\,\dd y\),
since \(p\) is independent of \(y\). Its absolute value is bounded
by \(C_\varphi a\rho^2\) by the preliminary height bound, uniformly
for \(0<\rho<1\). The spatial bounds and integrability of
\(G_\rho\) justify the integrations. Choose \(\rho\) after
\(\varphi\) to absorb this error, and then take \(s\) large to absorb
\(Cr\rho^2\).

For each \(y\) let \(m(y)\) denote the contact volume in the normal
ball. The Green pairing at fixed \(y\) is maximized at fixed volume
by a ball about the pole, since \(G_\rho\) is radial decreasing.
The resulting integrals are bounded by \(C m(y)\log(C/m(y))\)
for \(k=2\) and \(C m(y)^{2/k}\)
for \(k\ge3\), with value zero at \(m(y)=0\).
By concavity and \(\int\varphi m\le C\mu_s\), this yields
\(a\lesssim \mu_s\log(C/\mu_s)\) or \(a\lesssim\mu_s^{2/k}\),
respectively. The comparison with \(\mu_s\) uses that
\(\zeta(rX)=1\) on the fixed averaging box for large \(s\) and the
Gaussian density is bounded below there. In the logarithmic case
the function \(x\log(C/x)\) is increasing for small \(x>0\).
At \(x=c\,a/\log(1/a)\) its ratio to \(a\) tends to \(c\).
Taking \(c>0\) small in the lower mass inequality yields
\(\mu_s\gtrsim a/\log(1/a)\). Both mass bounds therefore hold on
every slice with sufficiently large \(s\).

To derive the scalar evolution we use the equation in similarity
variables,
\[
 (\partial_s-\cL-1)Z_s=f_s\chi_s+1-f_s-R_s.
\]
We test the equation for \(\zeta(rX)Z_s\) against \(|z|^2-2k\),
an eigenfunction of \(\cL\) with eigenvalue \(-1\).
The derivative is understood almost everywhere in \(s\), since the
cutoff moment \(N_s\) is locally absolutely continuous.
The cutoff commutators are supported at \(|X|\gtrsim r^{-1}\),
where the Gaussian suppresses their polynomial bounds in \(r^{-1}\).
The smooth-source and residual terms contribute \(O(r)\) to the test.
Consequently
\[
 N_s'=-\tfrac12\mu_s+\frac{1}{4k}\int |z|^2\zeta(rX)\chi_s\,\dd\gamma
                       +O(r).
\]
On the preliminary contact window the integral is at most
\(Ca\int (1+|X|)^M\zeta(rX)\chi_s\,\dd\gamma\).
The discarded Gaussian tail is \(O(a^m)\) for any fixed \(m\);
the lower mass bound makes it \(O(a\mu_s)\) for a large \(m\).
For a fixed \(J>0\), the polynomially weighted Gaussian density
is dominated by a constant times the density of \(N(0,2e^JI)\).
In the dilated integral, put \(X=e^{J/2}X'\) and \(r'=e^{J/2}r\).
The cutoff is exactly \(\zeta(r'X')\).
By pressure monotonicity, contact at \((r'X',-r^2)\) implies
contact at \((r'X',-(r')^2)\). Since the cutoff is nonnegative,
the dilated integral is at most \(\mu_{s-J}\).
The two-sided bounds in terms of \(a(r)\) and the fixed-ratio
comparison of \(a(r)\) yield
\(\mu_{s-J}\lesssim\mu_s\). It follows that
\[
 N_s'=-\tfrac12\mu_s+O(N_s\mu_s)+O(r).
\]
The mass lower bound dominates a fixed power of \(N_s\), so the
subpower lower bound on \(N_s\) makes \(r=o(\mu_s)\).
Thus \((L_s^2)'\asymp1\) for \(k=2\) and
\((N_s^{-(k-2)/2})'\asymp1\) for \(k\ge3\).
Integration establishes the scalar decay laws. The same equation
yields \(|(\log N_s)'|\lesssim s^{-1/2}\) or \(s^{-1}\), respectively,
which proves uniform slow variation on the stated intervals. The
two-sided mass bounds imply comparability of \(\mu_s\) there.
More generally, for each \(\eta>0\) and sufficiently large \(s,q\),
the logarithmic derivative estimate and the mass bounds imply
\(\mu_q/\mu_s\le C_\eta e^{\eta|s-q|}\).

For \(|X|\le s^B\) the fixed-box height and temperature estimates
of Proposition~\ref{prop:higher-clearing} apply at radius
\(r_X=4r(2+|X|)\), since \(-r^2/r_X^2\in[-1,0]\).
The corresponding similarity parameter
\(s_X=s-2\log(4(2+|X|))\) differs from \(s\) by \(O_B(\log s)\).
It follows that \(\theta_s\le C_BN_s\) and, on rescaling the excess
height to radius \(r\), that \(|Z_s(X)|\le C_BN_s(1+|X|)^2\).
On the contact set we use \(p\ge c|z|^2\) and absorb the
\(O(N_s|z|^2)\) term to obtain \eqref{eq:fibers}. For \(k=2\), the
estimates on \(|X|\le s^{B+1}\) cover the unit normal disk whenever
\(|y|\le s^B\). The fiber estimate then applies with
\(M_s(y)=C_BN_s(1+|y|^2)\) and
\(\eta=C_B\sqrt{N_s}(1+|y|)\). The scalar decay implies
\(\log(1/\eta)\asymp L_s\) uniformly on the window.
\end{proof}
\subsection{Ellipsoid models and slice comparison}\label{sec:charts}

The contact mass estimates fix the scale of the normal fibers. To
recover their shape, we compare the pressure on a fixed time slice
with stationary obstacle profiles whose contact sets are ellipsoids.
For \(2\le k<n\) and \(T=\ker Q\), the normalization and similarity
variables of Section~\ref{sec:base} determine the scale
\[
 \eps_s=
 \begin{cases}
 N_s/L_s,& k=2,\\
 N_s,& k\ge3.
 \end{cases}
\]
\begin{lemma}
\label{lem:ellipsoid-model}
Let \(p(Z)=\frac12 Z^{\mathsf T}Q_N Z\) on \(\mathbb R^k\), where
\(Q_N\) is positive definite and \(\operatorname{tr}Q_N=1\).
For every \(b>0\), there is a nonnegative profile \(W_b\) with
centered contact ellipsoid \(\mathcal E_b=\sqrt b\,\mathcal E_1\)
and \(\Delta W_b=\1_{\{W_b>0\}}\) in distributions. The profiles are
smooth up to the boundary from the positive side, where both \(W_b\)
and \(\nabla W_b\) vanish. They satisfy \(W_b(Z)=bW_1(Z/\sqrt b)\).
At infinity,
\[
 W_b(Z)=
 \begin{cases}
 p(Z)-2b\log|Z|+O_b(1),& k=2,\\
 p(Z)-b+O(b^{k/2}|Z|^{2-k}),& k\ge3 .
 \end{cases}
\]
In all ranks \(0\le W_b\le p\). At Newtonian ranks \(p-W_b\le b\),
and at rank two \(|\mathcal E_b|=4\pi b\).
For \(b=1\) the semiaxes, the radius for the far-field estimates,
and the constants in those estimates are uniform on
\(Q_N\succeq\lambda_* I\) for fixed \(\lambda_*>0\).
\end{lemma}

\begin{proof}
In an eigenframe of \(Q_N\) with eigenvalues \(\lambda_i>0\), let
\(a_i>0\) denote the semiaxes and set
\(D(t)=\prod_i(a_i^2+t)^{1/2}\). For \(Z\) outside the ellipsoid,
let \(t=t(Z)>0\) solve \(\sum_i Z_i^2/(a_i^2+t)=1\). We define
\[
 W(Z)=\frac{D(0)}4\int_0^{t(Z)}
       \left(\sum_i\frac{Z_i^2}{a_i^2+v}-1\right)\frac{\dd v}{D(v)}
\]
and set \(W=0\) inside. The integrand is positive before the endpoint.
By the implicit function theorem the exterior traces are smooth,
with \(W=|\nabla W|=0\) on the boundary. Differentiation yields
\(\partial_iW=\frac{D(0)}2 Z_i\int_0^t((a_i^2+v)D(v))^{-1}\dd v\).
Using the derivative of \(D^{-1}\) and the identity
\(\sum_i Z_i\partial_i t/(a_i^2+t)=2\), we obtain
\(\Delta W=\frac{D(0)}2(2/D(0)-2/D(t)+2/D(t))=1\).
Since \(W\) and its gradient vanish at the boundary, the equation
holds across it in distributions.

The quadratic coefficients at infinity are
\[
 \frac{D(0)}2\int_0^\infty\frac{\dd v}{(a_i^2+v)D(v)}
    =\mathbb E\frac{e^{q_i}G_i^2}{\sum_j e^{q_j}G_j^2},
 \qquad q_i=-2\log a_i,
\]
by the Gaussian Laplace transform, with \(G_i\) independent standard
Gaussians. These are the gradient components of
\(\mathbb E\log(\sum_j e^{q_j}G_j^2)\).
Subtracting \(\sum_i\lambda_iq_i\) yields a strictly convex function on
\(\sum_i q_i=0\), by the weighted variance formula for its Hessian.
It is coercive there by the lower bound
\(k\min_i\lambda_i\max_j q_j+\mathbb E\log G_1^2\).
At its minimizer the two gradient vectors coincide, since both have
sum one, and thus the Hessian is the prescribed one. On the stated
spectral set the coercive bound
and the value at \(q=0\) bound \(\max_j q_j\) uniformly. The zero sum
then bounds every \(q_j\). The area or height normalization rescales
these axes by a factor in a compact positive interval. The defining
equations then imply uniform exterior estimates, including when positive
eigenvalues coincide.

Subtracting the integral for \(W\) from that for \(p\) in the exterior
yields
\[
 p-W=\frac{D(0)}4\left[
 \int_0^t\frac{\dd v}{D(v)}
 +\int_t^\infty\sum_i\frac{Z_i^2}{a_i^2+v}\frac{\dd v}{D(v)}\right].
\]
Here \(t=|Z|^2+O(1)\). For \(k\ge3\) this is at most
\(D(0)\int_0^\infty D(v)^{-1}\dd v/4\), because the sum is at
most one on \(v\ge t\). The same bound holds inside by the
boundary maximum of \(p\). Its difference from that limit is
\(O(|Z|^{2-k})\). A common dilation of the axes sets the limit
to \(b\) without changing the Hessian. For \(k=2\) the second
integral is bounded and the first is \(2\log|Z|+O(1)\).
A common dilation sets \(D(0)=4b\), and the area is \(\pi D(0)\).
The nonnegativity of \(p-W\) and the homothety yield the remaining
claims.
\end{proof}

\begin{lemma}\label{lem:ellipsoid-capacity}
The height derivative \(G_b=\partial_b(p-W_b)\) vanishes on
\(\mathcal E_b\) and is harmonic outside. Its Laplacian is the
positive boundary measure
\[
 \Delta G_b=\frac{z\cdot\nu}{2b}\,
                   \mathcal H^{k-1}\!\restriction_{\partial\mathcal E_b}.
\]
Here \(\nu\) is the outward unit normal of the contact ellipsoid. By
the divergence theorem the measure has mass \(k|\mathcal E_b|/(2b)\).
The exterior gradient is bounded at the boundary for fixed \(b\).
On the spectral set of Lemma~\ref{lem:ellipsoid-model},
\(\sup_{z\notin\mathcal E_b}|z||\nabla G_b(z)|\le C_{k,\lambda_*}\)
uniformly in \(b>0\). For fixed \(b>0\)
in \(k\ge3\),
\(|1-G_b|+|z||\nabla G_b|\lesssim |z|^{2-k}\) at infinity.
In \(k=2\) put
\(\beta_Q=(2\pi)^{-1}\int_{\mathcal E_1}\log|Z'|\,\dd Z'\).
Then
\begin{equation}\label{eq:mixed-log-model}
 W_1(Z)=p(Z)-2\log|Z|+\beta_Q+O(|Z|^{-2}),
\end{equation}
and \(G_1=2\log|Z|-\beta_Q-1+O(|Z|^{-2})\) with
\(Z\cdot\nabla G_1=2+O(|Z|^{-2})\).
\end{lemma}

\begin{proof}
With \(J_b=p-W_b\), homothety yields
\(G_b(Z)=[J_1-\tfrac12 z\cdot\nabla J_1](Z/\sqrt b)\).
Since \(J_1\) and \(\nabla J_1\) agree with \(p\) and \(\nabla p\)
on the ellipsoid, the trace vanishes, and smoothness up to the
boundary from the exterior bounds the gradient.
Differentiating \(\Delta J_b=\1_{\mathcal E_b}\) and using the
normal speed of the homothety yields the boundary measure.
For \(k\ge3\), \(1-J_1\) is the Newton potential of
\(\1_{\mathcal E_1}\) by its Poisson equation and decay at infinity.
For \(k=2\), \(J_1=(2\pi)^{-1}\int_{\mathcal E_1}\log|Z-Z'|\,\dd Z'-\beta_Q\);
the difference is a bounded harmonic function fixed by its value
at \(Z=0\).
The far-field estimates, through two derivatives, follow from Taylor
expansion of the kernels. In the logarithmic case the first moment
of the ellipse vanishes, giving the stated remainder for \(W_1\) and
the two derivative estimates for \(G_1\).
On the compact spectral set the boundary estimates for \(G_1\) and
these far-field bounds are uniform, and homothety carries the bound
for \(|z||\nabla G_1|\) to every positive height.
Since \(G_b\) has zero boundary data and is positive at large
normal distances, the maximum principle implies \(G_b\ge0\).
Consequently \(W_b\) is nonincreasing in \(b\).
\end{proof}

\begin{lemma}\label{lem:profile-cylinder}
On \(\Omega=\{|y-y_0|<a,\ |z|<R\}\), let \(u\) be nonnegative
and continuous on \(\overline\Omega\), with
\(\Delta u=(1+e)\1_{\{u>0\}}\) in distributions with
\(\|e\|_\infty\le\delta_0\).
Let \(H\in\mathbb R\), \(d>0\), and
\(P_b=\sigma W_b(\cdot/\sqrt\sigma)\) for some \(\sigma>0\).
Set \(b_+=H_++d\). The conditions involving \(b_-=H-d\) apply
when \(H\ge2d\). All boundary inequalities use the continuous
boundary values of \(u\). On the normal side assume that
\(u-(p-NH)\) and \(P_{b_\pm}-(p-Nb_\pm)\) have absolute value
at most \(Nd/4\), with \(N>0\). Let \(E\ge0\). On the tangential side
assume \(P_{b_+}-u,u-P_{b_-}\le E\).
If \(P_{b_\pm}\le M\) and
\[
 0\le A=C(E/a^2+\delta_0)<1,\qquad AM\le\min(E,Nd/2),
\]
then \((1+A)P_{b_+}\le u(y_0,\cdot)\le(1-A)P_{b_-}\) on
\(|z|<R\), with the upper comparison used only when \(b_-\) is defined.
These inequalities bound the contact fiber between the corresponding
ellipsoids. The lower pressure bound implies \(u(y_0,z)\gtrsim |z|^2\)
within the normal ball for \(|z|\ge D\sqrt{\sigma b_+}\), with \(D\)
fixed and \(A=o(1)\).
\end{lemma}

\begin{proof}
We compare \(u\) with the barriers \((1+A)P_{b_+}-2E\eta\) and
\((1-A)P_{b_-}+2E\eta\), where \(\eta\in[0,1]\) is one on the
tangential side, vanishes near \(y_0\), and \(|\Delta\eta|\lesssim a^{-2}\).
If the tangential space has dimension zero, take \(\eta=0\).
The normal trace margin is at least \(Nd/2\), and \(AM\) is within
both boundary margins. Where the lower barrier exceeds \(u\), its
profile is positive, and its Laplacian dominates \(\Delta u\) for
large \(C\). Where \(u\) exceeds the nonnegative upper barrier,
\(\Delta u\ge1-\delta_0\) dominates its Laplacian. The two comparison
differences are subharmonic on their respective open positivity sets
and have nonpositive boundary values there. The maximum principle
then proves both comparisons. The exterior bound follows from the quadratic
growth of \(W_1\) and the scaling of \(W_b\).
\end{proof}
\subsection{Contact moments on the tangent space}
\label{sec:scalar-profiles}

The fiber volume and the logarithmic moment of the contact set
determine the evolution of the quadratic coefficients. In the
normalization of Section~\ref{sec:base}, with
\(\widehat Z_s=\zeta(rX)Z_s\) and \(P_t=e^{t\mathcal L}\),
the cutoff equation is
\begin{equation}\label{eq:mixed-cutoff-perturbation}
 (\partial_s-\mathcal L-1)\widehat Z_s=\zeta(rX)\chi_s+\mathcal R_s^{\rm cut}.
\end{equation}
In the frozen coordinates at the singular point, the error consists of cutoff commutators and
\(\zeta(rX)((f_s-1)(\chi_s-1)+\mathcal R(rX,-r^2))\), where
\(f_s=f(rX,-r^2)\) and \(\mathcal R\) is the fixed-heat residual in
\eqref{eq:anchor-inputs}. Its noncutoff part is
\(O(r(1+|X|)^2)\) on polynomial windows and the full error has
Gaussian norm \(O(r)\) with any fixed polynomial weight and Gaussian
width. All neutral and nonneutral tests below therefore use the same
Gaussian generator.

On the full tangent space \(T\) define
\begin{equation}\label{eq:full-tangent-moment}
 \begin{gathered}
 K_T(y)=I_T-yy^{\mathsf T}/2,\qquad
 M_s=-\tfrac12\langle\widehat Z_s,K_T\rangle,\qquad
 \overline C_s=M_s/N_s,\\
 \Theta_s=k N_s+\tr M_s,\qquad
 \overline h_s(y)=k+\tr(\overline C_sK_T(y)).
 \end{gathered}
\end{equation}
The Gaussian second limits in \eqref{eq:q} identify
\(M_s/a(r)\) and \(N_s/a(r)\) along subsequences with the tangential
Hessian and the normal coefficient \(\nu\), respectively. Thus
\(\|\overline C_s\|\lesssim1\) and
\(k+\tr\overline C_s=\Theta_s/N_s\asymp1\), with the latter ratio
bounded away from zero by the bounds on the time coefficient in
\eqref{eq:q}. Testing \eqref{eq:mixed-cutoff-perturbation} against
\(K_T\) yields the neutral equation
\begin{equation}\label{eq:full-tangent-drift}
 M_s'=-\tfrac12\langle\zeta(rX)\chi_s,K_T\rangle+O(r).
\end{equation}
Each entry of \(K_T\) has Hermite degree two. Gaussian
widening as in Lemma~\ref{lem:mass} bounds the tested source by
\(O(\mu_s)\), so \(|\Theta_s'|\lesssim\mu_s+r\).

\begin{lemma}\label{lem:thermal-moment}
The ratio \(u_t(rX,-\lambda r^2)/\Theta_s\) converges to one on
compact normal-positive boxes, uniformly for \(\lambda\) in compact
subsets of \((0,\infty)\). After multiplication by \(\zeta(rX)\),
the convergence also holds in Gaussian \(L^2\) with any fixed
polynomial weight, uniformly in \(\lambda\).
\end{lemma}

\begin{proof}
Along each quadratic second limit, the Gaussian moments and
Lemma~\ref{lem:second-limit} identify the common limit
\(A=k\nu+\tr B>0\) of \(\Theta_s/a(r)\) and \(u_t/a(r)\) off \(T\).
This applies to every sequence for which \(\lambda\) belongs to a
fixed compact subinterval of \((0,\infty)\). Since bounded shifts of
\(s\) preserve \(N_s\) up to a factor, Lemma~\ref{lem:mass} at
\(s-\log\lambda\) yields \(u_t\lesssim N_s\asymp\Theta_s\) on
\(|X|\le s\). The subspace \(T\) has Gaussian measure zero.
Outside this region, the bounded physical temperature and the
subpower bound on \(\Theta_s^{-1}\) allow us to discard the weighted
Gaussian tail.
\end{proof}

\begin{lemma}\label{lem:shared-outer-trace}
On a fixed polynomial window for \(y\), let \(\overline h_s(y)\)
be the full tangent height in \eqref{eq:full-tangent-moment}.
On any family of spheres \(|z|=\rho\lesssim1+|y|\) satisfying
\(\sqrt{N_s}(1+|y|)=o(\rho)\) uniformly, one has
\begin{align}
 &\left|U_s-p-N_s(|z|^2/2-\overline h_s(y))\right|\notag\\
 &\quad\lesssim (1+|y|^2)m_s+
 \mu_s\left[(1+|y|^2)(1+T)+(1+|y|^2)^{k/2}\Phi_k(\rho)\right]\notag\\
 &\qquad+N_s^2\rho^2+N_s^{3/2}|y|\rho+e^{-cs},\label{eq:shared-outer-trace}
\end{align}
where \(T=2\log(2+|y|)+2\), \(\Phi_2(\rho)=1+\log_+(1/\rho)\),
\(\Phi_k(\rho)=\rho^{2-k}\) for \(k>2\), and
\(m_s=\mu_s\) for \(k=2,3\), \(m_s=N_s^2(1+|\log N_s|)\) for \(k=4\), and
\(m_s=N_s^{1+k/4}\) for \(k\ge5\).
\end{lemma}

\begin{proof}
Write \(S_q=\zeta(e^{-q/2}X)\chi_q\). On polynomial windows the
contact fibers have volume at most \(C\mu_q(1+|y|^2)^{k/2}\) by
\eqref{eq:fibers} and, for \(k=2\), the area estimate of
Lemma~\ref{lem:mass}. For the \(L^2\) estimate, restrict to
\(|X|\le q^{1/3}\) when \(k=2\), and to \(|X|\le\sqrt{A\log q}\)
otherwise. These fibers lie in \(|z|\le1\), and their complement
contributes \(o(\mu_q)\) in \(L^2(\gamma)\) for large fixed \(A\).
Normal Mehler smoothing and tangential contraction yield
\[
 \|P_t S_q\|_2\lesssim\min\{\mu_q^{1/2},\,\mu_q t^{-k/4}\},
 \qquad 0<t\le1.
\]
Here the second bound uses the \(L^1_z\)-to-\(L^2(\gamma_N)\) kernel
bound on \(|z|\le1\), and the first follows by contraction.
We integrate over \(0<t\le1\) with \(q=s-t\), using comparability
at bounded lags. The second bound is integrable for \(k\le3\).
For \(k\ge4\), splitting at \(t=N_s\) yields \(O(m_s)\).

For large lags, the unit-time Mehler kernel at \(X'\), as a function
of the observation point in \(L^2(\gamma)\), has norm
\(C\exp(e^{-1}|X'|^2/[4(1+e^{-1})])\).
Minkowski's inequality, Gaussian widening and nesting thus yield
\(\|P_1 S_q\|_2\lesssim\mu_{q-\log(1+e^{-1})}\lesssim\mu_q\).
The spectral gap for \(\mathcal L+1\) above degree two implies
\(\|e^tP_t\Pi_{>2} S_q\|_2\lesssim e^{-(t-1)/2}\mu_q\) for \(t\ge1\).
The backward kernels for degrees zero and one have exponential
decay and pair with sources of size \(O(\mu_q)\).
All these exponential convolutions are \(O(\mu_s)\), since
\(\mu_{s'}/\mu_s\lesssim_\eta e^{\eta|s'-s|}\) for any fixed \(\eta>0\)
by Lemma~\ref{lem:mass}. The stable initial data and cutoff-equation
errors contribute \(O((1+s)e^{-s/2})\). Thus
\begin{equation}\label{eq:mixed-nonneutral}
 \|(I-\Pi_2)\widehat Z_s\|_2\lesssim m_s.
\end{equation}
The tube bound and Gaussian widening bound the derivatives by
\(O(N_s\mu_s+r)\) and \(O(\sqrt{N_s}\mu_s+r)\) for the trace-free
normal and mixed neutral coefficients. Integrating from their zero
limits with \(-N_s'\asymp\mu_s\) yields the last two polynomial
errors in \eqref{eq:shared-outer-trace}, leaving its indicated neutral
quadratic.

For the pointwise estimate, use Duhamel's formula on the nonneutral
part over a lag \(T\). Since \(e^{-T}|X|^2\lesssim1\), the data at
the earlier time contribute \(O(e^Tm_s)\). The neutral projection
of the source contributes \(O(\mu_s(1+|X|^2)T)\), and the smooth
and cutoff errors are \(O(e^{-cs})\). On an enlarged polynomial
window and for \(0\le t\le T\), the tube bound at \(s-t\) yields
\[
 \tfrac12 e^{-t/2}\rho
 \le |z'-e^{-t/2}z|+C\sqrt{N_s}|y'-e^{-t/2}y|
\]
on the contact set. This uses \(e^{t/2}\lesssim1+|y|\) and the assumed
gap between the tubular radius and \(\rho\). If the observation
window has exponent \(B\), use the tube estimate on a source window
of exponent \(B+1\). The Mehler center remains \(O(s^B)\), and the
Gaussian displacement to the complement contributes an \(O(e^{-cs})\)
tail even after integrating the \(O_B(\log s)\) lags.
Use half the Mehler exponential for this displacement and the
rest for the fiber volume bound. The source contribution is
bounded up to an exponentially small tail by
\[
 C\mu_s\int_0^T e^t (t\wedge1)^{-k/2}
 (1+e^{-t}|y|^2)^{k/2}e^{-c e^{-t}\rho^2/(t\wedge1)}\,\dd t.
\]
For \(t\le1\) use \(v=\rho^2/t\) to obtain
\(C(1+|y|^2)^{k/2}\Phi_k(\rho)\) for the integral on that interval.
For \(t\ge1\) the constant term contributes \(O(e^T)\), and the
other contributes \(O(|y|^2T)\) if \(k=2\) or \(O(|y|^k\rho^{2-k})\) by
\(v=e^{-t}\rho^2\) if \(k>2\). These are the terms of
\eqref{eq:shared-outer-trace}.
\end{proof}
\begin{lemma}\label{lem:bracket-moments}
Let \(m=k/2\), \(d_k=(4\pi)^{-m}|\mathcal E_1|\), and set
\(\varepsilon_s=N_s/L_s\) if \(k=2\), or \(N_s\) if \(k\ge3\).
Suppose \(|h_s(Y)|\lesssim1+|Y|^2\) and, on every fixed window
\(|Y|\le\sqrt{A\log s}\), the contact fibers restricted to
\(|z|\le3s\) contain \(\sqrt{\varepsilon_s}\mathcal E_{h_s-\Delta_s}\)
when \(h_s\ge2\Delta_s\) and lie in
\(\sqrt{\varepsilon_s}\mathcal E_{(h_s)_++\Delta_s}\), with
\(0<\Delta_s\le e_s(1+|Y|^2)\), \(e_s=o(1)\).
For each fixed tangential polynomial \(P\) and \(M>0\), if
\(A=A(P,M,k)\) is sufficiently large, then for sufficiently large \(s\)
\begin{equation}\label{eq:bracket-moments}
 \langle\zeta\chi_s,P\rangle
 =d_k\varepsilon_s^m\bigl(\mathbb E[P(h_s)_+^m]
                       +O(e_s+\varepsilon_s+s^{-M})\bigr).
\end{equation}
At rank two, with \(b=(h_s)_+\) and \(\beta_Q\) from
Lemma~\ref{lem:ellipsoid-capacity}, one also has
\begin{equation}\label{eq:bracket-log-moments}
 \left\langle\zeta\chi_s,P\log(|z|/\sqrt{\varepsilon_s})\right\rangle
 =\frac{\varepsilon_s}{2}\left(\mathbb E[P b(\beta_Q+\log b)]
  +O\big(e_s(1+|\log e_s|)+\varepsilon_s+s^{-M}\big)\right).
\end{equation}
The expectations are tangential and \(b\log b=0\) at \(b=0\).
\end{lemma}

\begin{proof}
With \(Z=z/\sqrt{\varepsilon_s}\), we freeze the normal density at
zero and integrate over \(\sqrt b\,\mathcal E_1\). Scaling the
ellipsoid yields volume \(|\mathcal E_1|b^m\) and, at rank two,
logarithmic integral \(2\pi b(\beta_Q+\log b)\). Replacing this
ellipsoid by the actual fiber incurs an error bounded by the
absolute integral over the layer between the two comparison
ellipsoids. For the constant weight this is
\(O(\Delta_s(b+\Delta_s)^{m-1})\). For the logarithm use
ellipsoid polar coordinates \(Z=\sqrt u\,\omega\) with
\(\omega\in\partial\mathcal E_1\), so the error is bounded by
\(C\int_I(1+|\log u|)\,\dd u\), with
\(I=[(h_s-\Delta_s)_+,b+\Delta_s]\) and lower endpoint zero
if \(h_s<2\Delta_s\). The integral is
\(O(\Delta_s(1+|\log\Delta_s|+\log(2+b)))\).
With \(H=e_s(1+|Y|^2)\), the negative logarithm in this bound is
controlled using \(\sup_{0<t\le H}t\log_+(1/t)\le
H(1+\log_+(1/H))\). The remaining factors are Gaussian integrable
with any fixed polynomial weight.
The density error is \(O(\varepsilon_s)\) after tangential
integration, since \(|1-e^{-\varepsilon_s|Z|^2/4}|\lesssim
\varepsilon_s|Z|^2\) and \(b+\Delta_s\lesssim1+|Y|^2\).
These estimates yield the stated errors on the Gaussian window.
On the remaining polynomial window, the volume and tube bounds of
Lemma~\ref{lem:mass} introduce only polynomial factors in \(|Y|\)
and \(s\) in the same units. For the logarithm, its integral on
\(|Z|\le1\) is bounded and its magnitude on the rest of the tube
is at most \(C(1+\log L_s+\log(2+|Y|))\).
The choice of \(A\) absorbs those factors. Beyond the polynomial window
the Gaussian tail dominates the mass scales and the logarithm,
using its local integrability at \(Z=0\).
\end{proof}

\subsubsection{Contact fibers on polynomial windows}

We now identify the ellipsoids that enter the moment estimates.
The comparison uses the outer trace on a normal sphere, with the
tangential radius chosen to control the variation of the height.

\begin{lemma}\label{lem:mixed-brackets}\label{lem:newton-window-comparison}
Fix a polynomial window \(|Y_0|\le s^B\), put \(H=\overline h_s(Y_0)\)
and \(Q=1+|Y_0|^2\). The comparison of
Lemma~\ref{lem:profile-cylinder} holds with \(\sigma=\varepsilon_s\)
and the following normal radii and tolerances:
\[
 \begin{array}{c|cc}
 &R&d\\ \hline
 k=2&L_s^{-D}&C_BQ\log L_s/L_s\\
 k\ge3&N_s^{1/4}\sqrt\Lambda&\Lambda s^{-\xi/2}
 \end{array}
\]
At rank two first choose \(D>4B+10\), then \(C_B\) sufficiently
large, allowing dependence on \(D\), and write \(\Delta_s(Y_0)=d\).
At Newtonian ranks \(\xi=1/(16k)\). For each center choose
\(\Lambda\ge1\) with \(Q\lesssim s^\xi\Lambda\) and
\(\Lambda\lesssim Q\), with fixed comparison constants. Hold
\(\Lambda\) fixed throughout that comparison cylinder.
In particular on the independent normal window \(|z|\le s^B\)
the contact fiber is bracketed by the scaled ellipsoids of heights
\(H-d\) (if \(H\ge2d\)) and \(H_++d\).
When \(H\) is bounded below and \(d/H\to0\), the slice at length
\(\sqrt{\varepsilon_s H}\) and height \(\varepsilon_s H\)
converges to \(W_1\) on each fixed normal box. Beyond a fixed
dilation of the outer ellipsoid one has \(U_s(Y_0,z)\gtrsim |z|^2\)
on the same window.
\end{lemma}

\begin{proof}
Abbreviate \(N=N_s\), \(L=L_s\). Use tangential radius \(a=\sqrt R\)
at rank two and \(a=Rs^\xi\) otherwise. Then \(a=o(\sqrt Q)\),
\(\sqrt{NQ}=o(R)\), and the height variation is \(O(a\sqrt Q+a^2)\).
Combine \eqref{eq:shared-outer-trace} with the large-radius profile
expansions of Lemmas~\ref{lem:ellipsoid-model}
and \ref{lem:ellipsoid-capacity}.

At rank two the normal trace of \(U_s-(p-NH)\) contributes
\(O(\varepsilon_s Q\log L)\), including the height variation.
For each height used, \(d\le b_\pm\lesssim Q\).
On \(|z|=R\), homothety and \eqref{eq:mixed-log-model} yield
\[
 P_b=p-Nb+\varepsilon_s b(-2\log R-\log L+\log b+\beta_Q)
          +O(\varepsilon_s^2 b^2/R^2).
\]
Here \(|\log b|=O(\log L)\) and \(\varepsilon_s b/R^2=o(1)\)
uniformly in the window. The same trace error bounds
\(P_{b_\pm}\) when \(C_B\) is chosen sufficiently large after \(D\).
At Newtonian ranks, the source and profile tails contribute
\(O(N^{(k-2)/4}(Q/\Lambda)^{k/2})\) in units of \(N\Lambda\).
The other trace errors in these units are bounded by
\[
 C\left[\frac{a\sqrt Q+a^2}{\Lambda}+N^{1/2}
   +s^\xi\frac{m_s+\mu_s(1+\log s)}{N}
   +N^{3/2}+N^{3/4}s^{\xi/2}\right].
\]
All are \(o(s^{-\xi/2})\) by the mass law and \(Q/\Lambda\lesssim s^\xi\).
Thus the normal trace errors are at most \(Nd/4\) in both cases.

The height bound and the profile drop bounds
\(O(\varepsilon_s b_\pm L)\) and \(O(Nb_\pm)\) allow us to take
\(E=CNQ\) on the tangential side and \(M=O(R^2)\). On \(\{U_s>0\}\),
\(\Delta U_s-1=f_s-1+u_t-\mathcal R=O(N)\) by
\eqref{eq:anchor-inputs} and the mass law. The spatial Hessian
vanishes almost everywhere on \(\{U_s=0\}\), so \(\delta_0=O(N)\).
Hence \(A=o(1)\) and \(AM\lesssim E(R^2/a^2)+NR^2\).
At rank two \(AM/E=O(R)\) and \(AM/(Nd)=o(1)\).
At Newtonian ranks these ratios are bounded by
\(C(s^{-2\xi}+N^{1/2})\) and \(C(s^{-\xi}+N^{1/2})s^{\xi/2}\),
respectively. Lemma~\ref{lem:profile-cylinder} therefore applies.
Homothety yields the profile limit, and the exterior bound extends
from the comparison ball
to the full normal window by \(NQ=o(R^2)\) and the quadratic
height estimate.
\end{proof}

\subsubsection{Rank-two mass asymptotics}

Integration of the ellipsoid bounds against degree-two Gaussian
polynomials determines an evolution equation for the leading tangent
moment. Its sign controls the positive spectrum.

For \(P=1\) or an entry of \(K_T\), put
\(\mu_P=\langle\zeta(rX)\chi_s,P\rangle\).
Lemmas~\ref{lem:mixed-brackets} and \ref{lem:bracket-moments} yield
\begin{equation}\label{eq:log-contact-mass}
 \mu_P=\varepsilon_s\bigl(\mathbb E[P(\overline h_s)_+]+O(L_s^{-1}\log L_s)\bigr).
\end{equation}
Here the bracket can be used with \(B=2\), and \(d_2=1\) since
\(|\mathcal E|=4\pi\). The expectations are taken on the full tangent space.

\begin{lemma}\label{lem:rank-two-positive-part}
The positive spectral part of \(\overline C_s\) tends to zero.
\end{lemma}

\begin{proof}
Combine the neutral equations \eqref{eq:full-tangent-drift}
and Lemma~\ref{lem:mass} with \eqref{eq:log-contact-mass} to obtain
\[
 2L_s \overline C_s'=\overline C_s\mathbb E[(\overline h_s)_+]-\mathbb E[K_T(\overline h_s)_+]
               +O(L_s^{-1}\log L_s).
\]
The errors \(L_s\mu_s=O(N_s)\) and \(L_s r/N_s=o(L_s^{-1})\)
fit the remainder by the mass law. The moments are locally
absolutely continuous.

In an orthonormal eigenframe of \(\overline C_s\) the leading matrix on
the right is diagonal by symmetry. For an eigenvalue \(c_i\),
Gaussian integration by parts yields
\(\mathbb E[(K_T)_{ii}(\overline h_s)_+]=c_i\mathbb E[y_i^2\1_{\{\overline h_s>0\}}]\).
Since \(\mathbb E \overline h_s=\mathbb E y_i^2=2\), the diagonal entry equals
\[
 c_i\left(\mathbb E[(\overline h_s)_-]
                   +\mathbb E[y_i^2\1_{\{\overline h_s\le0\}}]\right).
\]
If \(c_i\ge\delta>0\), then large \(|y_i|\) and bounded other
coordinates make \(\overline h_s<0\) on a fixed set of positive Gaussian
measure, since \(\|\overline C_s\|\) is bounded. This bounds the displayed
entry below by a positive constant depending on \(\delta\).
For sufficiently late \(s\), the derivative of the largest
eigenvalue is therefore bounded below by \(c_\delta/L_s\) whenever
that eigenvalue is at least \(\delta\). At multiplicities the
estimate holds on its entire eigenspace. If the eigenvalue reaches
\(2\delta\) for large \(s\), absolute continuity keeps it above
\(\delta\), and \(\int^\infty L_s^{-1}\,\dd s=\infty\) contradicts
boundedness. Let \(\delta\downarrow0\).
\end{proof}

\begin{corollary}\label{cor:rank-two-normal-constant}
At a singular point of intermediate rank \(k=2\), in the similarity
parameter \(s=-2\log r\),
\[
 \frac{\mu_sL_s}{N_s}\longrightarrow2,
 \qquad
 \frac{L_s^2}{s}\longrightarrow2 .
\]
Consequently the Gaussian second-order height \(a(r)\) of
Proposition~\ref{prop:higher-clearing} satisfies
\[
 \frac{\log(1/a(r))}{\sqrt{\log(1/r)}}\longrightarrow2.
\]
\end{corollary}

\begin{proof}
The bound \(2+\tr\overline C_s\ge b_0>0\) implies
\[
 (\overline h_s)_-\le \tfrac12\|(\overline C_s)_+\||y|^2,
 \qquad \mathbb E \overline h_s=2 .
\]
By Lemma~\ref{lem:rank-two-positive-part},
\(\mathbb E[(\overline h_s)_-]\to0\). It follows from
\eqref{eq:log-contact-mass} with \(P=1\) that
\(\mu_s/\varepsilon_s\to2\).

Since \(N_s'=-\mu_s/2+O(N_s\mu_s+r)\),
\[
 (L_s^2)'=\frac{\mu_sL_s}{N_s}
           +O(L_s\mu_s+L_s r/N_s)\longrightarrow2
\]
almost everywhere. Both error terms tend to zero by the mass and
subpower bounds. Integration yields \(L_s^2/s\to2\), and the
height limit follows from \(a(r)\asymp N_s\).
\end{proof}

\subsubsection{The Gaussian drift in all normal ranks}

The following Gaussian identity treats the logarithmic law at rank
two and the Newtonian law at higher ranks in the same form. We use its
trace to control the negative spectrum once the positive part is small.

Put \(m=k/2\), \(K=I-yy^{\mathsf T}/2\), \(h=k+\tr(CK)\) for
\(y\sim N(0,2I_d)\), and let \(c_i\) be the eigenvalues of \(C\).
Assume \(\|C\|\lesssim1\) and \(b=k+\tr C\ge b_0>0\).
Define the drift
\[
 G(C)=C\mathbb E[h\Phi'(h)]-m\mathbb E[K\Phi(h)],\qquad
 \Phi(t)=
 \begin{cases}t_+(\log(t_+/2)-1),&k=2,\\ t_+^m/m,&k\ge3,\end{cases}
\]
with the entropy value zero at the origin.

\begin{lemma}\label{lem:gaussian-least-mode}
The matrix \(G(C)\) is diagonal in each eigenbasis of \(C\).
For \(c_i>0\) one has \(G_i\gtrsim c_i^2\) if \(k\ge3\), and
\(G_i\ge0\) if \(k=2\) and \(\|C_+\|\) is sufficiently small.
For \(C\le0\) one has
\begin{equation}\label{eq:gaussian-least-mode}
 \tr G(C)=(k+\tr C)\sum_i c_i^2\mathbb E[y_i^2\Phi''(h)]
          \gtrsim \|C\|_F^2.
\end{equation}
\end{lemma}

\begin{proof}
Reflection eliminates the off-diagonal entries. For rank two, put
\(P=\|C_+\|\). When \(h\le b_0/2\), some \(c_lX_l\), with
\(X_l=y_l^2/2\) and \(c_l>0\), is at least \(b_0/(2d)\).
For \(P>0\) its density there, also after fixed polynomial weighting,
is \(O(e^{-c/P})\). Conditioning on the other coordinates and using
\(h\) as the integration variable shows that the substitution
\(\Phi'(h)\mapsto\log((h\vee (b_0/2))/2)\) in any fixed polynomially
weighted expectation introduces an error of \(O(e^{-c/P})\).
Here \(|\log h|\) is integrable on \((0,b_0/2)\), and on \(h\le0\)
the same event yields
the Gaussian tail bound. When \(P=0\), the two functions agree.
Gaussian integration by parts against \(\Phi\) yields
\[
 G_i=c_i(kD_i+\sum_l c_lD_l),\qquad
 \tr G=(k+\tr C)\sum_l c_lD_l,
 \qquad D_l=\mathbb E[K_{ll}\Phi'(h)].
\]

Each \(X_l\) has gamma law with shape \(1/2\) and scale \(2\).
Multiplying its density by \(X_l\) yields the gamma density with
shape \(3/2\), which is the law of \(X_l+V\) for an independent
gamma variable \(V\) with shape \(1\) and scale \(2\). Therefore
\[
 \mathbb E[K_{ll}\phi(h)]
   =\mathbb E[\phi(h)-\phi(h-c_lV)].
\]
For increasing \(\phi\) the expression on the right has the sign
of \(c_l\). If \(\phi'\) is bounded below on compact positive
intervals above \(b_0/2\), its magnitude is \(\gtrsim |c_l|\).
Indeed, restrict to a fixed small cube in \(y\) and a fixed short
positive interval for \(V\), on which \(h\) and \(h-c_lV\) stay
in one such interval. For \(k\ge3\), take \(\phi=\Phi'\) to get
\(c_lD_l\gtrsim c_l^2\), proving the Newtonian positive-eigenvalue
bound. For \(k=2\), the clipped logarithm yields, when \(c_i>0\),
\(G_i/c_i\gtrsim\|C\|_F^2-O(e^{-c/P})\ge0\) for small \(P\).
On \(C\le0\), \(h\ge b_0\), so another Gaussian integration by parts
yields \(D_l=c_l\mathbb E[y_l^2\Phi''(h)]\).
The same cube bounds these expectations below and proves
\eqref{eq:gaussian-least-mode}.
\end{proof}

\begin{corollary}\label{cor:spectral-trace}
Let \(C_s\) be bounded symmetric matrices with
\(k+\tr C_s\ge b_0>0\) and \(\|(C_s)_+\|\to0\).
Suppose a locally absolutely continuous scalar \(q(s)\) obeys
\[
 q(s)-\tr C_s\longrightarrow0,\qquad
 q'(s)=\omega_s\bigl(\tr G(C_s)+o(1)\bigr),\qquad
 \omega_s>0,\quad \int^\infty\omega_s\,\dd s=\infty.
\]
Then \(C_s\to0\).
\end{corollary}

\begin{proof}
For each \(\delta>0\), on \(q\le-\delta\) and for sufficiently large
\(s\), compactness, continuity of \(G\) at negative semidefinite
matrices, and
\eqref{eq:gaussian-least-mode} imply \(q'\ge c_\delta\omega_s\).
Continuity follows by dominated convergence in the defining
expectations, with \(t\Phi'(t)\) defined by continuity at zero.
Indeed every limit matrix there is negative semidefinite with
trace at most \(-\delta/2\). Absolute continuity rules out a
downward crossing of \(-\delta\), and the divergent integral
rules out staying below it. Thus \(\liminf\tr C_s\ge0\).
As \((C_s)_+\to0\), the negative spectrum also tends to zero.
\end{proof}

\subsubsection{Logarithmic tests at rank two}

At rank two we refine the leading mass law with radial logarithmic
tests. The distributional identities below account for the trace
on the central fiber and for the leading contribution of the contact
set. We use the normalizations
\begin{equation}\label{eq:rank-two-log-normalization}
 \begin{gathered}
 \kappa_{\mathcal E}=\log4-\gamma_{\rm E}-\beta_Q-1,\qquad
 d_s=-\log(2\varepsilon_s)+\kappa_{\mathcal E},\\
 x=|z|^2/4,\qquad R_2=-\log x-\gamma_{\rm E},
 \qquad R_0=(1-x)R_2-1-x .
 \end{gathered}
\end{equation}
Here \(d_s\) is positive for sufficiently large \(s\).

\begin{lemma}\label{lem:rank-two-scalar-test}
In the normal Gaussian pairing, with \(\delta_0^{\gamma_N}\) denoting
evaluation at zero, one has
\[
 \mathcal L_N R_2=1-\delta_0^{\gamma_N},\qquad
 (\mathcal L_N+1)R_0=1-x-\delta_0^{\gamma_N}.
\]
Both \(R_0\) and \(K_TR_2\) are orthogonal to the degree-two Hermite
modes. The scalar moment \(B_s=\langle\widehat Z_s,R_0\rangle\) satisfies
\begin{equation}\label{eq:rank-two-scalar-test}
 B_s'=-2N_s-\int\widehat Z_s(y,0)\,\dd\gamma_T
                    +\langle\zeta\chi_s,R_0\rangle+O(r).
\end{equation}
\end{lemma}

\begin{proof}
For the radial Gaussian law \(e^{-x}\dd x\), the normal generator is
\(e^x\partial_x(xe^{-x}\partial_x)\). The flux \(-e^{-x}\) of \(R_2\)
and the product rule yield the two distributional identities.
Orthogonality follows from \(\int x^jR_2e^{-x}\dd x=0,-1,-3\)
for \(j=0,1,2\). We test against \(\widehat Z_s\) by integrating
outside \(|z|=a\) and taking \(a\downarrow0\). The gradient boundary
term is \(O(a|\log a|)\), and the central trace follows by continuity.
The moments are locally absolutely continuous in \(s\). Testing
\eqref{eq:mixed-cutoff-perturbation} with \(R_0\) yields
\eqref{eq:rank-two-scalar-test}, using \(\langle\widehat Z_s,1-x\rangle=-2N_s\).
\end{proof}

\subsubsection{Full tangential logarithmic moments at rank two}

The logarithmic tests yield the next term in the scalar mass law
and the evolution of the full tangent matrix. We use the moments of
\eqref{eq:full-tangent-moment} at \(k=2\) and abbreviate \(C=\overline C_s\),
\(h=\overline h_s\), \(K=K_T(y_T)\), \(N=N_s\), \(L=L_s\), and
\(\varepsilon=\varepsilon_s\). The full moment bounds and the
rank-two mass law imply \(\|C\|\lesssim1\), \(2+\tr C\ge b_0>0\),
\(L'\asymp L^{-1}\), and \(L^2\asymp s\).

We use \(G,\Phi\) from Lemma~\ref{lem:gaussian-least-mode} with
\(k=2\) and take all expectations over the full tangent space.
Let \(C_+\) and \(C_-\) denote the positive and signed negative
spectral parts of \(C\). Lemmas~\ref{lem:mixed-brackets} and
\ref{lem:bracket-moments} apply with the full height and
\(e_s\lesssim L^{-1}\log L\).
Since \(R_2-d_s=\beta_Q+1+\log2-2\log(|z|/\sqrt\varepsilon)\)
and \(R_0=R_2-1+O(x(1+|\log x|))\), the mass and logarithmic
moments yield
\begin{equation}\label{eq:normalized-log-contact}
 \left\langle\zeta(rX)\chi_s,
  \begin{pmatrix} R_0-d_s\\ K(R_2-d_s)\end{pmatrix}\right\rangle
 =-\varepsilon
  \begin{pmatrix}\mathbb E[h\Phi'(h)]\\ \mathbb E[K\Phi(h)]\end{pmatrix}
   + O(\varepsilon L^{-1}\log^2 L).
\end{equation}
In the first component \(h\Phi'(h)=h_+\log(h_+/2)\), with zero
value for \(h\le0\). The last radial error contributes
\(O(N(1+L)\varepsilon)\) by the tube, area and Gaussian tail bounds.

Put
\[
 B=\langle\widehat Z_s,R_0\rangle,\qquad D=\langle\widehat Z_s,KR_2\rangle,\qquad
 v_P=\int P \widehat Z_s(y_T,0)\,\dd\gamma_T .
\]
By Lemma~\ref{lem:rank-two-scalar-test}, both tests are orthogonal to
degree two, so \(|B|+\|D\|=O(\varepsilon)\) by \eqref{eq:mixed-nonneutral}.

Define the corrected scalar and matrix by
\begin{equation}\label{eq:matrix-corrected}
 n_s=N+B/(2d_s),\qquad
 \widetilde C=\frac{NC+D/(2d_s)}{n_s}
             =C+\frac{D-BC}{2d_sN+B}.
\end{equation}
Write \(A=(N,M_s)\), \(J=(B,D)\), and \(v=(v_1,v_K)\).
Testing as in Lemma~\ref{lem:rank-two-scalar-test} also with \(KR_2\)
yields \(J'=-2A-v+\langle\zeta\chi_s,(R_0,KR_2)\rangle+O(r)\).
The neutral equation for \(A'\) cancels the constant \(d_s\) in
\eqref{eq:normalized-log-contact}, with error \(O(d_s(N\mu_s+r))\).
Also \((1-d_s')J/d_s=O(\varepsilon/L)\). Thus
\begin{equation}\label{eq:matrix-normalized-log-pair}
 2d_s(\partial_s+1/d_s)(n_s,n_s\widetilde C)
 =-v-\varepsilon\bigl(\mathbb E[h\Phi'(h)],\mathbb E[K\Phi(h)]\bigr)
    +O(\varepsilon L^{-1}\log^2 L).
\end{equation}
Subtracting \(\widetilde C\) times the scalar component and using
\(n_s/N=1+O(L^{-2})\), \(\widetilde C-C=O(L^{-2})\) and
\(v_1,v_K=O(N)\), we obtain
\begin{equation}\label{eq:matrix-drift-closed}
 2Nd_s\widetilde C'=Cv_1-v_K+\varepsilon G(C)
                           +O(\varepsilon L^{-1}\log^2L).
\end{equation}

\begin{lemma}\label{lem:rank-two-full-spectral-decay}
At rank two the full tangent moment satisfies
\(\overline C_s\to0\) and
\(\|(\overline C_s)_+\|\lesssim L_s^{-1/2}\log L_s\). The corrected
mass in \eqref{eq:matrix-corrected} satisfies
\(n_s'+n_s/d_s=o(N_sL_s^{-2})\).
\end{lemma}

\begin{proof}
We first quantify the decay \(C_+\to0\) of
Lemma~\ref{lem:rank-two-positive-part}.
On \(|y_T|\le\sqrt{A\log L}\), the inner ellipsoid bound implies
\(\widehat Z_s(y_T,0)>0\Rightarrow h<2\Delta_s\), so
\(h\lesssim_A L^{-1}(1+\log L)^2=o(1)\) there. Since
\(2+\tr C_-\ge b_0-o(1)\), on this set we have
\[
 \tr(C_+K)=h-2-\tr(C_-K)\le h-2-\tr C_-\le-b_0/2,
 \qquad \tr(C_+C)\ge0.
\]
As \(\widehat Z_s(y_T,0)\ge0\), the contribution from this window
to the pairing with \(Cv_1-v_K\) is nonnegative. For fixed \(M\)
and sufficiently large \(A\), on
\(\sqrt{A\log L}<|y_T|\le s\), the contact-mass lemma bounds the
center trace by \(CN(1+|y_T|)^2\), so its fixed polynomially weighted
Gaussian tail is \(O(NL^{-M})\). Beyond \(s\), the bounded physical
pressure and the cutoff bound the tail by \(O(e^{s-cs^2})\).
Combining these estimates with the sign of the Gaussian drift
from Lemma~\ref{lem:gaussian-least-mode}, we obtain
\[
 \langle C_+,Cv_1-v_K\rangle\ge-O(NL^{-M}),\qquad
 \langle C_+,G(C)\rangle\ge0 .
\]
Nonexpansiveness yields \(\|\widetilde C_+-C_+\|_F=O(L^{-2})\),
and hence \(\widetilde C_+\to0\). The pairing errors are
\(O(NL^{-2})\) and \(O(L^{-2})\), the latter multiplied by
\(\varepsilon_s\) in the drift equation. After division by \(Nd_s\)
these contribute \(O(L^{-3})\). Equation
\eqref{eq:matrix-drift-closed} and \(L'\asymp L^{-1}\) now imply
\[
 (\|\widetilde C_+\|_F^2)'\ge-CL^{-3}\log^2L
 \quad\Longrightarrow\quad
 \|\widetilde C_+\|_F^2\lesssim \int_L^\infty u^{-2}\log^2u\,\dd u
 \lesssim L^{-1}\log^2L .
\]

To control the negative spectrum, observe that on the same window
\(h\ge b_0-\|C_+\||y_T|^2/2=b_0-o(1)>2\Delta_s\).
The inner ellipsoid bound therefore implies \(\widehat Z_s(y_T,0)=0\)
there, so \(|v_1|+\|v_K\|=O(NL^{-M})\).
The trace of \eqref{eq:matrix-drift-closed} now has the form in
Corollary~\ref{cor:spectral-trace}, with \(q=\tr\widetilde C\),
\(\omega_s=1/(2L d_s)\asymp L^{-2}\), and error in the parentheses
\(O(L^{1-M}+L^{-1}\log^2L)=o(1)\). Thus \(C\to0\), since \(C_+\to0\).
Finally, \(h(y_T)\to2\) with a uniform quadratic bound, and
\(t\Phi'(t)\) is continuous at zero and vanishes at two. Dominated
convergence and the small central trace in the scalar component of
\eqref{eq:matrix-normalized-log-pair} yield
\(n_s'+n_s/d_s=o(N_sL_s^{-2})\).
\end{proof}

\begin{lemma}\label{lem:rank-two-ellipse-constant}
At rank two, the semiaxes \(a_1,a_2\) of \(\mathcal E_1\) satisfy
\(a_1a_2=4\). The eigenvalues of \(Q_N\) in the corresponding axes
are \(a_2/(a_1+a_2)\) and \(a_1/(a_1+a_2)\), and
\[
 \beta_Q=2\log((a_1+a_2)/2)-1,\qquad
 e^{\kappa_{\mathcal E}-1}=4\det Q_N\,e^{-1-\gamma_{\rm E}}.
\]
\end{lemma}

\begin{proof}
The area formula in Lemma~\ref{lem:ellipsoid-model} implies
\(a_1a_2=4\), and the coefficient integrals in its proof identify
the two eigenvalues.
The angular average of \(\log|a_1\cos\phi+i a_2\sin\phi|\) is
\(\log((a_1+a_2)/2)\), by factoring out \((a_1+a_2)e^{i\phi}/2\)
and expanding the remaining logarithm. Integrating the radial
variable on the ellipse yields the stated \(\beta_Q\). Substitution
in \eqref{eq:rank-two-log-normalization} yields the constant.
\end{proof}

\begin{proposition}\label{prop:rank-two-thermal-prefactor}
At a rank-two singular point in the normalization of Section~\ref{sec:base},
one has
\begin{equation}\label{eq:rank-two-thermal-prefactor}
 \begin{gathered}
 c_2(Q_N)=4\det Q_N\exp(-1-\gamma_{\rm E}),\qquad\quad\\
 2\varepsilon_s\sim c_2(Q_N)e^{-\sqrt{2s}},\qquad
 \Theta_s\sim c_2(Q_N)\sqrt{2s}\, e^{-\sqrt{2s}}.
 \end{gathered}
\end{equation}
\end{proposition}

\begin{proof}
By Lemma~\ref{lem:rank-two-full-spectral-decay},
\(\Theta_s/N_s=2+\tr\overline C_s\to2\) and
\(n_s'+n_s/d_s=o(N_sL_s^{-2})\).

Set \(\widetilde L_s=\log(1/n_s)\) and \(c=\kappa_{\mathcal E}-\log2\).
Since \(\widetilde L_s=L+O(L^{-2})\) and \(d_s=L+\log L+c\),
\[
 \widetilde L_s'=\frac1{\widetilde L_s+\log\widetilde L_s+c}
                 +o(\widetilde L_s^{-2}).
\]
For \(F(x)=x^2/2+x\log x+(c-1)x\), it follows that
\((F(\widetilde L_s))'=1+o(\widetilde L_s^{-1})\). Integrating
with \(\widetilde L_s\asymp\sqrt{s}\) yields
\[
 s=\tfrac12 L^2+L\log L+(c-1)L+o(L),\qquad
 L+\log L=\sqrt{2s}+1-c+o(1).
\]
Thus \(2\varepsilon_s\sim e^{\kappa_{\mathcal E}-1}e^{-\sqrt{2s}}\)
and \(\Theta_s\sim2N=2L\varepsilon_s\). Lemma~\ref{lem:rank-two-ellipse-constant}
identifies \(e^{\kappa_{\mathcal E}-1}=c_2(Q_N)\).
\end{proof}
\subsection{Newtonian mass asymptotics}
\label{sec:newton-mass}

The logarithmic mass calculation at rank two has a Newtonian
counterpart for \(k\ge3\). At a singular point of intermediate rank
we set \(m=k/2\), use \(N_s\asymp s^{-2/(k-2)}\) and the full tangent
height \(\overline h_s\), and retain \(\xi=1/(16k)\) from
Lemma~\ref{lem:newton-window-comparison}.

\begin{proposition}\label{prop:newton-mass-asymptotics}
At every such point \(\overline C_s\to0\) and
\(\|(\overline C_s)_+\|=O(s^{-\xi/8})\).
For \(d_k=(4\pi)^{-m}|\mathcal E_1|\), one also has
\[
 \mu_s/N_s^m\longrightarrow d_k k^m,\qquad
 N_s^{1-m}/s\longrightarrow (m-1)d_k k^m/2 .
\]
\end{proposition}

\begin{proof}
For any fixed \(A\), Lemma~\ref{lem:newton-window-comparison} applies
with \(\Lambda=1\) on \(|Y|\le\sqrt{A\log s}\), since
\(Q=O_A(\log s)\lesssim s^\xi\). The independent normal window with
\(B=2\) contains \(|z|\le3s\), and the tube bound excludes contact
points outside the comparison ball
on this window, since \(\sqrt{N_s\log s}=o(N_s^{1/4})\).
With \(\Delta_s=s^{-\xi/2}\), we obtain the
brackets for \(\mathcal C_s(Y)=\{z:|z|\le3s,~U_s(Y,z)=0\}\):
\begin{equation}\label{eq:newton-fiber-brackets}
 \sqrt{N_s}\mathcal E_{\overline h_s-\Delta_s}\subset\mathcal C_s(Y)
       \quad(\overline h_s\ge2\Delta_s),\qquad
 \mathcal C_s(Y)\subset\sqrt{N_s}\mathcal E_{(\overline h_s)_++\Delta_s}.
\end{equation}

For \(P=1\) or an entry of \(K_T\), let
\(\mu_P=\langle\zeta\chi_s,P\rangle\).
Lemma~\ref{lem:bracket-moments} with \(e_s=s^{-\xi/2}\) yields
\begin{equation}\label{eq:newton-contact-moment}
 \mu_P=d_kN_s^m\bigl(\mathbb E[P(\overline h_s)_+^m]+O(s^{-\alpha})\bigr),
 \qquad \alpha=\xi/4 .
\end{equation}
The expectation is taken on the full tangent space.

Substitution into the neutral equations yields
\begin{equation}\label{eq:newton-matrix-drift}
 \overline C_s'=\tfrac{d_k}{2}N_s^{m-1}G(\overline C_s)+O(s^{-1-\alpha}),
\end{equation}
with \(G\) from Lemma~\ref{lem:gaussian-least-mode}.
Here \(M_s'=-\mu_{K_T}/2+O(r)\) and
\(N_s'=-\mu_1/2+O(N_s\mu_s+r)\), so the additional source errors fit
the remainder, using \(\mu_s=O(s^{-1-2/(k-2)})\) and
\(r/N_s=o(s^{-1-\alpha})\).
In the variable \(\omega=\log s\) we have \(sN_s^{m-1}\asymp1\).
The positive-eigenvalue drift in Lemma~\ref{lem:gaussian-least-mode}
then implies that the largest eigenvalue \(\lambda\) satisfies
\(\dd\lambda/\dd\omega\gtrsim\lambda^2\) above
\(C_0e^{-\alpha\omega/2}\) for large \(C_0\), including at
multiplicities. Crossing back below the decreasing barrier is
impossible, and remaining above it would force \(1/\lambda<0\).
Thus \(\|(\overline C_s)_+\|=O(s^{-\alpha/2})\).
The trace of \eqref{eq:newton-matrix-drift} allows us to apply
Corollary~\ref{cor:spectral-trace} to \(q=\tr\overline C_s\)
with weight \(d_k N_s^{m-1}/2\asymp s^{-1}\), yielding
\(\overline C_s\to0\). Consequently \eqref{eq:newton-contact-moment}
with \(P=1\) implies \(\mu_s/N_s^m\to d_k k^m\), and the scalar
neutral equation yields \((N_s^{1-m})'\to (m-1)d_k k^m/2\).
\end{proof}
\subsection{Gaussian reflections and tangential derivatives}
\label{sec:detector}\label{sec:r6-curved-detector}

The mass estimates control the pressure on similarity windows.
We now use reflection and tangential differentiation to identify
the directions in which the pressure varies little. Both central
reflection and reversal of the normal coordinates preserve the first
quadratic. For either reflection, let \(G_s\) be the pressure difference
in similarity units multiplied by \(\zeta(rX)\). For a tangent unit
vector \(e\), we instead consider the quotient
\[
 G_s(X)=\frac{\zeta(rX)}{r\ell}
      \bigl(u(rX+\ell e,-r^2)-u(rX,-r^2)\bigr),
      \qquad \ell/r\le1 ,
\]
and later let the fixed physical step \(\ell\) tend to zero.
The signed equation in both cases is
\begin{equation}\label{eq:signed}
 (\partial_s-\cL-a_0)G_s=S_s+\operatorname{div}F_s+E_s,
 \qquad a_0=\begin{cases}1&\text{reflection},\\
                         1/2&\text{quotient}.\end{cases}
\end{equation}
Here \(S_s\) is the contact difference with the averaged source
coefficient from Section~\ref{sec:normalized-comparison}, and includes the factor
\(r/\ell\) for a quotient. In particular \(G_s S_s=-|G_s|\,|S_s|\).
The errors are bounded by
\begin{equation}\label{eq:detector-residual}
 |F_s|\le Cr^2(1+|X|)^m,\qquad |E_s|\le Cr(1+|X|)^m .
\end{equation}

For reflections the fixed heat residual yields \(F_s=0\).
For quotients we first divide the pressure equation by its mass
and denote the effective spatial matrix by
\(\widetilde A=A_{\mathrm{eff}}\). Evaluated on the pressure, the
resulting drift, potential, and positive sink are locally Lipschitz
in space. We retain \(\widetilde A(rX,-r^2)\) on the quotient,
so the difference of spatial matrices multiplies the translated Hessian.
By \eqref{eq:anchor-inputs}, the symbol
difference divided by \(\ell\) is bounded by \(Cr(1+|X|)\) when
\(\ell/r\le1\). It multiplies a bounded physical Hessian, with
factor \(r\) in similarity units. The source and lower-order
differences are \(O(r(1+|X|)^m)\) in similarity units.
The product of the contact-indicator difference and the averaged
positive sink is \(S_s\), which has the stated sign. The remaining
perturbation takes the form
\[
 (\widetilde A-I):D^2G_s
 =\operatorname{div}\!\big((\widetilde A-I)\nabla G_s\big)
   -\big(\operatorname{div}_X\widetilde A\big)\cdot\nabla G_s .
\]
Here the contrast and its \(X\)-derivative are both bounded by
\(Cr^2(1+|X|)^2\), and \(|G_s|+|\nabla G_s|\lesssim 1+|X|\)
uniformly in the step
by spatial \(C^{1,1}\) and \(u(0,-r^2)=|\nabla u(0,-r^2)|=0\).
All commutators on the cutoff annulus satisfy
\eqref{eq:detector-residual}. Applying Kato's inequality first to the
actual operator of the quotient and then using the same divergence
decomposition yields
\begin{equation}\label{eq:r6-curved-kato}
 (\partial_s-\cL-a_0)|G_s|+|S_s|
    \le \operatorname{div}\widetilde F_s+\widetilde E_s ,
\end{equation}
with \(\widetilde F_s=(\widetilde A-I)\nabla |G_s|\) for a quotient,
zero for reflections, and the bounds \eqref{eq:detector-residual}.
Smooth convex approximations of the absolute value justify the
inequality in distributions at every fixed step.

Write
\[
 \omega_s=s^{-\theta_k},\qquad \theta_2=\tfrac12,\quad
 \theta_k=1\ \ (k\ge3),\qquad
 \Omega_k(s)=1+\int_1^s\omega_v\,\dd v .
\]

We call a tangent direction \emph{quiet} if its derivative satisfies
the reflection-scale bounds below, and \emph{active} otherwise.

\begin{lemma}\label{lem:detector}\label{prop:r6-curved-detector}
For either reflection, \(\|G_s\|_{L^2(\gamma)}
\le Cr e^{C\Omega_k(s)}\), and the physical reflection difference is
at most \(Cr^3e^{C\Omega_k(s)}\) on fixed polynomial similarity windows.
For a unit vector \(e\in T\), put \(D_s=\zeta(rX)\partial_eU_s\)
and \(m_s^{(1)}=\|\Pi_1 D_s\|_2\). At each singular point,
either \(e\) is quiet, in which case
\[
 \|D_s\|_2\le Cr e^{C\Omega_k(s)},\qquad
 |\partial_e u(rX,-r^2)|\le Cr^2e^{C\Omega_k(s)}
 \quad\text{on fixed polynomial windows}
 \tag{quiet}
\]
or \(e\) is active, in which case \(m_s^{(1)}\ge c e^{-C\sqrt s}\)
for sufficiently large \(s\) when \(k=2\), and
\(m_s^{(1)}\ge c s^{-C}\) when \(k\ge3\). The quiet directions
form a subspace \(W\), and uniformly for unit
\(e\in T\),
\(\|D_s\|_2\le C m_s^{(1)}+Cr e^{C\Omega_k(s)}\).
The active lower bound is uniform on compact sets of active
unit directions.
For active directions, the first-mode coefficient vector
\(\mathfrak a(s)\) obeys
\(|\mathfrak a(s')-\mathfrak a(s)|\lesssim_J\omega_s|\mathfrak a(s)|\)
for \(|s'-s|\le J\). Also
\(\|D_s-\Pi_1D_s\|_2\lesssim\sqrt{\omega_s}|\mathfrak a(s)|\).
These estimates are uniform on compact sets of active directions.
\end{lemma}

\begin{proof}
Let \(P_L=e^{L\cL}\) and \(r_s=e^{-s/2}\). For a lag \(L\ge1\)
within the range of \eqref{eq:r6-curved-kato}, Mehler comparison
and Cauchy--Schwarz yield
\begin{equation}\label{eq:detector-mehler}
 |G_s(X)|\lesssim
 e^{a_0L+Ce^{-L}|X|^2}\|G_{s-L}\|_2
 + r_s e^{(a_0+1)L}(1+|X|)^m .
\end{equation}
Indeed, \(P_L\) maps Gaussian \(L^2\) to the indicated pointwise
weight. At lag \(v\) the scalar error contributes
\(r_{s-v}(1+|X|)^m\).
Differentiating the Mehler kernel in its integration variable bounds
the divergence error by \(Cr_{s-v}^2(1-e^{-v})^{-1/2}(1+|X|)^m\).
Both time integrals with weight \(e^{a_0v}\) fit the stated bound.

For a fixed polynomial \(P\) vanishing in the normal variable to order
\(b=0\) or \(1\), and \(r_j=e^{-j/2}\), one has
\begin{equation}\label{eq:window}
 \int_j^{j+1}\int |P S_s|\,\dd\gamma\,\dd s
 \le C d_{b,j}\|G_{j-J}\|_2+Cr_j,\qquad
 d_{b,j}=\begin{cases}N_j^{b/2}/L_j& k=2,\\ N_j^{(k-2+b)/2}&3\le k<n,\end{cases}
\end{equation}
for a fixed \(J\). For a finite quotient we take \(\ell\le r(j+2)\)
so that the similarity step is at most one throughout \([j-J,j+2]\).
For each fixed \(\alpha>0\), we may take \(J\) large enough that
\eqref{eq:detector-mehler}, applied from \(j-J\), yields on \([j-1,j+2]\)
\[
 |G_s(X)|\le C_\alpha(\|G_{j-J}\|_2+r_j)e^{\alpha|X|^2}.
\]
We test Kato's inequality against a nonnegative spacetime cutoff.
After integration by parts, the bound on \(|G_s|\) supplies the
factor \(\|G_{j-J}\|_2+r_j\) in the integral against the adjoint
heat derivative of the cutoff.
We partition \(|X|\le R_j\) into unit tangential annuli, where
\(R_j=\sqrt{Bj}\) for \(k=2\) and \(R_j=\sqrt{B\log(2+j)}\)
for \(k\ge3\). By \eqref{eq:fibers} the source on the \(m\)-th
annulus is supported in \(|z|\le\rho_m=C\sqrt{N_j}(2+m)\).
Tangential shifts of size at most one only enlarge the fixed
constant. For each fixed \(k\), \(\sup_{m\le R_j}\rho_m=o(1)\).

A smoothed logarithmic cutoff for \(k=2\) is one on the tube, has
a radial logarithmic profile between \(2\rho_m\) and \(1/2\),
and vanishes outside the unit disk. Its normalization is
\(\log(1/\rho_m)\asymp L_j\). The function, gradient and
Laplacian have \(L^1\) norms \(O(L_j^{-1})\), with the Laplacian
supported in the inner and outer transition layers.
For \(k\ge3\) a scaled ball cutoff has corresponding total bound
\(O(\rho_m^{k-2})\). We multiply by a tangential annular cutoff,
a time cutoff for \(I_j=[j,j+1]\), and the bound \(C\rho_m^b(2+m)^C\)
for \(|P|\) on the tube. The Mehler bound with small \(\alpha\) and the
Gaussian weight make all annular polynomial factors summable.
Testing \(\operatorname{div}\widetilde F_s\) against \(\phi\) in
Gaussian measure pairs it with \(-\nabla\phi+X\phi/2\).
The sum of these contributions is \(O(r_j^2)\). A smooth
majorant of \(|P|\) on \(|X|\ge R_j\), supported outside
\(R_j/2\), bounds the tail by
\(O(e^{-cR_j^2})(\|G_{j-J}\|_2+r_j)\). This proves
\eqref{eq:window} for sufficiently large \(B\).
Spatial \(C^{1,1}\) regularity implies convergence of the quotients in
Gaussian \(L^2\) on each fixed enlarged interval, with error
\(O(\ell/r_s)\) for unit directions. We take this limit before
using the convolutions over unbounded intervals. The tested equations pass to the limit by shifting the
finite difference onto the test. The signed energy bounds pass by
weak lower semicontinuity.

For both applications, let
\(G_< =\Pi_{\le 2a_0}G\), \(G_>=G-G_<\), and \(F=(\|G\|_2^2+r^2)^{1/2}\).
The divergence residual contributes \(O(r^2)\) to each of the
low-degree Hermite projections. The same bound holds when testing
against \(G\) or \(G_>\), by their uniform polynomial and Gaussian
\(H^1\) bounds.
The tests use \(\langle G,S\rangle\le0\) and the gap \(1/2\) of
\(\cL+a_0\) on the higher modes. Since
\(F F'=\tfrac12(\|G\|_2^2)'-r^2/2\) and \(F\ge r\), the divergence
error contributes \(O(r)\) after division by \(F\) in the first bound:
\begin{align}
 F'+\tfrac12 F &\lesssim \|G_<\|_2+r,\label{eq:modal-energy}\\
 (\|G_>\|_2^2)' +\|G_>\|_2^2
     &\le 2|\langle G_<,S\rangle|+Cr\|G_>\|_2+Cr^2 .
       \label{eq:modal-high-energy}
\end{align}

The following estimate treats both reflections and directions with
exponentially small envelopes. Suppose all low coefficients vanish
at infinity and \(F\le C T\), where \(T=1\) or
\(T(s)=e^{-(s-s_0)/4}\). When \(T=1\), we require \(b=1\) in
\eqref{eq:window} for each neutral coefficient. Define
\[
 B(s)=r(s)e^{K(\Omega_k(s)-\Omega_k(s_0))},\qquad
 M_\varepsilon=\sup_{s\ge s_0}\frac{F(s)}{B(s)+\varepsilon T(s)}.
\]
This supremum is finite for \(\varepsilon>0\). We take \(K\) large
and then \(s_0\) large enough that \(K\omega_s\le1/4\).
For a low coefficient with eigenvalue \(\lambda\ge0\), we integrate
the coefficient equation backward from infinity with kernel
\(e^{-\lambda(v-s)}\). For \(s\ge s_0+J+2\), \eqref{eq:window}
then yields
\[
 \|G_<(s)\|_2\le C r(s)
       +M_\varepsilon\bigl(C\omega_s B(s)
                                  +\varepsilon\eta(s_0) T(s)\bigr),
 \qquad \eta(s_0)\longrightarrow0.
\]
Indeed, \(B(j-J)/B(s)\lesssim e^{-(j-s)_+/4}\) since the
logarithmic slope of \(B\) lies in \([-1/2,-1/4]\).
The analogous sum for \(T\) has an exponential kernel except
when \(T=1\) and \(\lambda=0\). In that case
\(\sum_{j\ge \lfloor s\rfloor}d_{1,j}\to0\) by Lemma~\ref{lem:mass},
since \(d_{1,j}\) decays at a stretched exponential rate at rank
two and is \(O(j^{-1-1/(k-2)})\) at Newtonian ranks.
The neutral integrals therefore converge absolutely.
All kernel constants here are independent of \(K\) and \(s_0\).

In the past convolution of \eqref{eq:modal-energy}, the contribution
of \(\omega_v B(v)\) is at most \(B(s)/K\) by integrating
\(\omega_v e^{-K(\Omega_k(s)-\Omega_k(v))}\). The contribution of
\(\eta(s_0) T(v)\) is at most \(4\eta(s_0)T(s)\).
The initial term and the convolution of \(r(v)\) are bounded by
\(C_{K,s_0} B(s)\), since \((1+s-s_0)e^{-K(\Omega_k(s)-\Omega_k(s_0))}\)
is bounded. The fixed initial interval is controlled directly.
Taking \(C/K+4C\eta(s_0)<1/2\) yields a uniform bound on
\(M_\varepsilon\). Letting \(\varepsilon\downarrow0\) yields
\(F(s)\lesssim r(s)e^{K\Omega_k(s)}\).

For reflections \(F\) is bounded and vanishes by first-blow-up
convergence. The central reflection has only degree one at low
orders, and the neutral degree-two modes of the normal reflection
have a normal factor. The endpoint estimate with \(T=1\) therefore
applies to both reflections.

For the tangential derivative let \(\mathfrak a(s)\) be the coefficient
vector in an orthonormal
basis of the first Hermite eigenspace. Its degree-zero term is
\(\Op(r)\) by Gaussian integration by parts and central reflection.
Applying \eqref{eq:window} to the neutral first-degree equation yields
\[
 \sup_{j\le t\le j+1}|\mathfrak a(t)-\mathfrak a(j)|
 \le C j^{-\theta_k} F(j-J)+Cr_j .
\]
With \(\delta=1/4\), define
\(B_i=\sup_{t\ge i_0}e^{-\delta|t-i|}F(t)\).
Summing the neutral equation between \(i\) and \(t\) under this
weight bounds the variation of \(\mathfrak a\) by
\(C\sup_{j\ge i_0}\omega_j B_i+C_{i_0}e^{-\delta i}\).
Indeed, the factors along the intervening unit windows obey
\(e^{-\delta|t-i|+\delta|j-i|}\le C e^{-\delta|t-j|}\).
The finite initial windows and the forcing have the exponential
bound. Convolution of \eqref{eq:modal-energy} from \(i_0\)
has kernel \(e^{-(1/2-\delta)(t-v)}\) after weighting, and the
degree-zero term is \(\Op(r)\). For \(i_0\) sufficiently large,
we absorb the term in \(B_i\) and obtain
\(B_i\le C|\mathfrak a(i)|+C_{i_0}e^{-\delta i}\). In particular
\begin{equation}\label{eq:gaussian-relative-increments}
 \sup_{i\le t\le i+1}|\mathfrak a(t)-\mathfrak a(i)|
 \le C\omega_i|\mathfrak a(i)|+C_{i_0}e^{-\delta i}.
\end{equation}
All constants and the initial value of \(s\) are uniform in the unit
direction.

For \(K_0\) and \(i\) sufficiently large we have
\(K_0(1-C\omega_i-e^{-\delta})\ge C_{i_0}\). Then the quantity
\(D_i=|\mathfrak a(i)|-K_0e^{-\delta i}\) satisfies
\(D_{i+1}\ge(1-C\omega_i)D_i\) for sufficiently large \(i\). A positive
\(D_i\) propagates forward and yields
\(|\mathfrak a(s)|\ge c e^{-C\Omega_k(s)}\), including between
consecutive integer values of \(s\) by \eqref{eq:gaussian-relative-increments}. A
strict crossing persists on a neighborhood of directions, so
a finite subcover yields uniformity on compact active sets.
If \(D_i\le0\) for every sufficiently large \(i\), the envelope
bound implies \(F=O(e^{-\delta s})\). The preceding estimate with
\(T(s)=e^{-(s-s_0)/4}\) then yields the quiet bound.

The quiet directions form a subspace by linearity. On the unit
sphere of its tangential orthogonal complement the active lower
bound is uniform. It absorbs the exponential error of the envelope
and of \eqref{eq:gaussian-relative-increments}. Thus \(F(t)\le
e^\delta B_i\lesssim|\mathfrak a(t)|\) on \([i,i+1]\),
and the relative coefficient increment there is \(O(\omega_i)\).
Summation over finitely many windows proves the estimate for bounded
lags. The uniform estimate for \(F\) follows by decomposing a unit
tangent direction into its quiet and active parts.

On an active window, \eqref{eq:window} bounds the integrated source
in \eqref{eq:modal-high-energy} by \(C\omega_i|\mathfrak a(i)|^2\)
using the envelope for the whole field and \(r_i\ll
\omega_i|\mathfrak a(i)|\). These energy bounds for the quotients
pass to the derivative on each finite interval. Since the
coefficient norm ratios at integer ages \(i,j\) are bounded by
\(C_\eta e^{\eta|i-j|}\) for every \(\eta>0\), convolution from
\(\lfloor j/2\rfloor\) bounds the squared higher-mode norm by
\(O(\omega_j|\mathfrak a(j)|^2)\). The initial term is exponentially
small compared with this bound. Adding the degree-zero term
\(\Op(r)\) proves the estimate for \(D_s-\Pi_1D_s\).

Taking \(L=1+2\log(2+|X|)\) in \eqref{eq:detector-mehler}
keeps \(e^{Ce^{-L}|X|^2}\) bounded. On fixed polynomial windows,
\(s-L=s-O(\log s)\), so the remaining lag factors contribute
only powers of \(s\), which are absorbed in \(e^{C\Omega_k(s)}\).
The desired pointwise estimates follow on returning to physical units.
\end{proof}

\begin{lemma}\label{lem:moment-transfer}
At a singular point of rank \(2\le k<n\), set
\[
 g_s=\zeta(rX)U_s,\qquad
 \cM_s=\tfrac12\int g_s(XX^{\mathsf T}-2I)\,\dd\gamma .
\]
Let \(W\subset T\) be the subspace of quiet directions, and
\(E=T\ominus W\). In the orthogonal splitting \(W\oplus E\oplus T^\perp\),
the off-diagonal blocks and the \(W\)-block of \(\cM_s\) are
\(\Op(r)\). Its normal block converges to \(2Q|_{T^\perp}\); its
\(E\)-block has reciprocal least singular value bounded by
\(C_\eta r^{-\eta}\) for every \(\eta>0\), as in
Lemma~\ref{lem:detector}. In particular, for every \(\eta>0\),
\begin{align}
 \|\partial_v g_s\|_2&\le C|\cM_sv|+\Op(r)|v|,\label{eq:increment-moment}\\
 |P_{W^\perp}v|&\le C_\eta r^{-\eta}
               \bigl(|\cM_s v|+\Op(r)|v|\bigr).\label{eq:quiet-inverse}
\end{align}
For some fixed \(A\) large and \(c_0>0\) small one also has
\begin{equation}\label{eq:moment-transfer}
 |\cM_sY|+\|\partial_Y g_s\|_2
 \le C\|g_s(\cdot+Y)-g_s(\cdot-Y)\|_{L^\infty(B_{2A})}
                +\Op(r)|Y|\qquad (|Y|\le c_0).
\end{equation}
In these estimates the errors denoted by \(\Op(r)\) can be bounded by
\(Cr e^{C\Omega_k(s)}\), and the factor in \eqref{eq:quiet-inverse}
by \(C e^{C\Omega_k(s)}\).
\end{lemma}

\begin{proof}
Gaussian integration by parts yields
\(\int X\partial_vg_s\,\dd\gamma=\cM_sv\), so the first Hermite
projection is \((\cM_sv/2)\cdot X\). By symmetry and quietness the
\(W\)-rows and columns are \(\Op(r)\), as are the mixed normal entries
by normal reflection. The normal-block limit follows from the first
blow-up. Thus on the unit sphere of \(E\) the active lower bound for
the full first-mode coefficient transfers to its \(E\)-component.
Inverting the two blocks proves \eqref{eq:quiet-inverse}, with
factor \(C e^{C\Omega_k(s)}\) by the active lower bound.
For tangential directions the uniform first-mode estimate in
Lemma~\ref{lem:detector} bounds the derivative by its moment
and the quiet-scale error. The normal derivative has bounded
\(L^2\) norm per unit direction, and the normal block is invertible.
Using the mixed-block errors \(Cr e^{C\Omega_k(s)}|v|\)
to separate the two moments proves \eqref{eq:increment-moment}.
The derivatives of the fixed physical cutoff contribute only a
Gaussian tail.

For \(|Y|\le c_0\) we average \(\partial_Yg_s(X+tY)\) over
\(-1\le t\le1\) and test against \(K_A=\chi_A X\gamma\).
Here \(\chi_A\) equals one on \(B_A\) and vanishes off \(B_{2A}\),
and \(\gamma(X)\) is the Gaussian density.
For \(|h|\le1\), the square of \(\nabla K_A(X-h)\) divided by
\(\gamma(X)\) is bounded by a fixed polynomial times
\(Ce^{-|X|^2/8}\), uniformly for \(A\ge1\).
Thus translation of \(K_A\) by \(tY\) changes it by \(O(|Y|)\)
in \(L^2(\dd X/\gamma(X))\), and replacement by \(X\gamma(X)\)
changes it by \(O(e^{-cA^2})\). We first choose \(A\) large and
then \(c_0\) small so that \eqref{eq:increment-moment} absorbs these
errors. The average equals half the symmetric difference, proving
\eqref{eq:moment-transfer}.
\end{proof}
\subsection{Secant and subspace stability in physical coordinates}
\label{sec:physical-detector}

At a singular point \(a=(x_a,t_a)\) of intermediate rank, let
\(W_a\) denote the image of the quiet subspace under the inverse
linearization of the normal chart. All projections in this subsection
are Euclidean orthogonal projections in physical coordinates.

\begin{lemma}\label{lem:physical-detector}
Let \(V_i=u_i/G_i(x,t,0)\), \(i=1,2\), be normalized pressures
in a common physical chart with singular points \((x_i,t_i)\)
of the same intermediate rank \(k\). Assume uniform bounds on the
single-point estimates of Lemmas~\ref{lem:detector}--\ref{lem:moment-transfer},
the \(C^2\) normal charts and their inverse linearizations, and
the positive multipliers, their reciprocals, and first spatial
derivatives. Suppose that at a common earlier time \(t_*\) one has
\(t_i-t_*\asymp r^2\) for both \(i\) and that
\(z=x_2-x_1\) is a sufficiently small multiple of \(r\).
Let \(E=\|V_1-V_2\|_\infty\) on a sufficiently large fixed multiple
of \(B_r(x_1)\) at time \(t_*\). Then
\begin{equation}\label{eq:physical-detector}
 \begin{aligned}
 |P_{W_1^\perp}z|&\le C\Lambda_k(r)(r^2+E/r),\\
 \|P_{W_1}-P_{W_2}\|&\le C\Lambda_k(r)(r+E/r^2)
                &&\text{if }\dim W_1=\dim W_2 .
 \end{aligned}
\end{equation}
Here \(\Lambda_k(r)=e^{C\Omega_k(|\log r^2|)}\), with the
constant in the exponent allowed to increase. On the logarithmically
enlarged ball at time \(t_*\) about \(x_i\), one has
\(|\partial_e V_i|\le Cr^2\Lambda_k(r)\) for unit \(e\in W_i\).
\end{lemma}

\begin{proof}
Let \(r_i=\sqrt{t_i-t_*}\asymp r\), and let \(\phi_i\) be
the normal chart centered at \(x_i\), with \(L_i=D\phi_i(x_i)\).
Nesting implies that both the pressure and its spatial gradient
vanish at \((x_i,t_*)\). The pressure and gradient are therefore
\(O(r^2)\) and \(O(r)\) on fixed multiples of \(B_r(x_i)\). Write \(\alpha_i(x)\) for the positive
multiplier from the gauged pressure to \(V_i\) at the fixed time \(t_*\).
Its spatial derivative is bounded uniformly on the local cylinders.
We take the discrepancy ball to contain the image
of \(B_{2A+c_0}\) in the similarity coordinates at \(x_1\) and its
physical translates by \(O(r)\), where \(A,c_0\) come from
\eqref{eq:moment-transfer}. For small \(r\), these balls lie inside
both logarithmically enlarged neighborhoods. At distance \(d=|x-x_i|\)
from \(x_i\), the reflected chart coordinates are opposite up to
\(O(d^2)\), and the multipliers at the reflected points differ by
\(O(d)\). The vanishing of the pressure and its gradient at \(x_i\)
yields respective bounds \(O(d^2)\) and \(O(d)\). The chart and multiplier
therefore add \(O(d^3)\) to the reflection error. For a quiet
derivative, \(D\phi_i(x)-L_i=O(d)\) and the differentiated
multiplier contribute \(O(d^2)\). Lemma~\ref{lem:detector} then
bounds the reflection differences by \(O(r^3\Lambda_k(r))\) and
the quiet derivatives by \(O(r^2\Lambda_k(r))\) on fixed multiples
of the \(r\)-balls. Enlarging by a fixed power of \(|\log r|\)
changes only the constant in the exponent of \(\Lambda_k\).

We write \(\Delta_w F(x)=F(x+w)-F(x-w)\) for the symmetric increment.
For \(Y=L_1w/r_1\) with \(|Y|\le c_0\), set \(x=\phi_1^{-1}(r_1X)\),
\(s_1=-2\log r_1\). The cutoff in \(g_{s_1}\) equals one on the
test ball and its shifts. There,
\[
 \Delta_Y g_{s_1}(X)=\frac{\Delta_w V_1(x,t_*)}{r_1^2\alpha_1(x)}+O(r).
\]
Indeed, the inverse images of \(r_1(X\pm Y)\) are \(x\pm w+O(r^2)\)
and \(\alpha_1(x\pm w)=\alpha_1(x)+O(r)\). By
\eqref{eq:moment-transfer} and \eqref{eq:quiet-inverse}, transforming
back by \(L_1^{-1}\) yields
\[
 |P_{W_1^\perp}w|\lesssim
 \Lambda_k(r)\left(r^2+r^{-1}\|\Delta_w V_1\|_\infty\right)
\]
with the norm over the image of the test ball at \(x_1\).
The bound on \(\|L_1\|\) and \(r_1\asymp r\) determine how small
\(|z|/r\) and the angular step \(\ell_0\) must be in this estimate.
This uses
\(\operatorname{dist}(w,W_1)\le\|L_1^{-1}\|
\operatorname{dist}(L_1w,L_1W_1)\), also for a nonorthogonal chart.

After translating \(x_1\) to the origin, let \(D=V_1-V_2\) and
let \(R_i\) be the central reflection differences of \(V_i\).
For \(w=z\) the identity
\[
 \Delta_z V_1(x)=D(x+z)-D(z-x)+R_2(x+z)+R_1(z-x)
\]
bounds the increment by \(2E+O(r^3\Lambda_k(r))\).
For the angle estimate we take \(w=\ell_0r e\) for each unit \(e\in W_2\)
and a fixed small \(\ell_0>0\). Comparing with \(V_2\) and integrating
\(\partial_e V_2\) along the segment from \(x-w\) to \(x+w\)
yields the same bound. Dividing by \(\ell_0 r\) and using
\(\|P_{W_1}-P_{W_2}\|=\|P_{W_1^\perp}P_{W_2}\|\)
when the dimensions agree proves the angle estimate. In both estimates fixed powers of \(\Lambda_k\)
are absorbed by increasing its exponent.
\end{proof}
\subsection{Two-center comparison at a common scale}\label{sec:terminal}

We next compare two translated pressures at a time preceding both
singular times. The pressure discrepancy on this common slice controls
the separation of the singular times through the forward growth estimate.

\begin{lemma}\label{lem:two-center-time}\label{lem:terminal-age}
Let \(V_1,V_2\) be nondecreasing normalized pressures obtained by
translating solutions of the same smooth law \eqref{eq:mother-normalized}.
Assume uniform local pressure and coefficient bounds on a common
enlarged cylinder from the comparison slice through the later singular
time. Suppose the clearing and secant estimates hold at the two
singular points of the same intermediate rank, with translated
coordinates \((0,0),(z,\sigma)\).
The translation arguments differ by \(O(h)\) in space and \(O(h^2)\)
in time, where \(h>0\) is the original spatial separation. Assume
\(|\sigma|+|z|^2\le c\tau\) for a sufficiently small
\(c>0\), and \(E\) bounds their discrepancy at time \(-\tau\) on
\(B_{C\sqrt{\tau\log(e/\tau)}}(0)\) for a sufficiently large fixed \(C\).
For \(\sigma\ne0\) one has
\[
 |\sigma|a_-(\sqrt{|\sigma|})\lesssim |z|^2+E+h\tau+\tau^2,
\]
where \(a_-\) is the normalized Gaussian height at the earlier singular point
from Proposition~\ref{prop:higher-clearing}.
If in addition \(h^L\lesssim\tau\lesssim h^2\) for fixed \(L>2\)
and \(|P_{W_a^\perp}z|\gtrsim |z|\) at the first singular point, then
\begin{equation}\label{eq:trial-residual}
 \frac{|z|}{\sqrt\tau}\lesssim_\varepsilon
 \tau^{-\varepsilon}(\sqrt\tau+E/\tau),\qquad
 |\sigma|^{1+\nu}\lesssim_\nu |z|^2+E+h\tau+\tau^2.
\end{equation}
In particular, \(E\lesssim h^\gamma\tau\), \(\gamma>0\), implies
\(|z|^2+|\sigma|\lesssim_\eta\tau^{1+\eta}\) for
\(0<\eta<\min(1,\gamma/L,1/L)\).
\end{lemma}

\begin{proof}
Under the transversality hypothesis, the secant estimate at
\(r=\sqrt\tau\) proves the spatial bound in
\eqref{eq:trial-residual}, including when \(\sigma=0\).
For \(\sigma\ne0\), index the two points in order of increasing time
as \((x_-,t_-),(x_+,t_+)\). Both time differences from \(-\tau\)
are comparable to \(\tau\), and the ball at that slice contains
the enlarged comparison ball about \(x_+\).
The pressure \(V_+(x_+,t)\) is zero up to \(t_+\) by nesting.
The normalized sink of the phase indicator is one. On the local
pressure range the coefficient differences, including those of
\(\partial_s\Gamma\), are \(O(h)\) by smoothness of the common law.
In Lemma~\ref{lem:mother-kato}, evaluated at \((x_-,t_+)\)
with \(D=\tau\) and \(M=2\), the coefficient differences and
displacement contribute \(O(h\tau)\) and \(O(|z|^2)\), respectively.
Thus \(V_-(x_-,t_+)\lesssim E+h\tau+\tau^2+|z|^2\).
The lower bound for this value is \(|\sigma|a_-(\sqrt{|\sigma|})\)
up to a fixed factor, by Proposition~\ref{prop:higher-clearing}
at radius \(\sqrt{2|\sigma|}\) and slow variation.

The time estimate follows from
\(a_-(\sqrt{|\sigma|})\gtrsim_\nu|\sigma|^\nu\).
If \(E\lesssim h^\gamma\tau\), then \(h\lesssim\tau^{1/L}\) and
\(|z|^2\lesssim_\varepsilon\tau^{1+\min(1,2\gamma/L)-2\varepsilon}\).
For any \(\eta<\eta'<\min(1,\gamma/L,1/L)\), we can choose
\(\varepsilon\) small enough that the right-hand side of the time estimate
is \(O(\tau^{1+\eta'})\). We then choose \(\nu\) small enough that
\((1+\eta')/(1+\nu)\ge1+\eta\).
\end{proof}
\subsection{Geometry from the quiet subspaces}

The secant bounds constrain the singular set along the quiet subspaces.
A translation in such a direction changes the pressure little on the
comparison slice, which yields the first improvement over quadratic
time separation.

\begin{proposition}\label{prop:mother-quiet-geometry}
Let \(u\) satisfy the pressure, coefficient and temperature hypotheses
of \eqref{eq:mother-model} on an interior neighborhood where
\(\mathcal J_u\ge-Cu_t\) in \(\{u>0\}\) and \(V_t\ge0\) for
the normalized pressure \(V=u/G(x,t,0)\). The same equation governs
the pressure near both singular points. Fix \(2\le k<n\), a quiet
dimension \(d\), and \(0<\epsilon<1\).
The part of the rank-\(k\) stratum on which \(\dim W_a=d\)
has a countable cover by bounded pieces with injective
spatial projection. On each piece, for \(h=|x_a-x_b|\),
\begin{equation}\label{eq:stationary-secants}
 \begin{aligned}
 |P_{W_a^\perp}(x_b-x_a)|&\le C_\epsilon h^{2-\epsilon},&
 \|P_{W_a}-P_{W_b}\|&\le C_\epsilon h^{1-\epsilon},\\
 |t_a-t_b|&\le C_\epsilon h^{3-\epsilon}.
 \end{aligned}
\end{equation}
The \(d=0\) pieces are singletons after refinement. For \(d>0\) the
spatial images lie in \(C^{1,\alpha}\) graphs of dimension \(d\)
for each \(0<\alpha<1\) after countable refinement, and the time image
has Hausdorff and packing dimension at most \(d/3\). The explicit
time bound is
\begin{equation}\label{eq:direct-time-logarithmic}
 |t_b-t_a|\le C h^3
 \begin{cases}
  \exp(C\sqrt{\log(e/h)}),&k=2,\\
  (\log(e/h))^C,&k\ge3.
 \end{cases}
\end{equation}
\end{proposition}

\begin{proof}
We localize the constants and radii on pieces of small diameter.
For \(t_a\le t_b\), the clearing estimate yields
\(\sigma=t_b-t_a\lesssim h^2\), including equality of the times
when \(h=0\). For \(h>0\) we take \(r=Kh\), with \(K\)
large enough for the secant estimate to apply and for
\(\sigma/r^2\) to fall below half the threshold in
Lemma~\ref{lem:two-center-time}. Since we compare two points of the same
pressure on the slice \(t_a-r^2\), the pressure discrepancy is zero.
Lemma~\ref{lem:physical-detector} bounds the secant by
\(Ch^2\Lambda_k(h)\) and the angle by \(Ch\Lambda_k(h)\).
Using the second quiet subspace to project the secant changes the
projection by at most \(h\) times the angle. If \(d=0\), the
secant estimate implies that sufficiently small pieces are singletons.

We compare \(V(x,t)\) with \(V(x+w,t)\), where
\(w=P_{W_a}(x_b-x_a)\). The translation moves the second point
to \(x_b-w\), leaving the difference \((z,\sigma)\) with
\(z=P_{W_a^\perp}(x_b-x_a)\). At the comparison time we write
\(w=P_{W_b}w+P_{W_b^\perp}w\). The derivative estimate at \(b\)
applies to the first part, and the angle estimate bounds the second by
\(|P_{W_b^\perp}w|\lesssim h^2\Lambda_k(h)\).
At time \(t_a-r^2\) the pressure and spatial gradient vanish at \(x_b\)
by nesting and nonnegativity. The bounded Hessian of \(V\) therefore
yields \(|\nabla V|\lesssim r\sqrt{\log(e/r)}\) on the larger
ball containing the translated segments. Integrating \(w\cdot\nabla V\)
along each segment yields
\[
 E\lesssim |w|r^2\Lambda_k(r)
      +|P_{W_b^\perp}w|r\sqrt{\log(e/r)}\lesssim h^3\Lambda_k(h),
\]
after increasing the exponent constant in \(\Lambda_k\). For
\(\sigma>0\), we shrink the piece until \(|z|^2/r^2\) is below
the other half of the threshold. Lemma~\ref{lem:two-center-time}
at \(\tau=r^2\) then yields
\[
 \sigma a_a(\sqrt\sigma)\lesssim
 |z|^2+E+hr^2+r^4\lesssim h^3\Lambda_k(h).
\]
For \(\sigma\ge h^3\) the mass law bounds the inverse height
by \(\Lambda_k(h)\) up to a fixed power, which is absorbed in
the constant of its exponent. The bound
\eqref{eq:direct-time-logarithmic} follows in both cases, since
\(\sigma<h^3\) already satisfies it.

The spatial graph assertion follows from Lemma~\ref{lem:compact-graph}
with a loss below \(1-\alpha\). On each graph,
\eqref{eq:time-cover-dimension} bounds the time dimension by
\(d/(3-\epsilon)\), so letting \(\epsilon\downarrow0\) proves
the asserted dimension bound.
\end{proof}
\subsection{Affine frames away from the tangential plane}
\label{sec:mixed-affine}

We work at a singular point of rank \(2\le k<n\) with the
preceding normalization, quiet subspace \(W\), and
\(E=T\ominus W\). Restriction of the full tangent moment
\eqref{eq:full-tangent-moment} to \(E\) defines
\begin{equation}\label{eq:active-tangent-height}
 \begin{gathered}
 B_s=P_E M_s|_E,\qquad C_s=B_s/N_s,\qquad y_E=P_E y,\\
 K_E(y_E)=I_E-y_Ey_E^{\mathsf T}/2,\qquad
 h_s(y)=k+\tr(C_sK_E(y_E)).
 \end{gathered}
\end{equation}
For \(E=0\), set \(h_s=k\). In the \(W\oplus E\) splitting,
Lemma~\ref{lem:moment-transfer} bounds the quiet and mixed blocks of
\(M_s\) by \(\Op(r)\). The reciprocal \(N_s^{-1}\) grows
subpolynomially in \(r^{-1}\), meaning that it is \(O(r^{-\eta})\)
for every \(\eta>0\). Hence
\begin{equation}\label{eq:full-active-height-error}
 |\overline h_s(y)-h_s(y)|\le \Op(r)(1+|y|^2),\qquad
 k+\tr C_s\asymp1.
\end{equation}

\begin{lemma}\label{lem:mixed-frame}
One has \(\Theta_s\asymp N_s\). For \(E\ne0\) the least singular
value of \(B_s\) is bounded below by \(c e^{-C\sqrt{s}}\) if \(k=2\),
and by \(c s^{-C}\) if \(k\ge3\). Put \(\omega_s=s^{-1/2}\)
if \(k=2\) and \(\omega_s=s^{-1}\) otherwise. For each fixed \(J\),
\begin{equation}\label{eq:mixed-active-drift}
 \sup_{|s'-s|\le J}|(B_{s'}-B_s)v|
     \le C_J\omega_s |B_s v| \quad (v\in E).
\end{equation}
Also, denoting \(D_{v,s}=\zeta(rX)\partial_v U_s\), one has
\begin{equation}\label{eq:mixed-active-high}
 \|D_{v,s}-(B_sv)\cdot y\|_2\le C\sqrt{\omega_s}\,|B_s v|,
 \qquad v\in E.
\end{equation}
Let \(V\) be the physical normalized pressure of
\eqref{eq:mother-normalized}, expressed in the chart at the singular
point and multiplied by a constant so that its multiplier relative
to the gauged pressure equals one there. With \(\vartheta=V_t\)
we consider the columns
\[
 \Theta_s^{-1}\vartheta,\quad \Theta_s^{-1}(X\cdot w)\vartheta,
 \quad r^{-1}\partial_{B_s^{-1}e}V,\quad r^{-1}\partial_\nu V,
\]
where \(w,e,\nu\) enumerate orthonormal bases of \(W,E,T^\perp\),
respectively. At \((rX,-\lambda r^2)\), these converge to
\(1,X\cdot w,X\cdot e,Q\nu\cdot X\), respectively, uniformly on
compact boxes at positive distance from \(\{z=0\}\) and in
cutoff Gaussian \(L^2\), for \(\lambda\) in compact subsets of
\((0,\infty)\). The inverse Gram matrix of the original columns
\(\vartheta,(X\cdot w)\vartheta,r^{-1}\partial_{v}V\),
with \(v\) ranging over a basis of \(W^\perp\), therefore has
subpolynomial growth in \(r^{-1}\).
\end{lemma}

\begin{proof}
By Lemma~\ref{lem:moment-transfer}, \(B_sv\) is the first-mode
linear-field coefficient for \(v\in E\) up to \(\Op(r)|v|\).
Indeed \(P_T\mathcal M_s|_T=2M_s+O(e^{-c/r^2})\), since the
uncut quadratic has no tangential dependence, and the first
Hermite projection is \((\mathcal M_sv/2)\cdot X\).
The active lower bound absorbs this error
and yields \eqref{eq:mixed-active-drift} and \eqref{eq:mixed-active-high}
from Lemma~\ref{lem:detector}.

The thermal and normal limits follow from Lemma~\ref{lem:thermal-moment}
and the first blow-up with spatial \(C^{1,1}\).
For the active limit we use \eqref{eq:mixed-active-high} with
\(v=B_s^{-1}e\) and \eqref{eq:mixed-active-drift} with
\(s'=s-\log\lambda\).
With \(X'=X/\sqrt\lambda\) the rescaled derivative is
\(\sqrt\lambda\,\partial_vU_{s'}(X')\), and
\(\zeta(\sqrt\lambda rX')=\zeta(rX)\).
Its linear term is \((B_{s'}B_s^{-1}e)\cdot y\), where the vector
coefficient differs from \(e\) by \(O(\omega_s)\) for the fixed
compact \(\lambda\)-interval. On bounded balls the Gaussian densities
after this change are comparable. For the tails, a sufficiently large fixed Mehler lag bounds
the normalized field by \(C_\eta e^{\eta|X'|^2}\) with
\(\eta<\inf\lambda/16\). This bound is Gaussian integrable
after the change of variables. The first blow-up shows that the
enlarged compact boxes away from \(\{z=0\}\) lie in the positive
phase, where the differentiated equation applies.
Its scaled source is \(O(r\|B_s^{-1}\|)=o(1)\) by the bounded
Hessian and time derivative in physical units. The spatial tensor
converges to the identity and the scaled drift vanishes, so
interior estimates for the difference from \(X\cdot e\) upgrade
the local spacetime \(L^2\) convergence to uniform convergence.
The smooth multiplier relating the gauged pressure to \(V\)
changes the active columns by \(\Op(r\|B_s^{-1}\|)\) and the
thermal columns by \(\Op(r)+\Op(r^2/N_s)\). The limits form an affine basis with positive definite
Gram matrices on every open box and in Gaussian \(L^2\).
Let \(M\) be the original column map on either of these regions,
and write the normalized map as \(M'=MS\). The inverse in the
normalized basis is bounded. The coefficient left inverse
\(M^\dagger=S(M')^\dagger\) has norm
\(O(\Theta_s^{-1}+\|B_s^{-1}\|+1)\).
The norm of the inverse Gram matrix
\(S((M')^*M')^{-1}S^*\) is bounded by a constant times the square
of this quantity. Both bounds grow subpolynomially in \(r^{-1}\).
When \(E=0\), the active block is absent from these formulas.
\end{proof}
\subsection{Directional capacity and the rank-two active spectrum}
\label{sec:mixed-profiles}

The affine limits control the tangential derivatives to first order.
To determine the sign and relative decay of the active matrix, we
test the derivative equation against a normalized capacitary function
vanishing on an inner ellipsoid of the contact set.

\begin{lemma}\label{lem:active-window}
Let \(k\ge2\), \(v\in E\), \(I_j=[j,j+1]\), and
\(A_j(v)=\|\Pi_1D_{v,j}\|_2\). Put \(\kappa_j=L_j^{-1}\) if \(k=2\)
and \(\kappa_j=j^{-1}\) otherwise, with \(C_j=B_j/N_j\). One has
\begin{equation}\label{eq:profile-active-references}
 \begin{gathered}
 A_j(v)\asymp N_j|C_jv|,\qquad
 |(C_s-C_j)v|\lesssim\kappa_j |C_jv|,\\
 \|D_{v,s}-N_s(C_sv)\cdot y_E\|_2
    \lesssim\sqrt{\kappa_j}N_s|C_sv|\quad(s\in I_j).
 \end{gathered}
\end{equation}
For the finite quotients \(w^\ell_s\) of sufficiently small physical
step, uniformly on \(I_j\) one has \(\|\Pi_1 w^\ell_s\|_2\asymp A_j(v)\),
\(\|w^\ell_s\|_2=O(A_j(v))\), and
\(\|(I-\Pi_1)w^\ell_s\|_2=O(\sqrt{\kappa_j}A_j(v))\).
The Mehler pointwise bound is \(C_b A_j(v)e^{b|X|^2}\) for each
fixed \(0<b<1/4\). The absolute source mass integrated on \(I_j\) is
\(O(\kappa_j A_j(v))\) against each fixed polynomial weight
\((1+|X|)^d\), with tail \(O(j^{-M} A_j(v))\) on
\(|y|>\sqrt{K_M\log j}\) or \(|X|>2j\) for a sufficiently large
\(K_M\). The scalar error pairs to \(O(r_j)|v|\) against tests of uniformly
bounded polynomial growth.
\end{lemma}
\begin{proof}
The active estimates follow from Lemmas~\ref{lem:mixed-frame}
and \ref{lem:mass}. On the enlarged interval \([j-J,j+2]\) from Lemma~\ref{lem:detector},
spatial \(C^{1,1}\) regularity implies
\(\|w_s^\ell-D_{v,s}\|_2\le C\ell |v|^2/r_s\).
When \(E\ne0\), the active lower bound ensures
\(\inf_{|v|=1,\ v\in E} A_j(v)>0\), so for unit directions we can
choose one step \(\ell\le r_{j+2}\) satisfying
\(C\ell/r_{j+2}\le c\sqrt{\kappa_j}\inf_{|v|=1,\ v\in E} A_j(v)\).
This choice controls the error throughout the enlarged interval.
For the Mehler and source bounds we use the argument of
Lemma~\ref{lem:detector}, with the norm at the fixed earlier time
bounded by \(C A_j(v)\). Restricting the Gaussian annuli to the
given tail yields \(j^{-M}\) for sufficiently large \(K_M\).
In the cutoff equation \eqref{eq:signed} the scalar error has
Gaussian \(L^2\) norm \(O(r_j)|v|\). The active lower bound absorbs
it at arbitrary polynomial order.
\end{proof}

\begin{lemma}\label{lem:profile-capacity-collar}
Assume \(C_s\to0\) and \((\log s)\|(C_s)_+\|\to0\). For each
fixed large \(A\) there exists a smooth \(\delta_s=o(1)\) with
\(|\delta_s'|\lesssim s^{-1}\) such that, with
\(q_s=(1-\delta_s)\sqrt{\eps_s}\), every contact fiber in \(|z|\le3s\)
over \(|Y|\le\sqrt{A\log s}+1\) contains \(q_s\mathcal E_k\)
and lies in its dilation with squared factor
\(1+C\delta_s(1+|Y|^2)\).
Here \(\mathcal E_k\) denotes the ellipsoid of height \(k\). We call the region between the
inner and outer ellipsoids the annular layer.
\end{lemma}

\begin{proof}
The brackets in Lemma~\ref{lem:mixed-brackets} and
\eqref{eq:newton-fiber-brackets}, together with
\eqref{eq:full-active-height-error}, have heights \(h_s\)
up to \(O(d_s^*(1+|Y|^2))\), with \(d_s^*=L_s^{-1}\log L_s\)
for \(k=2\) and \(s^{-\xi/2}\) otherwise. Since
\(h_s=k+\tr C_s-Y_E^{\mathsf T}C_sY_E/2\), the inner height
loses at most \(C\|C_s\|+\|(C_s)_+\||Y|^2/2\) before the bracket
error. The outer height grows at most \(C\|C_s\|(1+|Y|^2)\)
before that error. Thus it suffices to take
\(\delta_s\ge C_A(\|C_s\|+(1+\log s)(\|(C_s)_+\|+d_s^*))\).
The inner normalized height \(k(1-\delta_s)^2\) is below
the lower bracket, and the outer bracket is bounded by
\(k(1-\delta_s)^2(1+C\delta_s(1+|Y|^2))\).
Let \(H(t)\) be the decreasing tail supremum of the required bound
in logarithmic age \(t=\log s\). Set
\(\delta_s=\int H(\log s-u)\eta(u)\,\dd u\) for a smooth
probability density \(\eta\) supported in \((0,\log 2)\).
It dominates the required bound, tends to zero, and has bounded
derivative in \(\log s\).
\end{proof}

\begin{lemma}\label{lem:profile-capacity-pairing}
Assume the active-window and collar estimates above, with
\(A\) sufficiently large. Let \(T_j\to\infty\) with
\(\log(T_{j+1}/T_j)\asymp j^{-1}\) and
\(\|(C_s)_+\|\lesssim T_j^{-\gamma}\) on \(I_j\) for some \(\gamma>0\).
Let \(\varphi_s\in H^1(\gamma_N)\) be a normal test of Gaussian
mean one, locally Lipschitz in \(z\) and locally absolutely
continuous in \(s\) with values in \(L^2(\gamma_N)\). Assume it
has uniform polynomial growth in \(z\), vanishes on \(q_s\mathcal E_k\),
and satisfies \(|z||\nabla\varphi_s|\lesssim\ell_s=e^{o(s)}\) outside
this inner ellipsoid. Suppose the weighted Euclidean Laplacian measure
\(\nu_s=(4\pi)^{-k/2}e^{-|z|^2/4}\Delta_z\varphi_s\) is supported
on \(q_s\partial\mathcal E_k\) and has uniformly bounded total variation. For
an orthonormal basis \((e_i)_i\) of \(E\), set
\[
 \begin{gathered}
 \lambda_s=\nu_s(\R^k),\qquad
 R_s=\lambda_s\varphi_s-\tfrac12 z\cdot\nabla\varphi_s,\\
 Y_i=y\cdot e_i/\sqrt2,\qquad
 b_s(v)=\bigl(\langle D_{v,s},Y_i\varphi_s\rangle\bigr)_i .
 \end{gathered}
\]
Suppose a positive locally absolutely continuous height \(n\) satisfies
\(n/N_s\to1\), \(\sqrt{\kappa_j}\|\varphi_s-1\|_2=o(1)\)
uniformly on \(I_j\), and
\begin{equation}\label{eq:capacity-error-budget}
 \begin{aligned}
 \kappa_j\|\ell_s\delta_s\|_{L^\infty(I_j)}
 &+\int_{I_j}\!\left[
  \sqrt{\kappa_j}\bigl(\|R_s\|_2+\|\partial_s\varphi_s\|_2\bigr)
  +\frac{|n'+\lambda_s n|}{N_j}\right]\dd s=o(j^{-1}).
 \end{aligned}
\end{equation}
Then \(C_s\le-c_\beta T_j^{-\beta}I_E\) on late windows for every
\(\beta>0\).
\end{lemma}

\begin{proof}
For the finite quotient \(w^\ell\), put
\(b^\ell_i=\langle w^\ell,Y_i\varphi_s\rangle\) and write its
right-hand side in \eqref{eq:signed} as \(S_s+\operatorname{div}F_s+E_s\).
The identities \(\mathcal L_N\varphi_s=\nu_s-\lambda_s\varphi_s+R_s\)
and \(\mathcal L_TY_i=-Y_i/2\) yield
\[
 \begin{aligned}
 n(b^\ell_i/n)'={}&\langle S_s+\operatorname{div}F_s+E_s,Y_i\varphi_s\rangle
 +\langle Y_i w^\ell,\nu_s\rangle\\
 &+\langle w^\ell,Y_i(R_s+\partial_s\varphi_s)\rangle
 -\frac{b^\ell_i}{n}(n'+\lambda_s n).
 \end{aligned}
\]
We fix an interval \(I_j\) with \(j\) large and initially keep
the physical step \(\ell\) nonzero. On this interval, temporal
Lipschitz continuity, the spatial gradient bound, and the cutoff
ensure that \(Y_iw^\ell\) is locally absolutely continuous in
Gaussian \(L^2\). The Hilbert-space product rule thus applies to
its pairing with \(\varphi_s\). With compact spatial cutoffs, we
approximate the test in \(H^1\) and locally uniformly, which
allows us to pair the Laplacian against the continuous finite
quotient on the support of \(\nu_s\).
The normal operator identity above is in Gaussian pairing with this
measure. Polynomial growth and the Mehler bound allow the cutoffs
to be removed. In particular the ordinary divergence term is
paired as
\[
 \langle\operatorname{div}F_s,Y_i\varphi_s\rangle
 =-\int F_s\cdot\big(\nabla(Y_i\varphi_s)-\tfrac12 X Y_i\varphi_s\big)
   \,\dd\gamma.
\]
The zero trace of the ellipsoidal tests on the moving boundary
eliminates a surface term under differentiation in \(s\). In the
fixed normal coordinates the inner ellipsoid changes by homothety,
and the tangential increment \(v\) leaves \(z\) unchanged. At
\(|Y|\le\sqrt{A\log j}\) and on the support of the spatial flux, the
points \(X\) and \(X+(\ell/r_s)v\) both lie in the closed contact set
by the inner collar inclusion and \(|\ell v|/r_s\le1\)
(Figure~\ref{fig:capacity-window}). Thus \(w^\ell=0\) there. Outside
the window, bounded total variation and the pointwise Mehler bound
with a fixed \(b<1/4\) bound the flux pairing by \(O(A_j(v)j^{-2})\).
Indeed, on the inner ellipsoid \(|z|=O(q_s)\), so the flux tail is
bounded by integrating \(C A_j(v)(1+|Y|)e^{-(1/4-b)|Y|^2}\) in
\(Y\). We take \(A\) large enough for this tail and the source tail
below. Integrating the radial bound
\(|z||\nabla\varphi_s|\lesssim\ell_s\) on the annular layer yields
\(|\varphi_s|\lesssim\ell_s\log(1+C\delta_s(1+|Y|^2))
\lesssim\ell_s\delta_s(1+|Y|^2)\).
In \(|Y|\le\sqrt{A\log j}\) and \(|X|\le2j\), if either endpoint
is in contact, then \(z\) lies in the annular layer or in the inner
ellipsoid, where the test vanishes. The polynomially weighted mass
estimate of Lemma~\ref{lem:active-window} on this region and its
tail bound on the complement yield
\[
 \int_{I_j}|\langle S_s,Y_i\varphi_s\rangle|\,\dd s
 \lesssim A_j(v)\bigl(\kappa_j\|\ell_s\delta_s\|_{L^\infty(I_j)}+j^{-2}\bigr).
\]
Since \(1/|z|\in L^1_{\rm loc}(\R^k)\), the scalar and divergence
errors integrated in time are
\(O((r_j+r_j^2(1+\sup_{I_j}\ell_s))|v|)\), which is negligible
by the active lower bound. The normal operator identity and the
mean-one normalization respectively imply
\(\int R_s\,\dd\gamma_N=0\) and
\(\int\partial_s\varphi_s\,\dd\gamma_N=0\). Their products with \(Y_i\)
are orthogonal to the first Hermite modes, so the error in their
pairing uses the factor \(\sqrt{\kappa_j}A_j(v)\).

\begin{figure}[tbp]
\centering
\begingroup
\definecolor{windowInk}{HTML}{202B35}
\definecolor{windowGray}{HTML}{64748B}
\definecolor{windowBlue}{HTML}{246680}
\definecolor{windowOrange}{HTML}{9E531F}
\definecolor{windowPale}{HTML}{E7F0F4}
\begin{tikzpicture}[
  x=1cm,y=1cm,font=\footnotesize,text=windowInk,line cap=round,
  heading/.style={anchor=west,inner sep=0pt,font=\footnotesize\bfseries},
  guide/.style={draw=windowGray,line width=.45pt},
  arrow/.style={-{Latex[length=3.5pt,width=3.5pt]},line width=.65pt}
]
  \path[use as bounding box] (0,0) rectangle (14.6,4.45);
  \node[heading] at (.1,4.20) {(a) Restricted normal fiber at fixed \(Y\)};
  \draw[windowGray!60,line width=.45pt] (.1,.55) rectangle (6.80,3.86);
  \draw[windowGray,densely dashed,line width=.65pt]
    (2.66,2.27) ellipse[x radius=1.90,y radius=1.18];
  \filldraw[fill=windowPale,draw=windowBlue,line width=.85pt]
    (2.66,2.27) ellipse[x radius=1.34,y radius=.83];
  \node at (2.62,2.27) {\(q_s\mathcal E_k\)};
  \fill[windowOrange] (4.0,2.27) circle[radius=1.65pt];
  \draw[guide] (4.0,2.27) -- (4.69,1.72);
  \node[anchor=west,inner sep=1pt] at (4.72,1.70) {\(z\in\operatorname{supp}\nu_s\)};
  \draw[guide] (3.72,3.25) -- (4.50,3.48);
  \node[anchor=west,inner sep=1pt] at (4.53,3.48) {Outer bracket};
  \node at (3.45,.84) {Restriction \(|z|\le3s\)};

  \node[heading] at (7.45,4.20) {(b) Tangential radius bound at fixed \(z\)};
  \draw[windowGray!60,line width=.45pt] (7.45,.55) rectangle (14.60,3.86);
  \fill[windowPale] (7.94,1.92) rectangle (10.75,2.20);
  \fill[windowOrange!14] (10.75,1.92) rectangle (13.05,2.20);
  \draw[windowGray,arrow] (7.94,2.06) -- (14.05,2.06);
  \node[anchor=west,inner sep=1pt] at (8.03,2.40) {Retained radii};
  \draw[guide,densely dashed] (10.75,1.91) -- (10.75,2.84);
  \draw[guide,densely dashed] (13.05,1.91) -- (13.05,2.84);
  \draw[windowBlue,line width=.65pt] (10.75,1.96) -- (10.75,2.16);
  \draw[windowBlue,line width=.65pt] (13.05,1.96) -- (13.05,2.16);
  \node at (10.75,3.02) {\(R_*\)};
  \node at (13.05,3.02) {\(R_*+1\)};
  \draw[guide] (10.75,3.30) -- (10.75,3.56) (13.05,3.30) -- (13.05,3.56);
  \draw[windowGray,{Latex[length=3.5pt]}-{Latex[length=3.5pt]},line width=.55pt]
    (10.75,3.43) -- (13.05,3.43)
    node[midway,fill=white,inner xsep=3pt,inner ysep=1pt] {\(1\)};
  \draw[windowOrange,arrow] (10.18,2.53) -- (12.02,2.53)
    node[pos=.88,above,inner sep=2pt] {\(|\delta Y|\)};
  \draw[guide] (10.18,2.06) -- (10.18,2.53) (12.02,2.06) -- (12.02,2.53);
  \fill[windowOrange] (10.18,2.06) circle[radius=1.65pt];
  \draw[windowOrange,fill=white,line width=.75pt] (12.02,2.06) circle[radius=1.65pt];
  \node at (10.18,1.70) {\(|Y|\)};
  \node at (12.02,1.70) {\(|Y|+|\delta Y|\)};
  \node at (11.02,1.27) {\(|Y+\delta Y|\le |Y|+|\delta Y|\le R_*+1\)};
  \node at (11.02,.82) {\(U_s(Y,z)=U_s(Y+\delta Y,z)=0\)};
\end{tikzpicture}
\endgroup
\caption{Flux cancellation in Lemma~\ref{lem:profile-capacity-pairing}.
  At a fixed age, the ellipsoids in (a) bound the restricted contact fiber of
  Lemma~\ref{lem:profile-capacity-collar}. Panel (b) shows the scalar
  radius bound for the full tangential coordinate \(Y\), with
  \(|Y|\le R_*=\sqrt{A\log s}\), \(\delta Y=(\ell_0/r)v\) and
  \(|\delta Y|\le1\). At fixed \(z\in\operatorname{supp}\nu_s\), both
  endpoints lie in the contact set. The Gaussian-weighted pairing over
  \(|Y|>R_*\) is controlled by the tangential tail estimate.}
\label{fig:capacity-window}
\end{figure}
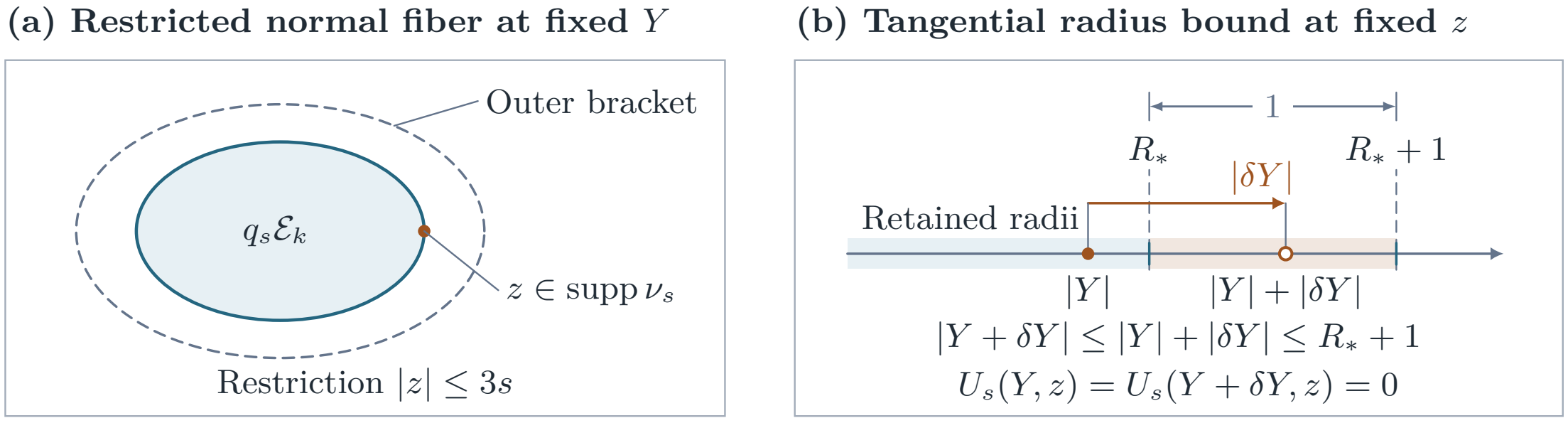

For \(\mathfrak C_s v=b_s(v)/(\sqrt2 n)\), we divide
the pairing identity by \(n\asymp N_j\) on \(I_j\), integrate,
and then let \(\ell\to0\) on this fixed interval. The spatial
\(C^{1,1}\) bound ensures that the quotient converges in Gaussian
\(L^2\) with error \(O(|\ell||v|^2/r_s)\). The active lower
bound bounds \(A_j(v)\) below on the unit sphere of \(E\), so the
step size and the estimates are uniform for unit \(v\). By
\eqref{eq:capacity-error-budget} the unit-age increment is
\(o(j^{-1})|C_jv|\) uniformly in direction. We iterate in \(j\)
after taking these fixed-window limits.
Since \(\varphi_s\) has Gaussian mean one, the pairing
of \(N_s(C_sv)\cdot y_E\) with \(Y_i\varphi_s\) equals
\(\sqrt2 N_s(C_sv)_i\). By \eqref{eq:profile-active-references},
the error in the pairing is at most
\(C\sqrt{\kappa_j} N_s|C_sv|(1+\|\varphi_s-1\|_2)\).
Together with \(n/N_s\to1\), this yields
\(|(\mathfrak C_s-C_s)v|=o(1)|C_sv|\).
Hence
\[
 |\mathfrak C_{j+1}v|\ge(1-o(j^{-1}))|\mathfrak C_jv|
      \ge(T_{j+1}/T_j)^{-\beta}|\mathfrak C_jv|
\]
at late \(j\), for each \(\beta>0\).
The active lower bound and the relative comparison ensure that
the starting matrix is invertible for sufficiently large \(j\). Iteration bounds the
least singular value below by \(c_\beta T_j^{-\beta}\).
The relative comparison and \eqref{eq:profile-active-references}
transfer the bound to \(C_s\) on \(I_j\). Choosing \(\beta<\gamma\)
excludes positive eigenvalues, and then the estimate holds for
each prescribed \(\beta\).
\end{proof}

\subsubsection{Relative decay of the active spectrum at rank two}

Throughout this subsection \(k=2\). We use the active moment
\(C_s\) and height \(h_s\) from \eqref{eq:active-tangent-height}
and abbreviate \(N=N_s\) and \(L=L_s\).

\begin{lemma}\label{lem:profile-log-capacity}
For small \(q>0\), let \(g_q(z)=G_1(z/q)/2\) from Lemma~\ref{lem:ellipsoid-capacity}
with \(k=2\). Let \(R_q=\int g_q\,\dd\gamma_N\) and \(\psi_q=g_q/R_q\).
With \(R_2\) and \(\kappa_{\mathcal E}\) as in
\eqref{eq:rank-two-log-normalization}, we have
\begin{equation}\label{eq:profile-ellipse-normalization}
 \begin{aligned}
 2R_q&=-\log q^2+\kappa_{\mathcal E}+O(q),\\
 \psi_q&=1-R_2/(2R_q)+O_{L^2(\gamma_N)}(q/R_q).
 \end{aligned}
\end{equation}
If \(\nu_q\) is the Gaussian-weighted flux of \(g_q\) and
\(F_q=z\cdot\nabla g_q-1\), then
\begin{equation}\label{eq:profile-ellipse-capacity}
 \mathcal L_N\psi_q=\nu_q/R_q-(1+F_q)/(2R_q),
 \qquad \|F_q\|_2=O(q).
\end{equation}
\end{lemma}

\begin{proof}
Lemma~\ref{lem:ellipsoid-capacity} implies \(|z||\nabla g_q|\lesssim1\)
and \(\nu_q(\R^2)=\tfrac12(1+O(q^2))\) by the flux \(2\pi\) of
\(\Delta g_q\) on \(q\partial\mathcal E_1\).
For \(|z|\ge Cq\), the error in
\(g_q=\log(|z|/q)-(\beta_Q+1)/2\) and its radial derivative error
are \(O(q^2/|z|^2)\). Both are \(O(q)\) in Gaussian \(L^2\),
including \(|z|\le Cq\) by dilation and logarithmic integrability.
The identity \(\int\log|z|\,\dd\gamma_N=\log2-\gamma_{\rm E}/2\)
yields \eqref{eq:profile-ellipse-normalization}. The Gaussian drift of
\(g_q\) yields \eqref{eq:profile-ellipse-capacity}, and the same
bounds imply \(\psi_q\in H^1(\gamma_N)\) and
\(|\psi_q|\lesssim1+\log_+|z|\).
\end{proof}

\begin{proposition}\label{prop:matrix-sign}
If \(E\ne0\), then \(C_s\to0\) and, for every \(\beta>0\),
\(C_s\le-c_\beta L_s^{-\beta}I_E\) for sufficiently large \(s\).
\end{proposition}
\begin{proof}
By \eqref{eq:active-tangent-height}, \(C_s=P_E\overline C_s|_E\).
Lemma~\ref{lem:rank-two-full-spectral-decay} implies \(C_s\to0\) and
\(\|(C_s)_+\|\le\|(\overline C_s)_+\|\lesssim L_s^{-1/2}\log L_s\).
Thus Lemma~\ref{lem:profile-capacity-collar} applies. Take
\(\varphi_s=\psi_q\) with \(q=\sqrt{2}q_s\) and \(d=2R_q\).
The factor \(\sqrt{2}\) ensures \(q\mathcal E_1=q_s\mathcal E_2\)
and, by \eqref{eq:profile-ellipse-normalization},
\(d=d_s-2\log(1-\delta_s)+O(q)\).
The flux and gradient
bounds yield \(\lambda_s=(1+O(q^2))/d\), \(\ell_s\lesssim L^{-1}\),
and \(\|R_s\|_2=O(L^{-2}+q/L)\) by
\eqref{eq:profile-ellipse-capacity}. The derivative of the normalized
dilation in \(\log q\) is \(O(L^{-1})\) in \(L^2\), since the
numerator has derivative \(-z\cdot\nabla g_q=O(1)\) and
\[
 \partial_{\log q}\psi_q
 =R_q^{-1}\bigl(-z\cdot\nabla g_q+
                   \psi_q\textstyle\int z\cdot\nabla g_q\,\dd\gamma_N\bigr).
\]
Since \(|(\log q)'|\lesssim L^{-1}\) by the mass law and
\(|\delta_s'|\lesssim s^{-1}\), we have
\(\|\partial_s\varphi_s\|_2=O(L^{-2})\).
The vanishing boundary trace of the dilated test yields no
surface term in this derivative. Since \(L_s\asymp L_j\) on
\(I_j\) and \(L_j^2\asymp j\), the first term of
\eqref{eq:capacity-error-budget} is
\(O(L_j^{-2}\|\delta_s\|_{L^\infty(I_j)})=o(j^{-1})\).

For the full scalar mass \(n_s\) of \eqref{eq:matrix-corrected},
Lemma~\ref{lem:rank-two-full-spectral-decay} and
\(\lambda_s-1/d_s=O((\delta_s+q)/L^2+q^2/L)=o(L^{-2})\)
imply \(n_s'+\lambda_s n_s=o(NL^{-2})\).
Together with \(n_s/N=1+O(L^{-2})\) and \(\|\varphi_s-1\|_2=O(L^{-1})\),
these estimates verify the remaining terms in
\eqref{eq:capacity-error-budget}. The other hypotheses of
Lemma~\ref{lem:profile-capacity-pairing} hold with \(n=n_s\),
\(T_j=L_j\), and \(\kappa_j=L_j^{-1}\). Indeed,
\(L_s'\asymp L_s^{-1}\) implies
\(\log(L_{j+1}/L_j)\asymp j^{-1}\), and the positive-part
bound has the required form for any fixed \(0<\gamma<1/2\).
\end{proof}
\subsection{Newtonian active spectrum}
\label{sec:newton-spectrum}

At ranks \(k\ge3\), we use the same pairing
Lemma~\ref{lem:profile-capacity-pairing} with a Newtonian test.
At an intermediate-rank singular point we write \(m=k/2\)
and \(d_k=(4\pi)^{-m}|\mathcal E_1|\).

\begin{proposition}\label{prop:newton-spectrum}
If \(E\ne0\), then for every \(\beta>0\),
\begin{equation}\label{eq:newton-negative}
 -C_s\ge c_\beta s^{-\beta}I_E
 \qquad\text{for sufficiently large }s.
\end{equation}
\end{proposition}

\begin{proof}
Proposition~\ref{prop:newton-mass-asymptotics} verifies the
hypotheses for the annular region in
Lemma~\ref{lem:profile-capacity-collar}. With \(\psi=G_k\) from
Lemma~\ref{lem:ellipsoid-capacity}, set
\(a_s=\int\psi(z/q_s)\,\dd\gamma_N\) and
\(\varphi_s(z)=\psi(z/q_s)/a_s\).
The maximum principle yields \(0\le\psi\le1\), and the bound on
\(|z||\nabla\psi|\) permits \(\ell_s=1\).
The integral of \(1-\psi(z/q_s)\) on \(|z|\lesssim q_s\)
is \(O(q_s^k)\), and the integrand outside this ball is at most
\(Cq_s^{k-2}|z|^{2-k}\), which is Gaussian integrable. Hence
\(1-a_s=O(q_s^{k-2})\).
By the change of variables \(z=q_sw\), the Gaussian flux is
\[
 \lambda_s=\frac{(4\pi)^{-m}q_s^{k-2}}{a_s}
   \int e^{-q_s^2|w|^2/4}\,\dd(\Delta\psi)(w)
 =\tfrac12d_k k^m q_s^{k-2}\bigl(1+O(q_s^2+q_s^{k-2})\bigr).
\]
Here \(\Delta\psi\) is supported on the fixed boundary
\(\partial\mathcal E_k\) and has total mass
\(|\mathcal E_k|/2=k^m|\mathcal E_1|/2\).
Since \(q_s^{k-2}=N_s^{m-1}(1+o(1))\) and \(N_s^{m-1}\asymp s^{-1}\),
this agrees with \(-N_s'/N_s\) up to \(o(s^{-1})\).
Indeed, the mass equation yields
\(N_s'/N_s=-\mu_s/(2N_s)+O(\mu_s+r_s/N_s)\), and
\(\mu_s/N_s^m\to d_k k^m\).

Outside \(|z|\lesssim q_s\), the test and its logarithmic dilation
derivative have far-field errors \(O((|z|/q_s)^{2-k})\) before
Gaussian normalization. Integration yields
\[
 \begin{aligned}
 \|R_s\|_2+\|\varphi_s-1\|_2
 &\lesssim
 \left(q_s^k+q_s^{2k-4}\left(1+\int_{q_s}^1 t^{3-k}\,\dd t\right)\right)^{1/2}\\
 &\lesssim
 \begin{cases}
 s^{-1}, & k=3,\\
 s^{-1}\sqrt{\log s}, & k=4,\\
 s^{-k/(2(k-2))}, & k\ge5 .
 \end{cases}
 \end{aligned}
\]
Thus both norms are \(o(s^{-1/2})\) for every fixed \(k\).
The logarithmic dilation derivative is
\(-z\cdot\nabla_z[\psi(z/q_s)]\) almost everywhere and is bounded.
It has no boundary measure since the dilated test has zero trace
on the moving ellipsoid. The derivative of the normalizing factor
with respect to the logarithmic radius is therefore bounded.
The mass equation and \(|\delta_s'|\lesssim s^{-1}\) imply
\(|(\log q_s)'|=O(s^{-1})\), so
\(\|\partial_s\varphi_s\|_2=O(s^{-1})\). Since \(\ell_s=1\),
the first term of \eqref{eq:capacity-error-budget} is
\(j^{-1}\|\delta_s\|_{L^\infty(I_j)}=o(j^{-1})\).
The preceding estimates control the remaining terms in
\eqref{eq:capacity-error-budget}, and
Lemma~\ref{lem:profile-capacity-pairing} applies with \(n=N_s\),
\(\kappa_j=j^{-1}\), and \(T_j=j\).
\end{proof}
\subsection{Normal profiles and regular charts}
\label{sec:newton-charts}

\begin{lemma}\label{lem:profile-chart}
Let \(u\) be a nonnegative, time-nondecreasing pressure on an
enlarged interior neighborhood of the singular point. Assume
the spatial \(C^{1,1}\) and temporal Lipschitz bounds and the smooth
uniformly parabolic obstacle law of Lemma~\ref{lem:mother-chart}.
We use the gauged normal coordinates and normalization of
Section~\ref{sec:base}, in which the limiting diffusion is \(I\)
and the sink equals one at the singular point. We work in a
neighborhood small enough that the evaluated sink is bounded away
from zero near the contact set.

For a point \((y,0,-\tau)\) in a logarithmically enlarged diffusion
neighborhood of the singular point, let \(s=-\log\tau\).
Suppose the inner lengths \(\ell=\ell(\tau,y)\) satisfy
\(\ell=o(\sqrt{\tau s})\) and \(\ell^2\ge c_\eta\tau^{1+\eta}\)
for every \(\eta>0\). Define
\begin{equation}\label{eq:rho}
 \rho=\min(\ell,\sqrt\tau)/s .
\end{equation}
Assume that the slices at length \(\ell\) and height \(\ell^2\)
converge to the stationary normal ellipsoid profile \(W_1\) of
Lemma~\ref{lem:ellipsoid-model} on each fixed rescaled normal box.
Assume also that \(u\gtrsim|z|^2\) for
\(|z|\ge D\ell\) in this neighborhood. These estimates and the
bounds on \(\ell\) hold uniformly in each fixed logarithmic
enlargement. Assume also that the relative variation of \(\ell\)
is \(o(1)\) under changes
\[
 |y'-y|\le K\ell,\qquad -K\rho^2\le\tau'-\tau\le K\ell^2
\]
for each fixed \(K\), uniformly in the logarithmic enlargements.
Then the following conclusions hold.

\begin{enumerate}
\item The rescaled pressures converge on fixed inner spacetime
cylinders. Near the free boundary in the enlarged neighborhoods,
there are regular charts of radius comparable to \(\rho\).
In flattened, scaled coordinates, the pressure divided by
\(\rho^2\) satisfies uniform estimates of each fixed order.

\item On each fixed enlargement at scale \(\rho\) about a boundary
point \((x_*,t_*)\), the planar half-quadratic approximates the
pressure to \(o(\rho^2)\). Its inward normal is \(\nu_*\), and
its coefficient is \(f(x_*,t_*)/(2\nu_*^{\mathsf T}A^a(x_*,t_*)\nu_*)\).
Here \(A^a(x,t)\) is the spatial
matrix in the gauge at the singular point, before division by
the mass \(J\), and \(f\) is the zero-pressure sink in the same
pressure normalization. Interior cylinders of comparable radius
cover the remaining positive side. Their scaled Schauder constants
are uniform, and the estimates use the pressure supremum on a
larger positive cylinder together with the scale term \(\rho^2\).

\item The chart estimates also hold for translated monotone obstacle
pressures with the same uniform local spatial \(C^{1,1}\) and
temporal Lipschitz bounds, provided the limiting spatial tensor
and source agree and the translated cylinders belong to a common
compact interior neighborhood with the smooth constitutive bounds
of Lemma~\ref{lem:mother-chart}. We require that the discrepancy
between the pressures be \(o(\rho^2)\) uniformly on a larger
spacetime diffusion neighborhood containing the enlarged local
\(\rho\)-boxes, with \(\rho\) evaluated at the local time and
tangential center.
\end{enumerate}
\end{lemma}

\begin{proof}
For a target interval \(|T|\le T_*\) in inner time units, we fix
\(K>T_*\) and start at time \(-\tau_+\), where
\(\tau_+=\tau+K\ell^2\). On that earlier slice each center
\(y+\ell Y\), \(|Y|\le R\) for fixed \(R\), lies in an enlarged
logarithmic neighborhood because \(t|\log t|\) increases near
zero and \(R\ell=o(\sqrt{\tau s})\).
Scale stability with a constant at least \(\max(K,R)\) ensures
that the scale at each such center is \((1+o(1))\ell\).
The slice estimates therefore bound the initial discrepancy
from the stationary cylinder by \(o(\ell^2)\) on the whole
\(R\ell\) box.
The pressure bound \(C(1+R^2)\ell^2\) there persists over the
comparison interval by time Lipschitz continuity. We compare the
pressures in inner units by Lemma~\ref{lem:mother-kato}. For fixed
\(R\), the matrix approaches the identity, the drift tends to zero,
and the sink approaches one with pressure derivative
\(O(\ell^2)\). The model profile has bounded second derivatives
and zero temperature. The initial and source errors thus contribute
\(o(1)\). For \(R\) large relative to the fixed target box,
\eqref{eq:side-buffer} bounds the lateral contribution by
\(C(1+R^2)e^{-cR^2/(K+T_*)}\). We first let \(\tau\to0\)
and then \(R\to\infty\). The comparison also covers boxes
extending past the singular time, as it uses the slice estimates
only at \(-\tau_+\).

In the rescaled positive phase, the obstacle equation and
\(U_T\ge0\) imply \(\widehat L U\ge c_0\), where
\(\widehat L\) is the scaled spatial operator. On each fixed compact subset of the
interior of the model contact cylinder, balls of a fixed small
radius remain inside that cylinder on every slice. If the pressure were positive at the center of any such ball,
Lemma~\ref{lem:slice-growth} would bound its supremum away from
zero, contrary to inner convergence there. The model and exterior
lower bounds likewise exclude contact a fixed distance into the
positive side, confining the free boundary to a neighborhood of
vanishing width in inner units. We choose a small fixed fraction
of \(\ell\) on which the smooth model boundary is flat to within
the tolerance of Lemma~\ref{lem:mother-chart}. For small \(\tau\),
the pressure discrepancy and the displacement of the boundary
then fit the same tolerance on those boxes. In \(\ell\) units,
the lemma yields \(C_p^{1+\alpha}\) graphs and
\(C_p^{2+\alpha}\) pressure on the positive side.
At a recentered face its Hessian trace is
\(q_*\nu_*\otimes\nu_*\), where
\(q_*=f(x_*,t_*)/(\nu_*^{\mathsf T}A^a(x_*,t_*)\nu_*)\)
is unchanged by mass division. In coordinates centered at the
face with \(\nu_*=e_n\), write the local graph as
\(x_n=\psi(x',t)\). On the \(\rho\)-box the graph differs from
its spatial tangent plane \(x_n=0\) by
\(O(\rho(\rho/\ell)^\alpha)\). On the positive side of this box,
the vertical Hessian is \(q_*+O((\rho/\ell)^\alpha)\).
Integrating twice from the graph at each time, and using the
vanishing traces of the pressure and spatial gradient, yields \(q_*(x_n-\psi(x',t))_+^2/2\) with error
\(O(\rho^2(\rho/\ell)^\alpha)\). Replacing \(\psi\) by zero
has the same error.

On a fixed \(\rho\)-box, the hypotheses imply
\(\ell'/\ell=1+o(1)\), while \(\rho\le\sqrt{\tau}/s\)
implies \(\tau'/\tau=1+O(s^{-2})\). Hence \(\rho'/\rho=1+o(1)\)
by \eqref{eq:rho}, so the discrepancy is \(o(\rho^2)\)
with \(\rho\) evaluated at the center of the box.
Lemma~\ref{lem:mother-chart} therefore yields regular charts for
the translated pressure in the original boundary boxes.
Outside their smaller boundary neighborhoods of width \(c\rho\),
points on the original contact side have contact balls of radius
comparable to \(\rho\). Slice growth then excludes positivity
of the translated pressure at the centers of those balls. On
the original positive side, normal growth and the graph bound
yield cylinders of radius \(c'\rho\) where the pressure is at
least \(c''\rho^2\). In a fixed \(\ell\)-chart the time
seminorm bounds the graph displacement by
\(O(\rho(\rho/\ell)^\alpha)\) over time \(O(\rho^2)\).
Beyond the graph neighborhoods, the profile and exterior bounds
give the corresponding positive cylinders. Scale stability and
the discrepancy bound on the enlarged neighborhood ensure that
these cylinders remain in the positive phase after translation. The interior estimates use the actual larger
pressure supremum plus \(\rho^2\). The bounds
\(\rho^2=o(\tau)\) and \(\rho^2\ge c_\eta\tau^{1+\eta}\)
follow from \eqref{eq:rho} by using the lower bound for
\(\ell^2\) with exponent \(1+\eta/2\) and absorbing \(s^2\).
\end{proof}

\begin{figure}[tbp]
\centering
\begin{tikzpicture}[
  x=1cm, y=1cm, font=\footnotesize, line cap=round, line join=round,
  panel title/.style={anchor=west, font=\footnotesize\bfseries, inner sep=0pt},
  panel detail/.style={anchor=west, inner sep=0pt},
  guide/.style={line width=.45pt},
  zoom arrow/.style={-{Latex[length=4pt,width=4pt]}, line width=.65pt}
]
  \definecolor{chartInk}{HTML}{202B35}
  \definecolor{chartBlue}{HTML}{246680}
  \definecolor{chartOrange}{HTML}{9E531F}
  \definecolor{chartGray}{HTML}{64748B}
  \definecolor{chartPale}{HTML}{E7F0F4}
  \path[use as bounding box] (0,0) rectangle (14.6,4.45);

  \node[panel title, text=chartInk] at (.1,4.24) {(a) Intrinsic scale};
  \node[panel detail, text=chartGray] at (.1,3.84) {Normal slice at age \(\tau\)};
  \draw[chartGray!60, guide] (.1,.55) rectangle (6.8,3.58);
  \filldraw[fill=chartPale, draw=chartBlue, line width=.85pt]
    (2.76,2.05) ellipse[x radius=1.68,y radius=.97];
  \node[text=chartInk, align=center] at (2.65,2.07) {Ellipsoidal\\contact model};
  \draw[chartOrange, densely dashed, line width=.75pt]
    (4.05,1.65) rectangle (4.83,2.45);
  \draw[chartOrange, fill=white, line width=.75pt] (4.44,2.05) circle[radius=1.55pt];
  \node[text=chartInk, anchor=west, align=left, inner sep=1pt] at (4.67,2.90)
    {Model\\neighborhood};
  \draw[chartGray, guide] (4.78,2.45) -- (4.84,2.59);
  \draw[{Latex[length=3pt,width=3pt]}-{Latex[length=3pt,width=3pt]}, chartBlue, guide]
    (1.08,.88) -- (4.44,.88);
  \node[fill=white, text=chartBlue, inner sep=1.6pt] at (2.76,.88) {\(\asymp\ell\)};

  \draw[chartGray, zoom arrow] (6.95,2.06) -- (7.65,2.06);

  \node[panel title, text=chartInk] at (7.8,4.24) {(b) Boundary chart};
  \node[panel detail, text=chartGray] at (7.8,3.84)
    {\(\rho=\min(\ell,\sqrt{\tau})/s,\quad s=-\log\tau\)};
  \fill[chartPale]
    (7.8,.55) -- (10.63,.55)
      .. controls (11.24,1.05) and (11.24,1.56) .. (11.24,2.06)
      .. controls (11.24,2.57) and (11.24,3.07) .. (11.85,3.58)
    -- (7.8,3.58) -- cycle;
  \draw[chartGray!60, guide] (7.8,.55) rectangle (14.5,3.58);
  \draw[chartGray, densely dashed, line width=.65pt] (11.24,.55) -- (11.24,3.58);
  \draw[chartBlue, line width=.85pt]
    (10.63,.55) .. controls (11.24,1.05) and (11.24,1.56) .. (11.24,2.06)
               .. controls (11.24,2.57) and (11.24,3.07) .. (11.85,3.58);
  \fill[chartOrange] (11.24,2.06) circle[radius=1.55pt];
  \node[text=chartInk] at (9.23,2.06) {Contact side};
  \node[text=chartInk] at (12.96,2.06) {Positive side};
  \draw[chartBlue, line width=.85pt] (7.88,.20) -- (8.22,.20);
  \node[anchor=west, text=chartInk, inner sep=1pt] at (8.28,.20) {Actual free boundary};
  \draw[chartGray, densely dashed, line width=.65pt] (11.45,.20) -- (11.85,.20);
  \node[anchor=west, text=chartInk, inner sep=1pt] at (11.91,.20) {Tangent plane};
\end{tikzpicture}
\caption{Schematic spatial sections for Lemma~\ref{lem:profile-chart}.
  The heat comparison starts at the earlier time \(t_a-\tau-K\ell^2\).
  The dashed box marks the model neighborhood at the intrinsic scale.
  Panel (b) is recentered at the boundary point \((x_*,t_*)\), where
  the planar half-quadratic has coefficient
  \(f(x_*,t_*)/(2\nu_*^{\mathsf T}A^a(x_*)\nu_*)\)
  in front of the squared inward normal coordinate.
  On the \(\rho\)-scale box the pressure error is
  \(O(\rho^2(\rho/\ell)^\alpha)=o(\rho^2)\).}
\label{fig:normal-chart-scales}
\end{figure}
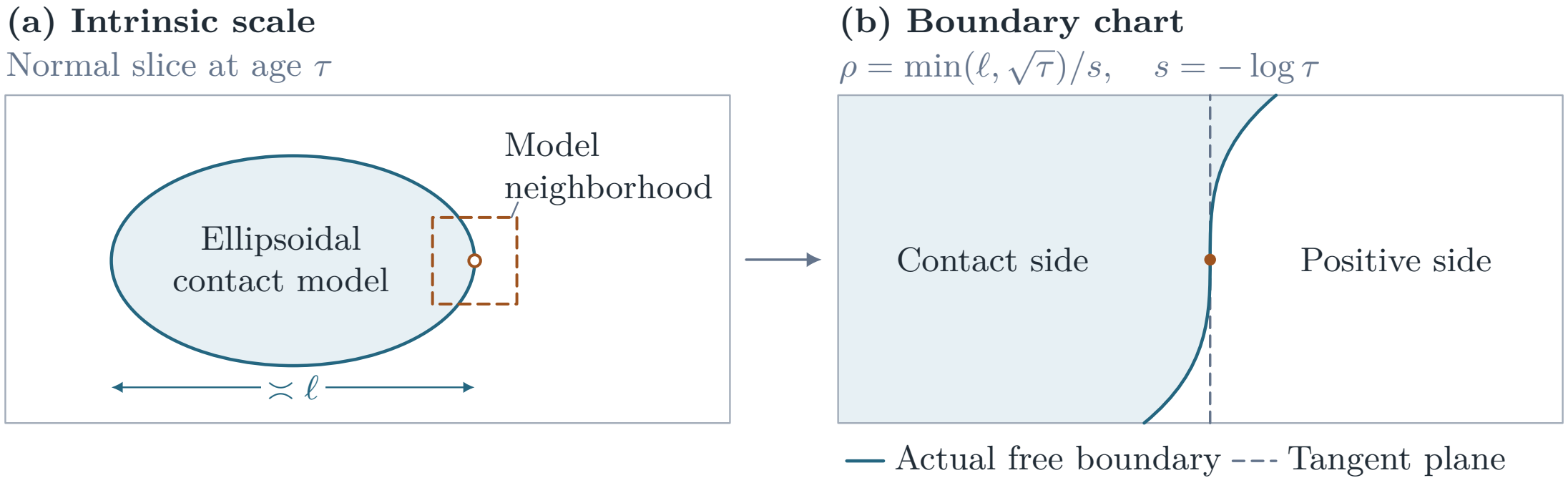

Figure~\ref{fig:normal-chart-scales} shows the normal slice and the
recentered chart at their respective scales.

\begin{proposition}\label{prop:normal-charts}
Extend \(A_s=-C_s\) by zero on the quiet space and let
\(b_s=k+\tr C_s\), taking \(A_s=0\) and \(b_s=k\) if \(E=0\).
Set \(h_s(Y)=b_s+Y^{\mathsf T}A_sY/2\) and
\(\lambda_s(Y)^2=\eps_s h_s(Y)\).
For each fixed \(B>0\), uniformly over \(|Y|\le s^B\), the slices at
length \(\lambda_s(Y)\) and height \(\lambda_s(Y)^2\) converge to
\(W_1\) on bounded normal sets, and \(U_s(Y,z)\gtrsim |z|^2\) for
\(D\lambda_s(Y)\le |z|\le s^B\). On these windows
\(\lambda_s(Y)^2\ge c_\eta e^{-\eta s}\) for each \(\eta>0\),
and at rank two \(\lambda_s(Y)^2\le e^{-c\sqrt{s}}s^{C_B}\).
On logarithmic diffusion buffers the chart property of
Lemma~\ref{lem:profile-chart} holds with
\[
 \ell^2=\tau\lambda_s(y/\sqrt\tau)^2
       =\eps_s(b_s\tau+y^{\mathsf T}A_s y/2),\qquad s=-\log\tau.
\]
\end{proposition}

\begin{proof}
We first compare the pressure slices. When \(E\ne0\),
Propositions~\ref{prop:matrix-sign} and \ref{prop:newton-spectrum}
yield \(b_s\asymp1\), \(0\le A_s\lesssim I\), and on \(E\)
the lower bounds \(A_s\gtrsim L_s^{-1/2}I_E\) for \(k=2\)
and \(A_s\gtrsim s^{-\xi}I_E\) for \(k\ge3\), \(\xi=1/(16k)\).
For these two lower bounds the capacity argument needs only
the fixed exponents \(\beta=1/4\) at rank two and \(\beta=\xi/16\)
at Newtonian ranks. They are strictly below the positive-part
decay exponents, so the same bounds also determine the sign.
When \(E=0\), use \(b_s=k\) and comparison at \(Y=0\).
For \(Y\in E\), \eqref{eq:full-active-height-error} and the mass law
imply \(\overline h_s(Y)/h_s(Y)=1+o(1)\) on each fixed polynomial
window. At rank two,
\(\Delta_s(Y)/\overline h_s(Y)\lesssim L_s^{-1/2}\log L_s=o(1)\),
so Lemma~\ref{lem:mixed-brackets} yields the profile and exterior
bound at either height. At Newtonian ranks we apply
Lemma~\ref{lem:newton-window-comparison} with
\(\Lambda=\max(1,h_s(Y))\). The lower bound ensures its condition
\(1+|Y|^2\lesssim s^\xi\Lambda\), and the upper bound implies
\(\Lambda\lesssim 1+|Y|^2\). The height error satisfies
\(d/\overline h_s(Y)=o(1)\).
Both comparison profiles therefore converge after rescaling to \(W_1\).
The lower comparison yields the exterior estimate up to \(R\).
The quadratic height bound extends it to \(R\le |z|\le s^B\),
since \(N_s(1+|Y|^2)=o(R^2)\).
Because \(h_s\) depends only on \(P_EY\), integrating the quiet
derivatives along the segment from \(P_EY\) to \(Y\) extends
both conclusions to the full window with error
\(\Op(r)=o(\lambda_s(Y)^2)\).
The mass laws and \(1\lesssim h_s(Y)\lesssim1+|Y|^2\)
then yield the stated bounds on \(\lambda_s(Y)^2\).

To apply Lemma~\ref{lem:profile-chart}, we use
Lemma~\ref{lem:mother-anchor} and the normalization in
Section~\ref{sec:base} for the obstacle law and pressure bounds
on the enlarged neighborhood. It remains to check the inner
scale and its stability.
The bounds \(\tau\eps_s\lesssim\ell^2\lesssim\tau\eps_s(1+s)\)
on logarithmically enlarged neighborhoods imply
\(\ell^2\ge c_\eta\tau^{1+\eta}\)
and \(\ell=o(\sqrt{\tau s})\). For \(k\ge5\) and
\(|P_Ey|\asymp\sqrt{\tau s}\), they refine to
\(\ell^2/\tau\gtrsim N_s s^{1-\xi}\to\infty\).
Let \(|y'-y|\le K\ell\) and
\(-K\rho^2\le\tau'-\tau\le K\ell^2\), with \(\rho\) as in
\eqref{eq:rho}. The bounds \(\rho^2\le\tau/s^2\) and
\(\ell^2=o(\tau s)\) imply \(1-K/s^2\le\tau'/\tau\le1+o(s)\),
so \(|s'-s|=O(\log s)\).
With \(\kappa_s=L_s^{-1}\) at rank two and \(s^{-1}\) otherwise,
the neutral and mass equations yield
\(|(\log\eps_s)'|+\|C_s'\|\lesssim\kappa_s\), and the spectral lower
bound on the fixed space \(E\) is at least \(c\sqrt{\kappa_s}\).
Thus the scalar relative change of \(\eps_s,b_s\) is
\(O(\kappa_s\log s)\) and the relative quadratic-form change of
\(A_s\) is \(O(\sqrt{\kappa_s}\log s)\), both \(o(1)\).

In the frozen formula for \(\ell^2\), the change in \(\tau\)
contributes \(O(\eps_s\ell^2)\). Cauchy--Schwarz in the
\(A_s\)-seminorm bounds the relative change from \(y'-y\) by
\(O(\sqrt{\eps_s\|A_s\|}+\eps_s\|A_s\|)=o(1)\).
This proves the scale comparison required by Lemma~\ref{lem:profile-chart}.
\end{proof}
\subsection{Intermediate-rank estimates in physical coordinates}

\begin{proposition}\label{prop:mother-profiles}\label{cor:r6-curved-profiles}
Let \(u\) satisfy the pressure, coefficient and temperature hypotheses
of \eqref{eq:mother-model} on a neighborhood where
\(\mathcal J_u\ge-Cu_t\) in \(\{u>0\}\) and
\(V_t\ge0\) for \(V=u/G(x,t,0)\). At a singular point of rank
\(2\le k<n\), the contact-mass and directional estimates of
Lemmas~\ref{lem:mass} and~\ref{lem:detector}, the affine frames of
Lemma~\ref{lem:mixed-frame}, and the normal profile and chart estimates
of Proposition~\ref{prop:normal-charts} hold. The secant and subspace
bounds for \(V\) in a common physical chart are those of
Lemma~\ref{lem:physical-detector}.
\end{proposition}

\begin{proof}
Lemma~\ref{lem:tensor-thermal-gauge} supplies the local neighborhood,
and Lemma~\ref{lem:mother-anchor} supplies the normal form. In particular,
freezing the tensor at the singular time yields the stated bounds on the
heat residual and its spatial coefficients. The Gaussian and slice
estimates above yield a chart at each singular point and its stability
under \(o(\rho^2)\) pressure perturbations.

To transfer the chart estimates, we express both pressures in a fixed
chart and use the same time-independent multiplier and constant
normalization, which preserve the discrepancy bound. The smooth changes
of coordinates and pressure then transfer the scaled estimates of each
finite order to physical coordinates. In the leading terms and the
secant estimate, each normal-coordinate map enters through its own
linearization, so the maps at the two singular points may differ.
\end{proof}

\section{Affine extraction and matching}\label{sec:matching}

We use the one-point estimates of the preceding section
to compare nearby points of the same intermediate rank. The argument
first identifies affine terms in the derivatives of translated
pressures. It then uses their coefficients to improve the time
estimate on a sequence of nested tangent subspaces.

Let \(a\) be an intermediate-rank singular point with \(W_a\ne0\),
and use the normalized pressure \eqref{eq:mother-normalized}.
On a logarithmic cylinder at backward time \(\tau=r^2\), the
intrinsic chart radius satisfies \(\rho\le r\) and
\(r/\rho=\Op(1)\). Lemma~\ref{lem:mother-chart}, applied with the
pressure supremum plus \(\rho^2\) on cylinders in the positive
phase, extends the bound \(\Op(\tau)\) to each fixed derivative
order in the scaled coordinates \((r,\tau)\).
An order-\(j\) derivative and its affine correction have crude norm
\(\Op(\tau^{1-j})\) by the chain rule.

On smaller buffers, a height \(\Op(Z)\) upgrades by interpolation to
the same bound in each fixed norm provided \(Z\) is bounded below by a
power of \(h\), and the crude order-\(q\) norms are at most \(C_qh^{-A}\)
with \(A\) independent of \(q\). For the derivative bounds this applies when
\(\tau\) is bounded below by a power of \(h\); take \(h=r\) on
unshifted charts. Alternatively, for a zero-trace field, the
Dirichlet estimate controls its order-\(q+2+\alpha\) intrinsic norm
by its height and \(\rho^2\) times the order-\(q+\alpha\) intrinsic
norm of the source. Passing to the scaled norms introduces a subpolynomial
factor, using the supremum bound for H\"older pairs farther apart
than \(\rho\). In particular the quiet estimate
\(\partial_eV=\Op(r^2)\) for \(e\in W_a\) upgrades to first-order
matching through all fixed reserves.

For a spatial displacement \(g_a(p)\) with bounded jets, put
\(V_p(x,t)=V(x+g_a(p),t)\). Subscript \(p\) on a coefficient denotes
the same spatial translation, so \(A_p(x,t)=A(x+g_a(p),t)\).
Write \(\theta_p=\partial_tV_p\), and write \(b_p\) for the
translated normalized drift \(b^V\) in \eqref{eq:mother-normalized}. Set
\[
 L_p=A_p:D^2+b_p\cdot\nabla,\qquad
 P_p=a_p(V_p)\partial_t-L_p+c_p,\qquad
 c_p=a_{p,s}(V_p)\theta_p-\Gamma_{p,s}(V_p).
\]
Thus \(P_p\) is the positive-phase linearization of
\eqref{eq:mother-normalized}. In coefficient derivatives the
superscript \(\mathrm{exp}\) keeps the state fixed.
Given a centered spatial gauge \(g_a\) on \(W_a\), we assume
\(g_a(0)=0\) and that \(Dg_a(0)\) is the inclusion into physical
space. We write \(D_a(p)=Dg_a(p)\) and freeze the metric at
\((x_a,t_a)\), setting \(G_a(p)=A_p(x_a,t_a)^{-1}\). Define
\begin{equation}\label{r7:metric-retraction}
 \mathcal E_a(p)=\big(D_a(p)^*G_a(p)D_a(p)\big)^{-1}D_a(p)^*G_a(p).
\end{equation}
It is a left inverse of \(D_a(p)\). For any parameter covector
\(\beta\) the physical covector \(H=\beta\mathcal E_a(p)\) satisfies
\begin{equation}\label{r7:metric-identities}
 HD_a(p)=\beta,\qquad
 A_p(x_a,t_a)H^\sharp
   =D_a(p)\big(D_a(p)^*G_a(p)D_a(p)\big)^{-1}\beta^\sharp .
\end{equation}
The sharp notation denotes the Euclidean representative of a covector
in the indicated space. The first identity is used for exchange of derivative directions,
and the second puts the leading affine source in a gauge direction.

For a spatially affine \(\ell\), a vector \(J\), and a matrix \(A_*\),
all independent of \(t\) and with \(J,A_*\) independent of \(x\), write
\(K=A_*\nabla\ell\). The product rule in the positive phase yields
\begin{equation}\label{eq:affine-source}
 \begin{split}
 P_p(\ell\theta_p+J\cdot\nabla V_p)
 ={}&-2\partial_t(K\cdot\nabla V_p)
      -2(A_p-A_*)\nabla\ell\cdot\nabla\theta_p\\
 &-(b_p\cdot\nabla\ell)\theta_p+\ell\mathcal F_p
      +(\partial_J A_p):D^2V_p+(\partial_J b_p)\cdot\nabla V_p\\
 &-(\partial_J^{\mathrm{exp}}a_p)\theta_p
      +\partial_J^{\mathrm{exp}}\Gamma_p,\\
 \mathcal F_p={}&(\partial_t A_p):D^2V_p
      +(\partial_t b_p)\cdot\nabla V_p-(\partial_t^{\mathrm{exp}} a_p)\theta_p
      +\partial_t^{\mathrm{exp}}\Gamma_p .
 \end{split}
\end{equation}
The bound \(P_p\theta_p=\mathcal F_p=\Op(1)\) also holds after
taking the matched parameter derivatives in the required scaled
norms. Each corresponding pressure derivative is \(\Op(\tau)\),
whereas \(D^2\) and \(\partial_t\) contribute \(\tau^{-1}\).
For \(\ell=\beta\mathcal E_a(p)(x-x_a)\) we take \(A_*=A_p(x_a,t_a)\).
The bound \(A_p-A_*=\Op(r)\), also for each fixed parameter jet,
then offsets \(\nabla\theta_p=\Op(r^{-1})\). By
\eqref{r7:metric-identities} the first term is the time derivative of a
first directional derivative in the gauge, so the matched parameter
derivatives obey the same \(\Op(1)\) bound. The remaining terms
are estimated with the same derivative orders, using
\(\ell=\Op(r)\).

\begin{lemma}\label{lem:affine}
Let \(g_a\) be a centered spatial gauge on \(W_a\), with \(g_a(0)=0\)
and \(Dg_a(0)v=v\) for \(v\in W_a\), as above. Assume the span
convergence and subpolynomial Gram inverse of Lemma~\ref{lem:mixed-frame}
on cutoff Gaussian slices and on fixed normal positive-phase cylinders at
comparable ages. Assume also the positive-side chart bounds of
Lemma~\ref{lem:profile-chart} on the logarithmic buffers. Let \(\Psi\) have zero regular
trace on the old positive-side charts, height \(\Op(r)\), and source
\(P_0\Psi=\Op(1)\) on fixed logarithmic buffers. Assume these bounds
in the derivative norms used in the boundary estimate, including two
additional orders for the height, and assume
polynomial lateral bounds with exponents independent of the buffer
multiplier. There is a unique pair consisting of a parameter covector
\(\beta\in W_a^*\) and a vector \(J\in W_a^\perp\) such that
\begin{equation}\label{eq:affine}
 \Psi(x,t)=\beta\mathcal E_a(0)(x-x_a)\theta(x,t)+J\cdot\nabla V(x,t)+\Op(r^2),
 \qquad t=t_a-r^2,
\end{equation}
on fixed logarithmic cylinders. The error satisfies the same estimate
through the prescribed finite derivative order.
\end{lemma}

\begin{proof}
Write \(C_a=(A_a/a_*)^{1/2}\), with \(A_a=A(x_a,t_a)\) and
\(a_*=a(x_a,t_a,0)\), and normalize the principal matrix by setting \(x-x_a=C_ax'\). This makes
\(H_a=\partial_t-(A_a/a_*):D^2\) the heat operator. In the normalized coordinates the quiet space is \(W'_a=C_a^{-1}W_a\). Since
\(C_a^{\mathsf T}A_a^{-1}=a_*^{-1}C_a^{-1}\), the range of
\((\mathcal E_a(0)C_a)^{\mathsf T}\) is exactly \(W'_a\).
The projection of \(C_a^{-1}(W_a^\perp)\) onto \((W'_a)^\perp\) is
invertible since its kernel is trivial and the dimensions agree.
When replacing complementary derivatives by those in the projected
frame, the quiet derivative contributions are \(\Op(r)\) after
division by \(r\). The subpolynomial frame normalization preserves their
vanishing in the limit.
The assumed Gram bound and span convergence transfer from the
normal chart. Its linearization changes physical
arguments by \(\Op(r^2)\) and the rescaled columns by \(\Op(r)\)
using bounded Hessians and \(\nabla\theta=\Op(r^{-1})\) in the positive phase.
This last bound controls differences across contact by the zero trace.
The Gaussian density and Jacobian ratios converge to one.

With \(r=e^{-s/2}\), \(x'=rX\), \(t=t_a-r^2\), and
\(\cP=\partial_s-\cL-1/2\), let \(\Omega_s\) be the positive
slice in similarity coordinates. Write \(\cL_+ F\) for the
expression \(\Delta_X F-X\cdot\nabla_XF/2\) on \(\Omega_s\).
The columns before cutoff are
\[
 Z=r^{-1}\Psi,\qquad R_0=\theta,\qquad
 R_i=r^{-1}e_i^*\mathcal E_a(0)(x-x_a)\theta,\qquad
 R_{m+j}=r^{-1}\partial_{n_j} V .
\]
Here \(e_i,n_j\) are orthonormal parameter and complementary
bases. Cut off all fields at \(M\sqrt{s}\), with support
in \(B_{2M\sqrt{s}}\). Their commutators have Gaussian norm
\(O(r)\) by the \(O(e^{-cM^2s})\) tail and the common crude
power bounds, for fixed large \(M\). In the positive phase,
\[
 \cP Z=g,\qquad \cP R_i=g_i-\tfrac12\1_{\{i=0\}}R_0,
 \qquad \|g\|_2+\sum_i\|g_i\|_2=\Op(r).
\]
Indeed, the uncut sources are \(rH_a\) applied to the fields of
height \(\Op(r)\), and \(r^2H_a\theta\). In
\[
 a_*H_aF=P_0F+(a_*-a)\partial_t F+(A-A_a):D^2F
                +b^V\cdot\nabla F-c_0F
\]
the two principal coefficient errors are \(\Op(r)\). With the
height reserves, \eqref{eq:affine-source} and the quiet bounds,
\(H_aF=\Op(1)\) for the height-\(\Op(r)\) fields and
\(H_a\theta=\Op(r^{-1})\). The reserves also bound
\(\|\cL_+R_i\|_2=\Op(1)\).
In the time transport of the zero extensions the moving-boundary
term is the boundary trace times the normal speed, hence is zero.
The corresponding product integrals can therefore be differentiated
using the positive-side age derivatives. Thus
\(\mathsf G_{ij}=\langle R_i,R_j\rangle\) and
\(d_i=\langle Z,R_i\rangle\) are locally absolutely continuous.
Write \(a=\mathsf G^{-1}d=\Op(1)\) and
\(Y=Z-\sum_i a_iR_i\), so \(Y\perp R_i\).
Put \(g_*=g-\sum a_i g_i=\Op(r)\) and
\(b_i=a_i'-\tfrac12\1_{\{i=0\}}a_0\). In the positive phase,
\(\cP Y=g_*-\sum b_iR_i\). Test with \(Y\), and differentiate
\(\langle Y,R_i\rangle=0\) using both evolution equations to obtain
\[
 \begin{split}
 (\|Y\|_2^2)'&=\|Y\|_2^2-2\|\nabla_X Y\|_2^2+2\langle g_*,Y\rangle,\\
 (\mathsf G b)_i&=2\langle Y,\cL_+ R_i\rangle
                     +\langle g_*,R_i\rangle+\langle Y,g_i\rangle .
 \end{split}
\]
The spatial integrations by parts take place in \(\Omega_s\), with
zero traces of both test fields and no term at the cutoff boundary.
The outputs of \(\cL_+\) are extended by zero after differentiation.
A distributional Laplacian of a zero extension could carry a
boundary flux, which vanishes in these pairings with zero-trace
fields. The zero-extended \(Y\) belongs to Gaussian spatial \(H^1\).

Span convergence yields
\(\|\Pi_{\le1}Y\|_2\le\epsilon(s)\|Y\|_2\) with
\(\epsilon(s)\to0\). The Hermite eigenvalues of \(-\cL\) on the
remaining degrees are at least one. Hence the first identity yields
\[
 (\|Y\|_2)'\le -\bigl(\tfrac12-o(1)\bigr)\|Y\|_2+\|g_*\|_2
\]
in the integrated sense, also at zeros of the norm by regularization.
For each fixed small loss, integration from sufficiently large \(s\),
using \(\|g_*\|_2=\Op(e^{-s/2})\), yields the Gaussian bound
\(Y=\Op(r)\). The second identity and the Gram inverse imply
\(b_i=\Op(r)\). For \(i>0\), the equation \(a_i'=b_i\) therefore
implies convergence with error \(\Op(r)\).
The bound \(a_0=\Op(1)\) eliminates the growing homogeneous
solution of \(a_0'-a_0/2=b_0\), giving
\(a_0(s)=-\int_s^\infty e^{(s-\sigma)/2}b_0(\sigma)\,\dd\sigma
=\Op(r)\). Multiplying the projected expansion by \(r\) yields
\eqref{eq:affine} in Gaussian norm on the cutoff.

The physical remainder has zero trace and \(H_a\)-source
\(\Op(1)\) in the required reserves by the same freezing
bounds. In the normalized coordinates propagate its Gaussian
height from \(R=Kr\) to \(r\) by stopped heat comparison in
the ball of radius \(LKr\sqrt{s}\). For \(|x'|\le Ar\sqrt{s}\),
\eqref{eq:heat-gaussian-dual} bounds the earlier-time contribution by
its Gaussian norm times \(C_K\exp(A^2s/[4(K^2+1)])\), since
the elapsed time is \((K^2-1)r^2\) and the old Gaussian has
variance \(2K^2r^2\). This is a direct use of the dual norm on
the growing window. Choose \(K\) large for the requested loss.
The side probability is bounded by
\(C\exp(-c(LK-A)^2s/(K^2-1))\). Choose \(L\) large to
suppress the polynomial lateral data, then take the old cutoff
equal to one on the comparison ball. Its multiplier can be fixed
strictly larger than \(L\), since the old logarithmic age
is \(s-2\log K\). A stop at the phase boundary
has zero data, and the contribution of paths reaching the earlier time slice is bounded by the free heat average of the absolute cutoff
data. The source contributes \(\Op(r^2)\).
The zero-trace Schauder upgrade above yields the reserves.
On a fixed normal positive-phase cylinder, subtract two expansions and divide
by \(r\). The subpolynomial Gram inverse bounds the difference of the
coefficient pairs by \(\Op(r)\). Letting \(r\downarrow0\) proves
uniqueness and cutoff independence.
\end{proof}

\subsection{Ordinary derivatives of translated pressures}

For a list \(I\) of parameter
entries, write \(A_I=\partial_I V_p\) and \(A_\varnothing=V_p\).
The entries are directions in the parameter space. Subsets of \(I\)
refer to list positions and can include repeated directions.
The derivatives are symmetric and multilinear in their entries.
For a scalar parameter write \(A_j=\partial_p^j V_p\).

\begin{lemma}\label{lem:trace}\label{lem:mother-rows}
Set \(K_p(x,t,s)=\int_0^s a_p(x,t,z)\,\dd z\) and
\(F_p=\Gamma_p+\partial_t^{\rm exp}K_p\).
For \(J=K_p,F_p\) write
\(\mathcal R_I(J)=\partial_I[J(V_p)]-J_s(V_p)A_I\).
In the positive phase,
\begin{equation}\label{eq:rawpde}
 P_pA_I=-\partial_t\mathcal R_I(K_p)+\mathcal R_I(F_p)
      +\sum_{\emptyset\ne S\subseteq I}(\partial_SL_p)A_{I\setminus S}.
\end{equation}
At age \(\tau\), fix a target parabolic order \(q\ge0\) in units
\((\sqrt\tau,\tau)\). Assume the order-zero derivative has size \(\Op(\tau)\)
and proper nonempty derivatives of length \(i\) have size \(\Op(U_i)\)
in the scaled norms specified below, where \(U_i=U_1\Lambda^{i-1}\),
\(0<U_1\le1\), and \(\Lambda\ge1\). If these bounds hold through
order \(q+2\), then through order \(q\) one has
\begin{equation}\label{eq:mother-row-source}
 \tau P_pA_I=\Op(\tau+U_j/\Lambda),\qquad j=|I|,
\end{equation}
where the second term is absent for \(j=1\).

Let \(R(p,x,t)\) extend jointly smoothly to the regular boundary from
the positive phase in a flattened parameter-dependent chart, through
the orders used below, and have zero trace there.
Then \(\partial_\alpha R\) has a trace lift. It
is a sum of products of smooth coefficient jets, \(k\ge1\) appended
first directional derivatives, and one derivative of \(R\) with a strict sublist of
\(\alpha\). Each appended first directional derivative is a factor
\(\partial_\mu A_i=A_{(i,\mu)}\), possibly spatially differentiated,
whose entries \(i,\mu\) come from \(\alpha\). There are at most
\(|\alpha|\) parameter labels and at most \(2k\) spatial derivatives
across the probes and the differentiated \(R\) factor. A first derivative
\(A_i\) has zero trace, so a derivative of order \(j\ge2\) has a lift \(B_I\)
with counts
\begin{equation}\label{eq:tracecounts}
 k\ge2,\qquad \sum_{\ell=1}^k |I_\ell|\le j,\qquad
 \sum_{\ell=1}^k |\gamma_\ell|\le 2(k-1),\qquad
 \text{factor }\ell=\partial_x^{\gamma_\ell}A_{I_\ell}.
\end{equation}
If the proper-derivative bounds hold through order \(q+2k\) for the
factors in a \(k\)-factor term, that term and its age-weighted
operator image have size, through order \(q\),
\begin{equation}\label{eq:trace-weight}
 \Op\!\left(U_j\left(\frac{U_1}{\tau\Lambda}\right)^{k-1}\right).
\end{equation}
For a general lift term with \(k\) appended first directional derivatives, assume
the probes and the lower append of \(R\) have size \(\Op(\tau)\)
through order \(q+2k+2\). The term and its age-weighted operator
image then have size \(\Op(\tau)\) through order \(q\).
The initial derivative bounds apply also when \(q=0\).
\end{lemma}

\begin{proof}
Differentiate
\(\partial_tK_p(V_p)-L_pV_p=-1+F_p(V_p)\).
The derivative of the complete derivative uses
\(\partial_t[a_p(V_p)]-F_{p,s}(V_p)=c_p\), proving
\eqref{eq:rawpde}. Each composition remainder consists of
explicit coefficient derivatives and products of \(k\ge1\)
proper nonempty derivatives of total length at most \(j\).
The explicit derivatives vanish at pressure zero, and after
composition their time derivatives are \(\Op(1)\).
Multiplying the differentiated mass term by \(\tau\)
offsets the time derivative on a product. The product height
for \(k\ge2\) is at most
\(\Op(U_j(U_1/\Lambda)^{k-1})\), and that for a single proper
derivative is at most \(\Op(U_j/\Lambda)\). The spatial operator on
the order-zero derivative and the pure coefficient terms have
age-weighted size \(\Op(\tau)\). These estimates in each
fixed scaled norm prove \eqref{eq:mother-row-source}.

At a regular face \(D^2V_p=\nu\otimes\nu/(\nu^{\mathsf T}A_p\nu)\)
by the vanishing first jets and the phase equation.
Differentiating \(\nabla V_p(X(p,y,t),t)=0\) at fixed \((y,t)\)
yields \(\nu\cdot\partial_iX=-\nu\cdot A_p\nabla A_i\).
Thus
\[
 {\mathcal D}_i=\partial_i-(A_p\nabla A_i)\cdot\nabla
\]
is tangent to the boundary in \((p,x)\) at fixed time. The joint
one-sided regularity permits successive tangential differentiation
of the trace. Apply the ordered product of the \({\mathcal D}_i\)
to \(R\). Its total trace vanishes, and the negative
of all but its leading term is the lift. Each spatial part adds one
probe and at most two spatial derivatives on the pressure factors.
Each parameter derivative assigns one label to a factor, with a
possible assignment to a coefficient. Derivatives of \(A_p\) are
bounded. Apply this also to \(R=A_i\), whose first jet formula yields
zero trace, to obtain \eqref{eq:tracecounts}.

For a derivative lift, the product of the \(k\) heights is
multiplied by \(\tau^{-(k-1)}\) from the spatial derivatives,
which proves \eqref{eq:trace-weight}. For a general lift there
are \(k+1\) factors of height \(\Op(\tau)\) and \(2k\)
derivatives. In the scaled norms the weighted operator uses
two additional orders, and the factor of \(\tau\) on the
potential offsets the temperature derivatives. Six additional
orders per omitted entry suffice. Each derivative factor omits
at least \(k-1\) entries and needs at most \(2k\) orders, while
the lower appended derivative of \(R\) omits at least \(k\)
entries and needs at most \(2k+2\) orders. We keep \(2k+2\)
additional orders for its first-order factors as well.
\end{proof}

To estimate derivatives after translation, consider a shift
\(\Delta(p)\) with \(\Delta(0)=0\). The jet of
\(F(p,x+\Delta(p),t)\) is obtained by partitioning any
sublist of labels into blocks hitting \(\Delta\). With \(q\)
shift blocks the remaining parameter jet of \(F\) takes \(q\)
spatial derivatives. At age \(r^2\), if the shift jets have
size \(\Op(h)\), \(r\asymp h\), and the remaining derivative is
matched, each such term has size \(\Op(h^q r^{2-q})=\Op(h^2)\).

An axis derivative is matched if
it has size \(\Op(r^2)\) at age \(r^2\) on old logarithmic
buffers with the specified finite reserves. The order-zero derivative
matches by quadratic growth and the charts. A finite family
of such bounds can be localized.

Taylor's formula will be applied on a fixed cylinder in the positive phase. On such a cylinder along the ray \(p=sw\), if
\(\partial_w^jF(0)=\Op(r^2)\) for \(j<K\) and
\(\partial_w^KF=\Op(Z)\) along the ray, then Taylor's integral
formula yields
\begin{equation}\label{eq:row-taylor}
 F(sw)=\Op(r^2+|s|^K Z).
\end{equation}
The formula holds through the target finite reserve for bounded
\(s\): derivatives and H\"older differences commute with the
integral, since the box and its age units are fixed.

Coefficient derivatives can be recovered from the affine frame. On a normal positive-phase cylinder of scale \(r\), the affine columns
are \(\theta_p\), \(\ell_i(p,x)\theta_p/r\) with
\(\ell_i(p,x)=e_i^*\mathcal E_a(p)(x-x_*)\), and
\(r^{-1}\partial_n V_p\) for complementary directions.
The gauge has bounded jets and \(Dg(0)e_i=e_i\) is quiet.
With matched pure appends the column jets are \(\Op(1)\), since
\(\partial_t A_\alpha\) and \(r^{-1}\nabla A_\alpha\) have
that size. The axis Gram inverse reads every coefficient jet
of a field whose append jets are \(\Op(r^2)\), with the same
\(\Op(r^2)\) error. Induct in the append length using Leibniz:
a derivative landing on a column uses a lower coefficient jet.

For a spatial gauge, isolating direction \(i\) and differentiating
\(A_i=\partial_{p_i}c\cdot\nabla V_p\) along the remaining entries
gives the identity
\begin{equation}\label{eq:rawaxis}
 A_{I}=\sum_{S\subseteq I\setminus\{i\}}
        (\partial_{S\cup\{i\}}c)\cdot\nabla A_{I\setminus(S\cup\{i\})}.
\end{equation}
Thus an additional entry requires at most one spatial
derivative of the parameter derivatives on proper sublists.
The accompanying gauge coefficients are bounded.
\subsection{Continuation by spatial translation}\label{sec:raw}\label{matching:continuation}

We use a stopped comparison to propagate bounds on translation
derivatives to smaller backward times. Starting within a cylinder of
radius \(D\sqrt{\tau\log(e/h)}\), the lateral exit probability for the
moving outer cylinder with multiplier \(D+a\) is
\(O(\log(e/h)h^{ca^2})\).
Indeed, on the \(j\)-th doubled interval an exit requires displacement
at least \(a\sqrt{2^j\tau\log(e/h)}\) in time at most \(2^{j+1}\tau\).
The bound follows from \eqref{eq:side-buffer} for the divided operator.

\begin{theorem}\label{matching:phase}\label{prop:mother-continuation}
Let \(m\ge1\), \(2<p_0<m+2\), and \(T_0=K_0^2h^2\).
Suppose that the singular point is at the origin in the normalized
physical chart of \eqref{eq:mother-normalized}. Assume the chart
and interior estimates of Lemma~\ref{lem:profile-chart} on the enlarged
cylinders at earlier times, including stability under
\(o(\rho^2)\) perturbations of the unnormalized pressures in the
translated equations. In particular the local chart radii satisfy
\(\rho\le\sqrt\tau\) and \(\rho^2\ge c_\eta\tau^{1+\eta}\) for each
\(\eta>0\), uniformly throughout those buffers. Let \(W\) be its quiet space
and \(c\) a polynomial gauge of uniformly bounded degree and
coefficients, with \(c(0)=0\) and \(Dc(0)\) the inclusion of \(W\).
Set
\[
 V_p(x,t)=V(x+c(p),t),\quad A_I=\partial_I V_p,\quad
 \theta_p=\partial_tV_p,\qquad p=sw,\quad |s|\le C_0h,\quad |w|=1 .
\]
Suppose the derivative lists form a finite family containing
\((w)\), closed under nonempty sublists and under appending \(w\)
up to length \(m+1\). Assume matching at parameter zero through length
\(m\) on enlarged logarithmic cylinders. At the initial scale,
suppose that for \(|I|=m+1\) the expansion is
\[
 A_I(0)=\kappa\ell_I(x)\theta_0+\Op(h^2)
 \qquad\text{at ages comparable to }T_0,
\]
where \(\kappa\in\{0,1\}\), each \(\ell_I\) is bounded and linear
with \(A(0,0)\nabla\ell_I\in W\), and \(p_0<3\) if \(\kappa=1\).
The hypotheses and estimates can be localized uniformly on a
fixed finite dimensional family of tensors of parameter directions. Put
\(\Lambda_\tau=(T_0/\tau)^{1/m}\) and
\(G_I(p,x,t)=\kappa\ell_I(x+c(p))\theta_p\) at the top order.
For \(h^{p_0}\le\tau\le T_0\), on fixed logarithmic buffers,
\begin{align*}
 A_I(sw)&=\Op\bigl(\tau\Lambda_\tau^{j-1}
                         +\1_{\{j=m\}}\kappa h^2\bigr)
                              &&(1\le j=|I|\le m),\\
 A_I(sw)-G_I(sw)&=\Op\bigl(h^2+\1_{\{m=1\}}\kappa h^4/\tau\bigr)
                              &&(|I|=m+1),\\
 V_{sw}-V_0&=\Op\bigl(|s|(\tau+\1_{\{m=1\}}\kappa h^2)\bigr).
\end{align*}
The derivative bounds, including the prescribed higher orders in
the scaled norms, hold in the positive phase up to the boundary.
First directional derivatives extend by zero. The bound for the
difference of pressures holds on the whole cylinder, in both the
normalized and the original variables.
\end{theorem}

\begin{proof}
Choose \(\delta>0\) sufficiently small and
\(0<\omega<\min\{\delta/2,1-2\delta-(p_0-2)/m\}\).
Divide the ages into bands \([T',T]\) with \(T'=Th^\omega\),
shortening the last one at \(h^{p_0}\). For small \(h\) there are
at most \(\lceil(p_0-2)/\omega\rceil+2\) bands.

Use the ordinary weights \(W_j^0=h^{-\delta}\tau
\widehat\Lambda_\tau^{j-1}\), with
\(\widehat\Lambda_\tau=h^{-2\delta}\Lambda_\tau\).
They satisfy \(W_1^0/(\tau\widehat\Lambda_\tau)\lesssim h^\delta\)
and have logarithmic slopes in \([0,1]\);
\(W_{m+1}^0=h^{-(2m+1)\delta}T_0\).
Use \(W_j=W_j^0+\1_{\{j=m\}}E\) for \(j\le m\), where
\(E=\kappa h^{2-(2m-1)\delta}\), and at the top use
\[
 W_{m+1}=W_{m+1}^0+\1_{\{m=1\}}\kappa h^{4-3\delta}/\tau .
\]
When \(\kappa=0\), the affine reference and both extra weights vanish.
The crude chart estimates of Section~\ref{sec:matching} bound the derivatives
of length at most \(m+1\) and their affine references in each fixed
age-scaled norm by \(C_bh^{-A}\), with \(A\) independent of the
requested order \(b\).
The derivative length fixes the power of \(h\) in this estimate.
For each fixed additional order, the change from intrinsic to
parabolic scales introduces only a subpolynomial factor.

Before the induction on the pressure bounds, we fix the target
cylinder and a nested family of larger logarithmic cylinders. One
enlargement is needed for each stopped comparison and each local
derivative estimate, over all derivative orders and intervals
\([T',T]\). Their number is independent of \(h\).
For a stopped comparison, the difference between the radius
multipliers is chosen so that the exit bound in
\eqref{eq:side-buffer}, multiplied by the crude polynomial bound, is
smaller than the corresponding pressure bound. For a local derivative
estimate, the spatial margin contains an intrinsic cylinder because
\(\rho\le\sqrt{\tau}\) and the logarithmic radius is proportional
to \(\sqrt{\tau\log(e/h)}\). The initial estimates hold on the
largest cylinder, with sufficient room for the \(O(h)\) translations.

If the height weight \(Z\) is bounded below by \(h^B\), interpolate with
a crude order \(b\) such that \((q/b)(A+B)<\eta/2\) to obtain order
\(q\) with an additional loss \(h^{-\eta}\). This uses the height on
larger flattened charts and interior boxes before contracting. For
one-sided interpolation at a band endpoint use the older part of the
intrinsic time box. If it crosses the earlier endpoint of the band, use the
previous band or initial time interval at the comparable larger backward times.

On the initial interval of comparable ages use
\[
 V_{sw+q}(x,t)
 =V_q\bigl(x+c(sw)+[c(sw+q)-c(sw)-c(q)],t\bigr).
\]
The bracket vanishes at \(q=0\), and its positive-order jets there
are \(O(h)\). If \(b\ge1\) parameter blocks hit the bracket, the
remaining derivative has length at most \(m\). Its \(b\) spatial derivatives
have height \(\Op(h^{2-b})\) by axis matching and interpolation.
The \(b\) shifts supply \(O(h^b)\). The term without shift blocks
is the shifted axis derivative, whose top reference is exactly \(G_I(sw)\).
This proves the initial height bounds.

Write \(U_j^0=W_j^0(T)\), \(U_j=W_j(T)\) for \(j\le m\), and
set \(U_{m+1}^0=W_{m+1}^0(T)\) for the ordinary top weight.
Write \(\Lambda=\widehat\Lambda_T\). The ordinary weights vary by at most
\(O(h^{-\omega})\) on \([T'/2,2T]\), so
\(U_1^0/(\tau\Lambda)\lesssim h^{\delta-\omega}\) and
\(U_j^0/W_j^0(\tau)\lesssim h^{-\omega}\) on the band.
At age \(2T\), the first band uses the initial time interval and later bands
use the preceding band, since \(2T<T h^{-\omega}\) for small \(h\).
For \(\delta,\omega>0\)
sufficiently small, \(h\widehat\Lambda_\tau\) and \(hU_1/\tau\)
have strictly positive powers of \(h\) uniformly on the band:
use \(p_0<m+2\) for the first margin and, for the extra first
weight when \(m=1\), \(p_0<3\).
Integrating the first directional derivative at age \(2T\) bounds the old pressure
difference by \(\Op(hU_1)\). Kato comparison propagates it through
age \(T'/4\) with coefficient error \(\Op(hT)\). A large radius multiplier makes the lateral exit contribution negligible. For \(g=G(x,t,0)\) and its
translate \(g_p\), the raw pressure difference is
\(g_p(V_p-V_0)+(g_p-g)V_0\). The second term is \(\Op(h\tau)\)
at age \(\tau\) by the old pressure height estimate. Use the same
fixed singular point coordinates for both raw pressures when applying the
chart transfer, then express their chart bounds for \(V_p\) and \(V_0\).
The raw discrepancy divided by the current age is
\(\Op(h^{1-\delta-\omega})\),
with the extra term \(\Op(h^{3-\delta-p_0})\) when \(m=1,\kappa=1\).
Fix \(a>0\) strictly below the relevant positive exponents and
reserve the losses so that the raw discrepancy is \(O(\tau h^a)\).
On the buffered band \(\tau\gtrsim h^{p_0}\). Choose
\(0<\eta<a/p_0\). Dividing by
\(\rho^2\gtrsim_\eta\tau^{1+\eta}\) contributes at most
\(C h^{a-p_0\eta}=o(1)\). The preceding propagation includes
the fixed enlargements of the local \(\rho\)-boxes, since their
time width is \(O(\rho^2)=o(\tau)\) and their radii are comparable
by Lemma~\ref{lem:profile-chart}. This supplies stable charts on
the band before any comparison of the higher derivatives.

For \(\kappa=1\) at the top let \(K=A(0,0)\nabla\ell_I\in W\).
The field \(K\cdot\nabla V_p\) has bounded source by
\eqref{eq:affine-source}, zero trace, and initial height \(\Op(h^2)\).
Stopped comparison and the reserve upgrade yield its time
derivative as \(\Op(h^2/\tau)\).
In \eqref{eq:affine-source} the explicit tensor time derivative
contributes \(\Op(1)\), and \(A_p-A(0,0)=\Op(h)\) while
\(\nabla\theta_p=\Op(\tau^{-1/2})\). The translated affine factor
has size \(\Op(h+\sqrt\tau)\), so
\(P_p G_I=\Op(h^2/\tau)\).

Propagate in derivative order on the positive part of the moving buffer.
For a comparison in height of a derivative of length \(j\), the derivative source
uses two scaled orders of proper derivatives. A \(k\)-factor lift and its
age-weighted operator use at most \(2k\) orders by
\eqref{eq:tracecounts}--\eqref{eq:trace-weight}. A parameter derivative
on a first directional derivative can produce an appended derivative \(A_{(i,\mu)}\).
Each such derivative has length at most \(j-k+1<j\), since the other
\(k-1\) factors each carry a label. Thus \(2(m+1)\) scaled orders of
proper derivatives suffice. Recover these orders
on smaller boxes from the provisional height estimates already
proved at lower lengths. The affine top reference uses the separate
estimate for \(K\cdot\nabla V_p\). The later return to the sharper
weights only uses heights of the appended derivatives and the lifts.
Using the ordinary weights in \eqref{eq:mother-row-source}
and \eqref{eq:trace-weight} yields age-weighted derivative source
\(\Op(U_j^0/\Lambda+\tau)\) and lift with its age-weighted source
\(\Op(U_j^0 h^{\delta-\omega})\). Only the top equation can
use the extra weight \(E\). For \(m\ge2\) it appears in a proper
derivative of length \(m\) and can be accompanied by at most one first
derivative. It therefore adds \(\Op(E)\) to the age-weighted source
and \(\Op(E U_1^0/\tau)\) to the lift and its age-weighted
source. These fit \(W_{m+1}^0\), since
\(E U_1^0/\tau\lesssim h^{2-2m\delta-\omega}\) and \(\omega<\delta\).
For \(m=1,\kappa=1\), the first derivative has weight
\(U_1=O(h^{2-\delta})\). The top equation has age-weighted source
\(\Op(U_1+\tau)\) and lift with its age-weighted source
\(\Op(U_1^2/\tau)\). The latter integrates from \(T\) to the
current age \(\tau\) with a bound of \(\Op(U_1^2/\tau)\),
which is absorbed by the extra top weight.

Apply both signed stopped comparisons to \(A_I-B_I\),
subtracting \(G_I\) at the top. The positive-side trace is zero.
The initial data contribute \(\Op(U_j)\) for \(j\le m\), and
\(\Op(W_{m+1}(T))\) at the top. Sufficiently large buffer
multipliers suppress polynomial lateral data. Time integration
of the preceding sources yields the provisional \(\Op(U_j)\)
in height for \(j\le m\), and
\(\Op(W_{m+1}(\tau))\) for the corrected top derivative.
For terms bounded uniformly after multiplication by the age the
time integrals contribute at most \(C\log(e/h)\), covered by the losses.

For \(j\le m\), integrate the appended derivative within its positive
component towards the axis or towards the endpoint with lift
trace. Relative to \(W_j^0(\tau)\), the ordinary lift contributes
\(\Op(h^{\delta-2\omega})\), and the ordinary appended derivative
contributes \(\Op(h^{1-2\delta-(p_0-2)/m-\omega})\) after integrating
over a parameter interval of length \(O(h)\). Both exponents
are positive by the band choice.
The extra terms are \(hE\), entering at \(j=m-1\) if \(m\ge2\),
and \(\Op(h^3+h^5/\tau)\) from the extra corrected top when
\(m=1\). When \(\kappa=1\), the former is \(o(\tau)\) by
\(3-(2m-1)\delta>p_0\) and the latter fits \(E\) by \(p_0<3\).
Integrating \(G_I\) contributes \(\Op(h(h+\sqrt\tau))\),
also offset by \(E\) in the top append. The axis bound and the
lift then yield \(\Op(W_j(\tau))\) in height. Interpolation on smaller
buffers now yields the output reserves. This closes each band and,
by integration of the first directional derivative across contact, yields the
value discrepancy. Raw normalization adds \(\Op(|s|\tau)\).
For a prescribed final loss, first make \((2m+1)\delta\)
smaller than half that loss and retain the strict age margins.
Next choose \(\omega\) as above. With these two parameters fixed,
only finitely many comparisons, scaled reserves and buffer
contractions are used. Choose their losses, after conversion
to powers of \(h\), within the remaining final loss and the
positive margins of the band argument.
\end{proof}

\begin{corollary}\label{matching:short}
Use \(\kappa=1\) in Theorem~\ref{matching:phase} with \(m=M-1\),
short parameter scale \(H\), and \(B=H^p\), \(p=9/4\), \(r=\sqrt B\).
On the old logarithmic buffers at ages comparable to \(B\),
the value discrepancy is \(\Op(HB)\) if \(M\ge3\) and
\(\Op(H^3)\) if \(M=2\). On a common normal positive-phase cylinder
throughout the ray, derivatives of lengths \(j\le M-2\) are \(\Op(B)\)
and the penultimate derivatives satisfy
\begin{equation}\label{eq:short-penultimate}
 A_I(sw)=
 \left(s\ell_{(I,w)}(x)+\int_0^s \ell_{(I,w)}(c(vw))\,\dd v\right)
       \theta_{sw}+\Op(B),\qquad |I|=M-1 .
\end{equation}
These estimates hold through the prescribed finite reserves.
\end{corollary}

\begin{proof}
Take \(p_0=5/2\). For \(M\ge3\) the top derivative is \(\Op(r+H)\)
on the box, and \(H^2(r+H)=o(B)\) proves the lower-derivative bounds
by axis matching and Taylor's formula. Integrate the top
derivative for the penultimate identity. The axis error is \(\Op(B)\),
and the corrected top integrates to \(\Op(H^3+H^5/B)\),
with only \(H^3\) needed if \(M\ge3\). Replacing \(\theta_{vw}\)
by \(\theta_{sw}\) contributes \(\Op(H^2(r+H)(1+H^2/B))\),
since \(\partial_v\theta_{vw}=\partial_t A_w\).
Since \(r\le H\), both errors are
\(\Op(H^3+H^5/B)=\Op(BH^{1/2})\).
The scalar in
\eqref{eq:short-penultimate} affects only the constant thermal column.
\end{proof}
\subsection{Affine coefficient extraction and transport}\label{sec:transport}

\begin{lemma}
\label{matching:typed}\label{lem:row-readout}
Let \(g_a\) be a bounded spatial gauge with \(g_a(0)=0\) and linear
part equal to the inclusion of \(W_a\). Let \(I\) be an ordered list of at least two parameter directions.
Assume the earlier-time chart and frame bounds from
Lemma~\ref{lem:affine} at each point. The allowed lists of additional
directions form a finite family, closed under taking sublists of
positions and containing the empty list. Suppose there is matching for
the derivatives in the additional directions alone, the first derivatives
\(A_{(v,\alpha)}\) for every \(v\in W_a\) and allowed append
\(\alpha\), and every proper nonempty derivative on a sublist of \(I\) with the
allowed appends. Write \(q\) for the maximum allowed append length.
Then there are
unique coefficient jets on the allowed append tensors, defining
\[
 G_{I,a}(p)=H_{I,a}(p)[x-x_a]\theta_p+
                   J_{I,a}(p)\cdot\nabla V_p,\qquad
 H_{I,a}(p)=\beta_{I,a}(p)\mathcal E_a(p),
\]
with \(\beta_{I,a}(p)\in W_a^*\), \(J_{I,a}(p)\in W_a^\perp\).
For every allowed append \(\alpha\),
\(\partial^\alpha(A_I-G_{I,a})(0)=\Op(r^2)\) with the
prescribed finite reserves. At the axis this reads
\begin{equation}\label{eq:readout}
 A_{I,a}=\beta_{I,a}(0)\mathcal E_a(0)(x-x_a)\theta+
          J_{I,a}(0)\cdot\nabla V+\Op(r^2).
\end{equation}
The coefficients of ordinary affine derivatives are symmetric and
multilinear in the derivative directions on the family where the
coefficients are computed.

For the paired assertion, let \(a,b\) be singular points of the same normalized
solution \(V\) in a common physical chart, on a localized piece of
fixed rank and quiet dimension from Proposition~\ref{prop:mother-quiet-geometry}.
For \(h=|x_b-x_a|>0\), take \(r=Kh\), with \(K\) fixed and large,
and use the common earlier time \(t_*=\min(t_a,t_b)-r^2\). Use a
box of space scale \(r\) and time scale \(r^2\) at this time with a
fixed enlargement that stays normal-positive relative to both singular points and has ages comparable to \(r^2\) at both. The frame
bound is used on the common box at \(p=0\). The geometric construction
below obtains such boxes from full-spine and first-quadratic
localizations alone.
Identify the parameter spaces by aligned orthonormal frames, with
the same directions in the original and appended lists at both singular points. Suppose the
corresponding centered gauge jets differ by \(\Op(h)\) through
order \(|I|+q\). This covers the derivatives of the gauge used by the
shift rule, as well as the order \(q+1\) needed for the retraction
jets through order \(q\). Then the coefficient jets have the same
modulus and
\begin{equation}\label{matching:typed-chord}
 \partial^\alpha\!
 \left[H_{I,a}(p)(x_b-x_a+g_b(p)-g_a(p))\right]_{p=0}
                                  =\Op(h^2).
\end{equation}
In particular, for \(d=x_b-x_a\) and complementary secants
\(d=P_{W_a}d+\Op(h^2)\), the axis coefficients satisfy
\begin{equation}\label{eq:coeff}
 |\beta_{I,b}(0)(P_{W_b}d)|+
 h|\beta_{I,b}(0)-\beta_{I,a}(0)|+
 h|J_{I,b}(0)-J_{I,a}(0)|=\Op(h^2),
\end{equation}
where the covectors at the two singular points are compared in the aligned
frames.
\end{lemma}

\begin{proof}
Induct on the append length \(a\le q\), keeping
\(k_a+\alpha_0=k+6(q-a)+\alpha_0\) scaled orders for a
target reserve \(k+\alpha_0\). For an initial derivative of length \(i\)
keep \(k+6(|I|+q+1-i)+\alpha_0\) orders. Set the current
coefficient jets to zero and extend the lower jets polynomially.
The remainder \(R=A_I-B_I-G_{I,a}\) has zero trace and the joint
one-sided regularity of Lemma~\ref{lem:trace}, using the chart
\(X(y,q,t)-g_a(p)\) of the translated family.
Reserve one original entry in \eqref{eq:rawaxis}; the proper derivatives
with the appends remain matched, so \(\partial^\alpha A_I=\Op(r)\).
The same height for \(\partial^\alpha G_{I,a}\) uses the matched
pure appends and the factor \(\Op(r)\) on the thermal column.

All source terms of \eqref{eq:rawpde} use proper or purely appended
derivatives, with at most two parabolic derivatives. The explicit
terms either vanish at pressure zero or use a purely appended derivative.
Thus the appended source is \(\Op(1)\). In
\eqref{eq:affine-source}, fix the spatial evaluation of \(A_*\) at
\((x_a,t_a)\) and let it vary with \(p\) as in
\eqref{r7:metric-identities}. For \(\ell=H_{I,a}(p)[x-x_a]\),
that identity yields
\(K\cdot\nabla V_p=A_{b(p)}\), where
\(b(p)=(D_a(p)^*G_a(p)D_a(p))^{-1}\beta_{I,a}(p)^\sharp\in W_a\).
In a fixed basis of \(W_a\), the append derivatives of this probe
use matched first derivatives with sublists of the allowed append.
This bounds the source of \(G_{I,a}\) by \(\Op(1)\).
A monomial
of \(B_I\) with \(b\) factors omits at least \(b-1\) entries in each
factor. Its reserve covers the \(2(b-1)\) spatial derivatives in
\eqref{eq:tracecounts} and two more orders for \(P_0\).
Commuting \(P_p\) through the appends uses at most two orders of
lower append remainders of height \(\Op(r^2)\); its coefficient
jets have size \(\Op(1)\) by the pure append bounds.
This yields \(P_0\partial^\alpha R(0)=\Op(1)\).

The lift in Lemma~\ref{lem:trace} uses lower remainders and matched
probes; with \(b\) probes the remainder loses at least \(b\) append
entries, leaving the \(2b+2\) orders for the lift and \(P_0\).
Its size is \(\Op(r^2)\) through \(k_a+2+\alpha_0\) and its
source is \(\Op(1)\) through \(k_a+\alpha_0\).
Subtract it and apply Lemma~\ref{lem:affine} on smaller buffers.
The affine frame fixes the current jets in the axis basis
\(\mathcal E_a(0)\), respects the linear relations among the
derivatives and append tensors, and permits extension by orthogonal
projection from their span after singular-value localization.

To see the common-box condition, after the indicated localization fix
a reference spine \(T_*\) with \(\|P_{T_j}-P_{T_*}\|\le1/8\) for
both \(j=a,b\), a unit \(\nu_*\in T_*^\perp\), and a lower bound
\(\lambda>0\) for the nonzero eigenvalues of the first-quadratic
Hessians. Take \(K\) large so that \(h\le r/8\) and
\(|t_b-t_a|\le r^2/4\), using clearing for the latter. The box
\[
 B_{r/8}(x_a+r\nu_*)\times(t_*-r^2/8,t_*+r^2/8)
\]
has the enlargement of spatial radius \(r/4\) and time half-length
\(r^2/4\) with the same center. On it the distances from the two
affine spines are at least \(r/2\), and the ages belong to
\([3r^2/4,3r^2/2]\). The first-quadratic approximation with
error at most \(\lambda r^2/64\) yields \(V\ge7\lambda r^2/64\)
on the enlargement. Bounded gauge derivatives allow the
following comparisons on the smaller box for \(|p|\le cr\)
with fixed sufficiently small \(c>0\). The gauges are applied to the
same pressure at the same physical time, so
\[
 V^b_p(x,t)=V^a_p(x+\Delta g(p),t),\qquad
 \Delta g=g_b-g_a,\qquad \Delta g(0)=0.
\]
Differentiate first in the original entries of \(I\). If
\(\operatorname{Part}(S)\) denotes the partitions of the list positions
in \(S\), the chain rule yields
\[
 A^b_I(p,x,t)=
 \sum_{S\subseteq I}\ \sum_{\mathcal P\in\operatorname{Part}(S)}
 D_x^{|\mathcal P|}A^a_{I\setminus S}(p,x+\Delta g(p),t)
 \left[\partial_B\Delta g(p)\right]_{B\in\mathcal P} .
\]
The empty partition contributes \(A^a_I(p,x+\Delta g(p),t)\).
In the difference after subtracting this term, every partition has a
block containing an original entry. Applying append derivatives to the
difference preserves this property, and the original pressure derivative on a sublist
stays proper. A shift block uses at most \(|I|+q\) entries. At \(p=0\)
each such block contributes \(\Op(h)\), and
each corresponding spatial derivative contributes \(r^{-1}\) in the age
norms. The proper derivatives with allowed appends, including the pure append
derivatives, therefore bound the difference by \(\Op(h^2)\) through the
prescribed reserves. Applying the same shift rule to the small
remainders in the affine expansion preserves that bound: every spatial derivative
coming from a shift uses at least one append entry absent from the
remainder. The translated thermal and gradient columns coincide
exactly with the \(b\)-columns, since \(\Delta g\) depends on \(p\)
alone. With \(C=H_a(x_b-x_a+\Delta g)\), the affine difference is
\[
 \bigl((H_b-H_a)[x-x_b]-C\bigr)\theta_p^b
             +(J_b-J_a)\cdot\nabla V_p^b.
\]
The first gauge jets are the inclusion maps of the aligned quiet frames,
so the quiet projections differ by \(\Op(h)\). The inverse formula
\eqref{r7:metric-retraction}, the bounded inverses at the axis,
and the aligned gauge jets through order \(q+1\) yield
\(\partial^\alpha(\mathcal E_b-\mathcal E_a)(0)=\Op(h)\).
The metric tensors in these formulas are evaluated at the fixed
singular point times \(t_a,t_b\), whose difference is \(O(h^2)\).
Thus \(\beta_a(\mathcal E_b-\mathcal E_a)\) in the
slope and the quiet component of \(J_b-J_a\) each contribute
\(\Op(hr)\), using the pure derivative bounds and the angle estimate.
Let \(\mathcal M_b(p)\) be the map with the \(b\)-columns scaled
as in the coefficient-jet test, and let
\(\mathbf c=(-C,r(\beta_b-\beta_a),rP_{W_b^\perp}(J_b-J_a))\).
The preceding estimates yield
\(\partial^\alpha(\mathcal M_b\mathbf c)(0)=\Op(h^2)\).
By the pure append estimates, every allowed derivative of
\(\mathcal M_b\) at zero has size \(\Op(1)\). For the unknown
\(\partial^\alpha\mathbf c(0)\), Leibniz' rule leaves the leading term
\(\mathcal M_b(0)\partial^\alpha\mathbf c(0)\) and products using
only shorter coefficient jets. Induction with the subpolynomial left
inverse of \(\mathcal M_b(0)\) bounds the coefficient jets
by \(\Op(h^2)\). At the axis the complementary secant yields
\(\mathcal E_a(0)d=P_{W_a}d+\Op(h^2)\); transporting to \(b\)
and replacing \(\beta_a\) by \(\beta_b\) contribute \(\Op(h^2)\).
\end{proof}

\begin{corollary}
\label{matching:long}
Fix \(P_1>2\) and an integer \(M\ge1\) bounding the requested
lengths of derivative lists, and write \(p=sw\) for the long ray.
Take
\[
 N=\max\{M+\lceil P_1\rceil-3,\lfloor P_1\rfloor-1\}.
\]
Suppose a spatial polynomial gauge
of uniformly bounded degree and coefficients matches a downward
closed family through length \(N+1\) containing \((w)\) and closed
under appending \(w\) up to this length. For each requested reference
of length at most \(M\), assume the axis expansion
\[
 A_I(0)=\beta_I\mathcal E_a(0)[x-x_a]\theta_0+\Op(r^2),
 \qquad r=\sqrt{\tau},
\]
with bounded covector \(\beta_I\) and with each proper sublist
of \(I\), also after appending \(w\), in the matched family. On
\(h^{P_1}\le\tau\le C_0h^2\), along a ray of length \(O(h)\),
the value discrepancy is \(\Op(h\tau)\) on the logarithmic buffers.
Each first directional derivative \(A_v\) with \((v,w^j)\) in the matched family
for \(0\le j\le N\) has size \(\Op(\tau)\) on the same buffers.
On a common normal positive-phase cylinder with \(|x-x_a|\lesssim r\), matched
derivatives through length \(M\) have size \(\Op(\tau)\), and the reference derivatives satisfy
\[
 A_I(p)=\beta_I\mathcal E_a(p)[x-x_a]\theta_p+\Op(hr).
\]
The assertions on the box hold with prescribed finite reserves.
An ordinary derivative \(A_J\) of length at most \(M+1\) has size
\(\Op(r)\) on that box if an entry can be reserved in
\eqref{eq:rawaxis} so that all nonempty derivatives on its right-hand
side belong to the matched family and have the extra spatial
derivative in their reserves.
\end{corollary}

\begin{proof}
Since \(N\ge M\) and \(N+2>P_1\), apply
Theorem~\ref{matching:phase} with \(\kappa=0\) and \(m=N\),
at scale \(Ch\) for fixed large \(C\), and exponent in \((P_1,N+2)\).
This yields the value and first-order bounds.
The value bound preserves the normal positive-phase cylinder on the ray.
For a reserve \(k+\alpha_0\) use \(k+2+\alpha_0\) on a larger
fixed box. Intrinsic estimates bound nearby H\"older pairs;
for the other pairs the supremum estimate and
\(\rho^2\gtrsim_\eta\tau^{1+\eta}\) contribute a subpolynomial factor
in the age-scaled norm. This yields one common norm along the ray
with only finitely many extra initial reserves.

For a matched derivative of length \(j\le M\), its axis jets below order
\(K'=N+1-j\) are matched, and its \(K'\)-th ray derivative
has size \(\Op(h^2)\) in this norm by the top estimate.
The Taylor formula \eqref{eq:row-taylor} yields
\(\Op(\tau+h^{N+3-j})=\Op(\tau)\) since \(N+3-M\ge P_1\)
and \(\tau\ge h^{P_1}\). Here the box and its age units are
fixed while integrating the parameter remainder.

For the extra ordinary derivative apply \eqref{eq:rawaxis} at its
distinguished entry. The matched derivatives of length at most \(M\) have size
\(\Op(r^2)\) and one spatial derivative contributes at most \(r^{-1}\)
in the scaled reserves. The order-zero derivative is the base pressure,
whose gradient has size \(\Op(r)\) on the box.
For the ray derivative of a reference \(A_I\), reserve an entry
from \(I\) in the list \((I,w)\). Each nonempty derivative on the
right-hand side is a derivative on a proper sublist of \(I\), with or without
the append \(w\), so the same estimate applies to \(\partial_w A_I\).
If an insertion uses a reference derivative instead, its affine
temperature term must be included. In particular, differentiating
its linear coefficient produces a constant multiple of \(\theta_p\).
The affine representative
with \(\beta_I\) fixed has the same ray derivative bound:
\(\mathcal E_a\) has bounded jets, \(|x-x_a|=O(r)\) and
\(\partial_w\theta_p=\partial_t A_w=\Op(1)\).
Integration yields the reference error \(\Op(r^2+hr)=\Op(hr)\).
\end{proof}
\subsection{Time modulus on a quiet line}

\begin{lemma}\label{lem:quiet-rank-two-profiles}
Suppose the hypotheses of Proposition~\ref{prop:mother-quiet-geometry}
hold. At a rank-two singular point in dimension three whose quiet
line equals the spine, the frame conclusions of Lemma~\ref{lem:mixed-frame} with
\(E=0\) hold on fixed buffered normal positive-phase cylinders and in the
cutoff Gaussian norms. The chart conclusions of
Lemma~\ref{lem:profile-chart} hold on each fixed logarithmic
diffusion buffer, with \(\ell^2=2\tau N_s/L_s\) and
\(\rho=\ell/s\), where
\(s=-\log\tau\). These conclusions follow from the caloric second
limits, the rough mass law and the quiet derivative estimate.
\end{lemma}

\begin{proof}
Use the normalized frozen coordinates of Section~\ref{sec:base}, put
\(r=\sqrt\tau\) and \(\sigma_s=N_s/L_s\), and write \(X=(y,z)\) with
\(z\in\R^2\). By Lemma~\ref{lem:detector} and \(a(r)\asymp N_s\),
the tangential derivative of the excess divided by \(a(r)\) tends
to zero on compact normal positive-phase cylinders, also at comparable ages.
Indeed, after normalization its size is at most
\(Cr\exp(C\sqrt{s})/N_s=o(1)\). Thus the block \(B\) of every second
limit in \eqref{eq:q} vanishes. Its normal coefficient is the
subsequential limit of \(N_s/a(r)\). Dividing by \(N_s\) and using
Lemma~\ref{lem:second-limit} shows that
\begin{equation}\label{eq:quiet-rank-two-second}
 \frac{U_r(X,T)-p(X)}{N_s}\longrightarrow |z|^2/2+2T
\end{equation}
with interior derivatives on compact boxes away from the spine for
\(T<0\). Here \(U_r\) is defined in Section~\ref{sec:base}; the same
limit on every subsequence yields full convergence.

In particular \(u_t(rX,-\lambda r^2)/(2N_s)\to1\) on these boxes,
uniformly for \(\lambda\) in compact subsets of \((0,\infty)\).
Lemma~\ref{lem:mass} bounds this ratio on \(|X|\le s\). Outside
that window the Gaussian tail absorbs \(N_s^{-1}\) and the bounded
physical temperature. This yields cutoff Gaussian convergence with
any fixed polynomial weight. The first blow-up and the spatial
Hessian bound yield the two normal columns
\(r^{-1}\partial_\nu u\to Q\nu\cdot X\) in the same norms. Thus the
temperature column, its product with the quiet linear coordinate,
and the two normal columns, normalized as in
Lemma~\ref{lem:mixed-frame} with \(2N_s\) in place of \(\Theta_s\),
span the affine functions in the limit. This substitution does not
change the limit, since the tangential moment of \(Z_s/N_s\) tends
to zero by the Gaussian second limit. After extracting its constant
multiplier at the singular point, the smooth normalization to \(V\) changes
the rescaled temperature by \(O(r+r^2/N_s)\) and the rescaled spatial
columns by \(O(r)\) on fixed boxes. The weighted Gaussian bounds
allow the same passage in the cutoff norms. In particular the
inverse Gram norms of the original columns are subpolynomial both in
Gaussian norm and on fixed buffered normal positive-phase cylinders.

For the charts, fix a small \(R>0\). On \(|y|\le1,\ |z|=R\),
\eqref{eq:quiet-rank-two-second} yields
\(U_s-(p-2N_s)=N_sR^2/2+o(N_s)\). Let
\(P_b(z)=\sigma_s W_b(z/\sqrt{\sigma_s})\), with \(W_b\) as in
Lemma~\ref{lem:ellipsoid-model}. On the same normal boundary,
\(P_b-(p-bN_s)=o(N_s)\) for any fixed \(b>0\), by the logarithmic
asymptotic and \(\log\sigma_s=-L_s-\log L_s\). On the whole
comparison cylinder \(\{|y|<1,|z|<R\}\),
\eqref{eq:gaussian-slice-residual} and Lemma~\ref{lem:mass} yield
\(\Delta U_s=(1+e_s)\1_{\{U_s>0\}}\) with
\(\|e_s\|_\infty\lesssim N_s\) for large \(s\). The side height
errors are \(O(N_s)\), uniformly for \(R\le1\) and \(b\) near two:
this follows from \(|U_s-p|\lesssim N_s\) and the logarithmic
bound for \(p-P_b\) on the cylinder.

We apply Lemma~\ref{lem:profile-cylinder} with \(H=2\) and
\(d=D R^2\). Its correction multiplier is \(A=O(N_s)\) uniformly
for small \(R\), and \(M\lesssim R^2\) because \(P_b\le p\).
We first choose \(D\) large enough for \(AM\le N_sd/2\) and the
normal trace margins, and then take \(R\) small enough that
\(d<1\) and \(AM\le E\), where \(E=C N_s\) is the lateral
height bound. With these choices and sufficiently large \(s\), the
central slice lies between \((1+A)P_{2+d}\) and \((1-A)P_{2-d}\).
First let \(s\to\infty\), then let \(R\downarrow0\), using the
scaling of \(W_b\), to obtain
\[
 \frac{U_s(0,\sqrt{2\sigma_s}Z)}{2\sigma_s}\longrightarrow W_1(Z)
\]
uniformly on bounded normal sets. At one fixed small \(R\) the
lower comparison also yields \(U_s(0,z)\gtrsim |z|^2\) from
\(D_1\sqrt{\sigma_s}\) up to \(R\), for a fixed \(D_1\).

The quiet derivative estimate changes these pressures by
\(O(\sqrt{s}\,r\exp(C\sqrt{s}))=o(\sigma_s)\) on passing from
\(y=0\) to any \(|y|\le D_2\sqrt{s}\) and below \(|z|=R\).
The exterior lower bound therefore persists there after increasing
\(D_1\). For \(R\le |z|\) in the same logarithmic buffer,
\(N_s(1+s)=o(1)\) makes the height bound of Lemma~\ref{lem:mass}
sufficient. Consequently the slice convergence and exterior bound
are uniform on each fixed logarithmic buffer. From the mass law,
\(\ell^2=o(\tau)\) and \(\ell^2\ge c_\eta\tau^{1+\eta}\).
The scale has no tangential dependence and the age changes in
Lemma~\ref{lem:profile-chart} are \(O(\ell^2)=o(\tau)\), hence
\(|s'-s|=o(1)\). The mass slow variation yields the required
relative \(o(1)\) stability of \(\ell\). Apply the lemma in the frozen
obstacle equation, with its positive sink and bounded pressure derivatives.
In particular spatial nondegeneracy on full slice balls converts
small pressure inside the model conductor to actual contact.
The resulting \(\rho\)-charts transfer under the stated
\(o(\rho^2)\) raw pressure discrepancy. The common frozen chart and
smooth multipliers preserve the scale, age and transfer margins
in physical coordinates.
\end{proof}

\begin{proposition}\label{prop:quiet-line-time}
Under the local-cylinder assumptions of
Proposition~\ref{prop:mother-quiet-geometry}, fix
\(P>2\) and \(0<\varepsilon<1\). The intermediate-rank singular points with
\(\dim W_a\le1\) have a countable cover by singletons and pieces
satisfying \eqref{eq:main-modulus} and
\[
 \|P_{W_a}-P_{W_b}\|\le C h^{1-\varepsilon},\qquad
 |P_{W_a^\perp}(x_b-x_a)|\le C h^{2-\varepsilon},
 \qquad h=|x_b-x_a|.
\]
In dimension three this covers the whole rank-two stratum.
\end{proposition}

\begin{proof}
The argument for \(W_a=0\) uses the secant estimate underlying
Proposition~\ref{prop:mother-quiet-geometry}. After localizing the
clearing constants, we compare at a common earlier time with both
backward times comparable to \(r^2=(Kh)^2\). The fixed constant
\(K\) is large enough that \(h/r\) is in the range of
Lemma~\ref{lem:physical-detector}. Since the same pressure is used at
both points, the discrepancy in that lemma is zero. We obtain
\(h\lesssim h^2\Lambda_k(h)\), which excludes distinct spatial
centers on a sufficiently small piece. Clearing identifies times
at equal spatial centers. For a one-dimensional quiet subspace the
proof below combines the local chart and frame bounds with affine
coefficient extraction, continuation, and the two-center time estimate
in Lemma~\ref{lem:two-center-time}.

On each quiet-line piece in the three-dimensional rank-two case
one has \(W_a=T_a\). Lemma~\ref{lem:quiet-rank-two-profiles}
then yields stable charts and a subpolynomial Gram inverse. The
corresponding first-order bounds through the required derivative orders
follow by interpolation. On other quiet-line pieces these estimates follow
from Proposition~\ref{prop:mother-profiles}. After angular localization
we orient the unit vector \(e_a\) by projecting a fixed vector onto
\(W_a\), and obtain the complementary frame by projection onto
\(W_a^\perp\) followed by orthonormalization. The resulting
orthogonal identification \(O_{ba}\) of the frames at \(a,b\)
satisfies \(\|O_{ba}-I\|=\Op(h)\).

Localize separately the full spines \(T_a\) of the first quadratics
of the normalized pressure \(V=u/G(x,t,0)\), so that
\(\|P_{T_a}-P_{T_*}\|\le1/8\) for one fixed reference plane \(T_*\)
per piece. Fix a common positive lower bound \(\lambda\) for the
nonzero Hessian eigenvalues and localize the convergence radii so
that the first-quadratic approximation has error at most
\(\lambda R^2/64\) on \(B_{3R}(x_a)\times[t_a-3R^2,t_a]\) at
all smaller radii \(R\). These refinements use a countable cover of
the Grassmannian and integer bounds for eigenvalues and radii.
Fix a unit \(\nu_*\in T_*^\perp\). For two distinct singular points use
\(R=Kh\), where \(K\) is large and fixed, and
\(t_*=\min(t_a,t_b)-R^2\). The box
\[
 B_{R/8}(x_a+R\nu_*)\times(t_*-R^2/8,t_*+R^2/8)
\]
has the enlargement
\(B_{R/4}(x_a+R\nu_*)\times(t_*-R^2/4,t_*+R^2/4)\).
Take \(K\) so that \(h\le R/8\) and \(|t_a-t_b|\le R^2/4\)
by the coarse time bound. Since \(|P_{T_i}\nu_*|\le1/8\) for
\(i=a,b\), the enlarged spatial ball stays at distance at least
\(R/2\) from both affine spines. Both ages lie between
\(3R^2/4\) and \(3R^2/2\). The quadratic lower bound and the
approximation error yield \(V\ge7\lambda R^2/64\) on the enlarged
box. The pair therefore admits a common positive-phase cylinder with
the enlargement needed for the affine expansions. On that cylinder
we localize the profile and frame estimates for the finite losses
used below.

Put
\(N=\max\{2,\lfloor P\rfloor-1\}\), and choose
\[
 \max\{2,P-1\}<L<p_0<N+1.
\]
These inequalities admit a choice also when \(P\) is an integer.
We use scalar displacement polynomials \(c_a(p)\) with
\(c_a(0)=0\), \(c_a'(0)=e_a\), and \(P_{W_a}c_a(p)=p e_a\).
Their coefficients are bounded after localization. When comparing
parameter derivatives, identify the scalar entry with \(e_a\).

The first translation derivative is matched by the quiet estimate.
Suppose the derivatives through order \(j-1\) are matched and the existing
displacement coefficients are aligned with modulus \(\Op(h)\), where
\(2\le j\le N\). Set the order-\(j\) coefficient to zero before
applying Lemma~\ref{matching:typed} with no appends. With the pressure
\(V\) and \(\theta=V_t\), its axis expansion is
\[
 A_{j,a}=\beta_{j,a}\bigl(e_a\cdot\mathcal E_a(0)(x-x_a)\bigr)\theta
          +J_{j,a}\cdot\nabla V+\Op(r^2),\qquad J_{j,a}\in W_a^\perp,
\]
where \(\beta_{j,a}\) acts as a scalar on the oriented line and
\(r\) is the square root of the age at \(a\). Equation~\eqref{eq:coeff}
yields, with \(d=x_b-x_a\),
\[
 |\beta_{j,b}|\,|P_{W_b}d|=\Op(h^2),\qquad
 |J_{j,b}-O_{ba}J_{j,a}|=\Op(h).
\]
The boundedness of \(J_{j,a}\) and the estimate for \(O_{ba}-I\)
yield \(|J_{j,b}-J_{j,a}|=\Op(h)\) in ambient coordinates.
The coarse secants yield \(|P_{W_b}d|\ge h/2\) for distinct nearby
singular points. For each positive integer \(q\), localize on
\(|\beta_{j,b}|\ge1/q\) and shrink the spatial diameter until
\(|\beta_{j,b}|\,h/2\le \Op(h^2)\) excludes distinct pairs. These
pieces are singletons. On \(\beta_{j,a}=0\), replace the displacement
by \(c_a(p)-p^jJ_{j,a}/j!\). The order-\(j\) derivative changes by
\(-J_{j,a}\cdot\nabla V\) and is matched, with every earlier derivative
unchanged. The new coefficient is complementary and aligned, as
required for the next step. Use the finite reserves for
Theorem~\ref{matching:phase} and its coefficient estimates and choose any additional
reserves for earlier derivatives before the induction. After finitely many
countable refinements, all orders through \(N\) match on the surviving
pieces.

For two distinct singular points on such a piece, we translate the
first to \((0,0)\) and set \(p=e_a\cdot d\). We compare
\(V(x,t)\) with \(V(x+c_a(p),t)\). Their relevant singular points are \((0,0)\)
and \((z,\sigma)\), with
\[
 z=d-c_a(p)\in W_a^\perp,\quad |z|=\Op(h^2),\qquad
 \sigma=t_b-t_a,\quad |\sigma|\lesssim h^2.
\]
The first identity uses the exact coordinate of the displacement.
Assume \(\sigma\ne0\), since equal times already satisfy the conclusion.
Set \(B=\max\{h^L,|z|^2,|\sigma|\}\) and take the comparison time
\(\tau=C_0B\) for fixed large \(C_0\). It is at least \(h^{p_0}\) and
at most \(K_0^2h^2\) for fixed large \(K_0\). Apply
Theorem~\ref{matching:phase} with \(m=N-1\) and \(\kappa=0\) to the
single repeated direction. The old pressure discrepancy on the
logarithmic buffer is \(E=\Op(h\tau)\). In the quiet rank-two case,
writing \(s=-\log\tau\), the graph scale satisfies
\(\rho^2/\tau=2N_s/(L_s s^2)\). This ratio has a subpolynomial
lower bound by Lemma~\ref{lem:mass}. Thus the positive powers of \(h\)
in the age-relative band discrepancies of Theorem~\ref{matching:phase}
yield \(o(\rho^2)\) on its continuation window. With \(g=G(x,t,0)\)
and \(g_p(x,t)=g(x+c_a(p),t)\), replacing normalized by raw
pressures adds \((g_p-g)V\), of size \(\Op(h\tau)\) on the same
buffer. The two raw pressures are compared in the same fixed
singular point coordinates before transferring their chart bounds to \(V\).
Since
\(h^L\lesssim\tau\lesssim h^2\), \(\log(e/h)\) and
\(\log(e/\tau)\) are comparable. Choose the fixed multiplier of
the continuation buffer large enough to include the trial ball
from Lemma~\ref{lem:two-center-time}. The coefficient translations
differ by \(O(h)\) in space and agree in time. The choice of \(C_0\)
ensures the smallness condition on \((z,\sigma)\) in
Lemma~\ref{lem:two-center-time}, and transversality follows from
\(z\in W_a^\perp\). Its trial estimates yield
\[
 |z|^2=\Op(h^2B),\qquad |\sigma|^{1+\nu}=\Op(hB)
 \quad\text{for every }\nu>0.
\]
For the first inequality use \(h^L\le B\lesssim h^2\) to convert the
loss from \(\tau\) to \(h\). The second uses the first together with
\(E=\Op(hB)\) and \(\tau^2\lesssim h^2B\).
Fix \(\nu>0\) and a loss \(\eta>0\) with
\(\eta+L\nu<1\) and \(\eta+P\nu<L+1-P\).
The ratio \(|z|^2/B\) tends to zero. Also,
\[
 \frac{|\sigma|}{B}\lesssim
 h^{(1-\eta-L\nu)/(1+\nu)}=o(1).
\]
Thus \(B=h^L\) for small \(h\), and the time estimate then yields
\(|\sigma|\lesssim h^{(1+L-\eta)/(1+\nu)}\le h^P\).
The claimed secant and projection bounds are inherited from
Proposition~\ref{prop:mother-quiet-geometry}.
\end{proof}
\subsection{Finite matching and contraction kernels}
\label{flag:flags}

On a profiled piece use \eqref{eq:readout}--\eqref{eq:coeff} in
orthonormal quiet frames aligned to \(\Op(h)\), \(h=|x_b-x_a|\).
Exact coordinates on \(Q\subset W\) mean \(P_Qg(p)=P_Qp\).
Countable localization fixes positive lower bounds for the nonzero
singular values and the constants for the finitely many losses and
reserves at each target order.

\begin{lemma}
\label{matching:exchange}
Let \(I=(J,\eta)\) have the transported affine reference of
Lemma~\ref{matching:typed}, and assume that the first derivative
in direction \(v\), together with its allowed appended derivatives,
is matched. For an allowed append \(\alpha\), suppose all
derivatives on proper sublists of \((J,\mu,v)\) match for each
\(\mu\subseteq\alpha\), including \(\mu=\alpha\). Assume also
that \((J,\mu,v)\) itself matches for every
\(\mu\subsetneq\alpha\), and that \((J,\alpha,v)\) either
matches or has an affine expansion. Write \(C(p)=H_I(p)Dg(p)v=\beta_I(p)(v)\).
Then
\[
 \partial^\alpha C(0)=\beta_{(J,\alpha,v)}(\eta)
\]
with \(\beta=0\) for a matched derivative. In particular, under the
assumptions on proper sublists when the append is empty,
\begin{equation}\label{eq:exit-swap}
 \beta_I(v)=\beta_{I'}(v')
 \quad\text{if } (I,v)\text{ and }(I',v')
             \text{ reorder the same entries}.
\end{equation}
\end{lemma}

\begin{proof}
Reserve \(v\) in \((I,v,\mu)\) and apply the labeled product rule
to \(Dg(p)v\cdot\nabla V_p\). When a direction from \(I\) differentiates \(Dg(p)v\), the
pressure factor is differentiated along a proper sublist of \(I\)
and a sublist of \(\mu\). Matching bounds its spatial derivative
by \(\Op(r)\), including the empty list by the estimate for
the pressure itself. The other terms sum to
\(\partial_\mu[Dg(p)v\cdot\nabla A_I(p)]_{p=0}\).
Replace the appended jets of \(A_I\) by those of \(G_I\) with error
\(\Op(r)\) after the one spatial derivative. The derivative of \(G_I\)
along \(Dg(p)v\) is
\[
 C(p)\theta_p+
 H_I(p)[x-x_a]\,\partial_t A_v(p)+J_I(p)\cdot\nabla A_v(p).
\]
The first-order bounds after appending sublists of \(\mu\) yield
\(\Op(1)\) for the time derivative and \(\Op(r)\) for the spatial
gradient. Since the affine factor and its jets have size \(\Op(r)\)
on the normal positive-phase cylinder, the last two terms contribute \(\Op(r)\).

When reserving \(\eta\) instead, every term in \eqref{eq:rawaxis}
except the spatial derivative of the pressure differentiated along
the full list \((J,\mu,v)\) involves a matched proper sublist. If
the full list matches, that spatial derivative is also \(\Op(r)\).
Otherwise we use its affine expansion.
Its linear thermal factor differentiated along \(Dg(0)\eta\) yields
\(\beta_{(J,\mu,v)}(\eta)\theta\) by \eqref{r7:metric-identities}.
The differentiated temperature and complementary gradient terms contribute
\(\Op(r)\) by the matched first directional derivative \(A_\eta\). Equating the two
formulas yields
\[
 \partial_\mu(C\theta_p)(0)=\beta_{(J,\mu,v)}(\eta)\theta+\Op(r).
\]
For proper \(\mu\subsetneq\alpha\) the coefficient on the right
is zero. Induction on \(|\mu|\) eliminates all lower jets of
\(C\) in the product rule. The thermal column has a subpolynomial
lower bound on the normal positive-phase cylinder by Lemma~\ref{lem:mixed-frame}.
Dividing there and letting \(r\downarrow0\) identifies the last
coefficient and yields the asserted identity, also when
\(\alpha\) is empty.
\end{proof}

\subsection{Admissible derivative lists and reference tensors}

After \(s\ge0\) strict contractions with positive-dimensional
retained subspaces, write
\[
 W=E_{s-1}\oplus Q,\qquad E_i=F_0\oplus\cdots\oplus F_i,
 \qquad 1\le c_0<\cdots<c_{s-1}.
\]
Put \(E_{-1}=0\) and \(c_{-1}=0\). The empty flag has \(Q=W\),
no reference tensors, and zero arrays of restricted coefficients and slopes.
A list \(I\) is admissible if
\(|I_i|\le c_i\) for all \(i\), where \(I_i\) is its
sublist in \(E_i\). Lists use orthonormal labels in the
adapted spaces; all resulting arrays are interpreted multilinearly.
For level \(i\), a reference is a list \((J,\eta_i)\) with
\(|J|=|J_i|=c_i\), \(J\) respecting the earlier filtration bounds, and
\(\eta_i\in F_i\). Its covector is
\[
 B^{(i)}_{(J,\eta_i)}(v)=T_i[J,\eta_i,v],
\]
where the saved symmetric tensor \(T_i\) has degree \(c_i+2\)
and is extended by zero in each entry outside \(E_i\).
The axis derivative is \(B^{(i)}_{(J,\eta_i)}(\mathcal E_a(0)(x-x_a))\theta\)
modulo a matched remainder. Its proper sublists are admissible.
The parent level \(0\) consists of the pure \(F_0\) reference derivatives.

Call a nonempty block \(S\) eligible for output in \(F_i\) if
\[
 S\cap E_i=\varnothing,\qquad
 |S\cap E_j|\le c_j-c_i\quad(j>i).
\]
Its grade is \(c_i+|S|\). Eligibility is equivalent to preserving
all the filtration bounds when \(S\) is attached to any admissible initial list of
length \(c_i\) in \(E_i\).

\begin{lemma}\label{flag:cap-partition}
Let \(I\) be an admissible list of length \(a\). Partition its
positions into nonempty blocks and assign a basis direction to each
block, forming a new list \(I'\). Suppose a filtration bound fails
for \(I'\), and let \(i\) be the first level at which the maximal
excess \(\ell>0\) is attained. A block is compensating at level
\(i\) if its assigned direction is in \(E_i\), all its original
directions are outside \(E_i\), and it satisfies the eligibility
condition at the level of its assigned direction. There are at
least \(\ell\) such blocks, each of grade at most \(a-\ell+1\).
If one has grade \(a\), then \(\ell=1\), its assigned direction
is in \(F_i\), and all other blocks are singletons whose assigned
directions lie in \(E_i\). The list \(I'\) is then a reference
at level \(i\). Moreover, deleting one entry in the smallest
subspace whose bound fails at each stage produces an admissible
sublist in \(\ell\) deletions.
\end{lemma}

\begin{proof}
Put \(s_i=|I_i|\). At least \(c_i+\ell-s_i\) blocks output
into \(E_i\) from outside. If \(c_i-s_i+1\) fail eligibility
at level \(i\), take the largest witnessing level \(j\).
One ineligible block contains \(c_j-c_i+1\) entries in \(E_j\),
and each other ineligible block contains at least one. Adding the
\(s_i\) entries in \(E_i\) exceeds \(c_j\). Thus at least \(\ell\) blocks
are eligible at \(i\), hence at the levels \(k\le i\) of their assigned directions.
The other \(c_i+\ell-1\) or more blocks outputting into \(E_i\)
yield each compensating block \(S\) the bound
\[
 c_k+|S|\le c_i+|S|\le a-\ell+1.
\]
Grade \(a\) forces equality, hence \(\ell=1,\ k=i\) and lists supplied by singleton blocks in \(E_i\). Earlier filtration bounds hold by the choice of \(i\).
Deleting a label in the smallest exceeded space lowers every
positive excess by one.
\end{proof}

For each grade \(n\), write \(x_{i,S}\in F_i\) for arrays indexed
by the eligible blocks of that grade, symmetric in the block entries.
If \(I\) is admissible of length \(n\), let \(S_i=I\setminus E_i\)
and define
\begin{align}
 [\mathcal L_n x]_I
  &=\sum_{\substack{|I_i|=c_i\\n>c_i}}
                  T_i[I_i,x_{i,S_i},\cdot],\label{flag:axis-map}\\
 [\mathcal A_n x]_{k,I,\eta_k}
  &=[\mathcal L_n x]_I(\eta_k),
           \qquad |I_k|=c_k,\quad \eta_k\in F_k .\label{flag:tag-map}
\end{align}
The summands use eligible blocks by admissibility. Only \(i\ge k\)
contribute to the restricted coefficient. In these arrays use a sum over the
multidegrees in the adapted spaces, with the Euclidean tensor
inner products on the symmetric groups of indices. For the tags keep the
testing direction separate from the list. In particular one may
orthogonally separate each array by the number of \(Q\)-labels
and use \(\operatorname{Sym}^{q}Q^*\) as the common \(Q\)-factor
in the part with \(q\) such labels. All adjoints, orthogonal
projections and Moore--Penrose inverses below use these grouped
inner products.

\begin{lemma}\label{all:grade-action}
Suppose all derivatives indexed by admissible lists of length below \(M\) match, and
the reference derivatives have the stated affine covectors. For each
level \(i\), let \(\Delta_i\) be a bounded symmetric jet of
degree \(M-c_i\ge2\) with values in \(F_i\), supported on
eligible blocks and vanishing if every initial lies in the old
spaces \(E_{s-1}\). Precompose the spatial gauge by
\[
 p\longmapsto p+\sum_i\frac{\Delta_i[p^{M-c_i}]}{(M-c_i)!}.
\]
The new gauge preserves the exact \(Q\)-coordinates, the old
reference derivatives, and every match for an admissible list below order \(M\).
The change of the affine covectors on the derivatives indexed by admissible lists of
order \(M\) is \(\mathcal L_M\Delta\). In particular, when
one of the \(M\) entries is a distinguished \(v\in Q\), the change
in the array of earlier restricted coefficients on the other
\(M-1\) entries is
\(\mathcal A_{M-1}\Delta(\cdot,v)\), and the covectors
paired with any final-\(Q\) entry are unchanged.
\end{lemma}

\begin{proof}
The precomposition fixes \(E_{s-1}\) and preserves the \(Q\)-projection,
so the unappended references and exact coordinates are unchanged.
In a chain rule term of length \(a\le M\), a filtration excess \(\ell\)
requires a compensating correction block. Its grade is \(M\),
which by Lemma~\ref{flag:cap-partition} is at most \(a-\ell+1\).
Thus \(a=M\), \(\ell=1\), and the output is a reference with
singleton contributions from the unchanged list \(I_i\) and
one correction block \(I\setminus E_i\). Its covector is
\(T_i[I_i,\Delta_i[I\setminus E_i],\cdot]\).
If all filtration bounds hold for a term containing a correction,
the derivative is indexed by a shorter admissible list and is
matched. This proves the stated action of \(\mathcal L_M\).
Removing a marked entry in the retained subspace leaves the initial list count unchanged and
yields \(\mathcal A_{M-1}\Delta(\cdot,v)\) on earlier restricted coefficients. Evaluation
on \(Q\) vanishes by support of the saved tensors.
\end{proof}

At level \(j>0\) let \(\mathcal A_{c_j}^{<j}\) denote the map for the earlier restricted coefficients,
further restricted to lists in \(E_j\), with the same conventions.
For \(v\in F_j\) use the tests
\[
 L_j(v)_{k,I,\eta_k}=T_j[I,\eta_k,v]
 \qquad
 S_j(v)_{J,\eta_j}=T_j[J,\eta_j,v],
\]
where \(I,J\) lie in \(E_j\), have length \(c_j\), and satisfy
the earlier filtration bounds. The \(L_j\) test has \(k<j\) and \(|I_k|=c_k\).
Call the data normalized if
\begin{equation}\label{flag:normalized}
 L_j(v)\perp\operatorname{im}\mathcal A_{c_j}^{<j},
 \qquad
 |v|\lesssim\|L_j(v)\|+\|S_j(v)\| .
\end{equation}
The second inequality is localized. For \(j=0\) use just the
parent contraction \(S_0\), which has this gap.

\begin{lemma}\label{flag:tag-gap}\label{all:retained-factor}
Write \(\Pi_j\) for projection off the older image of the restricted coefficient map in
\eqref{flag:normalized}, omitting the older component at level zero. For each level the map
\[
 v\longmapsto (S_j(v),\Pi_j L_j(v))
\]
has a localized left inverse. Thus if \(S_j(v)=s\) and
\(L_j(v)=a+\mathcal A_{c_j}^{<j} y\), then
\begin{equation}\label{flag:quotient-gap}
 |v|\lesssim \|s\|+\|\Pi_j a\|.
\end{equation}
For each fixed grade \(n\), the same tests yield a localized
left inverse of \(\mathcal A_n\). Its component with \(q\) retained
entries factors as
\begin{equation}\label{all:retained-product}
 \mathcal A_{n,q}=A_{n,q}\otimes
       \operatorname{Id}_{\operatorname{Sym}^{q}Q^*}.
\end{equation}
The Moore--Penrose inverse and image projection have the same product form.
Restriction to a subspace \(Q_1\subset Q\) replaces only the symmetric
factor.
\end{lemma}

\begin{proof}
Projecting \eqref{flag:normalized} yields \eqref{flag:quotient-gap}.
At the last unresolved level \(j\), use lists \((J,S)\) with
\(|J|=c_j\), \(J\subset E_j\), and testing directions in \(E_j\).
The tests at level \(j\) yield \(S_j(x_{j,S})\), and the earlier unknowns are
\(y_{i,D}=x_{i,(D,S)}\) with \(D\subset E_j\).
Above level \(j\), the margins add to
\((c_j-c_i)+(c_\ell-c_j)=c_\ell-c_i\).
Thus \eqref{flag:quotient-gap} recovers \(x_{j,S}\), and descending
in \(j\) inverts \(\mathcal A_n\). With the grouped inner products
specified after \eqref{flag:tag-map}, group by transverse entry
multiplicities to obtain the product form.
Every entry in the retained subspace passes into the append block unchanged,
so the shared symmetric factor is unaffected by the transverse
matrix. Singular value decomposition yields the inverse and
projection identities, also when \(Q_1\) yields a zero factor.
\end{proof}

\begin{remark}\label{flag:constant-suffices}
The current test \(S_j\) suffices at level zero. At level one,
if \(F_0=\R e_0\), each earlier restricted coefficient has initial list \(e_0^{\otimes c_0}\)
and test entry \(e_0\). The older map is multiplication
by \(T_0[e_0^{\otimes(c_0+2)}]\ne0\) on each \(F_1\) append block,
so \(L_1=0\) by normalization. Thus \(S_j\) suffices at every
level when \(\dim W\le3\), since then a second exit forces
\(\dim F_0=1\). The dimension threshold is sharp for the flag algebra.
Take \(F_0=\operatorname{span}(e_1,e_2)\), \(F_1=\R f\), \(Q\) a line
and \(c_0=1,c_1=3\). Specify the symmetric tensors by
\(T_0[e_j^3]=1\) for \(j=1,2\) and \(T_1[e_1,e_2,f^3]=1\),
with other entries zero. At grade three the older tests have lists
\((e_j,f,f)\) and tags \(e_k\). The older image
\(\{\operatorname{diag}(u_1,u_2)\}\) is orthogonal to
\[
 L_1(\mu f)=\mu\begin{pmatrix}0&1\\1&0\end{pmatrix}.
\]
This verifies the joint gap despite \(S_1(\mu f)=0\), since its lists
have at most one \(F_0\)-label. At the terminal linear test the
projection removes the diagonal correction and retains \(\mu\).
\end{remark}

\subsection{One step of the matching induction}

\begin{proposition}
\label{flag:next-contraction}
On a localized piece as in the paired assertion of
Lemma~\ref{matching:typed}, take a normalized flag, possibly empty.
Suppose the bounded aligned gauge has exact \(Q\)-coordinates, quadratic complementary secants
to \(Q\), and matches the admissible lists through order \(M-1\),
where \(M\ge c_{s-1}+2\). It can be corrected at order \(M\)
while preserving all previous matches and all saved references.
On a countable refinement either all derivatives indexed by admissible lists of length
\(M\) match, the piece consists of singletons, or a strict
positive retained kernel \(Q'\subsetneq Q\) occurs. In the
last case set \(F_s=Q\ominus Q'\), \(E_s=E_{s-1}\oplus F_s\)
and \(c_s=M-1\). The new saved tensor \(T_s\) is supported
on \(E_s\) and satisfies \eqref{flag:normalized}. The corrected
gauge is exact on the old \(Q\), and its order-\(M\) derivatives
satisfying the earlier filtration bounds have the centered affine covectors
\(T_s[I,\cdot]\) with zero complementary gradient term.
In particular those with a \(Q'\)-entry match. The new projections
are aligned and have quadratic complementary secants to \(Q'\).
\end{proposition}

\begin{proof}
Set the working degree-\(M\) gauge coefficients to zero. For an admissible list with \(|I|=M\), let \(B_I\) be the affine thermal covector of
\eqref{eq:readout}--\eqref{eq:coeff}. At a retained level \(k\) fix a reference
\((J,\eta_k)\), and appends \(\alpha\) outside \(E_k\) with
\[
 |\alpha|\le M-c_k-1,\qquad
 |\alpha\cap E_j|\le c_j-c_k\quad(j>k).
\]
Derivatives on proper sublists and first directional derivatives with these appends, as well as
the pure appends, are admissible through \(M-1\).
Thus Lemma~\ref{matching:typed} applies. For \(d=x_b-x_a\) put
\[
 \xi(p)=\mathcal E_a(p)(d+g_b(p)-g_a(p)).
\]
All allowed derivatives of \(H_{(J,\eta_k),a}(p)Dg_a(p)\xi(p)\)
are \(\Op(h^2)\) by \eqref{r7:metric-identities} and
\eqref{matching:typed-chord}. The secant and left inverse yield
\[
 \xi_Q(0)=d_Q+\Op(h^2),\qquad d_Q=P_Qd,\qquad
 \xi_{E_{s-1}}(0)=\Op(h^2).
\]

We first compare the transported coefficients on secants.
Write \(\beta=H_{(J,\eta_k),a}Dg_a\). For a tag \((k,I,\eta_k)\)
of grade \(n\le M-1\), write \(I=(J,\alpha)\) with \(J=I_k\).
Leibniz' rule in the labeled append positions yields
\begin{equation}\label{flag:chord-leibniz}
 \sum_{S\subseteq\alpha}
     (\partial_{\alpha\setminus S}\beta)(0)[\partial_S\xi(0)]
     =\Op(h^2).
\end{equation}
Each coefficient jet here is bounded by Lemma~\ref{matching:typed}.
The \(S=\varnothing\) term uses \(\xi_Q(0)=d_Q+\Op(h^2)\)
and \(\xi_{E_{s-1}}(0)=\Op(h^2)\). Decompose every nonempty
\(\partial_S\xi(0)\) into its \(Q\)-component and its \(F_i\)-components.
Put \(\mu=\alpha\setminus S\). For a component direction \(v\),
the list in the exchange of derivative directions is \((J,\mu,v)\), of length \(n+1-|S|\).
If this list is admissible and its length is at most \(M-1\), all its
sublists match, so Lemma~\ref{matching:exchange} yields
\((\partial_\mu\beta)(0)[v]=0\). For \(v\in Q\) admissibility is automatic.
The only remaining \(Q\)-term therefore has \(S=\varnothing\) and
\(n=M-1\); its coefficient from the same exchange is
\(\mathcal U(v)_{k,I,\eta_k}=B_{(I,v)}(\eta_k)\).

For \(S\ne\varnothing\) and \(v\in F_i\), partition \(I\) into the
block \(S\) and the unchanged singleton positions in \((J,\mu)\),
and assign output \(v\) to \(S\). If the resulting list violates a filtration bound,
the excess is at most one, and \(S\) is the only possible compensating
block. Lemma~\ref{flag:cap-partition} makes it eligible at level \(i\)
and yields \(d'=c_i+|S|\le n\). For \(d'<n\) the coefficient
\((\partial_\mu\beta)(0)|_{F_i}\) thus multiplies a component of the
lower-grade array \(x_{d'}\), where
\(x_d=(P_{F_i}\partial_S\xi(0))_{c_i+|S|=d}\) on the eligible blocks.
At equality Lemma~\ref{flag:cap-partition} makes \((J,\mu)\)
the list supplied by singleton blocks \(I_i\), and the list \((I_i,v)\) is a level-\(i\)
reference. All its proper sublists match, including those obtained by
shortening \(\mu\), so exchange of derivative directions yields its coefficient
\(T_i[I_i,v,\eta_k]\). Conversely, each term in \(\mathcal A_n\) that
can contribute to the tag has \(i\ge k\), \(|I_i|=c_i\), and
\(S=I\setminus E_i\subseteq\alpha\). It is exactly this equality case
in \eqref{flag:chord-leibniz}. Thus the equations are
\[
 \mathcal A_nx_n+\sum_{d'<n}C_{nd'}x_{d'}
       +\mathbf 1_{\{n=M-1\}}\mathcal U(d_Q)=\Op(h^2)
\]
The coefficients are bounded. The distinguished entries determine the
tensor symmetries in \eqref{flag:axis-map}--\eqref{flag:tag-map}.
The left inverses from Lemma~\ref{flag:tag-gap} yield
\(x_n=\Op(h^2)\) successively for all grades \(n<M-1\).
We project the last equation onto the orthogonal complement of the
image of \(\mathcal A=\mathcal A_{M-1}\), using
\(\pi=P_{(\operatorname{im}\mathcal A)^\perp}\). This yields
\begin{equation}\label{flag:projected-chord}
 \pi\mathcal U(d_Q)=\Op(h^2).
\end{equation}
For the final-\(Q\) array \(\mathcal D(v)_{I,q}=B_{(I,v)}(q)\),
both lists \((I,v)\) and \((I,q)\) are admissible for \(v,q\in Q\).
Their proper sublists match, so \(B_{(I,v)}(q)=B_{(I,q)}(v)\).
The axis chord bound for \((I,q)\) and
\(P_{W_a}d-d_Q=\Op(h^2)\) yield \(\mathcal D(d_Q)=\Op(h^2)\).
This is the only array for an empty flag.

We now correct the gauge and extend the thermal tensor.
For a block \(S\) of grade \(M-1\) at level \(i\), prescribe
the degree-\((M-c_i)\) correction into \(F_i\) on \((S,v)\)
as
\[
 \Delta_i[S,v]=-[\mathcal A^\dagger\mathcal U(v)]_{i,S},
 \qquad v\in Q .
\]
By \eqref{all:retained-product} the inverse acts only on
transverse components, preserving the symmetry in all retained
entries including \(v\). The correction is therefore a symmetric
jet when extended by zero on unused multidegrees. By
Lemma~\ref{all:grade-action} the corrected array of restricted coefficients is
\(\pi\mathcal U\) and \(\mathcal D\) is unchanged.

In the aligned frames, \eqref{eq:coeff} yields \(\Op(h)\) differences
of the thermal covectors \(B_I\) and hence of \(\mathcal U\) and
\(\mathcal D\). The same bound for the saved tensors yields it for
\(\mathcal A\) by \eqref{flag:axis-map}--\eqref{flag:tag-map}.
When the domain is nonempty, Lemma~\ref{flag:tag-gap} yields a uniform
bound on \((\mathcal A^*\mathcal A)^{-1}\) after localization.
The identity \(X^{-1}-Y^{-1}=X^{-1}(Y-X)Y^{-1}\) then yields
\(\Op(h)\) differences for \(\mathcal A^\dagger\) and
\(1-\pi=\mathcal A\mathcal A^\dagger\). These maps are zero when
the domain is empty. In particular \(\Delta_i\) have aligned jets,
and the corrected covectors \(B_I+(\mathcal L_M\Delta)_I\) are aligned
by the stated action of \(\mathcal L_M\).

Write \(\mathcal S=(\pi\mathcal U,\mathcal D)\) and let \(Q'=\ker\mathcal S\).
Localize rank and nonzero singular values, so
\(\operatorname{dist}(v,Q')\lesssim|\mathcal S v|\) for \(v\in Q\).
For \(v=d_Q\), the preceding chord bounds and the old complementary
secant yield \(\operatorname{dist}(d,Q')=\Op(h^2)\). In the aligned
coordinates for the old \(Q\)-spaces, a unit vector in \(Q'_b\)
obeys \(|\mathcal S_a v|=| (\mathcal S_a-\mathcal S_b)v|=\Op(h)\).
The same estimate with the singular points interchanged yields \(\Op(h)\)
alignment of the kernel projections, also after returning to the
physical frames. The zero kernel yields singletons by shrinking
and clearing.

The corrected covectors on length-\(M\) admissible lists
define a symmetric \((M+1)\)-tensor \(\widehat T\).
When the maximum excess is greater than one, no single entry deletion
leaves an admissible list, so these tensor coefficients may be set to
zero. For maximum excess one let \(j\) be the first level whose bound fails.
There are \(c_j+1\) labels in \(E_j\), and at most \(c_{j-1}\) in
\(E_{j-1}\), so a label in \(F_j\) exists. Use it as the testing direction:
deleting it lowers the counts at levels \(j\) and later by one, leaving
an admissible list. If all filtration bounds hold, use a testing direction in \(Q\),
where there are at least \(M+1-c_{s-1}\ge3\) labels. Any two choices
whose deletion leaves an admissible list yield the same coefficient by
\eqref{eq:exit-swap}, using matching of proper sublists through
length \(M-1\).

If a marked entry \(v\) is in \(Q'\), choose the testing direction outside
the mark. In the first-violated-level case the remaining list after removing
the test label and \(v\) has exactly \(c_j\) labels in \(E_j\).
Its contraction is therefore a tag of \(\pi\mathcal U(v)\). When all
filtration bounds hold the chosen testing direction is in \(Q\), so the contraction is
a component of \(\mathcal D(v)\). Both vanish. Conversely, every
stack entry is a tensor evaluation on the same marked entry, so the
kernel of contraction by \(v\in Q\) is exactly \(Q'\).

Let \(g_a^{\mathrm{tan}}\) be the gauge after the precomposition, and
write \(J_{I,a}\in W_a^\perp\) for its complementary gradient
coefficient in \eqref{eq:readout}. Define the symmetric degree-\(M\)
jet \(N_a\) by \(N_a[I]=-J_{I,a}\) on admissible lists and zero
on the other multidegrees. Set
\[
 g_a^{\mathrm{new}}(p)=g_a^{\mathrm{tan}}(p)+\frac{1}{M!}N_a[p^M].
\]
All derivatives of the added term below order \(M\) vanish at zero.
At order \(M\) the chain rule changes \(A_{I,a}\) only by
\(N_a[I]\cdot\nabla V\), which cancels its complementary gradient
without changing its thermal covector. The range of \(N_a\) is in
\(W_a^\perp\), so the old \(Q\)-coordinates stay exact. Every admissible list of length \(M\) has at least \(M-c_{s-1}\ge2\) old \(Q\)-labels,
and the correction preserves the lower-order saved references.
Since the precomposed gauges have aligned jets, applying
\eqref{eq:coeff} to those gauges yields alignment of \(J_{I,a}\)
and hence of the normal correction.

If \(Q'=Q\), the thermal covectors on all admissible lists vanish
as well. Otherwise restrict \(\widehat T\) to \(E_s\), which recovers it
by zero extension. The construction of \(\widehat T\) uses the same
admissible multidegrees and testing choices in the aligned old frames,
so its coefficients inherit the \(\Op(h)\) differences of the corrected
covectors. The aligned projections onto \(Q'\) yield aligned frames
for \(F_s=Q\ominus Q'\), and the restriction defining \(T_s\) therefore
has the same modulus.

On the earlier restricted coefficients, passing from \(Q\) to \(F_s\) restricts the common
factor \(\operatorname{Sym}^q Q^*\) to \(\operatorname{Sym}^q F_s^*\)
for each \(q\). By \eqref{all:retained-product} this commutes with the
projection off the older image. Thus for \(v\in F_s\), \(L_s(v)\)
is the restriction of \(\pi\mathcal U(v)\) and lies perpendicular to
\(\operatorname{im}\mathcal A_{c_s}^{<s}\). The final-\(Q\) tests
restrict to \(S_s(v)\). In either array the components with any
\(Q'\)-entry are already zero by the tensor kernel, so the restriction
retains the localized stack gap on \(F_s\). This yields
\eqref{flag:normalized} with the older projection used at the final coefficient estimate.
\end{proof}

\begin{proposition}\label{flag:hierarchy}
On a profiled piece with \(1\le\dim W<\infty\), use the localizations
of Lemma~\ref{matching:typed} for the paired coefficient estimates. Prescribe a finite
depth \(D(M)\ge M\) for each possible saved order \(M\ge2\),
and an initial depth \(D(1)\ge2\). There is a countable
refinement into singletons and pieces with at most
\(\dim W-1\) retained exits. On a piece with \(s\) exits
there are aligned spaces
\[
 W=F_0\oplus\cdots\oplus F_{s-1}\oplus Q,\qquad \dim Q>0,
\]
strictly increasing orders \(M_i=c_i+1\), and normalized
saved tensors \(T_i\) on \(E_i=F_0\oplus\cdots\oplus F_i\).
The saved gauge at level \(i\) is exact on
\(W\ominus E_{i-1}\). It matches the derivatives below \(M_i\)
satisfying the earlier filtration bounds. For each derivative of length \(M_i\)
satisfying the earlier filtration bounds it yields the expansion
\[
 A_{I,a}=T_i[I,\mathcal E_a(0)(x-x_a)]\theta+\Op(r^2)
\]
with the finite scaled reserves. The tensor is extended by
zero in \(W\ominus E_i\). The final gauge is exact on \(Q\),
preserves the saved references, and matches all the derivatives indexed by admissible lists through order \(D(M_{s-1})\), with \(D(1)\) used when
\(s=0\). The complementary chords to \(Q\) are \(\Op(h^2)\).
The coefficients and projections are bounded and aligned.

The assertion and the normalization apply at every finite flag
depth. When the maximum \(\dim W-1\) of retained exits occurs,
every \(F_i\) and \(Q\) is a line. In particular, if
\(D(1)=L_0\) and \(D(M)\le M+L\) for \(M\ge2\), the matching
procedure uses derivative orders at most \(L_0+L(\dim W-1)\).
\end{proposition}

\begin{proof}
Aligned quiet frames follow by projecting a fixed frame and applying
Gram--Schmidt. Start with the inclusion gauge and the empty flag.
Quietness yields matching at order one. At each subsequent order apply
Proposition~\ref{flag:next-contraction} up to the current depth.
A zero kernel yields singletons. At a strict positive contraction
save the corrected gauge and reset the depth. The new bound is automatic
at lower orders, and at the saved order any list satisfying it contains
an entry in the retained subspace and therefore matches. Every strict exit lowers the
retained dimension, so the procedure uses finitely many orders and
thresholds on each countably localized piece.
Under the stated depth bounds the first saved order is at most
\(L_0\), and each reset adds at most \(L\). There are at most
\(\dim W-1\) resets with positive retained dimension.
\end{proof}

\paragraph{Derivative orders in the matching argument.}
For the depths of Proposition~\ref{flag:terminal}, put
\(d=\dim W\) and \(d_0=\max\{2,\lfloor P\rfloor-1\}\).
When \(d\ge1\), the argument above bounds the lengths of the
matched and derivatives with affine expansions by
\[
 N=\begin{cases}
 d_0,&2<P<6,\\
 d_0+(d-1)(d_0-2),&P\ge6.
 \end{cases}
\]
The case of a zero-dimensional quiet subspace is handled by
Proposition~\ref{prop:quiet-line-time} without a flag. At stage \(M\),
the transported level-\(k\) reference of length \(c_k+1\) uses
appends of length at most \(M-c_k-1\). The appended derivatives on proper sublists, first directional derivatives, and pure appends have lengths at most
\(M-1\), \(M-c_k\), and \(M-c_k-1\), respectively. Their filtration constraints are those of Proposition~\ref{flag:next-contraction}.
Exchange of derivative directions uses the formal raw identity of length \(M+1\):
in \eqref{eq:rawaxis}, reserving an entry leaves pressure derivatives of
length at most \(M\) with one spatial derivative. The gauge
derivatives in this product rule are kept through order \(N+1\).

The derivative requirements for Proposition~\ref{flag:terminal}
come from Lemma~\ref{lem:two-center-time},
Theorem~\ref{matching:phase} and Corollaries~\ref{matching:short}
and \ref{matching:long}. Along a long ray the largest required
parameter order is
\(\max\{M_i+\lceil L\rceil-3,\lfloor L\rfloor\}
=M_i+d_0-2\le D(M_*)\), where \(M_*\) is the last saved order.
For \(K\) output orders in Lemma~\ref{flag:flag-readout}, its
shift identity uses \(K+M_i-1-|I|\) orders at length \(|I|\),
with up to \(M_i-1\) further orders for the long-derivative deletions from the derivative list.
The continuation proof propagates heights first and recovers
derivatives by interpolation on larger buffers, using crude
chart bounds through a finite order determined by the desired
loss. Its number of age bands is bounded independently of \(h\).
Thus the final comparison requires a finite order \(K_*\).

For each matched derivative of length \(i\le N\), one can keep
\[
 K_i=K_*+12(N+1)(N-i)
\]
scaled orders, with the fixed H\"older exponent in
Lemma~\ref{matching:typed}. If the total length of an affine expansion with its appends is \(M\), then its initial derivatives of
length \(i\le M-1\) require \(K_M+6(M+1-i)\) orders,
which is at most \(K_i\). In the trace lift of a product of
\(b\ge2\) derivatives, each factor loses at least \(b-1\) labels, and
the lift and its parabolic source require at most \(2b\)
orders. For a remainder lifted with \(b\ge1\) first directional
derivatives, at least \(b\) entries are omitted from the appended
list, leaving the \(2b+2\) orders required by the lift. The probe
orders come from the matched first-order family. The base pressure,
coefficient and chart bounds can consequently be fixed through a
finite larger order before localizing their constants.
\subsection{Final time estimates along the nested subspaces}

We work with the normalized flag of \eqref{flag:normalized},
whose levels are \(E_i=F_0\oplus\cdots\oplus F_i\) and
\(Q_i=W\ominus E_i\), with \(E_{-1}=0\) and \(Q_{-1}=W\).
We write \(Q\) for the final retained subspace. At the \(i\)th
strict contraction, the gauge \(c_i\) is exact in \(Q_{i-1}\)
and yields matching below order \(M_i\) for lists satisfying the
earlier filtration bounds. Its leading thermal tensor is \(T_i\)
on \(E_i\), and the filtration bound at level \(i\) is
\(m_i=M_i-1\).

\begin{lemma}
\label{flag:flag-readout}
At a retained level \(i\), set \(M=M_i\), \(B=H^p\) with \(p=9/4\)
as in Corollary~\ref{matching:short}, and \(r=\sqrt B\).
Suppose \(h^A\lesssim B\lesssim h^2\)
for fixed \(A>2\). A list is admissible here if it satisfies the filtration bounds
at levels \(k<i\).
In this lemma all scaled norms use space scale \(r\) and time scale
\(B\). The scales \(h,H,r\) are comparable up to fixed positive powers,
so the notation \(\Op\) can use any of them as the loss parameter.
Let \(T=\operatorname{im}Dg_a(\xi)\) be the tangent space of the
long gauge at the endpoint \(\xi=O(h)\).
Assume the following conditions on a common normal positive-phase cylinder.
\begin{itemize}
\item The long family has derivatives indexed by admissible lists through order \(M-1\)
of scaled size \(\Op(B)\), including its base field. Older
references have purely thermal affine expansions with their axis
covectors represented at the endpoint by \(\mathcal E_a(\xi)\)
as in Corollary~\ref{matching:long}, and errors \(\Op(hr)\).
The bounds hold through the
reserves required for shift expansion and insertion of derivative directions on an
enlargement of the box at distance \(O(r)\) from each older
affine origin.
\item The saved short family satisfies the hypotheses of
Corollary~\ref{matching:short} for the admissible lists through
length \(M\), with the required finite scaled reserves. It stays
positive on an enlarged box along its ray to \(v\), with
\(|v|\le H\) and \(v\perp E_{i-1}\oplus Q\). In the common box
coordinates its spatial recentering is \(O(r)\), the short age is
comparable to \(B\), and its endpoint agrees with the long
endpoint \(U\).
\item The quiet spaces, levels and retained spaces of the two gauges
are identified by the isometry taking each long orthonormal frame
vector to its corresponding short frame vector. These vectors
differ by \(\Op(h)\) in physical coordinates. With this identification,
the earlier reference tensors \(T_k^{\rm long}\) and
\(T_k^{\rm short}\), \(k<i\), satisfy
\(\|T_k^{\rm long}-T_k^{\rm short}\|=\Op(h)\), and the earlier
flags on both sides are normalized. The tensor \(T_i\) denotes the
current short tensor.
\item The affine frame at \(U\) uses
\(\mathcal E_*=\mathcal E_a(\xi)\) from \eqref{r7:metric-retraction}.
Let \(\mathcal E_{\rm sh}\) be the retraction from the same formula
at the short axis, using \(Dc_i(0)\) and the short frozen metric
at parameter zero. In the common physical coordinates and aligned
parameter frames, assume
\[
 \|\mathcal E_{\rm sh}-\mathcal E_*\|=\Op(H+h).
\]
The affine frame has scaled inverse \(\Op(1)\) on the constant and linear thermal
columns and the columns \(r^{-1}\partial_eU\) for an orthonormal
basis \(e\) of \(T^\perp\). Also \(P_T\nabla U=\Op(B)\).
\end{itemize}
Then \(|P_{F_i}v|=\Op(r)\), using only the shift identities
through order \(M-1\).
\end{lemma}

\begin{proof}
Identify the two parameter spaces using the aligned orthonormal frames.
At the endpoints put \(Y(p)=g_a(\xi+p)-g_a(\xi)\) and
\(X(q)=c_i(v+q)-c_i(v)\).
Solve \(P_TY(p(q))=P_TX(q)\). The restriction
\(DY(0):W_a\to T\) has a bounded inverse. In the aligned
frames \(DY(0)\) and \(DX(0)\) differ by \(\Op(H+h)\),
so the solution has bounded jets and
\(Dp(0)=\operatorname{Id}+\Op(H+h)\).
Set \(E(q)=X(q)-Y(p(q))\in T^\perp\) and
\(F_q(x,t)=U(x+Y(p(q)),t)\). The short family
\(S_q=F_q(x+E(q),t)\) yields the derivative identity
\begin{equation}\label{flag:shift}
 S_I-F_I=E_I\cdot\nabla U+R_I,
\end{equation}
where \(R_I\) sums over nonempty collections of disjoint nonempty
proper blocks \(D\) of list positions. A term with \(j\) such blocks is a contraction
of \(\nabla^j F_{I\setminus\bigcup D}\) with the \(j\) coefficients
\(E_D\). The only term containing \(E_I\) is displayed separately.
With \(K\) prescribed output orders, it suffices in this shift induction
to keep \(K+M-1-|I|\) scaled orders at order \(|I|\), since \(j\) is
at most the number of removed entries. For the long derivatives take these
reserves with a further \(M-1\) orders for the deletions from the derivative list below.

Write \(\lambda=|P_{F_i}v|\). Below the penultimate order the
short derivatives have size \(\Op(B)\). At order \(M-1\), the saved
axis expansion identifies the slope \(\ell_{(I,w)}\) in
\eqref{eq:short-penultimate} with \(T_i[I,w,\mathcal E_{\rm sh}(\cdot)]\).
For \(v=sw\), the derivative of the short family thus has slope
\(\beta_I\mathcal E_{\rm sh}\), where \(\beta_I=T_i[I,v,\cdot]\)
has size \(O(\lambda)\) by the support of \(T_i\) and
\(v\perp E_{i-1}\). Both the integral in
\eqref{eq:short-penultimate} and the change of affine origin
contribute to the constant thermal column. On the common box,
replacing the short slope by \(\beta_I\mathcal E_*\) changes the
pressure modulo that column by \(\Op(r(H+h)\lambda)\), by the
assumed retraction estimate and \(\theta=\Op(1)\) from the
base-field bounds. In the scaled frame a physical slope of size
\(s\) corresponds to a coefficient of size \(rs\).

Start with the order-zero derivative \(F_\varnothing=U=\Op(B)\).
Induct for \(1\le a=|I|<M-1\) on \(F_I=\Op(B)\),
\(|E_I|=\Op(r)\), and the eligible block bound
\(|P_{F_k}\partial_Dp(0)|=\Op(r)\) at grade
\(a=m_k+|D|\). All filtration constraints use the levels \(k<i\).
Every term in \(R_I\) contains \(j\) factors \(E_D=\Op(r)\)
and \(j\) spatial derivatives of a strictly shorter parameter
derivative, including order zero. The latter is \(\Op(B)\) in the
scaled norms, so these terms are \(\Op(B)\).

In the parameter chain rule for \(F_I\), each partition of \(I\)
contributes one derivative of the long family. For each block \(D\),
the corresponding direction comes from \(\partial_Dp(0)\).
If the resulting list is admissible, the term is \(\Op(B)\) since
these parameter coefficients are bounded. If the maximal filtration
excess is \(\ell>0\), we apply \eqref{eq:rawaxis} with a distinguished
entry in the smallest subspace whose bound fails. Each term removes
that entry and possibly further entries. The maximal excess
decreases by at least one. Continue on the remaining derivative until it
is admissible. This uses at most \(\ell\) spatial derivatives with
bounded gauge coefficients, so its size is \(\Op(r^{-\ell}B)\).
These deletions estimate the derivative of the long family, with the original partition
coefficients still outside the estimate. Lemma~\ref{flag:cap-partition}
provides at least \(\ell\) eligible coefficients. If they all
have lower grade, each brings a factor \(\Op(r)\), which offsets
the derivative loss. A coefficient of grade \(a\) instead forces
\(\ell=1\), with all the other blocks singletons in the reference
list. The coefficient of grade \(a\) belongs to the array \(x\).

In the exceptional terms, each singleton contributes its identity
part and an error of size \(\Op(H+h)\). For output level \(k\),
the identity part uses the initial list \(I_k\) and the block
\(I\setminus E_k\). These terms sum to the slope map
\(\mathcal L_a^{\rm long}x\) in \eqref{flag:axis-map}, formed
from the earlier tensors of the long family. Every error from
a changed singleton still contains the distinguished coefficient,
even when the latter is itself a singleton. Since the long reference
expansions use \(\mathcal E_*\), changes to the singleton contributions
produce an error \(\Op(r(H+h)|x|)\) after removing the constant
thermal term. Errors in the earlier reference expansions also
contain the distinguished coefficient and contribute \(\Op(hr|x|)\).
Below order \(M-1\), the coefficient of the linear thermal term
in \eqref{flag:shift} therefore satisfies
\(\|\mathcal L_a^{\rm long}x\|\le\Op(r+(H+h)|x|)\).
At order \(M-1\), the same comparison yields
\[
 \bigl\|T_i[I,v,\cdot]-(\mathcal L_{M-1}^{\rm long}x)_I\bigr\|
 \le\Op\bigl(r+(H+h)(\lambda+|x|)\bigr).
\]
In both cases apply the left inverse on the restricted coefficients in Lemma~\ref{flag:tag-gap}
to the long flag truncated before level \(i\). The original admissible lists are exactly the lists for this flag. Since \(H+h\) is bounded by a
positive power of \(r\), the inverse estimate absorbs
\(\Op(H+h)|x|\). Below order \(M-1\) this yields
\(|x|=\Op(r)\). The reference factors have size \(\Op(r)\)
because the box lies at distance \(O(r)\) from their origins, so the
exceptional terms also have size \(\Op(B)\). This proves the bound
for \(F_I\) and, by the gradient columns in \eqref{flag:shift},
the bound \(|E_I|=\Op(r)\) since their coefficients are \(r E_I\).
At order \(M-1\) it yields \(|x|=\Op(r+\lambda)\). Only the column of the linear thermal term
is needed at this order.

Use the short flag for the final quotient test. The summands in
\eqref{flag:axis-map} are linear in their reference tensors, and
the initial lists and eligible blocks have identical labels under the
frame isometry. Consequently
\[
 \bigl\|(\mathcal L_{M-1}^{\rm long}
            -\mathcal L_{M-1}^{\rm short})x\bigr\|
 \lesssim \sum_{k<i}\|T_k^{\rm long}-T_k^{\rm short}\|\,|x|
 =\Op\bigl(h(r+\lambda)\bigr).
\]
This error fits \(\Op(r+(H+h)\lambda)\), as does the preceding
error in the linear coefficient by \(|x|=\Op(r+\lambda)\). The short slope
map takes values in covectors supported on \(E_{i-1}\), so tests
on \(F_i\) yield \(S_i(P_{F_i}v)\) directly. For lists entirely
in \(E_i\), all initial lists and eligible blocks in that map also lie in
\(E_i\). Write \(x_i\) for the restriction of \(x\) to these
blocks. In the tests of the earlier restricted coefficients the long contribution after
projection is
\[
 \Pi_i\mathcal A_{m_i}^{<i,{\rm long}}x_i
 =\Pi_i\bigl(\mathcal A_{m_i}^{<i,{\rm long}}
             -\mathcal A_{m_i}^{<i,{\rm short}}\bigr)x_i
 =\Op\bigl(h(r+\lambda)\bigr).
\]
Here \(\Pi_i\) is the orthogonal projection off the short image.
The estimate follows from the slope-map difference and
\(\|\Pi_i\|\le1\). By \eqref{flag:quotient-gap},
\[
 \lambda\lesssim\|S_i(P_{F_i}v)\|+\|\Pi_i L_i(P_{F_i}v)\|
 \le\Op\bigl(r+(H+h)\lambda\bigr).
\]
Absorb the term with \(\lambda\) by \(H+h=O(r^{2/p}+r^{2/A})\).
\end{proof}

\begin{lemma}\label{lem:quiet-retranslation}
Let \(U\) be a nondecreasing normalized translated pressure with singular point
\((z,\sigma)\) and physical quiet space \(W_b\). Put \(w=-P_{W_b}z\),
\(U'(x,t)=U(x-w,t)\). Suppose \(h^L\lesssim B\lesssim h^2\)
for a fixed \(L>2\), \(|\sigma|+|z+w|^2\lesssim B\), and
\(|w|=\Op(h^2)\). At \(-\tau=-C_0B\), for each fixed \(C_0>0\),
the discrepancy on a fixed logarithmic buffer at the origin satisfies
\begin{equation}\label{eq:quiet-retranslation}
 \|U'-U\|_\infty=\Op\bigl(|w|B+|w|^3\bigr).
\end{equation}
Suppose also that \(V_a\) is a nondecreasing normalized translated pressure
of the same equation with an singular point at \((0,0)\) of the same rank and
\(\|P_{W_a}-P_{W_b}\|\le1/2\). Assume \(U-V_a=\Op(hB)\)
on this buffer with the multiplier required in
Lemma~\ref{lem:two-center-time}, and that their coefficient arguments differ by
\(O(h)\) in space and \(O(h^2)\) in time. If
\(|w|^3\lesssim Bh^\gamma\) for some \(\gamma>0\), then for \(C_0\) large,
\begin{equation}\label{eq:quiet-trial-gain}
 |z+w|^2=\Op(E_*^2/B),\qquad
 |\sigma|^{1+\nu}=\Op(E_*),\qquad E_*=hB+|w|^3 ,
\end{equation}
for every \(\nu>0\).
\end{lemma}

\begin{proof}
After fixing \(C_0\), take \(R^2=C_1(B+|w|^2)\) with \(C_1\)
large enough to have \(\sigma-R^2<-\tau\), and compare from
\(\sigma-R^2\) to \(-\tau\) in a ball about \(z\) of radius
\(K R\sqrt{\log(e/R)}\). The target buffer lies well inside this ball
since \(|z|\lesssim\sqrt B+|w|\lesssim R\) and the logarithms of
\(R,B,h\) are comparable. On the earlier time slice
Lemma~\ref{lem:physical-detector} yields the discrepancy
\(\Op(|w|R^2)\) by integrating along \(w\) on an enlarged buffer.
The stopped estimate of Lemma~\ref{lem:mother-kato} adds
\(O(|w|R^2)\) from the coefficient shifts. The side discrepancy
is bounded by \(C|w|\) by the spatial Lipschitz bound. In
\eqref{eq:side-buffer} choose \(K\) to yield tail probability
\(O(R^2)\), so the lateral boundary contribution is \(O(|w|R^2)\).

The corrected singular point is \((z+w,\sigma)\) with \(z+w\perp W_b\).
Thus \(|P_{W_a^\perp}(z+w)|\ge
(1-\|P_{W_a}-P_{W_b}\|)|z+w|\), and the shift
by \(w=\Op(h^2)\) preserves the coefficient bounds. Apply
\eqref{eq:trial-residual} with \(E=\Op(E_*)\), using
\(B^2\lesssim h^2B\) and \(E_*^2/B\lesssim E_*\).
\end{proof}

\begin{proposition}\label{flag:terminal}
Assume the profiled charts, affine frames and two-center estimates of
Lemma~\ref{lem:terminal-age}. Fix \(P>2\) and write
\(d_0=\max\{2,\lfloor P\rfloor-1\}\). In Proposition~\ref{flag:hierarchy}
use the depths
\[
 D(1)=d_0,\qquad
 D(M)=
 \begin{cases}
 \max\{d_0,M\},& 2<P<6,\\
 M+d_0-2,& P\ge6,
 \end{cases}
 \qquad M\ge2 .
\]
The resulting pieces satisfy \eqref{eq:main-modulus}.
\end{proposition}

\begin{proof}
Write \(V_a(x,t)=V(x_a+x,t_a+t)\) and similarly at \(b\).
Equal-time pairs already satisfy the conclusion.
If \(h=|x_b-x_a|>0\), choose \(\xi\in Q_a\) by
\[
 P_{Q_b}g_a(\xi)=P_{Q_b}(x_b-x_a),\quad
 z=x_b-x_a-g_a(\xi),\quad U(x,t)=V_a(x+g_a(\xi),t).
\]
The derivative \(P_{Q_b}|_{Q_a}\) at zero has bounded inverse.
Hence \(\xi=O(h)\) and \(z\perp Q_b\), with \(z=\Op(h^2)\)
by complementary secants and \(g_a(\xi)-\xi=O(h^2)\).
Clearing yields \(|\Delta t|\lesssim h^2\) for \(\Delta t=t_b-t_a\)
and equality of times for \(h=0\).

Put \(z_\perp=P_{W_b^\perp}z\),
\(w=-P_{W_b}z\perp Q_b\). Choose
\(\max\{2,P-1\}<L<d_0+1\), with \(L<5\) when \(P<6\).
On \(h^L\lesssim B\lesssim h^2\), use Theorem~\ref{matching:phase}
with \(\kappa=0\), \(m=d_0-1\), and \(L<p_0<d_0+1\).
The pure \(Q_a\)-derivatives yield \(U-V_a=\Op(hB)\) at age \(C_0B\)
on the logarithmic buffer of Lemma~\ref{lem:two-center-time}.
Use its fixed buffer multiplier when choosing the continuation band.
Choose \(K_0\) so that \(T_0=K_0^2h^2\) includes the comparison times.

If \(P<6\) or the flag is empty, use
\(B=\max\{h^L,|z_\perp|^2,|\Delta t|\}\).
For \(P<6\), \(|w|^3=\Op(h^6)=o(hB)\) since \(L<5\).
An empty flag yields \(w=0\).
Equation~\eqref{eq:quiet-trial-gain} then yields
\[
 |z_\perp|^2=\Op(h^2B),\qquad |\Delta t|^{1+\nu}=\Op(hB).
\]
Choose \(\nu>0\) and a loss \(\epsilon>0\) with
\(\epsilon+L\nu<1\) and \(\epsilon+P\nu<L+1-P\).
Dividing by \(B\) yields \(|z_\perp|^2/B\lesssim h^{2-\epsilon}\)
and \(|\Delta t|/B\lesssim h^{(1-\epsilon-L\nu)/(1+\nu)}\).
Thus \(B=h^L\) for small \(h\), and
\(|\Delta t|\lesssim h^{(L+1-\epsilon)/(1+\nu)}\le h^P\).

For a nonempty flag with \(P\ge6\), we estimate the normal and time differences first. Put \(p=9/4\) and
\[
 B_* = \max\{h^L,|z_\perp|^2,|\Delta t|,|w|^p\}.
\]
Then \(h^L\le B_*\lesssim h^2\), and \(E_*\le hB_*+B_*^{3/p}\)
at \(B=B_*\). In particular
\(|w|^3/B_*\le B_*^{3/p-1}\lesssim h^{2(3/p-1)}\).
Since \(h\le B_*^{1/L}\),
\(E_*\lesssim B_*^{1+\delta}\) with
\(\delta=\min(1/L,3/p-1)>0\). Choose \(\nu=\delta/4\) in
\eqref{eq:quiet-trial-gain} and allow a loss of at most
\(B_*^{-\delta/4}\) in each of its bounds. This yields
\[
 |z_\perp|^2+|\Delta t|=O(B_*^{1+\delta/4}).
\]

The remaining estimate concerns the components along the quiet
subspace. The long family uses the final gauge at \(a\), and the short family
uses the saved gauge at \(b\). Use the frames of
Proposition~\ref{flag:hierarchy} to identify their corresponding
levels and retained spaces. The earlier tensors for the final
gauge at \(a\) are exactly the saved tensors at \(a\), since the
hierarchy preserves those references. Their differences from the
saved tensors at \(b\) are \(\Op(h)\) in the paired frames by
the coefficient alignment of the hierarchy. This alignment is
obtained from \eqref{eq:coeff} and the tensor operations of
Proposition~\ref{flag:next-contraction}. Those operations use the
same patterns of derivative directions at both singular points and bounded inverse and
projection maps on the localized ranks. All short spaces in the
following formulas are at \(b\). At a retained level \(i\) put
\[
 v_i=P_{Q_{i-1}}w,\quad d_i=P_{E_{i-1}}w,\quad D_i=B_*+|d_i|^2,
 \qquad z_i'=z+c_i(v_i)+d_i.
\]
Then \(z_i'=z_\perp+O(|w|^2)\), and
\begin{equation}\label{eq:terminal-age-guards}
 h^L\le D_i\lesssim h^2,\qquad
 |z_i'|+|d_i|\lesssim\sqrt{D_i},\quad |\Delta t|\lesssim D_i,
 \quad |v_i|\le B_*^{1/p}\le D_i^{1/p}.
\end{equation}
Indeed \(|d_i|\le|w|=\Op(h^2)\) and \(|w|^2\le B_*^{2/p}\).
The endpoint identity is
\[
 \widehat V_q^i(x,t)=V_b(x-z_i'+c_i(q),t-\Delta t),
 \qquad U(x,t)=\widehat V^i_{v_i}(x+d_i,t).
\]

The two families are compared at backward time \(C_0D_i\), with
\(C_0\) fixed and large. Set \(D=D_i\),
\(H=D^{1/p}\), \(r=\sqrt D\), and take the short ray direction
\(w_i\) along \(v_i\), or any unit vector in \(Q_{i-1}\) if \(v_i=0\).
Corollary~\ref{matching:short} carries the axis slope into
\eqref{eq:short-penultimate}, so its retraction uses
\(D_{\rm sh}=Dc_i(0)\) and \(G_{\rm sh}=A(x_b,t_b)^{-1}\).
The recentering in the endpoint identity changes only the constant
of this affine function. The long endpoint retraction uses
\(D_*=Dg_a(\xi)\) and \(G_*=A(x_a+g_a(\xi),t_a)^{-1}\).
The metrics are evaluated in the same physical chart of the common equation. Their evaluation points differ by \(O(h)\) in space and
\(O(h^2)\) in time, so \(\|G_{\rm sh}-G_*\|=O(h)\).
The two axis inclusions differ by \(\Op(h)\) in the paired frames.
Bounded second gauge jets and \(\xi=O(h)\) yield
\(\|D_{\rm sh}-D_*\|=\Op(h)\). Uniform ellipticity and the uniform
lower singular value bounds of the two tangent maps make
\((D^*GD)^{-1}D^*G\) locally Lipschitz in these estimates, by the
matrix inverse identity. Consequently the two retractions differ by
\(\Op(h)\), which verifies the \(\Op(H+h)\) hypothesis of
Lemma~\ref{flag:flag-readout}. For the shift identity, the short
endpoint tangent map is \(Dc_i(v_i)\). Its additional change from
\(D_{\rm sh}\) is \(O(H)\) by the bounds on \(v_i\)
and the gauge jets.

On a time enlargement of size \(O(D)\), both ages stay comparable
to \(D\) by \(|\Delta t|\lesssim D\). The \(O(r)\) recenterings fit the
logarithmic buffers because \(\log(e/H)\asymp\log(e/h)\). The short
age lies in the continuation window since \(H^{5/2}=o(D)\) and
\(D=o(H^2)\). The long age is above the threshold \(h^{p_0}\) for
\(p_0>L\), because \(D\ge h^L\). Thus fixed enlargements of both
time windows retain the strict margins used in the derivative estimates.

Short appends in \(Q_{i-1}\) preserve the earlier filtration bounds, and
Corollary~\ref{matching:short} yields short value error \(\Op(H^3)=o(D)\).
Long appends in \(Q_a\) preserve all the filtration bounds,
and first directional derivatives with long appends use at most one entry in each
\(E_k\). Admissible lists through order \(M_i-1\) for the earlier filtration bounds also satisfy the current and later filtration bounds. Proper sublists of
older references with one long append have length at most \(M_i-1\).
Hence Corollary~\ref{matching:long} applies with \(P_1=L\) and
derivative bound \(M_i-1\), because
\[
 N_i+1=\max\{M_i+\lceil L\rceil-3,\lfloor L\rfloor\}
      =M_i+d_0-2\le D(M_*),
\]
where \(M_*\) is the last saved order.
It yields long value error \(\Op(hD)\) and the required endpoint derivatives
from the saved thermal references. The ordinary insertion bound
uses only matched derivatives at the distinguished entry. When a partition
produces an older reference, Lemma~\ref{flag:flag-readout} uses
its transported affine expansion. Its constant thermal component
is handled by the constant column of the affine frame.
At \(\xi=0\) use the axis bounds.
For \(T=\operatorname{im}Dg_a(\xi)\), the first directional derivatives yield
\(P_T\nabla U=\Op(D)\) since \(Dg_a(\xi):W_a\to T\) has bounded inverse.

Use an enlarged normal positive-phase cylinder for \(V_a\) at distance \(O(r)\)
from the older affine origins. It stays positive along both rays
by the endpoint identity and the two \(o(D)\) value errors.
The signed difference equation underlying
\eqref{eq:pressure-kato} has source \(\Op(h)\) in the scaled
norms there: the laws differ by a translation of size \(O(h)\)
and \(U_t,D^2U=\Op(1)\). Its coefficients have the required
reserves, so interior estimates upgrade the value error to
\(Z=\Op(hD)\) in the scaled norms on a smaller box.

To establish the frame at this finite age, write \(C\) for the
differential of the inverse frozen normal chart at \(a\), so
\(CC^{\mathsf T}=A(x_a,t_a)/a(x_a,t_a,0)\). Let
\(W'=C^{-1}W_a\) be the quiet space in normalized coordinates. The
map \(\mathcal E_a(0)C\) annihilates \((W')^\perp\), since the
frozen metric in \eqref{r7:metric-retraction} is a scalar multiple
of the Euclidean metric in the normalized coordinates. Its restriction to \(W'\)
is an isomorphism. The map
\(P_{(W')^\perp}C^{-1}:W_a^\perp\to (W')^\perp\) is also an
isomorphism. For \(v\in W_a^\perp\),
\[
 \bigl|P_{(W')^\perp}C^{-1}v\bigr|
 =\operatorname{dist}(C^{-1}v,C^{-1}W_a)
 \ge \|C\|^{-1}\operatorname{dist}(v,W_a)=\|C\|^{-1}|v|.
\]
Using its bounded inverse to select complementary gradient directions in
the physical frame introduces only quiet gradient components in the
normalized frame. Their scaled size is \(\Op(r)\) by the quiet estimate.
Replacing the spatial chart by its differential at this scale also
contributes \(\Op(r)\) in the scaled columns, by its quadratic coordinate
error and the fixed-order pressure bounds on the positive box.

With the active and thermal normalizations of
Lemma~\ref{lem:mixed-frame}, the columns for \(V_a\) converge to
an affine basis after these changes of basis. These columns use the
physical retraction at parameter zero and the complementary gradients.
Their Gram inverse is bounded for small \(r\). Since the normalization
factors have subpolynomial norms, the inverse for the original columns
has size \(\Op(1)\).
In the unnormalized scaled columns, replacing \(V_a\) by \(U\)
contributes \(\Op(h)\). The time derivative contributes \(D^{-1}\) and
the scaled gradient contributes \(r^{-2}\). Since \(\xi=O(h)\),
the metric retraction changes by \(O(h)\) and orthonormal bases of
\(W_a^\perp\) and \(T^\perp\) can be chosen at distance \(O(h)\).
These changes contribute \(\Op(h)\) in the columns, using the
\(O(r)\) bound for their spatial arguments. Changing an origin by
\(O(r)\) only adds bounded multiples of the constant column. The
product of the axis inverse norm and the column error is \(o(1)\).
Thus the endpoint frame keeps a subpolynomial inverse by perturbation
of its coefficient map on the box.

Lemma~\ref{flag:flag-readout} with \(A=L\) now yields
\begin{equation}\label{eq:terminal-exit-gain}
 |P_{F_i}w|=\Op(\sqrt{D_i}).
\end{equation}

It remains to combine the estimates at successive levels. If there
are \(s\le\dim W_b-1\) retained contractions, we choose
\(\eta_0>0\) small enough that
\[
 \zeta=(1-\eta_0)^s>\max\{2/p,2(L+1)/(3L)\}.
\]
This choice is uniform in \(s\) because \(p>2\) and \(L>2\).
The scales \(h,H,r\) are bounded above and below by fixed
powers of one another, so the losses in
\eqref{eq:terminal-exit-gain} can be chosen to yield
\(|P_{F_i}w|^2\lesssim D_i^{1-\eta_0}\) at each level. Orthogonality yields
\(D_{i+1}=D_i+|P_{F_i}w|^2\lesssim D_i^{1-\eta_0}\).
Iterating from \(D_0=B_*\) and using \(w\perp Q_b\) yields
\(|w|^2\le D_s\lesssim B_*^\zeta\).
Since \(\zeta p/2>1\), the three residual terms in the maximum
are \(o(B_*)\). Thus \(B_*=h^L\) for small \(h\), and
\(|w|^3=O(h^{3L\zeta/2})=o(h^{L+1})\).
Apply \eqref{eq:quiet-trial-gain} again at the same age
\(C_0B_*\), now with \(E_*=O(h^{L+1})\). It yields
\[
 |z_\perp|^2=\Op(h^{L+2}),\qquad
 |\Delta t|^{1+\nu}=\Op(h^{L+1}).
\]
Taking \(\nu>0\) and a loss \(\epsilon>0\) with
\(\epsilon+P\nu<L+1-P\) yields \eqref{eq:main-modulus}.
\end{proof}
\subsection{Time modulus at intermediate ranks}

\begin{proposition}\label{prop:mother-matching}
Let \(u\) solve \eqref{eq:mother-model} on a local cylinder as in
Proposition~\ref{prop:mother-quiet-geometry}. Fix \(P>2\) and
\(0<\varepsilon<1\). At ranks \(2\le k<n\) its singular set
has a countable cover satisfying \eqref{eq:main-modulus}.
Each piece is a singleton or has assigned planes \(Q_a\subset W_a\)
of fixed dimension such that, for \(h=|x_b-x_a|\) on the piece,
\[
 \|P_{Q_a}-P_{Q_b}\|\le C h^{1-\varepsilon},
 \qquad |P_{Q_a^\perp}(x_b-x_a)|\le C h^{2-\varepsilon}.
\]
The cover and constants may depend on \(P\) and \(\varepsilon\).
\end{proposition}

\begin{proof}
Proposition~\ref{prop:quiet-line-time} covers quiet subspaces of
dimension at most one. In dimension three this covers the only
intermediate rank, namely rank two. On the remaining pieces,
Proposition~\ref{prop:mother-quiet-geometry} gives the initial
projection and complementary secant bounds. As in
Proposition~\ref{prop:quiet-line-time}, we localize the spines of
the first blow-ups, the positive lower bounds for the nonzero
eigenvalues, and the convergence radii. This provides a common
positive-phase cylinder with a fixed enlargement for comparing two
singular points on the same piece. The profile charts and frame
estimates of Proposition~\ref{prop:mother-profiles} then allow us to
apply Proposition~\ref{flag:hierarchy}. We use the depths of
Proposition~\ref{flag:terminal}, with \(d_0=D(1)\). If the initial
quiet subspace has dimension \(d\ge1\), the bound on the number of
strict contractions with positive-dimensional kernels limits the
required derivative order to \(d_0\) for \(2<P<6\) and to
\(d_0+(d-1)(d_0-2)\) for \(P\ge6\).

We fix the finite derivative orders and losses, and then fix the
radius multipliers and the polynomial and Gaussian window exponents
before localizing the constants. A countable refinement makes the
frozen chart and pressure bounds, positive spectral bounds, thresholds
for the rescaled times, and frame bounds uniform on each piece. The
positive spectral bound in physical coordinates transfers to the
frozen normalization as follows. If the full Hessian becomes
\(cJ^{\mathsf T}HJ\), its smallest positive eigenvalue is at least
\(c\sigma_{\min}(J)^2\lambda_{\min}^+(H)\).
At each singular point we use its own \(Q_N\) and \(N_s\).
The comparison uses the common cylinder and the left inverse of its
affine coefficient map. We choose the losses small enough for the
two geometric estimates and the strict inequalities in
Proposition~\ref{flag:terminal}. That proposition proves
\eqref{eq:main-modulus} on the resulting pieces, with the retained
planes furnished by Proposition~\ref{flag:hierarchy}.
\end{proof}

\subsection{Completion of the proof}
\begin{proof}[Proof of Theorem~\ref{thm:flat-all}]
Lemma~\ref{prop:stationary-first} classifies the first blow-ups.
The open cover from Lemma~\ref{lem:tensor-thermal-gauge} has a
countable subcover. In each neighborhood we use a
single exponential multiplier. The normalized pressure is then
nondecreasing in time, with strictly positive temperature in the
positive phase and strictly positive total thermal source. We
restrict to compact interior cylinders with fixed enlargements for
the local estimates. For the Hessian comparison, the artificial
faces on which the pressure is bounded away from zero lie in one
larger compact set. The temperature therefore has a uniform
positive lower bound there. All auxiliary comparisons, including
those between pairs of singular points, use the same transformed
equation in each neighborhood. The positive time multiplier
preserves the contact set and the ranks of the first blow-ups.

Proposition~\ref{prop:full-rank} yields immediate local clearing
and countably many singleton pieces for the full-rank stratum.
This covers all singular points when \(n=1\). We choose
\(t_a+\tau_a\) inside the clearing cylinder and then decrease
\(r_a\) so that \(C_a r_a^2\le\tau_a\).
For rank one in dimensions \(n\ge2\),
Lemma~\ref{lem:rank_one_parabolic_clearing} proves quadratic
clearing, and Proposition~\ref{prop:mother-rank-one} yields the
spatial graphs and time modulus.

At intermediate ranks \(2\le k<n\), quadratic clearing follows
from Proposition~\ref{prop:higher-clearing}. For fixed \(P>2\)
and \(0<\alpha<1\), we apply
Proposition~\ref{prop:mother-matching} with
\(0<\varepsilon<1-\alpha\). Besides the time modulus, this
proposition bounds the secants and variation of the projections
on pieces whose retained planes have dimension at most \(n-k\).
On bounded small pieces the bounds with exponents
\(1-\varepsilon\) and \(2-\varepsilon\) imply
\eqref{eq:graph-jets} with exponents \(\alpha\) and \(1+\alpha\).

Lemma~\ref{lem:compact-graph} produces the required graphs from
these estimates. It also yields the compact spacetime closures
and spatial isometries in all cases.
\end{proof}

\section{Temperature asymptotics and interface motion}\label{sec:thermal-endpoints}
\begin{lemma}\label{lem:thermal-dichotomy}
Let \(u\ge0\) solve \(Hu=-G(x,t,u)\1_{\{u>0\}}\), with \(u_t\ge0\)
and the pressure regularity of Section~\ref{sec:setup}. Let \(a\)
be an interior singular point of quadratic rank \(k\ge2\). Assume
\(G\) is smooth, \(G(x_a,t_a,0)>0\), and for some \(C\ge0\),
\[
 G_t(x,t,u(x,t))\le C u_t(x,t)
 \qquad\text{in the positive phase near }a .
\]
Here \(G_t\) denotes differentiation at fixed pressure. Either \(u_t\equiv0\)
on a backward cylinder about \(a\), or \(u_t>0\) in the positive
phase in a two-sided neighborhood of \(a\).
\end{lemma}

\begin{proof}
We translate \(a\) to the origin and divide the pressure by
\(G(x_a,t_a,0)\), so that the normalized source satisfies
\(G(0,0,0)=1\) and \(G(x,t,u)\ge3/4\) on a small cylinder.
Lemmas~\ref{prop:stationary-first} and~\ref{lem:spatial-slice}
identify the stationary first quadratic \(p\), show that the continuous
temperature \(\theta=u_t\) has zero trace on the contact set, and imply
\(\Delta u\ge3/4\) on each positive slice. In tangent--normal
coordinates \(x=(y,z)\), the identity \(\Delta p=1\) yields
\(c_p|z|^2\le p(z)\le |z|^2/2\) for some \(c_p>0\). We fix
\(b>0\) with \(b^2/2<1/(32n)\) and
\(\varepsilon<\min(1/(32n),c_pb^2/4)\). At a sufficiently small
fixed scale \(R>0\), convergence to the first blow-up implies
\[
 |u(x,t)-p(z)|\le\varepsilon R^2
 \qquad (x\in B_R,\ |t|\le R^2).
\]
Thus the open set \(S_R=\{x\in B_R:|z|>bR/2\}\) lies in the
positive phase on every slice of this interval. It is path
connected since one can contract the tangential coordinate to
zero and use the connected normal annulus in dimension \(k\ge2\).

Every positive point \(x_0\in B_{R/4}\) on one of these slices
can be joined to \(S_R\) by a path in \(\{u(\cdot,t)>0\}\cap B_R\).
Indeed, Lemma~\ref{lem:slice-growth} on \(B_{R/2}(x_0)\), with
\(\kappa=1/(4n)\), produces a point \(x_*\) in the closure of this
component with \(u(x_*,t)\ge R^2/(16n)\). The quadratic approximation forces
\(|z_*|>bR\), so a positive ball about \(x_*\) joins the component to \(S_R\).

If \(\theta\) vanishes on \(B_{R/4}\times(-R^2/16,0)\), this is the
first alternative. Otherwise, fix \((x_1,t_1)\) there with
\(\theta(x_1,t_1)>0\). A compact path from \(x_1\) to \(S_R\) at time
\(t_1\) has a connected open neighborhood with closure in the positive
phase. By nesting, this neighborhood remains positive at all later
times of the cylinder. In the positive phase, \eqref{eq:mother-temperature}
and the assumed bound on \(G_t\) imply \((H+G_u+C)\theta\ge0\).
Thus \(e^{C_0t}\theta\) is a nonnegative heat supersolution whenever
\(C_0\ge\sup(G_u+C)\) on the cylinder. The strong minimum principle,
applied along the path from \(x_1\) and then through \(S_R\) at increasing
times, yields strict positivity of \(\theta\) throughout \(S_R\) for
\(t>t_1\).

For a point \(x\in B_{R/4}\) with \(u(x,t)>0\) at such a time, the
compact slice path from \(x\) to \(S_R\) has a strictly positive
pressure minimum. Continuity ensures that a fixed neighborhood of
the path remains positive on \([t-\delta,t]\) for some
\(0<\delta<t-t_1\). The same minimum principle, with the positive shell
temperature at \(t-\delta\), shows that \(\theta(x,t)>0\). A smaller
two-sided cylinder with bottom after \(t_1\) proves the second
alternative.
\end{proof}

The stationary pressure \(u=f_0|z|^2/(2k)\) realizes the first
alternative and has an interval of singular times.

\begin{remark}
At rank one both alternatives can fail. In one space dimension,
write \(x_-=\max(-x,0)\) and, for \(\lambda>0\), set
\[
 F(s)=\lambda^{-2}(e^{\lambda s}-1-\lambda s)\1_{\{s>0\}},
 \qquad u(x,t)=x_-^2/2+F(x+\lambda t)\quad (t\le0).
\]
The two positive intervals are disjoint for \(t<0\). The value
and first spatial derivative of each term vanish at its face, and
\(F''-\lambda F'=1\) on \(s>0\). Thus \(Hu=-\1_{\{u>0\}}\)
for \(t<0\), with zero temperature in the left phase and strictly
positive temperature in the right phase. For \(t>0\), we set
\(u(x,t)=e^{t\Delta}u(\cdot,0)(x)-t\). Its temperature is the
heat evolution of \(u_{xx}(\cdot,0)-1=(e^{\lambda x}-1)_+\),
so it is positive and \(u(x,t)>0\) for \(t>0\). The initial
traces agree. The backward quadratic at the origin is \(x^2/2\),
and both phases meet every backward cylinder centered there.
\end{remark}
\subsection{Exact temperature asymptotics}

At a singular point \(a=(x_a,t_a)\), write
\[
 A_a=A(x_a,t_a),\qquad B_a=B(x_a,t_a,0),\qquad g_a=G(x_a,t_a,0),
 \qquad C_a=(A_a/B_a)^{1/2}.
\]
The Hessian of the normalized first quadratic in frozen coordinates is
\[
 \widehat Q_a=g_a^{-1}A_a^{1/2}Q_a A_a^{1/2}.
\]
It has trace one. Let \(Q_N\) be its restriction to its positive
eigenspace, and let \(\mathcal E_1\) be the contact ellipsoid associated
to \(Q_N\) in Lemma~\ref{lem:ellipsoid-model}. The normal variables
are identified with this eigenspace using the Euclidean metric in the
frozen coordinates.

\begin{lemma}\label{lem:full-rank-scalar}
In the normalization of Section~\ref{sec:base}, suppose the pressure
is independent of the tangential variables. Write \(d_k=(4\pi)^{-k/2}
|\mathcal E_1|\), \(m=k/2\), and use \(\varepsilon_s=N_s/L_s\) if \(k=2\)
and \(\varepsilon_s=N_s\) if \(k\ge3\). Then
\begin{equation}\label{eq:full-rank-scalar-mass}
 \Theta_s\sim kN_s,\qquad \mu_s\sim d_k k^m\varepsilon_s^m,
 \qquad
 \begin{cases}
 2\varepsilon_s\sim c_2(Q_N)e^{-\sqrt{2s}},& k=2,\\
 N_s^{1-m}/s\longrightarrow (m-1)d_k k^m/2,& k\ge3,
 \end{cases}
\end{equation}
where \(c_2(Q_N)=4\det Q_N\,e^{-1-\gamma_{\rm E}}\).
For every fixed \(0<\eta<1\), the normal contact slice in a fixed
small physical neighborhood contains and is contained in the
ellipsoids \((1\mp\eta)\sqrt{k\tau\varepsilon_s}\,\mathcal E_1\),
respectively, for all sufficiently small \(\tau=e^{-s}\). In the
coordinates \(z=\sqrt{k\varepsilon_s}Z\) of the similarity slice,
\(U_s/(k\varepsilon_s)\to W_1(Z)\) locally uniformly.
\end{lemma}

\begin{proof}
Replacing the radial cutoff \(\zeta(r(y,z))\) by \(\zeta(0,rz)\) in the
tangential moments changes them by \(O(e^{-c/r^2})\). The difference is supported
where \(|(y,z)|\gtrsim r^{-1}\), and the pressure on its support has a
polynomial bound in \(r^{-1}\) and \(|z|\). The latter cutoff separates
from the tangential Gaussian in the integral. Since \(Z_s\) is
independent of \(y\) and \(K_T\) has mean zero, the separated integral
vanishes, so \(M_s=O(e^{-c/r^2})\).

Independence of \(y\) removes the tangential block from every quadratic
second limit in \eqref{eq:q}, so \(A=k\nu\). The pairing that defines
\(N_s\) yields \(N_s/a(r)\to\nu\) along the corresponding subsequence.
Every second limit therefore has the same polynomial after division by
\(\nu\), which proves
\begin{equation}\label{eq:full-rank-scalar-excess}
 \frac{r^{-2}v(rX,r^2T)-p(z)}{N_s}
       \longrightarrow |z|^2/2+kT
\end{equation}
locally uniformly off the spine for \(T<0\) and in cutoff Gaussian
\(L^2\) on the slice \(T=-1\). Here \(v\) denotes the normalized
pressure, and all moments are taken for \(v\).

For a small fixed radius \(R>0\) in similarity variables,
\eqref{eq:full-rank-scalar-excess} gives
\(U_s=p-kN_s+N_sR^2/2+o_R(N_s)\) on \(|z|=R\).
The far-field expansions in Lemmas~\ref{lem:ellipsoid-model}
and~\ref{lem:ellipsoid-capacity} yield
\(\varepsilon_s W_b(z/\sqrt{\varepsilon_s})=p-bN_s+o_R(N_s)\)
on this sphere for each fixed \(b>0\). At rank two the expansion uses
\(-\varepsilon_s\log\varepsilon_s=N_s+o(N_s)\).
On \(|z|\le R\), the residual estimate
\eqref{eq:gaussian-slice-residual} and Lemma~\ref{lem:mass} imply
\(\Delta_z U_s=(1+O(N_s))\1_{\{U_s>0\}}\).
We choose \(C\) larger than the constant in this error and then choose
\(D\) large relative to \(C+1\). For \(R\) sufficiently small,
\(b_-=k-DR^2>0\), and with \(b_+=k+DR^2\) the boundary estimates yield
\begin{equation}\label{eq:full-rank-scalar-brackets}
 (1+CN_s)\varepsilon_s W_{b_+}(z/\sqrt{\varepsilon_s})
 \le U_s(z)\le
 (1-CN_s)\varepsilon_s W_{b_-}(z/\sqrt{\varepsilon_s}).
\end{equation}
Here \(W_b\le p\), so the multiplicative corrections introduce errors
of at most \(CN_s\sup_{|z|=R}p\lesssim CN_s R^2\).
The lower comparison has Laplacian at least that of \(U_s\) wherever
it exceeds \(U_s\), and the upper comparison has Laplacian at most
that of \(U_s\) wherever \(U_s\) exceeds it. The maximum principle
therefore extends \eqref{eq:full-rank-scalar-brackets} throughout the
normal ball. Convergence to the first blow-up at scale \(r\) implies
positivity on the similarity annulus \(R\le |z|\le1\). At each physical
normal distance \(\rho\ge r\), rescaling at radius \(\rho\) places the
point on the unit normal sphere at a time in \([-1,0]\). Positivity
of the first quadratic again excludes contact, up to a fixed physical
radius independent of \(R\). First taking
\(s\to\infty\) at fixed \(R\), then \(R\downarrow0\), proves the contact
inclusions and the pressure limit.

In the contact integrals, replacing the cutoff by \(\zeta(0,rz)\) again
introduces only a Gaussian tail error. Under the normal rescaling
\(z=\sqrt{\varepsilon_s}Z\), the inclusions identify the limiting
contact volume with \(|\mathcal E_k|\), and the Gaussian density
converges uniformly to its value at zero. This proves the mass
asymptotic in \eqref{eq:full-rank-scalar-mass}. For \(k\ge3\),
integrating \(N_s'=-\mu_s/2+O(N_s\mu_s+r)\) from the proof of
Lemma~\ref{lem:mass} yields the stated limit for \(N_s^{1-m}/s\).

For \(k=2\), in the notation of \eqref{eq:rank-two-log-normalization},
the leading term of \(R_0-d_s\) in the rescaled contact integral is
\(\log2+\beta_Q-2\log|Z|\). Its average on \(\mathcal E_2=\sqrt2\mathcal E_1\)
is zero, since the average of \(\log|Z|\) on \(\mathcal E_1\) is
\(\beta_Q/2\). The local integrability of the logarithm, the contact
inclusions, and the Gaussian tail imply
\(\langle\zeta\chi_s,R_0-d_s\rangle=o(\varepsilon_s)\).
For a fixed relative bracket error \(\eta<1/2\), the symmetric
difference with \(\mathcal E_2\) is confined to an ellipsoid shell
away from the origin after the normal rescaling. We let \(s\to\infty\)
and then \(\eta\downarrow0\), using integrability of the logarithm on
the common interior and the uniform decay of the radial remainder
\(O(x(1+|\log x|))\), \(x=|z|^2/4\), on the contact sets.

Write \(B_s=\langle\widehat Z_s,R_0\rangle\). Orthogonality of \(R_0\)
to the quadratic Hermite modes and Gaussian convergence in
\eqref{eq:full-rank-scalar-excess} imply \(B_s=o(N_s)\).
Nesting implies \(v(0,-r^2)=0\). Since \(v\) is independent of
\(y\), the central trace in \eqref{eq:rank-two-scalar-test}
vanishes identically. With \(n_s=N_s+B_s/(2d_s)\),
the scalar mass equation yields
\[
 n_s'+\frac{n_s}{d_s}
 =\frac{\langle\zeta\chi_s,R_0-d_s\rangle}{2d_s}
  +\frac{(1-d_s')B_s}{2d_s^2}+O(N_s\mu_s+r)
 =o(N_s/L_s^2).
\]
Here \(d_s=L_s+\log L_s+\kappa_{\mathcal E}-\log2\) and
\(d_s'=O(L_s^{-1})\) by Lemma~\ref{lem:mass}.
Put \(\widetilde L_s=\log(1/n_s)=L_s+o(L_s^{-1})\) and
\(d_0=\kappa_{\mathcal E}-\log2\). Then
\(\widetilde L_s'=1/(\widetilde L_s+\log\widetilde L_s+d_0)
+o(L_s^{-2})\). The derivative of
\(\widetilde L_s^2/2+\widetilde L_s\log\widetilde L_s
+(d_0-1)\widetilde L_s\) is \(1+o(L_s^{-1})\).
Since \(L_s\asymp\sqrt{s}\), the integrated error is \(o(L_s)\), and
\[
 s=\tfrac12 L_s^2+L_s\log L_s+
       (\kappa_{\mathcal E}-\log2-1)L_s+o(L_s).
\]
Equivalently \(\sqrt{2s}=L_s+\log L_s+d_0-1+o(1)\), so
\(2\varepsilon_s\sim e^{\kappa_{\mathcal E}-1}e^{-\sqrt{2s}}\).
Lemma~\ref{lem:rank-two-ellipse-constant} identifies
\(e^{\kappa_{\mathcal E}-1}=c_2(Q_N)\).
\end{proof}

\begin{theorem}\label{prop:thermal-asymptotics}
Let \(u\) satisfy the hypotheses of Theorem~\ref{thm:flat-all} at an
interior singular point \(a\) of rank \(k\ge2\). Define
\[
 Q_r^-(a)= B_r(x_a)\times(t_a-r^2,t_a),\qquad
 S_a(r)=\frac{B_a}{g_a}\sup_{Q_r^-(a)}u_t,\qquad s_r=2\log(1/r).
\]
Then, as \(r\downarrow0\),
\begin{equation}\label{eq:thermal-outer-exact}
 S_a(r)\sim
 \begin{cases}
 c_2\sqrt{2s_r}\exp(-\sqrt{2s_r}),& k=2,\\[2mm]
 \big[(m-1)k d_k\log(1/r)\big]^{-1/(m-1)},& k\ge3,
 \end{cases}
\end{equation}
where \(c_2=4\det Q_N\,e^{-1-\gamma_{\rm E}}\), with
\(\gamma_{\rm E}\) the Euler--Mascheroni constant, and
\(m=k/2,\ d_k=(4\pi)^{-m}|\mathcal E_1|\) for \(k\ge3\).
The same limits hold with \(B_r(x_a)\) replaced by \(x_a+C_a B_r\).
\end{theorem}

\begin{proof}
At a full-rank point, we extend the pressure and its constitutive laws
independently of one new spatial variable, with diffusion
\(\operatorname{diag}(A,B(x,t,0))\) and drift \((b,0)\). Derivatives
in the new direction vanish in the pressure equation and in
\(\mathcal J_u\). The metric of Lemma~\ref{lem:stationary-freeze} at
\(t_a\) is a product with the unit metric in this direction, so the
normal chart and spatial multiplier can be chosen to preserve the
independence. The nonzero normal quadratic is unchanged, and the
lifted physical ball projects onto the original ball. In the extra
dimension we use Lemma~\ref{lem:mass} and then apply
Lemma~\ref{lem:full-rank-scalar}.

Let \(\Phi_a\) be the frozen normal chart with \(\Phi_a(x_a)=0\)
and \(D\Phi_a(x_a)=C_a^{-1}\), using the product chart in the lifted
case. The exponential change in Lemma~\ref{lem:tensor-thermal-gauge}
preserves the coefficients at zero pressure at \(a\). The strict
positivity of the transformed temperature and total thermal source
allows us to apply Lemma~\ref{lem:mother-anchor}. We denote by \(v\)
the pressure after the spatial multiplier \(m_a\) of
Lemma~\ref{lem:stationary-freeze} and division by the frozen source
\(g_a/B_a\).
Thus, with \(X=\Phi_a(x)\) and \(T=t-t_a\),
\[
 \frac{B_a}{g_a}u(x,t)=e^{KT}m_a(X)v(X,T),\qquad
 \frac{B_a}{g_a}u_t(x,t)=e^{KT}m_a(X)(v_T+Kv)(X,T).
\]
The Hessian of the first quadratic of \(v\) is
\((B_a/g_a)C_a^{\mathsf T}Q_a C_a=\widehat Q_a\). We use the
Gaussian moments \(N_s,\Theta_s\) of \(v\) from
Section~\ref{sec:base}, with \(s=-2\log r\).

Put \(\vartheta=v_T\) and write \(Q_r^-\) for the backward cylinder
in the frozen chart centered at the origin. By
Proposition~\ref{prop:higher-clearing} and the moment bounds,
\(\vartheta/\Theta_s\) stays bounded on \(Q_{2r}^-\),
\(v=O(r^2)\) there, and \(r^2=o(\Theta_s)\).
By Lemma~\ref{lem:thermal-moment},
\(\vartheta(rX,r^2T)/\Theta_s\to1\) for \(T<0\) off the spine.
The spine has zero spatial measure, so dominated convergence implies
\(|Q_{2r}^-|^{-1}\int_{Q_{2r}^-}(\vartheta-\Theta_s)_+=o(\Theta_s)\).
We apply \eqref{eq:thermal-mean-value} with threshold \(\Theta_s\)
on the backward cylinder of radius \(r/2\) ending at each
\((x,t)\in Q_r^-\). This cylinder lies in \(Q_{2r}^-\) and has
volume comparable to \(|Q_{2r}^-|\). Backward time differences and
continuity of the trace extend the estimate to its top. Hence
\[
 \sup_{Q_r^-}(\vartheta-\Theta_s)_+
 \lesssim \frac{1}{|Q_{2r}^-|}\int_{Q_{2r}^-}(\vartheta-\Theta_s)_+
             +O(r^2)=o(\Theta_s).
\]
Evaluation at \((re/2,-r^2/2)\) for a unit
normal vector \(e\) supplies the lower bound by the same moment lemma.
Consequently \(\sup_{Q_r^-}\vartheta\sim\Theta_s\). This argument
uses only the shifted mean-value inequality in the actual operator.

On fixed multiples of \(Q_r^-\), the multiplier in the formula for
\(u_t\) is \(1+O(r)\) and \(Kv=O(r^2)\). The pullback of either
physical cylinder in the statement lies between \(Q_{c r}^-\)
and \(Q_{C r}^-\) for fixed \(c,C>0\). At full rank the slow variation
of \(N_s\) and \(\Theta_s\sim kN_s\) imply \(\Theta_{s+O(1)}\sim\Theta_s\).
At intermediate ranks the same relation follows from the mass law and
\(\lvert\Theta_s'\rvert\lesssim\mu_s+r\) in Section~\ref{sec:scalar-profiles}.
Thus \(S_a(r)\sim\Theta_s\). At full rank the asymptotics follow from
Lemma~\ref{lem:full-rank-scalar}. The intermediate-rank asymptotics
follow from Proposition~\ref{prop:rank-two-thermal-prefactor} when
\(k=2\) and Proposition~\ref{prop:newton-mass-asymptotics} when
\(k\ge3\).
In both Newtonian cases \(\Theta_s\sim kN_s\) and
\(N_s^{1-m}/s\to(m-1)d_k k^m/2\), giving the second line of
\eqref{eq:thermal-outer-exact}.
\end{proof}

\begin{corollary}\label{cor:classical-extinction}
At an interior singular point of rank \(k\ge2\) under the fixed-heat
hypotheses of Lemma~\ref{lem:thermal-dichotomy}, the temperature either
vanishes in a backward neighborhood or has the asymptotics
\eqref{eq:thermal-outer-exact} with \(B_a=1\). In particular, the
conclusion applies to locally bounded classical Stefan pressures
with constant source \(f_0>0\) and \(u_t\ge0\), with \(g_a=f_0\).
At full rank the conclusion establishes the endpoint upper bounds
posed in \cite[equations~(1.2)--(1.3)]{FRTL}, together with the exact
asymptotic in the positive-temperature branch.
\end{corollary}

\begin{proof}
In the positive-temperature branch of
Lemma~\ref{lem:thermal-dichotomy}, the relative source bound
implies \eqref{eq:tensor-osgood} with \(F(s)=s\), so
Theorem~\ref{prop:thermal-asymptotics} applies. In the classical
constant-source case, the bounded right-hand side yields local
\(W^{2,1}_p\) regularity for finite \(p\) and a continuous pressure
representative. With the comparison function \(-f_0t\) for
\(\Delta-\partial_t\), \cite[Theorem~1]{ALS} yields the pressure bounds
on an interior two-sided neighborhood of \(a\) by taking a larger
backward cylinder whose top lies after \(t_a\).
\end{proof}

\begin{corollary}\label{cor:full-rank-ellipsoid}
Let \(a\) have full rank \(k=n\ge2\) under the hypotheses of
Theorem~\ref{prop:thermal-asymptotics}. Put \(\tau=t_a-t\),
\(s=|\log\tau|\), and
\(K_\tau=\{x\in\overline B_\rho(x_a):u(x,t_a-\tau)=0\}\) for a small
fixed \(\rho>0\). Set
\begin{equation}\label{eq:thermal-full-rank-scale}
 \ell_a(\tau)^2=\tau
 \begin{cases}
 c_2\exp(-\sqrt{2s}),& k=2,\\[1mm]
 \big[(m-1)k d_k s/2\big]^{-1/(m-1)},& k\ge3 .
 \end{cases}
\end{equation}
Then \((K_\tau-x_a)/\ell_a(\tau)\) converges in Hausdorff
distance to \(C_a\mathcal E_1\). On compact sets of \(Z\), one also has
\[
 \frac{B_a\,u(x_a+C_a\ell_a(\tau) Z,t_a-\tau)}
      {g_a\,\ell_a(\tau)^2}\longrightarrow W_1(Z).
\]
In dimension two the contact shape can be written explicitly as
\[
 \frac{K_\tau-x_a}{\sqrt{\tau}\exp(-\sqrt{s/2})}
 \longrightarrow 4e^{-(1+\gamma_{\rm E})/2}C_a(I-\widehat Q_a)\overline B_1
\]
in Hausdorff distance.
\end{corollary}

\begin{proof}
In the product lift of Theorem~\ref{prop:thermal-asymptotics},
Lemma~\ref{lem:full-rank-scalar} brackets the contact slice by the
ellipsoids \((1\mp o(1))\sqrt{k\tau\varepsilon_s}\mathcal E_1\) and
identifies the pressure profile there as \(W_1\). The radius
\(\sqrt{k\tau\varepsilon_s}\) is asymptotic to \(\ell_a(\tau)\) by
\eqref{eq:full-rank-scalar-mass}.

The physical limit follows from the inverse chart, which differs
from its linearization \(C_a\) by \(O(\ell_a^2)\) on the contact scale.
For the pressure limit, nesting and nonnegativity imply
\(u(x_a,t_a-\tau)=0\) and \(\nabla_xu(x_a,t_a-\tau)=0\). The spatial
Hessian bound then yields \(\nabla_xu=O(\ell_a)\) on the relevant
boxes. Replacing the inverse chart by its linearization introduces
an error of \(O(\ell_a^3)\) in the pressure, and the two gauge
multipliers tend to one.

For the explicit two-dimensional limit, in the principal axes of
\(\mathcal E_1\) its semiaxes \(a_1,a_2\) satisfy \(a_1a_2=4\).
The eigenvalues of \(\widehat Q_a\) are
\(a_2/(a_1+a_2)\) and \(a_1/(a_1+a_2)\), respectively, by
Lemma~\ref{lem:rank-two-ellipse-constant}.
Thus \(\sqrt{c_2}\mathcal E_1=4e^{-(1+\gamma_{\rm E})/2}
(I-\widehat Q_a)\overline B_1\).
\end{proof}

\paragraph{Comparison with formal extinction asymptotics.}
In the planar inward-solidification model, McCue, King and Riley
\cite[equations~(3.10) and~(3.20)]{MKR2} use the area parameter
\(|K_\tau|=\pi\tau\sigma^2\) and logarithmic time \(T=|\log\tau|\).
Their quadratic corresponds to \(Q_N=\operatorname{diag}(2a_1,1-2a_1)\).
Their predicted semiaxes, divided by \(\sqrt\tau\exp(-\sqrt{T/2})\),
are \(4(1-2a_1)e^{-(1+\gamma_{\rm E})/2}\) and
\(8a_1e^{-(1+\gamma_{\rm E})/2}\). These are exactly the semiaxes
in Corollary~\ref{cor:full-rank-ellipsoid} when \(C_a=I\).
Since \(|\mathcal E_1|=4\pi\), their area formula also gives the same
leading coefficient \(c_2\) in \(\sigma^2/4\). Their formal terminal
temperature, expressed with sign and source normalized as in the melting
problem, has coefficient \(c_2=4\det Q_N\,e^{-1-\gamma_{\rm E}}\) in
front of \(\sqrt{2s_r}\exp(-\sqrt{2s_r})\), with \(s_r=2\log(1/r)\)
\cite[equations~(3.19) and~(3.22)--(3.25)]{MKR2}.
Theorem~\ref{prop:thermal-asymptotics} establishes this coefficient for
the supremum over a backward cylinder.
McCue, King and Riley also derived formal three-dimensional ellipsoidal
profiles for the interface, with corresponding temperature and speed
asymptotics \cite{MKR3}.

The planar ellipse scenario was also predicted by Andreucci, Herrero and
Vel\'azquez \cite{AHV01}. Ageno's report on work with Had\v{z}i\'c and
Rapha\"el \cite{AgHR26} announced convergence to an ellipse in the
planar classical problem for data and interfaces close to an ellipse.
Corollary~\ref{cor:full-rank-ellipsoid} describes the local contact set at
each full-rank point satisfying its hypotheses, with the limiting ellipse
specified by the first quadratic and the frozen coefficients.

\paragraph{Dependence on the normal quadratic.}
For \(k=2\), \(c_2\) is maximal when \(Q_N=I/2\). For \(k\ge3\),
the unit-drop profile satisfies
\(W_1-p+1=\mathcal N(\1_{\mathcal E_1})\), where \(\mathcal N\)
is the Newton potential in \(\R^k\). Evaluating at the origin yields
\[
 1=\frac{1}{(k-2)|\mathbb S^{k-1}|}
        \int_{\mathcal E_1}|z|^{2-k}\,\dd z .
\]
At fixed volume the integral is maximal for the centered ball.
A ball of radius \(b_0\) has drop \(b_0^2/[2(k-2)]\), hence
\(d_k\ge (m-1)^m/\Gamma(m+1)\), with equality exactly for an isotropic
normal quadratic. The coefficient of \(S_a(r)\) in
\eqref{eq:thermal-outer-exact} is therefore maximal in the isotropic case
in every rank \(k\ge2\). At rank three it is at most \(2\pi\).
For comparison with the classical radial melting law, let \(k=n\ge3\)
and \(Q_N=I/k\). Then \(\mathcal E_1=B_{\sqrt{2(k-2)}}\), and the
radius in \eqref{eq:thermal-full-rank-scale} is asymptotic to
\[
 \left(\frac{2(4\pi)^{k/2}}{(k-2)^2|\mathbb S^{k-1}|}\right)^{1/(k-2)}
 \sqrt{\tau}\,|\log\tau|^{-1/(k-2)}.
\]
Herrero and Vel\'azquez obtained this coefficient in their radial
construction \cite{HV97}. Kriventsov and Weiss later established the
same rate with its exact coefficient in the radial class under their
stated assumptions \cite[Theorem~1.1]{KWradial}. For \(k=3\) the
coefficient is \(4\sqrt\pi\), the stable rate in
\cite[Theorem~1.1, equation~(1.3)]{ZhangRadial}. In dimension two,
the fundamental radial logarithmic rate is established in
\cite{HR19,HV97,KWradial}.
\subsection{A directional thermal condition at singular points}

\begin{corollary}\label{cor:directional-thermal}
Under the original source bound \eqref{eq:tensor-osgood}, let \(a\)
be an interior singular point of rank \(k\). Then
\begin{equation}\label{eq:directional-thermal}
 \nu^{\mathsf T}\left[A_t(a)-\frac{G_t(a,0)}{g_a}A_a\right]\nu
 \ge0\qquad (\nu\in\operatorname{ran}Q_a).
\end{equation}
In particular, \(A_a^{-1/2}A_t(a)A_a^{-1/2}\) has at least \(k\)
eigenvalues at least \(G_t(a,0)/g_a\), counting multiplicity.
\end{corollary}

\begin{proof}
Let \(N=\operatorname{ran}\widehat Q_a\) and suppose first that \(k\ge2\).
At full rank we use the inner length \(\ell=\ell_a(\tau)\) from
\eqref{eq:thermal-full-rank-scale} and the pressure limit in
Corollary~\ref{cor:full-rank-ellipsoid}. At intermediate rank the
corresponding length is \(\ell=\sqrt\tau\,\lambda_s(0)\) from
Proposition~\ref{prop:normal-charts}, where \(s=|\log\tau|\). On a bounded inner box the tangential similarity
coordinate satisfies \(|Y|=O(\lambda_s(0))\). Since \(\lambda_s(0)\to0\)
and \(h_s(Y)/h_s(0)=1+O(|Y|^2)\), the length relative to its value at
the tangent center tends to one. Thus, after undoing the gauges and
linearizing the frozen spatial chart in the intermediate-rank case,
we obtain the same locally uniform limit in both cases
\[
 U_\tau(X):=\frac{B_a}{g_a\ell^2}
 u(x_a+\ell C_a X,t_a-\tau)\longrightarrow W_1(P_N X),
\]
where \(P_N\) is orthogonal projection onto \(N\). Indeed, the
inverse-chart error is \(O(\ell^2)\), and the spatial gradient is
\(O(\ell)\) on bounded inner boxes by the Hessian bound and the zero
gradient at \(x_a\) on the earlier slice.

Every compact subset of \(\{X:P_NX\notin\mathcal E_1\}\) therefore
lies in the rescaled positive phase for all sufficiently small
\(\tau\). There \(u\), \(\nabla_xu\) and \(u_t\) tend uniformly to zero.
Interior smoothness makes the phase inequality valid on each of
these slices, so we can test the original bound on \(\mathcal J_u\)
against nonnegative smooth functions supported in the rescaled positive
phase. The uniform bound on the physical Hessian makes the error in
freezing \(A_t\) an \(o(1)\) term. The drift term
\(b_t\cdot\nabla_xu\), the difference \(G_t(x,t,u)-G_t(a,0)\), and
\(F(u_t)\) also tend uniformly to zero. The fixed linear change of
coordinates yields
\(D^2_x u=(g_a/B_a)C_a^{-\mathsf T}D^2_XU_\tau C_a^{-1}\).
The uniform pressure convergence lets us pass to the distributional
limit and obtain the pointwise exterior inequality
\[
 \frac{g_a}{B_a}
 (C_a^{-1}A_t(a)C_a^{-\mathsf T}):D^2W_1
 \ge G_t(a,0),
\]
where the Hessian is extended by zero on the tangential space.

The exterior Hessian of \(W_1\) has boundary value
\(\widehat\nu\otimes\widehat\nu\) along the ellipsoid wall.
Differentiating \(\nabla W_1=0\) along the wall shows that its Hessian
annihilates tangent vectors, and the exterior Laplacian is one.
The normals \(\widehat\nu\) cover the unit sphere in \(N\).
Since \(N=C_a^{\mathsf T}\operatorname{ran}Q_a\) and
\(C_aC_a^{\mathsf T}=A_a/B_a\), the vectors
\(C_a^{-\mathsf T}\widehat\nu\) cover
\(\{\nu\in\operatorname{ran}Q_a:\nu^{\mathsf T}A_a\nu=B_a\}\).
The boundary limit and homogeneity imply \eqref{eq:directional-thermal}.

At rank one, testing the same inequality off the spine of the first
quadratic blow-up gives \(A_t(a):Q_a\ge G_t(a,0)\).
Since \(Q_a\) has rank one and \(A_a:Q_a=g_a\), this is
\eqref{eq:directional-thermal}. The eigenvalue assertion follows
from the min--max principle on \(A_a^{1/2}\operatorname{ran}Q_a\).
\end{proof}

\begin{remark}
Consider a nonzero trace-free symmetric matrix \(D\) in dimension
\(n\ge2\) and set, near the origin,
\[
 A=I+tD,\quad B=1,\quad b=0,\qquad
 u=\frac{|x|^2}{2n}+t|x|^4,\quad
 G=1+tA:D^2|x|^4-|x|^4 .
\]
On a small cylinder this is a pressure for \eqref{eq:mother-model}
with strictly positive temperature off the contact line \(x=0\).
At the origin \(A_t:Q_a=G_t(a,0)=0\), while the matrix in
\eqref{eq:directional-thermal} is indefinite. Here
\(-\mathcal J_u=A:D^2|x|^4\asymp\sqrt{u_t}\), so the lower limit of
\(\mathcal J_u\) on approach to contact is zero, but any modulus
in its lower bound has finite integral in \eqref{eq:tensor-osgood}.
\end{remark}
\subsection{Inner temperature and normal velocity}

\begin{lemma}\label{lem:intrinsic-annular-stop}
Let \(r=\sqrt{\tau}\), \(R=\delta r\) for fixed \(\delta\in(0,1)\),
and \(R_T\asymp r\). In the decomposition \(X=(y,z)\) with
\(z\in\R^k\), \(k\ge2\), consider a backward spatial path as in
Lemma~\ref{lem:stopped-comparison}. Suppose its spatial generator on
\(\{|y-y_*|<R_T,\ a\ell<|z|<R\}\) satisfies
\[
 \|A-I\|\lesssim\tau,\qquad |b|\lesssim r
\]
through the elapsed time \(0<T\lesssim\tau\), with \(a>0\) fixed.
Assume \(\ell=o(r)\) and \(\ell^2\gtrsim_\eta\tau^{1+\eta}\)
for every \(\eta>0\). Suppose the process starts at a point satisfying
\(|y-y_*|\le R_T/2\) and \(a\ell<|z|\le M\ell\), for fixed \(M>a\).
For any stopping time \(S\le T\) bounded by the exit time from this
spatial box, we set
\[
 J=\begin{cases}
 \log(R/(a\ell)),& k=2,\\
 1,& k\ge3.
 \end{cases}
\]
For all sufficiently small \(\tau\),
\begin{equation}\label{eq:intrinsic-annular-stop}
 \mathbb E S\lesssim \frac{R^2}{J},\qquad
 \mathbb P(S=T)\lesssim\frac{R^2}{TJ},\qquad
 \mathbb P(|y_S-y_*|=R_T)\lesssim\frac{R^2}{R_T^2J}.
\end{equation}
The tangential exit term is omitted when the tangent space is trivial.
\end{lemma}

\begin{proof}
For \(k=2\), with \(\varrho=|z|\), we use the function
\[
 \phi(z)=\frac{a^2\ell^2-\varrho^2}{4}
+\frac{R^2-a^2\ell^2}{4J}\log\frac{\varrho}{a\ell}.
\]
It solves \(\Delta_z\phi=-1\) with zero values on both boundary
circles, so \(\phi\ge0\). At the starting point,
\(\phi\le R^2\log(M/a)/(4J)\) since \(\varrho\le M\ell\).
The derivatives of \(\phi\) satisfy
\[
 |D^2\phi|\lesssim 1+\frac{R^2}{J\varrho^2},
 \qquad |\nabla\phi|\lesssim R+\frac{R^2}{J\varrho}.
\]
As \(R\lesssim r\) and \(\varrho\ge a\ell\), the difference between
the actual generator on \(\phi\) and \(\Delta_z\phi\) is at most
\[
 C\left(\tau+\frac{\tau^2}{J\ell^2}+
                 \frac{\tau^{3/2}}{J\ell}\right)=o(1).
\]
For \(k\ge3\), the function \(\phi=(R^2-|z|^2)/(2k)\) is nonnegative
on the annulus, is \(O(R^2)\) at the starting point, and has generator
\(-1+O(\tau)\). In either case, It\^o's formula and nonnegativity at the
stopping time imply \(\tfrac12\mathbb ES\le \phi(z_0)\).
The bound is uniform in \(\delta\) for \(\tau\) sufficiently small
depending on \(\delta\).

Markov's inequality bounds the probability that \(S=T\). The
tangential displacement is the sum of a martingale and the integrated
drift. At a tangential exit its magnitude is at least \(R_T/2\),
whereas the drift up to \(S\) is \(O(rT)=o(R_T)\). The quadratic
variation bound implies \(\mathbb E|M_S|^2\lesssim\mathbb ES\) for the
stopped tangential martingale \(M_S\). Chebyshev's inequality applied
to this component of the joint stopped diffusion proves the last
estimate of \eqref{eq:intrinsic-annular-stop}.
\end{proof}
In the frozen spatial chart \(X=\Phi_a(x)\) of
Theorem~\ref{prop:thermal-asymptotics}, we distinguish the tangent
and normal spaces of \(\widehat Q_a\). At each rank \(k\ge2\),
\(\ell_a(\tau)\) is the length in \eqref{eq:thermal-full-rank-scale},
with the normal quadratic and ellipsoid of that theorem. We set
\[
 \Psi(Z)=G_1(Z)=-W_1(Z)+\tfrac12 Z\cdot\nabla W_1(Z).
\]
By Lemma~\ref{lem:ellipsoid-capacity}, this function is zero on
\(\mathcal E_1\) and harmonic outside. The exterior pressure Hessian
at the wall is \(\nu_{\mathcal E_1}\otimes\nu_{\mathcal E_1}\).
Differentiating \(\Psi\) there yields
\(\partial_\nu\Psi=Z\cdot\nu_{\mathcal E_1}(Z)/2\).

\begin{theorem}\label{thm:intrinsic-temperature-speed}
Let \(a\) satisfy the hypotheses of Theorem~\ref{prop:thermal-asymptotics}
at rank \(k\ge2\). Write \(\ell=\ell_a(\tau)\). Uniformly for bounded
tangential centers \(Y_0\) and bounded \((Y,Z,S)\), with \(Y\)
tangential and \(Z\) normal, one has
\begin{equation}\label{eq:intrinsic-temperature}
 \frac{\tau B_a}{\ell^2 g_a}
 u_t\left(\Phi_a^{-1}\big(\sqrt\tau Y_0+\ell(Y+Z)\big),
          t_a-\tau+\ell^2 S\right)\longrightarrow \Psi(Z).
\end{equation}
At the same points the normalized pressure, with factor \(B_a/(\ell^2g_a)\),
converges to \(W_1(Z)\). The wall is covered by regular charts in
these inner spacetime coordinates, converging to those of the
stationary cylinder with normal section \(\partial\mathcal E_1\). In the flattened charts the
temperature convergence holds also for first spatial derivatives
up to the wall from the positive side.

Let \(V_\nu\) be the signed normal velocity in physical coordinates,
with the normal pointing from the contact set into the positive phase.
At boundary points in these windows whose scaled normal coordinate
tends to \(Z_*\in\partial\mathcal E_1\), one has
\begin{equation}\label{eq:intrinsic-velocity}
 \frac{\tau}{\ell}V_\nu
 \longrightarrow
 -\frac{(C_a Z_*)\cdot\nu_*^{\rm phys}}{2},
 \qquad
 \nu_*^{\rm phys}=
 \frac{C_a^{-\mathsf T}\nu_{\mathcal E_1}(Z_*)}
 {|C_a^{-\mathsf T}\nu_{\mathcal E_1}(Z_*)|}.
\end{equation}
Here \(\nu_*^{\rm phys}\) is also the limit of the physical unit normals.
\end{theorem}

\begin{proof}
Let \(v\) be the normalized pressure from the proof of
Theorem~\ref{prop:thermal-asymptotics}, and set \(\vartheta=v_t\)
with time centered at \(a\). At full rank the moments are those of
the product lift, while the comparison takes place in the original
frozen coordinates, with no tangential side. We write \(r=\sqrt\tau\),
\(s=-\log\tau\), and \(\kappa_s=k\varepsilon_s\), where
\(\varepsilon_s=N_s/L_s\) at rank two and \(\varepsilon_s=N_s\)
otherwise. The mass laws of Lemma~\ref{lem:full-rank-scalar} at
full rank and Propositions~\ref{prop:rank-two-thermal-prefactor}
and~\ref{prop:newton-mass-asymptotics} at intermediate ranks yield
\[
 \ell^2\sim\tau\kappa_s,\qquad
 \kappa_s\sim
 \begin{cases}\Theta_s/L_s,&k=2,\\ \Theta_s,&k\ge3.\end{cases}
\]
In particular \(\ell=o(r)\), and \(\kappa_s\) tends to zero
more slowly than any positive power of \(\tau\). We first work
with \(\ell=\sqrt{\tau\kappa_s}\), which is asymptotic to the
length in the statement.

We first compare temperatures across the annulus. Fix
\(0<\eta<1/4\), \(0<c\ll\eta\), and \(0<\delta\ll\sqrt c\).
For a target in the inner window the comparison box has backward
time length \(c\tau\), tangent radius \(r\) about \(rY_0\), and
outer normal radius \(R=\delta r\). For all sufficiently small
\(\tau\), each contact fiber in the box, restricted to radius \(R\),
contains \((1-\eta)\ell\mathcal E_1\) and is contained in
\((1+\eta)\ell\mathcal E_1\). At full rank this follows from the
normal contact inclusions of Lemma~\ref{lem:full-rank-scalar} at
age \(\tau'\). At intermediate
ranks the brackets in Lemma~\ref{lem:mixed-brackets} use the full
height \(\overline h_{s'}(y/\sqrt{\tau'})\), which tends uniformly to
\(k\) on bounded tangential similarity windows by
Lemma~\ref{lem:rank-two-full-spectral-decay} and
Proposition~\ref{prop:newton-mass-asymptotics}. The independent normal
window in Lemma~\ref{lem:mixed-brackets} contains all \(|z|\le R\),
since \(|z|/\sqrt{\tau'}\le 2\delta\). On those windows the
tolerance tends to zero, taking \(\Lambda=1\) at Newtonian ranks. Also
\(\tau'/\tau=1+O(c)+o(1)\) and
\(\varepsilon_{s'}/\varepsilon_s\to1\) for bounded shifts in \(s\).
Thus the ratio of either ellipsoid scale to \(\ell\) is
\(1+O(c)+o(1)\), proving the inclusions throughout the box.

For fixed \(\delta>0\), Lemma~\ref{lem:thermal-moment} yields
\(\vartheta/\Theta_s=1+o(1)\) uniformly on \(|z|=R\).
Proposition~\ref{prop:higher-clearing} and the mass bounds yield
\(0\le\vartheta\lesssim\Theta_s\) throughout the box. In the positive
phase,
\[
 |(\partial_t-\cL)\vartheta|\lesssim1,
 \qquad \cL=A_{\rm eff}:D^2+b_{\rm eff}\cdot\nabla,
 \qquad \|A_{\rm eff}-I\|\lesssim\tau,\quad
 |b_{\rm eff}|\lesssim r .
\]
The bounds follow from \eqref{eq:mother-temperature},
\eqref{eq:anchor-inputs}, and the local pressure bounds. The spatial
Lipschitz bound for \(A_{\rm eff}\) in \eqref{eq:anchor-inputs}
supplies the diffusion regularity required for the stopped comparison.

For the upper comparison let \(H_-(Z)=\Psi(Z/(1-\eta))\), and
let \(\gamma_-\) be the minimum of \(H_-(z/\ell)\) on \(|z|=R\).
For the lower comparison take \(H_+(Z)=\Psi(Z/(1+\eta))\)
and let \(\gamma_+\) be the corresponding maximum. Both
\(\gamma_\pm\sim L_s\) at rank two since
\(2\log(R/\ell)\sim L_s\), and both tend to one at higher ranks.
We extend \(H_\pm\) by zero inside the corresponding ellipsoids and
write \(h_\pm(z)=H_\pm(z/\ell)/\gamma_\pm\). On the respective
ellipsoid exteriors up to \(R\) these harmonic functions are
bounded, and \(|D^j h_\pm|\lesssim 1/(J\ell^j)\) for \(j=1,2\),
where \(J\) is as in Lemma~\ref{lem:intrinsic-annular-stop} with
a fixed normal ball of radius \(a\ell\) strictly inside the smaller
ellipsoid for every \(\eta\le1/4\). At rank two \(2J\sim L_s\),
so \(\Theta_s/(J\kappa_s)\to2\). At higher ranks that ratio tends
to one. The ratio \(\Theta_s/(\gamma_\pm\kappa_s)\) tends to one
at every rank.

With \(e_\tau\to0\) chosen from the outer trace, we use
\((1+e_\tau)\Theta_s h_-\) for the upper comparison on the actual
positive phase and \((1-e_\tau)\Theta_s h_+\) for the lower comparison
on the exterior of the larger ellipsoid. Both stopped domains lie
in \(a\ell<|z|<R\). The zero temperature on the contact boundary
implies the upper inequality there, and nonnegativity implies the
lower inequality on the larger ellipsoid. The choices of
\(\gamma_\pm\) ensure the corresponding inequalities on the outer
normal sphere. The errors at the earlier slice and the tangential
boundary are each bounded by \(C\Theta_s\) times the respective exit
probability.
Lemma~\ref{lem:stopped-comparison} and
Lemma~\ref{lem:intrinsic-annular-stop} bound their combined
contribution by \(C\kappa_s(\delta^2/c+\delta^2)\) for bounded
starting normal coordinates in inner units. The constant is independent
of \(c,\delta,\eta\) once \(\tau\) is sufficiently small for these
parameters. The time integral of the forcing is bounded by
\[
 C\tau+C\frac{\Theta_s}{J}
        \left(\frac{\tau^2}{\ell^2}+\frac{\tau^{3/2}}{\ell}\right)
=O(\tau+\tau\sqrt{\kappa_s})=o(\kappa_s).
\]
After division by \(\kappa_s\), the comparisons yield
\(H_+(Z)-o(1)-C(\delta^2/c+\delta^2)\) and
\(H_-(Z)+o(1)+C(\delta^2/c+\delta^2)\) as lower and upper bounds.
The same bounds hold inside the comparison ellipsoids by
nonnegativity and the inner inclusion. Sending \(\tau\downarrow0\),
then \(\delta\downarrow0\) at fixed \(c\), and finally \(\eta\downarrow0\)
proves uniform convergence to \(\Psi\) on the inner boxes.

To pass to derivatives at the boundary, we first use the pressure
convergence to obtain uniform boundary charts. On enlarged inner boxes the slice convergence in
Lemma~\ref{lem:full-rank-scalar} at full rank or
Lemma~\ref{lem:mixed-brackets} at intermediate ranks yields uniform
spacetime convergence of \(v/\ell^2\) to \(W_1\), since the elapsed
backward time varies by \(O(\ell^2)=o(\tau)\) and the local lengths
in the bounded similarity windows are \((1+o(1))\ell\). The contact
inclusions confine the boundary to a shrinking neighborhood of
\(\partial\mathcal E_1\). On a box of inner radius \(d\) centered on
the model boundary, the model pressure differs from its tangent
half-quadratic by \(O(d^3)\) on both sides. We cover the model boundary
with finitely many boxes and fixed enlargements, choosing \(d\) small
enough for the flatness threshold in Lemma~\ref{lem:mother-chart}.
For such \(d\) and \(\tau\) small enough, the pressure convergence
adds an error small relative to \(d^2\). The lemma yields uniformly
smooth charts in inner units. Compactness and confinement of the
boundary identify their limit. The corresponding
flattened pressures have uniform finite-order estimates.
For \(\vartheta/\kappa_s\) the differentiated equation in
inner units has bounded smooth coefficients and a forcing of size
\(O(\ell^2/\kappa_s)=O(\tau)\) in fixed H\"older norms up to the
wall. The unnormalized \(\vartheta\) is a time derivative of the
inner pressure in fixed spatial coordinates. On a flattened chart
with shift \(g\) in the last spatial coordinate and pressure
\(U_{\rm flat}\), its pullback is
\(\partial_S U_{\rm flat}-g_S\partial_{Y_n}U_{\rm flat}\).
Both terms already have uniform scaled norms. The coefficients of
the pulled-back temperature equation thus have uniform finite-order
bounds by \eqref{eq:mother-temperature} and the chart estimates.
The forcing uses only explicit derivatives of the laws and bounded
scaled pressure jets.
On smaller flattened boxes, local Dirichlet estimates with zero data
bound \(\vartheta/\kappa_s\) at each fixed order, using its uniform
bound on a larger box. Interior estimates treat points in the positive
phase away from the boundary. Interpolation with the uniform limit
then yields derivative convergence on smaller boxes, including first
spatial derivatives up to the boundary.

In frozen coordinates let \(\nu\) point into the positive phase.
Differentiating \(\nabla v=0\) along the boundary using the positive-side
jets, we find that the Hessian trace is
\(q\nu\otimes\nu\), with \(q\to1\) by the frozen coefficients
and Lemma~\ref{lem:mother-chart}. Thus the signed frozen
velocity is \(-\partial_\nu\vartheta/q\). For \(\ell=\sqrt{\tau\kappa_s}\),
its limit in units \(\ell/\tau\) is \(-Z_*\cdot\nu_{\mathcal E_1}(Z_*)/2\).
The time-independent change of coordinates maps the normal
by the inverse transpose and multiplies the normal speed by
\(1/|(D\Phi_a^{-1}(X))^{-\mathsf T}\nu|\). Its differential tends
to \(C_a\), proving \eqref{eq:intrinsic-velocity}.
Finally \((B_a/g_a)u_t=e^{Kt}m_a(\vartheta+Kv)\) in centered
time and the frozen chart. The factor tends to one, and
\(Kv/\kappa_s=O(\tau)\) with the same bound for its spatial
first derivatives in inner units. Replacing \(\sqrt{\tau\kappa_s}\)
by the asymptotically equivalent \(\ell_a(\tau)\) proves the
pressure limit, \eqref{eq:intrinsic-temperature}, and the stated
trace convergence.
\end{proof}
\subsection{The arrival-time graph at a full-rank point}

\begin{corollary}\label{cor:dynamic-full-rank-arrival}
Let \(a\) have full rank \(k=n\ge2\) under the hypotheses of
Theorem~\ref{thm:intrinsic-temperature-speed}. In a sufficiently small
product neighborhood of \(a\), the free boundary is the graph of the
first time of positivity \(\Gamma(x)=\inf\{t\in I:u(x,t)>0\}\), where
\(I\) is the time interval of the neighborhood. This function is smooth off
\(x_a\), is \(C^1\) across \(x_a\), and satisfies
\(\Gamma(x_a)=t_a\) and \(\nabla\Gamma(x_a)=0\).
Let \(\rho\) be the gauge of the physical ellipsoid
\(\mathcal D=C_a\mathcal E_1\), let \(P(X)=\rho(X)^2\), and write
\(X=x-x_a\), \(\xi=|\log P(X)|\), and \(\tau_x=t_a-\Gamma(x)\).
As \(x\to x_a\), \(x\ne x_a\), one has
\begin{equation}\label{eq:dynamic-arrival-value}
 \tau_x\sim P(X)
 \begin{cases}
  \displaystyle\frac{e^{\gamma_{\rm E}}}{4\det Q_N}
        \exp(\sqrt{2\xi}),& k=2,\\[2mm]
  \displaystyle\big[(m-1)k d_k\xi/2\big]^{1/(m-1)},& k\ge3,
 \end{cases}
\end{equation}
where \(m=k/2\). The gradient has the uniform asymptotic
\begin{equation}\label{eq:dynamic-arrival-gradient}
 \nabla\tau_x=\frac{\tau_x}{P(X)}\nabla P(X)
             +o\big(\tau_x/\rho(X)\big).
\end{equation}
In particular, \(\Gamma\) is not \(C^{1,1}\) in any neighborhood of
\(x_a\), and \(a\) is isolated in the singular set.
\end{corollary}

\begin{proof}
Corollary~\ref{cor:full-rank-ellipsoid} and its proof imply that for
each \(\epsilon>0\) and all sufficiently small \(\tau>0\),
\begin{equation}\label{eq:dynamic-arrival-sandwich}
 (1-\epsilon)\ell_a(\tau)\mathcal D
 \subset K_\tau-x_a\subset
 (1+\epsilon)\ell_a(\tau)\mathcal D.
\end{equation}
They pass to physical coordinates because the frozen chart and its
inverse agree with their linearizations up to \(O(\ell_a(\tau)^2)\)
on the contact scale. The forward map yields the outer bound. For the inner inclusion, we
reserve a fixed fraction of \(\epsilon\) to absorb the
\(O(\ell_a(\tau)^2)\) error in mapping the smaller physical ellipsoid
back into frozen coordinates.
The positive definite first quadratic implies that \(x_a\) is the only
zero on the slice at \(t_a\) in a fixed small ball, which is entirely
positive at all slightly later times by Proposition~\ref{prop:full-rank}.
We fix a small \(\tau_0>0\) and choose a smaller ball contained in
the inner contact ellipsoids for \(\tau\) near \(\tau_0\). For every
\(x\) in this ball, nesting and continuity imply the existence of a
first positivity time \(\Gamma(x)\) in the interior
of the resulting time interval, with \(u(x,\Gamma(x))=0\).
For \(x\ne x_a\), it satisfies \(0<\tau_x\to0\) as \(x\to x_a\), by
the inner inclusion at each fixed small age. The upper inclusion at
\(\tau_x\) and the lower one at ages \(\tau<\tau_x\), where \(x\) is
positive, imply \(\rho(X)\sim\ell_a(\tau_x)\) by continuity of \(\ell_a\).

To see that the graph exhausts the free boundary locally, apply
\eqref{eq:dynamic-arrival-sandwich} also at neighboring ages. A point
strictly inside the inner ellipsoid or strictly outside the outer one
stays on that side in a small spacetime neighborhood, by continuity
of \(\ell_a\). At a strictly earlier time than \(t_a\), the free boundary
therefore lies in the collar
\(1-\epsilon\le\rho(X)/\ell_a(\tau)\le1+\epsilon\).
The regular charts of Theorem~\ref{thm:intrinsic-temperature-speed}
cover this boundary for all sufficiently small \(\tau\). With the normal
pointing into the positive phase, the velocity is strictly negative there,
since the centered ellipsoid satisfies \(Y\cdot\nu_{\mathcal D}(Y)>0\)
uniformly on \(\partial\mathcal D\). For a smooth local defining function
\(D\) positive in the phase, \(D_t=-V_\nu|\nabla_xD|>0\) on the wall.
The implicit function theorem yields a smooth time graph satisfying
\(\nabla\Gamma=\nu/V_\nu\). By nesting, the local crossing occurs at
the first positivity time at the given spatial coordinate. Since \(a\)
is the only boundary point in the product neighborhood at or after
\(t_a\), it is isolated in the singular set.

For \(k=2\), writing \(s_x=|\log\tau_x|\) in
\eqref{eq:thermal-full-rank-scale} yields
\(\xi=s_x+\sqrt{2s_x}-\log c_2+o(1)\).
In particular \(s_x\sim\xi\) and
\[
 \sqrt{2\xi}-\sqrt{2s_x}
 =\frac{2(\xi-s_x)}{\sqrt{2\xi}+\sqrt{2s_x}}\longrightarrow 1.
\]
Thus \(s_x=\xi-\sqrt{2\xi}+1+\log c_2+o(1)\), which yields
\((e c_2)^{-1}=e^{\gamma_{\rm E}}/(4\det Q_N)\) for the coefficient.
For \(k\ge3\), the scale formula first implies \(s_x\sim\xi\), and
substitution into its power of \(s_x\) proves
\eqref{eq:dynamic-arrival-value}.

For \(Y=X/\rho(X)\in\partial\mathcal D\), the normal convergence
and signed velocity in Theorem~\ref{thm:intrinsic-temperature-speed}
yield, uniformly in direction,
\[
 \nabla\tau_x=-\frac{\nu}{V_\nu}
 =\frac{\tau_x}{\rho(X)}
   \left(\frac{2\nu_{\mathcal D}(Y)}{Y\cdot\nu_{\mathcal D}(Y)}+o(1)\right).
\]
Euler's identity for \(P\) yields
\(\nabla P(X)=2\rho(X)\nu_{\mathcal D}(Y)/(Y\cdot\nu_{\mathcal D}(Y))\),
which proves \eqref{eq:dynamic-arrival-gradient}.
The value asymptotic implies \(\tau_x=o(|X|)\) and
\(\tau_x/|X|^2\to\infty\). The first relation and the gradient estimate
show that \(\Gamma\) is continuously differentiable at \(x_a\) with zero
derivative. The second relation contradicts the quadratic bound for a
\(C^{1,1}\) function with zero derivative there.
\end{proof}

\begin{theorem}\label{thm:full-rank-arrival-hessian}
Under the hypotheses and with the notation of
Corollary~\ref{cor:dynamic-full-rank-arrival}, the arrival age satisfies
\begin{equation}\label{eq:full-rank-arrival-hessian}
 \frac{P(x-x_a)}{\tau_x}D_x^2\tau_x\longrightarrow D^2P
 \qquad (x\to x_a,\ x\ne x_a)
\end{equation}
uniformly in direction. In a sufficiently small spatial neighborhood,
the arrival age is strictly convex.
\end{theorem}

\begin{proof}
We first work in the frozen chart in the original spatial dimension,
with the time origin at \(t_a\). Write \(\ell=\ell_a(\tau)\),
\(\kappa(\tau)=\ell^2/\tau\), \(A_*(\tau)=\kappa(\tau)/\tau\),
\(\vartheta=v_t\), and \(\varphi=v_{tt}\).
The scalar excess limit \eqref{eq:full-rank-scalar-excess} on an
enlarged annulus will control the second time derivative at the outer
sphere. The moving charts from Theorem~\ref{thm:intrinsic-temperature-speed}
control the spatial derivatives of its Dirichlet data at the boundary.

At the regular boundary, let \(\nu\) point into the positive phase and
write \(q=\partial_{\nu\nu}v\), \(a_\vartheta=\partial_\nu\vartheta\),
and \(V=-a_\vartheta/q\). Differentiating the zero temperature along
the boundary yields \(\varphi=-Va_\vartheta=a_\vartheta^2/q\) as a
positive-side trace. In particular, Theorem~\ref{thm:intrinsic-temperature-speed}
implies
\begin{equation}\label{eq:hessian-phi-wall}
 |\varphi|\lesssim A_*(\tau),\qquad
 \frac{\varphi}{A_*(\tau)}\longrightarrow b(Z)^2,\qquad
 b(Z)=\frac{Z\cdot\nu_{\mathcal E_1}(Z)}2
 \quad (Z\in\partial\mathcal E_1)
\end{equation}
on the wall in inner coordinates.

To bound the second time derivative, we use the positive-phase equation
in the form \(Jv_t-L_t v=-S\), with \(L_t=A^a:D^2+b^a\cdot\nabla\),
before division by the mass. Here \(J,S\) depend smoothly on position,
time and pressure, while the coefficients of \(L_t\) depend on
position and time. Differentiating the equation twice yields
\begin{equation}\label{eq:hessian-phi-equation}
 J\varphi_t-L_t\varphi+\widetilde c\,\varphi=\mathcal F,\qquad
 |\widetilde c|\lesssim1,\qquad
 |\mathcal F|\lesssim1+|\nabla\vartheta|+|D^2\vartheta|.
\end{equation}
Indeed, the spatial terms on the right are
\(2(\partial_tL_t)\vartheta+(\partial_t^2L_t)v\).
With derivatives of the laws taken at fixed pressure,
\(\widetilde c=2J_t+3J_v\vartheta+S_v\), and the remaining terms in
\(\mathcal F\) are
\[
 -(J_{tt}+2J_{tv}\vartheta+J_{vv}\vartheta^2)\vartheta
 -(S_{tt}+2S_{tv}\vartheta+S_{vv}\vartheta^2).
\]

We choose a fixed small ball inside a larger physical ball and bound
\(|\nabla\vartheta|\lesssim\ell^{-1}\) and
\(|D^2\vartheta|\lesssim\ell^{-2}\) in its positive phase at time
\(-\tau\). Near the model boundary, the smaller inner charts from
Theorem~\ref{thm:intrinsic-temperature-speed} cover a fixed inner
collar. For positive centers outside that collar but within a fixed
multiple of \(\ell\) from the origin, the frozen-coordinate contact
inclusions \eqref{eq:dynamic-arrival-sandwich} provide positive
cylinders of radius comparable to \(\ell\). At larger distances the
same follows from containment of the contact set in \(B_{C\ell}\).
In both cases the relation \(\ell(\tau+O(\ell^2))/\ell(\tau)=1+o(1)\)
ensures positivity on a two-sided time interval of size comparable
to \(\ell^2\).

In such a positive cylinder about \((X_0,t_0)\), we subtract the spatial
affine Taylor polynomial of \(v(\cdot,t_0)\) at \(X_0\) before
rescaling. The bounds \(C_x^{1,1}\) and \(\mathrm{Lip}_t\) control
\[
 \ell^{-2}\big[v(X_0+\ell Y,t_0+\ell^2 S)-v(X_0,t_0)
                              -\ell\nabla v(X_0,t_0)\cdot Y\big].
\]
In the equation for this scaled pressure the principal matrix is
\(A^a\), the drift is \(\ell b^a\), and the source is
\(-S+b^a\cdot\nabla v(X_0,t_0)\). The laws are evaluated at the affine
function plus \(\ell^2\) times the scaled pressure, so their scaled
derivatives with respect to position, time and state are uniformly
bounded on the enlarged boxes. Interior estimates then yield the two
derivative bounds.

The positive definite first quadratic ensures strict positivity on the
lateral boundary of the fixed ball over a small time interval about
zero. On an earlier slice \(-\tau_0\), the wall is compact and regular.
The function \(\varphi\) is bounded on that slice and on the lateral
boundary. We apply the maximum principle to both signs in the positive
phase, with the wall data \eqref{eq:hessian-phi-wall} and the forcing
bound \(C\ell^{-2}\) in \eqref{eq:hessian-phi-equation}. It follows that
\begin{equation}\label{eq:hessian-phi-bound}
 \sup_{\{v(\cdot,-\tau)>0\}\cap B_{r_0}}
 |\varphi(\cdot,-\tau)|
 \lesssim 1+\sup_{\tau'\in[\tau,\tau_0]} A_*(\tau')
             +\int_\tau^{\tau_0}\ell_a(\tau')^{-2}\,d\tau'
 \lesssim A_*(\tau).
\end{equation}
The last inequality follows from \eqref{eq:thermal-full-rank-scale}.
Indeed, \(A_*(e^{-s})=e^s\kappa(e^{-s})\) is eventually increasing,
and the source integral \(\int_{s_0}^s \kappa(e^{-u})^{-1}\,du\)
grows subexponentially in \(s\).

For the inner limit of \(\varphi\), the function \(F(Z)=\tfrac12 Z\cdot\nabla\Psi(Z)\) is harmonic
outside \(\mathcal E_1\), has wall value \(b^2\), and tends at
infinity to one for \(k=2\) and zero for \(k\ge3\). We show
\begin{equation}\label{eq:hessian-phi-profile}
 \frac{\varphi(\ell Z,-\tau+\ell^2 S)}{A_*(\tau)}
 \longrightarrow F(Z)
\end{equation}
on compact positive-side inner boxes, including the first spatial
derivatives in flattened wall charts.

For fixed \(0<\eta<1/4\), \(c\ll\eta\), and \(\delta\ll\sqrt{c}\),
the diffusion stops at the wall, at the outer sphere of radius
\(R=\delta\sqrt{\tau}\), or at the earlier slice \(-(1+c)\tau\).
For targets \(-\tau+\ell^2 S\) with bounded \(S\), the elapsed time
to the earlier slice is \(c\tau+\ell^2 S\asymp c\tau\). The contact
inclusions put the positive domain outside \((1-\eta)\ell\mathcal E_1\),
where we compare with \(F_\eta(X)=F(X/((1-\eta)\ell))\).
Throughout this time window, \eqref{eq:thermal-full-rank-scale} yields
\(\ell(\tau')/\ell(\tau)=1+O(c)+o(1)\) and
\(A_*(\tau')/A_*(\tau)=1+O(c)+o(1)\), including targets shifted by
\(O(\ell^2)\) from age \(\tau\). In fact \(\tau'/\tau=1+O(c)+o(1)\)
and the ratio of the two \(\kappa\) values tends to one for bounded
shifts of \(-\log\tau\). Thus the discrepancy at the actual wall is
\(O(c+\eta)+o(1)\) by \eqref{eq:hessian-phi-wall} and smoothness of
the model trace. The earlier slice contributes \(O(\delta^2/(c\mathsf J))\)
by \eqref{eq:hessian-phi-bound} and
Lemma~\ref{lem:intrinsic-annular-stop}, where
\(\mathsf J=\log(R/(a\ell))\) at rank two and \(\mathsf J=1\)
otherwise. The radius factor \(a\) is fixed so that \(B_{a\ell}\)
lies inside the inner ellipsoid for every \(\eta\le1/4\).
The normalized forcing in \eqref{eq:hessian-phi-equation} contributes
\(O(\tau\ell^{-2}/A_*)=O(\tau/\kappa^2)=o(1)\). The error in applying the divided
operator to \(F_\eta\), including the bounded potential, contributes
\(O(\tau(1+\tau/\ell^2+\sqrt\tau/\ell))=o(1)\) by
\eqref{eq:anchor-inputs}. A bounded potential changes the comparison
weights by \(O(\tau)\).

At rank two the outer data are bounded after division by \(A_*\),
by \eqref{eq:hessian-phi-bound}. To bound their weight by
\(O(\mathsf J^{-1})\), we apply the stopped diffusion to
\(\log(|X|/(a\ell))/\mathsf J\), which is nonnegative on the stopped
domain and equals one on the outer sphere. Its starting value is \(O(\mathsf J^{-1})\)
and its generator error integrated in time is
\(O(\tau(\tau/\ell^2+\sqrt\tau/\ell)/\mathsf J)=o(\mathsf J^{-1})\).
At Newtonian ranks the normalized outer data themselves tend to zero.
To see this, set \(r=\sqrt\tau\) and \(s=-\log\tau\). For fixed
\(\delta,c>0\), we work on the shell
\(\delta/2<|X|<2\delta\), \(-1-2c<T<-1+c\) in
\((X,T)\mapsto(rX,r^2T)\). Its closure is positive at small \(r\)
by the full-rank first quadratic. The scalar excess limit
\eqref{eq:full-rank-scalar-excess}, restricted to the original
coordinates, yields
\[
 v(rX,r^2T)/r^2
 = p(X)+N_s\bigl(|X|^2/2+kT\bigr)+o(N_s)
\]
uniformly on the shell. Denote the polynomial by \(\mathcal Q_s\)
and the difference by \(E\).
If \(\mathcal A_r,\mathcal B_r,\mathcal S_r\) are the coefficients of
the actual divided equation in the similarity variables, then
\[
 (\partial_T-\mathcal A_r:D^2-\mathcal B_r\cdot\nabla)E
 =1-\mathcal S_r+(\mathcal A_r-I):D^2\mathcal Q_s
                  +\mathcal B_r\cdot\nabla\mathcal Q_s .
\]
Indeed \(\mathcal Q_{s,T}-\Delta\mathcal Q_s=-1\) since \(\Delta p=1\).
Interior estimates for the bounded scaled pressure
and the frozen coefficient bounds imply that the right-hand side
and its first \(T\)-derivative have \(O(r)\) norms in a fixed parabolic
H\"older space. A first Schauder estimate bounds \(E_T,\nabla E,D^2E\)
in that space on a smaller shell by \(C(\|E\|_\infty+r)=o(N_s)\).
In the equation for \(E_T\), the coefficient derivatives multiply
\(\nabla E,D^2E\) and have uniformly bounded H\"older norms there.
A second estimate on a smaller shell yields \(E_{TT}=o(N_s)\).
Since \(\mathcal Q_{s,TT}=0\) and \(\kappa(\tau)\sim kN_s\) at these
ranks, \(\varphi=o(N_s/\tau)=o(A_*(\tau))\) there. Also \(F_\eta\to0\)
on the outer sphere when \(k\ge3\).

Applying the stopped comparison to both signs and letting
\(\tau\to0\), then \(\delta\to0\) at fixed \(c\), and finally
\(c,\eta\to0\), proves uniform convergence on the positive side.
At the wall we use flattened charts, identifying positive points
of the actual and limiting domains by their nonnegative depth
coordinate. In the inner charts the
differentiated temperature equation has uniformly smooth coefficients
and forcing \(O(\tau)\) after division by \(\kappa\) and rescaling
by \(\ell\), as in Theorem~\ref{thm:intrinsic-temperature-speed}.
Dirichlet estimates on a larger chart bound the normalized temperature
at each fixed order. Interpolation with the uniform limit, using one
extra order in the estimates, yields convergence of its derivatives in
the desired H\"older norms on smaller charts. The scaled pressure and
graph estimates imply the corresponding convergence for \(q\) on the
wall. In \eqref{eq:hessian-phi-equation}, the forcing is therefore
\(O(\ell^2(1+\kappa/\ell^2)/A_*)=O(\tau)\) in rescaled H\"older norms.
The wall identity \(\varphi/A_*=(\ell a_\vartheta/\kappa)^2/q\)
ensures convergence of the normalized Dirichlet data in those norms.
Applying the Dirichlet estimates for \(\varphi\) on a still smaller
chart proves first spatial derivative convergence in
\eqref{eq:hessian-phi-profile}.

To differentiate the arrival age, we follow the boundary with spatial
velocity \(V\nu\) and denote the material derivative by a dot. Since \(\nabla\vartheta=a_\vartheta\nu\)
there,
\(\dot a_\vartheta=\partial_\nu\varphi+V\partial_{\nu\nu}\vartheta\).
The wall formula \(q=S(X,t,0)/(\nu^{\mathsf T}A^a\nu)\) implies
\(\tau\dot q=o(1)\). Indeed \(A^a=I+O(\tau)\) on the wall,
\(\dot\nu\perp\nu\), and
\(\dot\nu=-\nabla_{\partial K_t}V=O(\tau^{-1})\) by the scaled
temperature derivative estimates. The explicit coefficient
derivatives and the remaining spatial material derivative are
bounded by \(C(1+|V|)\). In particular \(\tau|\dot q|=O(\tau+\ell)\).
Consequently
\[
 \frac{\tau^2}{\ell}\dot V
 \longrightarrow
 -\partial_\nu F+b\,\partial_{\nu\nu}\Psi
 =-\frac{b+Z_T\cdot\nabla_T b}{2}
\]
on the limiting ellipsoid, where \(Z_T\) is the tangential projection
of \(Z\) at the wall. The last equality differentiates
\(F=Z\cdot\nabla\Psi/2\) and uses the boundary trace
\(\partial_\nu\Psi=b\).

Let \(P_F\) be the squared gauge of \(\mathcal E_1\).
The frozen arrival age has gradient \(-\nu/V\) on the wall.
At fixed age, the scaled gradient \((\ell/\tau)\nabla\tau_x\)
converges to \(\nu/b=\nabla P_F\) in \(C^1\) on the wall charts in
inner spatial coordinates. Thus derivatives in the scaled wall
parameters determine the action of
\((\ell^2/\tau)D^2\tau_x\) on the wall tangent space.
For the double normal entry, along the material path differentiate
\(|\nabla\tau_x|=(-V)^{-1}\) to obtain
\[
 D^2\tau_x(\nu,\nu)=-\dot V/(-V)^3,\qquad
 \frac{\ell^2}{\tau}D^2\tau_x(\nu,\nu)
 \longrightarrow\frac{b+Z_T\cdot\nabla_T b}{2b^3}
 =D^2P_F(\nu,\nu).
\]
The final equality follows from \(D^2P_F Z=\nabla P_F(Z)\),
\(Z\cdot\nu=2b\), and the tangential derivative of
\(\nu\cdot\nabla P_F=1/b\).
Transforming back to physical coordinates conjugates the limiting
Hessian by \(C_a^{-1}\). The additional chain rule term is
\(O(\ell)\) after multiplication by \(\ell^2/\tau\), from the
arrival gradient bound. On the wall \(P(x-x_a)\sim\ell^2\).
This proves \eqref{eq:full-rank-arrival-hessian}. The limit is
positive definite, and the arrival age is \(C^1\) at \(x_a\). Its
derivative along each line is thus strictly increasing across \(x_a\)
as well as away from it, proving strict convexity locally.
\end{proof}

\section{Changes of variables and variable-coefficient estimates}
\label{sec:extensions}

\subsection{Exact transfer of the time dimension bound}

Let \(\mathcal P=\partial_t-A:D_x^2-b\cdot\nabla_x-c\) have
smooth coefficients and symmetric positive definite \(A\).
Consider \(\mathcal Pu=-f\1_{\{u>0\}}\) with smooth \(f>0\),
\(u\ge0\) and the pressure bounds of Section~\ref{sec:setup}.
The changes below may be local on a countable cover.

\begin{corollary}\label{thm:exact-change}
Let \(m,\Phi,\tau\) be smooth, with \(m(x,t)>0\), \(y=\Phi(x,t)\) a
local spatial diffeomorphism for each \(t\), and \(\tau=\tau(t)\)
with \(a=\tau'>0\).
Let \(A_*(y),b_*(y),c_*(y,\tau)\) be smooth target coefficients,
with \(A_*\) symmetric locally uniformly positive definite and
\(\partial_\tau c_*\ge0\). Assume
\begin{equation}\label{eq:exact-change}
 \begin{aligned}
 D_x\Phi\,A\,D_x\Phi^{\mathsf T}&=a A_*(\Phi),&
 \mathcal Pm&=-ma c_*(\Phi,\tau),\\
 \Phi_t-A:D_x^2\Phi-D_x\Phi(b+2A\nabla_x\log m)&=-a b_*(\Phi).
 \end{aligned}
\end{equation}
Set \(\mathcal D=\partial_t-((D_x\Phi)^{-1}\Phi_t)\cdot\nabla_x\).
Suppose that \(\mathcal D(u/m)\ge0\), with strict inequality in the
positive phase, and that \(\mathcal D(f/(ma))\le0\). By
Theorem~\ref{thm:flat-all}, the singular time set of \(u\) has
Hausdorff and packing dimension zero whenever it is nonempty. The singular rank and each locally prescribed time-modulus
exponent \(P>2\) from Theorem~\ref{thm:flat-all} are preserved under the
change of variables.
\end{corollary}

\begin{proof}
Under the substitution \(u=m\,v(\Phi,\tau)\), the Hessian term in \(v\)
has symbol \(mD_x\Phi A D_x\Phi^{\mathsf T}\). The coefficient of \(v\)
is \(\mathcal Pm\), and that of \(\nabla_yv\) is \(m\) times the
expression on the second line of \eqref{eq:exact-change}. After
division by \(ma\), the equation becomes
\(v_\tau-A_*:D_y^2v-b_*\cdot\nabla_yv-c_*v=-F\1_{\{v>0\}}\), with
\(F(\Phi(x,t),\tau(t))=f(x,t)/(m(x,t)a(t))\), which is smooth and positive.
Differentiation at fixed \(y\) yields
\(a v_\tau=\mathcal D(u/m)\) and \(aF_\tau=\mathcal D(f/(ma))\).
The transformed field satisfies \eqref{eq:stationary-model} with
sink \(F-c_*v\) and fixed-pressure thermal source
\(-F_\tau+(\partial_\tau c_*)v\ge0\). On smaller boxes the smooth
inverse and the positive gauge preserve the pressure bounds.
At a singular point \((x_0,t_0)\), the spatial increment on a parabolic
blow-up box is \(rD_x\Phi(x_0,t_0)X+O(r^2)\), the time increment
is \(r^2a(t_0)T+o(r^2)\), and the gauge tends to \(m(x_0,t_0)>0\).
The first blow-up type and rank are therefore preserved.
The time change is locally bi-Lipschitz.
The preimage of a piece with power-\(P\) modulus satisfies
\(|\Delta t|\le C(|\Delta x|^P+|\Delta t|^P)\). On pieces with
time diameter small enough that \(C|\Delta t|^{P-1}\le1/2\), the
last term is absorbed on the left.
\end{proof}

\begin{corollary}\label{cor:exact-classes}
The result applies to the following classes.
\begin{enumerate}
\item Let \(A=A(t)\), \(b=K(t)x+\beta(t)\), and \(c=c(t)\).
If \(A'+KA+AK^{\mathsf T}=\lambda(t)A\), take
\(m'/m=c\), \(a'/a=\lambda\), and \(\Phi=M(t)x+d(t)\) where
\(M'=MK\), \(d'=M\beta\), with \(M A M^{\mathsf T}=aI\) initially.
The sign conditions are those of Corollary~\ref{thm:exact-change} with
\(\mathcal D=\partial_t-b\cdot\nabla\).
\item For the stationary divergence operator
\(\partial_t-\sum_i\partial_{x_i}(a_i(x_i)\partial_{x_i})\) with
\(a_i(x_i)=(d_i+e_i x_i)^{4/3}>0\), the original signs \(u_t>0\)
in the positive phase and \(f_t\le0\) suffice. The diffusion may vary in
every spatial direction.
\item If \(\ell_i(t)=\alpha_i+\beta_i t>0\), the drift-free,
potential-free diffusion with \(A(t)=\operatorname{diag}(\ell_i^{-2})\)
satisfies the conjugacy conditions using
\[
 \tau=t,\qquad \Phi_i=\ell_i x_i,\qquad
 m=\prod_i\ell_i^{1/2}\exp\!\left(\sum_i\frac{\beta_i\ell_i x_i^2}{4}\right).
\]
The transported signs are needed here. The ratios of the diffusivities
can vary in time.
\end{enumerate}
\end{corollary}

\begin{proof}
The target in each case is the heat operator.
In the affine case \(MAM^{\mathsf T}\) has derivative
\(\lambda MAM^{\mathsf T}\). In the divergence case we use
\(\Phi_i'=a_i^{-1/2}\), \(m=\prod_i a_i^{-1/4}\), and \(a=1\).
The drift from the spatial change is \(a_i'/(2\sqrt{a_i})\) in each
coordinate and is canceled by the gauge. The target potential
\(c_*=-\mathcal Pm/m=\sum_i(-a_i''/4+(a_i')^2/(16a_i))\) vanishes.
The zero-set derivative property implies \(u_t=0\) almost everywhere
on the contact set. The positive-phase sign therefore implies the
global almost-everywhere inequality.
For the last case \(\Phi_t=2D_x\Phi A\nabla\log m\), and both
\(m_t/m\) and \(A:D^2m/m\) equal
\(\sum_i(\beta_i/(2\ell_i)+\beta_i^2x_i^2/4)\).
\end{proof}

\subsection{A relative source bound and a material derivative}

\begin{corollary}\label{cor:relative-source}
For constant diffusion and \(\pot_t\ge0\), replace the source
monotonicity in \eqref{eq:model} by \(f_t\le C_0u_t\) in
\(\{u>0\}\). All conclusions of Theorem~\ref{thm:flat-all} hold.
\end{corollary}

\begin{proof}
For \(B=1\) and \(G(x,t,s)=f(x,t)-\pot(x,t)s\), the total source
satisfies \(\mathcal J_u=-f_t+\pot_tu\ge-C_0u_t\), which is
\eqref{eq:tensor-osgood} with \(F(s)=s\).
\end{proof}

\begin{corollary}\label{cor:state-scalar-factor}
Theorem~\ref{thm:flat-all} also applies when
\(A(x,t,s)=a(x,t,s)A_0(x,t)\) and
\(b(x,t,s)=a(x,t,s)b_0(x,t)\) for a smooth positive scalar \(a\),
if the original total source, with time derivatives taken at fixed
pressure, satisfies \eqref{eq:tensor-osgood}.
\end{corollary}

\begin{proof}
Dividing the pressure equation by \(a\) replaces the mass and sink by
\(B/a\) and \(G/a\). In the positive phase, the pressure equation implies
\[
 \widehat{\mathcal J}_u
 =a^{-1}\mathcal J_u-\frac{a_t B}{a^2}\theta.
\]
Here \(a_t\) is taken at fixed pressure. On a compact local pressure
range the new source is bounded below by \(-C(F(\theta)+\theta)\).
For \(\widetilde I(s)=I(s)+s^2/2\), set \(s=e^{-v}\). The original
and new
integrals have denominators \(\sqrt{m(v)}\) and
\(\sqrt{m(v)+1/2}\), respectively, where \(m(v)=e^{2v}I(e^{-v})\).
If \(m>1\) eventually, the two integrals diverge together. Otherwise
there are disjoint unit intervals beginning at \(v_j\to\infty\) with
\(m(v_j)\le1\). The monotonicity of \(I\) ensures that
\(m(v_j+h)\le e^{2h}\) for \(0\le h\le1\), so each interval
contributes a fixed positive amount to the new integral.
The rescaled equation satisfies the hypotheses of
Theorem~\ref{thm:flat-all}.
\end{proof}

For a prescribed smooth \(A,b\) with spatial pressure jets
\(\|D^2u\|_{\mathrm{op}}\le M\) and \(|\nabla u|\le N\),
a fixed-state coefficient inequality
\[
 -G_t\ge M\|A_t\|_*+N|b_t|+\delta,\qquad \delta>0,
\]
implies \(\mathcal J_u\ge\delta\). Here \(\|\cdot\|_*\) is the sum
of singular values. This case also works with \(u_t\ge0\) in place
of strict positivity, since an interior zero of the smooth phase
temperature would contradict its differentiated equation.

\begin{corollary}\label{cor:material-tensor}
Let \(D=\partial_t+W(x,t)\cdot\nabla\) for smooth \(W\), and replace
\(u_t\) by \(Du\) in \eqref{eq:mother-model} and in the thermal sign
conditions. With \(\Theta=Du\), suppose \eqref{eq:tensor-osgood}
holds with \(\theta=\Theta\) and the total source
\[
 [D,L_t]u-(D^{\mathrm{exp}}G)(x,t,u).
\]
Here \(D^{\mathrm{exp}}\) differentiates at fixed pressure. Then the
geometric conclusions of Theorem~\ref{thm:flat-all} hold in the
original coordinates, with \(t\) as the time coordinate.
\end{corollary}

\begin{proof}
Let \(y=\Phi(x,t)\) be the inverse local flow chart, so \(D\Phi=0\).
The pullback of the time derivative at fixed \(y\) is \(D\).
Under conjugation of \(L_t\) to \(\bar L_t\), the commutator
\([D,L_t]u\) becomes \((\partial_t\bar L_t)\bar u\).
In the original coordinates the coefficients of the commutator are
\[
 [D,L_t]u=
 \bigl(DA-(DW)A-A(DW)^{\mathsf T}\bigr):D^2u
 +\bigl(Db-(DW)b-A:D^2W\bigr)\cdot\nabla u .
\]
The smooth change preserves the local pressure bounds and uniform
ellipticity on smaller boxes, so Theorem~\ref{thm:flat-all} applies
in the moving coordinates. The invertible leading spatial map
preserves the first blow-up type and rank.
The inverse map contributes \(O(|t_b-t_a|)\) to a spatial difference,
which is absorbed in the power bound after localization.
For clearing, points with \(|x-x_a|\le r/2\) map to within
\(Lr/2+M(t-t_a)\) of the image of the singular point at time \(t_a\).
In the moving coordinates we use the clearing radius
\(\rho=c\sqrt{t-t_a}\), with \(c\) chosen so that the clearing
constant times \(c^2\) is at most one. For \(C\) sufficiently large,
\(t-t_a\ge Cr^2\) implies \(Lr/2\le\rho/4\). An upper bound on
\(t-t_a\) ensures that \(\rho\) is admissible and \(M(t-t_a)\le\rho/4\).
The Whitney extension in Corollary~\ref{cor:flat-time-jets} has zero
first derivative on the time-flat piece. The spatial differential of
the inverse map is therefore injective on the graph, so the
transformed spatial projection remains locally a \(C^{1,\alpha}\) graph.
The parabolic map and its inverse are locally Lipschitz in the
parabolic metric, and the power bound yields the asserted local
isometry of the graph's spatial projection.
\end{proof}

\subsection{The net source condition}

\begin{example}\label{ex:increasing}\label{ex:scalar-clock}
For \(\mu>0\) and \(1\le k\le n\) set
\[
 p(z)=\frac1{k\mu}\sum_{j=1}^k(\cosh(\sqrt{\mu}\,z_j)-1),
 \qquad z\in\R^k .
\]
Then \(\Delta p-\mu p=1\). For a smooth \(q(t)>0\) with \(q'>0\),
take \(u=q(t)p(z)\) and \(d(t)=q'(t)/(\mu q(t))\). The equation
is \(u_t-d(t)\Delta u=-(q'(t)/\mu)\1_{\{u>0\}}\) on a bounded
interior cylinder. The temperature is strictly positive
in the positive phase, and the rank is \(k\) at every point on \(z=0\)
at every time. The relative source \(f/d=q\) increases.
The choice \(q=e^{\mu t}\) yields constant diffusion and an increasing
source. The choice \(q=1+\mu t\) yields a constant physical source
and \(d=(1+\mu t)^{-1}\).
\end{example}

\begin{example}\label{ex:increasing-aniso}
Semidefinite matrix monotonicity in either direction permits a
full interval of singular times when the change is tangential to
contact. In \((z,y)\in\R^k\times\R\), fix
\(s\in\{-1,1\}\) and put
\[
 A(t)=\operatorname{diag}(I_k,1+s\epsilon t),\quad
 g(t)=\frac{K\epsilon t}{2(k+2)},\quad
 u=\left(\frac1{2k}-sKy^2\right)|z|^2+g(t)|z|^4.
\]
For \(K,\epsilon>0\) small on a fixed bounded cylinder, \(u\) is
positive exactly off \(z=0\), and \(u_t=g'|z|^4>0\) there. Since
\(\Delta_z|z|^4=4(k+2)|z|^2\), the source is
\[
 f=1-2ksKy^2-2sK|z|^2-g'|z|^4>0,
\]
which is independent of time. The rank is \(k\) on the whole contact
plane. Both \(A-I\) and \(f-1\) can be made arbitrarily small in
any fixed \(C^j\) norm on the cylinder. The principal matrix
changes only in the direction tangent to contact, and
\(A_t:D^2p_a=0\) for the quadratic blow-up at each contact point.
In the positive phase \(\mathcal J_u=A_t:D^2u=s\epsilon u_{yy}
=-2\epsilon K|z|^2\). Its magnitude is comparable to
\(\sqrt{u_t}\) at fixed \(K,\epsilon>0\), outside the divergent
Osgood regime.
\end{example}
\subsection{Sharpness for a constant source}

The scalar construction below uses the classical condition for
nonuniqueness of the zero-data profile \(h''=f(h)\), which underlies
the strong minimum principle of V\'azquez \cite{Vazquez84}. We use a
smooth flat profile to realize this condition in a pressure equation
with constant sink and smooth space-time diffusion.

\begin{proposition}\label{prop:tensor-osgood-sharp}
Let \(F\) be continuous and nondecreasing near zero, with \(F(0)=0\).
Suppose the integral in \eqref{eq:tensor-osgood} is finite. For
every \(1\le k\le n\) there is a smooth pressure on a spatial ball
times an open interval, with \(B=G=1\), \(b=0\) and a smooth
uniformly elliptic matrix \(A(x,t)\), such that
\[
 u_t>0\quad\text{in }\{u>0\},\qquad
 \mathcal J_u\ge-CF(u_t).
\]
The contact set at every time is a fixed plane of codimension \(k\),
and all its points are singular of rank \(k\). Moreover \(A(x,0)=I\),
\(A_t\preceq0\), and all spatial derivatives of \(A-I\) and \(A_t\)
vanish on the contact plane. For \(n\ge2\) the matrix changes
anisotropically in time away from that plane.
\end{proposition}

\begin{proof}
We use the equivalent integral test with denominator \(\sqrt{sF(s)}\)
from Section~\ref{sec:tensor-thermal}. Let \(q>2\) and
\(L(s)=\log(e/s)\).
The modulus \(F_0(s)=\min\{F(s),sL(s)^q\}\) has a finite integral,
since the maximum of the two inverse square roots is integrable.
For the smooth lower approximation \(f=(F_0)_-\) in
\eqref{eq:tensor-envelope}, the bounds \(0<F_0(s/2)\le f(s)\le F(s)\)
ensure that the integral test remains finite.
Differentiating the convolution kernel yields
\(|f^{(j)}(s)|\le C_j s^{1-j}L(s)^q\) for every \(j\ge0\).

Define \(h\) for small \(r>0\) by
\[
 r=\int_0^{h(r)}\frac{\dd s}{\sqrt{2\int_0^s f(\xi)\,\dd \xi}} .
\]
It follows that \(h>0\), \(h''=f(h)\), and \(h(0)=h'(0)=0\).
The upper bound \(f\le sL(s)^q\) implies \(h'\lesssim hL(h)^{q/2}\).
Inverting the resulting integral lower bound
\(r\gtrsim L(h(r))^{1-q/2}\) shows that
\(h(r)\lesssim \exp(-c r^{-2/(q-2)})\).
For \(j\ge2\), the terms in the differentiated equation have the form
\(f^{(\ell)}(h)\prod_i h^{(j_i)}\), with \(\sum_i j_i=j-2\) and
\(\ell\) factors. The bounds on \(f^{(\ell)}\) yield by induction
\(\left|h^{(j)}\right|\le C_j hL(h)^{jq/2}\).
In particular all right derivatives tend to zero at zero.
Extend \(h\) evenly, let \(h_2''=h\) with \(h_2(0)=h_2'(0)=0\),
and for \(z\in\R^k\) set \(\eta(z)=\sum_i h(z_i)\),
\(H(z)=\sum_i h_2(z_i)\). Both are smooth and flat at the origin.
Then \(\eta>0\) off the contact plane, \(\Delta_z H=\eta\), and
\(0<\Delta_z\eta=\sum_i f(h(z_i))\le kF(\eta)\) off that plane.
Set \(x=(z,y)\) and
\[
 \begin{aligned}
 u&=\frac{|z|^2}{2k}+H+t\eta,\qquad
 P_0=\frac1k+\partial_{11}H,\qquad P_1=\partial_{11}\eta,\\
 A&=I-\frac{t\Delta_z\eta}{P_0+tP_1}\,e_1\otimes e_1 .
 \end{aligned}
\]
In a sufficiently small cylinder the denominator is bounded below,
\(A\) is uniformly elliptic and \(u>0\) exactly for \(z\ne0\).
Since \(A:D^2u=1+\eta\) and \(u_t=\eta\), the pressure equation
holds almost everywhere with source one. The correction to
\(|z|^2/(2k)\) is flat in space, which fixes the singular rank.
Finally
\[
 \mathcal J_u=A_t:D^2u=-\frac{P_0}{P_0+tP_1}\Delta_z\eta
        \ge-C F(u_t).
\]
The same differentiation yields
\(A_t=-(P_0\Delta_z\eta)/(P_0+tP_1)^2\,e_1\otimes e_1\), proving
the remaining matrix assertions.
\end{proof}

For \(F(s)=s[\log(e/s)]^p\) near zero, the critical exponent in
\eqref{eq:tensor-osgood} is \(p=2\) for the class allowing \(A(x,t)\).
Indeed, the equivalent integral is comparable to
\(\int^\infty v^{-p/2}\,\dd v\) under \(v=\log(e/s)\).
The matrix in the example has the same spatial jets as the
identity on the contact plane. The source condition instead compares
\(\mathcal J_u\) with the actual temperature at nearby points of the
positive phase. Example~\ref{ex:increasing-aniso}
uses a purely time-dependent tensor and a spatially varying sink.

Corollary~\ref{cor:directional-thermal} yields a necessary sign
condition for the original Osgood lower bound, in every direction
of \(\operatorname{ran}Q_a\). In particular a time-independent
positive source and a negative definite \(A_t(a)\) preclude a
singular point under that bound.

\subsection{Finite-order temperature after a null contact slice}
\label{sec:finite-order-null-slice}

Let the contact slice at \(t_0\) be null in an interior spatial
box \(\Omega\). The equation on \(\Omega\) after \(t_0\) is
smooth by Lemma~\ref{lem:null-slice-smoothing}. If \(x_*\in\Omega\)
remains in contact at a later time, let \(I_*\) be the open time
interval from \(t_0\) to that time. Then \(\theta(x_*,t)=0\) on \(I_*\).
If there is a finite spatial order of vanishing on \(I_*\), let
\(m\) be the smallest such order and choose \(t_*\) attaining
it. The leading homogeneous polynomial \(P_m\) at \((x_*,t_*)\)
is nonzero and nonnegative, so \(m\ge2\) is even. All spatial
derivatives of \(\theta\) of order less than \(m\) vanish at
\(x_*\) on \(I_*\). Their time derivatives therefore vanish there too.

\begin{proposition}[Finite-order null-slice criterion]
\label{prop:finite-order-null-slice}
Assume the pressure equation in \eqref{eq:mother-model} with the
stated coefficient and pressure bounds on an interior product
patch, with \(u\ge0\) and \(u_t\ge0\).
Suppose \(\mathcal J_u\ge -CF(\theta)\) locally in the positive phase near
the contact set for a continuous nondecreasing \(F\) with \(F(0)=0\).
If a point persists in contact after a null contact
slice and has minimum finite spatial temperature order \(m\)
as above, then there are \(c,s_1>0\) such that
\begin{equation}\label{eq:null-slice-threshold}
 F(s)\ge c s^{1-2/m}\qquad(0<s<s_1).
\end{equation}
Consequently if
\(\liminf_{s\downarrow0}F(s)/s^{1-2/m}=0\) for every even
\(m\ge2\), any point persisting after a null slice must have
spatially flat temperature at every time of its persistence
interval. Under these liminf conditions, the null slice clears
immediately in the patch if every prospective persistent point
has a finite spatial temperature order at some time in that interval.
Spatial analyticity of \(\theta\) at interior times after null slices
implies this finite-order hypothesis when \(\theta>0\) in the positive phase.
\end{proposition}

\begin{proof}
At a time attaining the minimum order, the lower jets of
\(\theta_t\) vanish. The temperature equation thus yields
\[
 \mathcal J_u(x_*+X,t_*)=-A(x_*,t_*):D^2P_m(X)+O(|X|^{m-1}).
\]
Normalize the frozen matrix \(A(x_*,t_*)\) to the identity by a linear change of spatial coordinates. For \(n\ge2\)
the spherical integral of \(\Delta P_m\) equals
\(m(m+n-2)\) times the strictly positive spherical integral of
\(P_m\). In dimension one the same positivity follows by differentiating the even monomial. There is an open patch of directions with
\(\Delta P_m>0\), and the nonzero polynomial \(P_m\) cannot
vanish on the whole associated open cone. Along a resulting ray
\(\theta\asymp r^m\) and \(\mathcal J_u\le-c r^{m-2}\).
These are positive-phase points because \(u\ge0\) is smooth in time
and \(\theta>0\). Along the ray the continuous temperature takes
all sufficiently small positive values, proving
\eqref{eq:null-slice-threshold}.
If \(\theta(\cdot,t)\) is spatially analytic and flat at a point,
it vanishes on a neighborhood at that time. This contradicts
local nullity when the positive-phase temperature is strictly positive.
\end{proof}

Whenever this criterion yields immediate clearing, the covering
arguments of Corollary~\ref{cor:mother-null-slice} and
Proposition~\ref{prop:full-rank} apply. In particular the locally
null singular times and the full-rank singular points are countable in
any region where the criterion applies to all the corresponding
patches. The test concerns the non-switching equation after a
null contact slice.

\paragraph{Spatially analytic temperature.}
One class in which the extra regularity is automatic has
\(B=B(t)\), \(A=A(t)\), \(b(x,t)=K(t)x+\beta_0(t)\), and
\(G(x,t,s)=f(x,t)+c(t)s\), where \(f\) is polynomial in \(x\)
of uniformly bounded degree. Use a local time-dependent affine
change \(y=M(t)x+d(t)\), with invertible \(M\),
\(M'=MK/B\), \(d'=M\beta_0/B\), and write \(u(x,t)=m(t)v(y,t)\)
with \(m'/m=-c/B\). In the smooth equation after the null slice
this removes drift and reaction. The new tensor is
\(D=MAM^{\mathsf T}/B\) and the new sink is spatially polynomial.
Subtract a polynomial particular solution by solving the
coefficient ODE on the invariant space of polynomials of that
degree. For the homogeneous solution use a spatial cutoff equal
to one on an interior ball. Duhamel's formula starts at an
earlier interior time and has forcing supported in the cutoff
annulus. The Gaussian with covariance \(2\int_s^t D(q)\,\dd q\)
extends to complex spatial arguments. On a smaller ball with
sufficiently small imaginary part its annular contribution is
bounded by \(C(t-s)^{-n/2}\exp(-c_*/(t-s))\), by separation from
the annulus and ellipticity. This gives spatial analyticity at
each later time. The equation and affine change then give
spatial analyticity of \(\theta\).

For fixed heat diffusion with \(G(x,t)=g(x)+f(x,t)\), smooth
\(g\) and spatial polynomial degree of \(f\) at most \(D_0\),
first subtract a local smooth solution \(w\) of \(\Delta w=g\).
The remaining argument gives spatial analyticity of the
temperature. Here \(\mathcal J_u=-f_t\), so the nonzero
leading term of order \(m-2\) in the proof bounds \(m\) by
\(D_0+2\). The criterion needs only the largest even order
\(m_*\le D_0+2\), because a liminf of zero for \(m_*\)
gives a liminf of zero for all smaller even orders.

\paragraph{Sharpness tests.}
For every even \(m\ge2\) take a small two-sided heat cylinder and set
\[
 u=\frac{|x|^2}{2n}+\frac{|x|^{m+2}}{(m+2)(m+n)}+t|x|^m,
 \qquad
 G=1+t m(m+n-2)|x|^{m-2}.
\]
Then \(u_t=|x|^m\) and \(u_t-\Delta u=-G\) away from the
origin, with \(u,G>0\) there in a sufficiently small cylinder.
The origin stays in contact and
\(\mathcal J_u=-m(m+n-2)\theta^{1-2/m}\).
For an even \(m\ge4\), a modulus obeying
\eqref{eq:null-slice-threshold} at that order allows persistence
in this class. At \(m=2\) the example has \(\mathcal J_u=-2n\),
which violates every lower bound with \(F(0)=0\).

All the even-order liminf conditions hold for
\(F(s)=s[\log(e/s)]^q\) with finite \(q\).
The case \(q>2\) illustrates the finite-order hypothesis.
For \(\alpha>0\) let \(T(x)=\exp(-|x|^{-\alpha})\) off zero
and extend it smoothly by zero there. With
\(u=|x|^2/(2n)+tT\) and \(G=1+t\Delta T-T\), the contact point
persists and the temperature is spatially flat there.
Moreover
\[
 -\mathcal J_u=\Delta T\sim
 \alpha^2 T[\log(1/T)]^{2+2/\alpha}.
\]
Taking \(\alpha=2/(q-2)\) gives the lower bound with the
specified logarithmic modulus in this smooth flat case.

\subsection{Purely time-dependent diffusion after a null contact slice}

\begin{proposition}\label{prop:time-tensor-null-slice}
Assume the pressure and temperature hypotheses of \eqref{eq:mother-model}
with \(B=1\), \(b=0\), \(G=f_0>0\) constant and \(A=A(t)\). On the
interior region under consideration assume
\begin{equation}\label{eq:null-slice-weak-sign}
 \liminf_{\substack{(x,t)\to a\\u(x,t)>0}}\mathcal J_u(x,t)\ge0
 \qquad\text{at each free boundary point }a.
\end{equation}
If a contact slice in an interior product patch in this region has
zero spatial measure, the patch is positive at every later time in
its time interval. The singular times arising from locally
null contact slices form a countable set. Every full-rank singular point
immediately clears a fixed neighborhood, and the full-rank stratum is
countable. In particular, the source condition here follows from
\(\mathcal J_u\ge -CF(u_t)\) with \(F(s)\to0\) as \(s\downarrow0\).
\end{proposition}

\begin{proof}
Write \(L_t=A(t):D^2\). After a null slice, the analytic
temperature conclusion above applies with the constant sink.
A persistent contact point \(x_*\) would thus have a minimum finite
order \(m\) on \(I_*\), with the spatial jets described at the
start of Section~\ref{sec:finite-order-null-slice}. Indeed, each
later slice has dense positivity, where the temperature is strictly
positive. Spatial analyticity then excludes infinite-order vanishing
at \(x_*\). Every point on the persistence segment is a free boundary
point, so \eqref{eq:null-slice-weak-sign} applies at a time \(t_*\)
attaining the minimum order.

If \(m=2\), the smooth extension of \(\mathcal J_u=L'_tu\) at
\((x_*,t_*)\) equals \(-L_{t_*}P_2<0\) by the temperature equation.
Density of the positive phase contradicts \eqref{eq:null-slice-weak-sign}.
If \(m\ge4\), the spatially constant operators \(L_t\) and
\(L'_t\) commute, and \(L_tL'_tu=L'_t(\theta+f_0)=L'_t\theta\).
Thus the differentiated equation gives
\[
 L_t^2\theta=L_t\theta_t-L'_t\theta .
\]
At \(t_*\) the right side vanishes to order at least \(m-2\). The term
of degree \(m-4\) gives \(L_{t_*}^2P_m=0\). Consequently the positive-time
Gaussian average of \(P_m\) centered at zero equals
\((P_m+sL_{t_*}P_m)(0)=0\), contradicting nonnegativity and nontriviality.

For the countability conclusions use a countable basis of interior
product boxes. The clearing statement allows at most one time with a
nonempty null contact slice per box. At a full-rank singular point, the positive definite
first quadratic from Lemma~\ref{prop:stationary-first} isolates its
spatial zero on its contact slice. Choose a basis box containing that point inside this spatial neighborhood. Such a box can be assigned to
at most one full-rank singular point, by slice isolation at equal times and
clearing at unequal times. The last assertion about the source follows
from the zero contact trace of \(u_t\) in Lemma~\ref{prop:stationary-first}.
\end{proof}

\paragraph{Compatibility with variable coefficients or sources.}
For the unit-mass linear equation with sink \(f(x,t)\), retain
\eqref{eq:null-slice-weak-sign}. At each candidate persistent point,
assume finite spatial temperature order at some time on its persistence
interval. After a null slice, set \([L_t,L'_t]=L_tL'_t-L'_tL_t\).
Applying \(L_t\) to the
temperature equation and using \(L_tu=\theta+f\) gives
\[
 L_t^2\theta=L_t\theta_t-L'_t\theta+\mathcal R_{\mathrm{comp}},\qquad
 \mathcal R_{\mathrm{comp}}=L_tf_t-L'_tf-[L_t,L'_t]u .
\]
The separate conditions \([L_t,L'_t]=0\) and \(L_tf_t=L'_tf\)
give \(\mathcal R_{\mathrm{comp}}=0\). More generally,
\(\mathcal R_{\mathrm{comp}}\le0\) suffices locally on the later patch.
The argument at \(m=2\) still uses
\(\mathcal J_u=L'_tu-f_t\) and \eqref{eq:null-slice-weak-sign}.
For \(m\ge4\), evaluate the identity at \((x_*+rX,t_*)\), divide
by \(r^{m-4}\) and let \(r\downarrow0\). The terms with fewer than
four spatial derivatives of \(\theta\) vanish in this limit, as do
\(L_t\theta_t\) and \(L'_t\theta\). The residual has nonpositive
sign, giving \(L_*^2P_m(X)\le0\) for all \(X\), where
\(L_*=A(x_*,t_*):D^2\). The Gaussian average
\(s\mapsto(e^{sL_*}P_m)(0)\) has nonpositive second derivative by
positivity of the heat kernel, and zero initial value and slope by
homogeneity. This contradicts its strict positivity for \(s>0\).
For a time-only mass \(B(t)\), check these
conditions for the divided operator and sink. The new thermal source is
\(\mathcal J_u/B-(B_t/B)\theta\), which has the same weak contact-side sign.

\paragraph{Scope of the sign and compatibility tests.}
To see why the sign at a single singular point is insufficient, let \(k\ge5\), \(r=|z|\) in
\(\R^k\), and set \(q(s)=1+s^3/3\), \(\dd t/\dd s=q\), \(t(0)=0\).
Use \(A(t(s))=q(s)^{-1}I\), \(B=G=1\), \(b=0\), and
\[
 u(z,t(s))=\sum_{j=1}^{4}
 \frac{q^{(j-1)}(s)r^{2j}}{\prod_{i=1}^j2i(2i+k-2)} .
\]
The radial formula for the Laplacian yields \(u_s-\Delta u=-q\). The factor
\(2ku_s/r^2=s^2+sr^2/[2(k+2)]+r^4/[12(k+2)(k+4)]\) is positive
for \(r>0\), since its discriminant is
\((4-k)r^4/[12(k+2)^2(k+4)]\). On a small cylinder the positive
quadratic term makes the contact set the persistent origin. The source
\(\mathcal J_u=-s^2(q+u_s)/q^3\) has contact-side limit \(-s^2/q^2\),
zero at \(s=0\). The temperature has order six there and order two at
nearby nonzero times.

For the load condition, in two dimensions set \(A=I+t\,\mathrm{diag}(1,-1)\),
\(P=x^4+6x^2y^2+y^4\), and take
\[
 u=\frac{x^2+y^2}{4}-2x^4+2y^4+tP,\qquad
 f=1-24x^2+24y^2-P .
\]
On a small cylinder \(f>0\), \(u_t-L_tu=-f\) almost everywhere,
and \(u_t=P>0\) away from the persistent origin. Here
\(\mathcal J_u=-24(x^2+y^2)\) has contact-side limit zero at all
times. The operators commute, while \(L_tf_t=0\) and \(L'_tf=-96\),
so \(\mathcal R_{\mathrm{comp}}=96\).
\subsection{An uncountable set of rank-one singular times}

\begin{theorem}\label{thm:uncountable-rank-one-times}
In dimension two there is a solution of \eqref{eq:mother-model}
with \(A=I\), \(B=1\), \(b=0\), and a smooth pressure-independent
sink \(G(x,t)>0\) with \(G_t<0\), whose interior rank-one singular
times contain an uncountable compact set of upper box dimension zero.
The temperature is strictly positive in the positive phase.
\end{theorem}

\begin{proof}
Write the spatial coordinates as \((y,z)\) and the original time as
\(s\). Fix a Cantor set \(K\) compactly contained in a bounded
\(y\)-interval. Choose \(f\ge0\) smooth with zero set \(K\) and all
derivatives zero on \(K\). One can obtain \(f\) by adding positive
flat bumps on the complementary intervals with summable smooth norms.

\paragraph{Construction of the initial pressure.}
For \(\kappa>0\), set \(w_\pm=\pm z-f(y)+s\). The operator acting
on a profile \(F(y,w)\) is
\[
 PF=-F_{yy}+(1+f'')F_w+2f'F_{yw}-(1+(f')^2)F_{ww}.
\]
On \(w_\pm>0\), applying \(\partial_s-\Delta\) to
\(e^{-\kappa s}F(y,w_\pm)\) yields \(e^{-\kappa s}(P-\kappa)F(y,w_\pm)\).
We choose \(F=F_w=0\) at \(w=0\), with higher normal derivatives
determined by the requirement that
\[
 R=(P-\kappa)F+1
\]
is flat at \(w=0\). In the \(m\)-th differentiated identity the
coefficient of \(\partial_w^{m+2}F\) is \(-(1+(f')^2)\), so the recursion has smooth coefficients in \(y\).
In particular, \(F_{ww}(y,0)=(1+(f')^2)^{-1}\). The prescribed
derivatives are realized by summing their Taylor monomials against
smooth cutoffs in \(w\) equal to one near zero. The support of the monomial of
degree \(m\) can be chosen so its \(C^{m-1}\) norm on the
buffered \(y\)-interval is at most \(2^{-m}\) for \(m\ge3\).
The resulting \(F\) is smooth and has the prescribed jets.

Let \(\overline R\) be the smooth extension of \(R\) by zero to
\(w\le0\). On a thin spatial rectangle and a small two-sided time
interval, the sink is
\[
 g(y,z,s)=e^{-\kappa s}
 \bigl(1-\overline R(y,w_+)-\overline R(y,w_-)\bigr).
\]
Every positive \(w_\pm\) is at most \(|z|+|s|\). Flatness of
\(\overline R\) therefore ensures \(g\ge c\) and \(-g_s\ge c\)
for some \(c>0\) on a sufficiently small rectangle and time interval.
Taylor's formula also yields \(F>0\) and \(F_w-\kappa F>0\)
for small positive \(w\).
The function
\[
 V^{\rm old}(y,z,s)=
 e^{-\kappa s}\bigl(F(y,(w_+)_+)+F(y,(w_-)_+)\bigr)
\]
is a pressure with sink \(g\) for \(s\le0\). The positive
branches are disjoint there and each has zero spatial gradient on
its face. The formula for \(V^{\rm old}\) is also defined for small
positive \(s\) and provides nondecreasing lateral data.

For the forward continuation from \(V_0=V^{\rm old}(\cdot,0)\),
we choose a smooth bounded spatial domain inside the thin rectangle
and containing a smaller rectangle around \(K\times\{0\}\) in its
interior. The continuous lateral data agree with \(V_0\) at time zero.
We solve the Dirichlet problem \((\partial_s-\Delta)V_\varepsilon
=-g\beta_\varepsilon(V_\varepsilon)\), with smooth nondecreasing
\(\beta_\varepsilon\) equal to zero on \(({-\infty},0]\) and
one on \([\varepsilon,\infty)\). For fixed \(\varepsilon\), this is
the heat Dirichlet problem with a bounded Lipschitz reaction.
The time-zero equation on the explicit branches implies, almost
everywhere,
\[
 -\Delta V_0=-g(\cdot,0)\1_{\{V_0>0\}}-V^{\rm old}_s(\cdot,0^-)
 \le -g(\cdot,s)\beta_\varepsilon(V_0).
\]
Thus \(V_0\) is a stationary subsolution. Taking
\(C\ge\|\Delta V_0\|_\infty\) and at least the upper Lipschitz
bound of the lateral data in time makes \(V_0+Cs\) a supersolution
that dominates those data. The two barriers bound
\(V_\varepsilon\) and ensure convergence to the initial trace
uniformly in \(\varepsilon\). The initial subsolution and the ordering
of the source and lateral data allow comparison with positive time
translates, yielding monotonicity. The two pressures agree at
\(s=0\), so their union has a bounded distributional heat operator
across that slice. Interior parabolic \(L^p\) estimates then yield
compactness and local \(W^{2,1}_p\) bounds for every finite \(p\).
For a locally uniform limit \(V\), the equation holds in the positive
phase, and the zero-set derivative property implies that the
derivatives vanish almost everywhere on the contact set. A smooth local heat potential
for \(g\) is obtained by taking the heat potential of a smooth cutoff
of \(g\) on a larger interior cylinder. The interior
estimate of \cite[Theorem~1]{ALS} then bounds \(D_x^2V,V_s\)
locally, including across \(s=0\). In the positive phase
\(V_s\ge0\) solves \((\partial_s-\Delta)V_s=-g_s>0\), so
\(V_s>0\) there.

Lemma~\ref{prop:stationary-first} identifies the two-sided first
limits from the explicit backward ones. At \((y,0,0)\),
\(y\in K\), the first quadratic is \(z^2/2\), since \(f\)
is flat at \(y\). At every other free boundary point at \(s=0\),
there is just one active face and the first limit is a half-quadratic.
In fact, a point in the spatial interior of the old zero slice
has identically zero backward rescalings. If it were a free
boundary point, this would contradict the nonzero stationary limit.
All the free boundaries at negative times are regular as well.

\paragraph{Regular regions for the time change.}
We work inside a compact spatial rectangle whose horizontal
projection contains \(K\) in its interior. At a regular free
boundary point, Lemma~\ref{lem:mother-chart} ensures that the
derivatives have smooth traces from the positive side. On a slightly
smaller compact set without singular points, these derivatives admit
smooth extensions from the positive phase.
Indeed, one can extend across the regular graphs in flattened
coordinates and join the extensions by a smooth partition of unity,
using the derivatives in the interior of the positive phase and
zero in the interior of the contact set.

In the \(j\)-th bounded complementary interval of \(K\), choose a nonnegative smooth function \(b_j\)
with compact support and integral one. Let
\(H_j(y)=\int_{-\infty}^y b_j(\xi)\,\dd\xi\).
The spatial strip over \(\operatorname{supp}b_j\) has no singular
points at \(s=0\). A compact buffered portion of this strip
therefore has a two-sided neighborhood \(|s|<\sigma_j\) without
singular points. Here we use that the free boundary is closed and
the regular set is relatively open by Lemma~\ref{lem:mother-chart}.

To choose the support of the time-transition derivative, take the
singular set of \(V\) in a slightly larger compact spacetime
rectangle. Its time projection is compact and has measure zero.
The full-rank part is countable by Proposition~\ref{prop:full-rank}.
At rank one, Lemma~\ref{lem:rank_one_parabolic_clearing} and
Proposition~\ref{prop:geometry} yield countably many bounded
one-parameter pieces with local quadratic time modulus. Intervals
of length \(h\) in each parameter cover the times of that piece by
\(O(h^{-1})\) intervals of length \(O(h^2)\), so its time
projection has Hausdorff dimension at most \(1/2\).
Thus \((0,\sigma_j)\) contains an open interval of times at which the
whole spatial rectangle has regular free boundary.
We choose a smooth cutoff \(\chi_j\) supported in
\((-\sigma_j,\sigma_j)\) and equal to one near zero. The support
of \(\chi'_j\) lies in a compact interval of regular times for
\(s>0\) and in a compact transition interval for \(s<0\).
This choice uses only the two planar rank conclusions above.

\paragraph{The transformed pressure and sink.}
For strictly positive, rapidly decreasing amplitudes \(\delta_j\) put
\[
 \tau(y,s)=\sum_{j\ge1}\delta_jH_j(y)\chi_j(s),
 \qquad t=s+\tau(y,s).
\]
We impose smooth summability and \(\|\tau\|_{C^3}\) small, so
on a smaller product neighborhood the map is a smooth
diffeomorphism with inverse \(s=S(y,t)\). Write
\(D=1+\tau_s\) and, in the original coordinates, let \(a,b_*\)
be the pullbacks of \(S_y,S_{yy}\). Then
\[
 S_t(y,s+\tau)=D^{-1},\qquad a=-\frac{\tau_y}{D},\qquad
 b_*=-\frac{\tau_{yy}+2\tau_{ys}a+\tau_{ss}a^2}{D}.
\]
The spatial corrections are supported over the gap bands
\(\operatorname{supp}(b_j)\times\operatorname{supp}(\chi_j)\).
The \(j\)-th summand of \(\tau_s\) is supported in the time
transitions chosen over the entire spatial rectangle. Consequently
the expression in the positive phase
\[
 E=2aV_{ys}+a^2V_{ss}+b_*V_s+\frac{\tau_s}{D}V_s
\]
has a smooth extension to the whole neighborhood with
arbitrarily small \(C^1\) norm. Separating the common factors of the time change from the local
products yields
\[
 \begin{aligned}
 E={}&-2D^{-1}(\tau_yV_{ys})+D^{-2}(\tau_y^2V_{ss})
       -D^{-1}(\tau_{yy}V_s)+2D^{-2}(\tau_{ys}\tau_yV_s)\\
     &-D^{-3}\tau_{ss}(\tau_y^2V_s)+D^{-1}(\tau_sV_s).
 \end{aligned}
\]
On a slightly enlarged compact neighborhood of each relevant
gap or transition support, first choose the smooth extensions
constructed above. Multiplying by the corresponding cutoff factors
lets us extend the products by zero outside that neighborhood.
Disjointness of the gap supports in \(y\) eliminates mixed
indices from the products of spatial derivatives of the time change. For each
\(j\), choose \(0<\delta_j\le1\) so that its individual terms
in all six parenthesized products have \(C^{\max(j,3)}\) norm
at most \(\eta 2^{-j}\). Include the \(j\)-th term of \(\tau\)
and that of \(\tau_yV_{zs}\) in the same choice. Each term includes
at least one factor of \(\delta_j\), and the extensions used to
bound it were fixed before choosing \(\delta_j\).
The sums converge smoothly, with \(O(\eta)\) bounds at order
three. Forming the common smooth factors \(D^{-1}\) and
\(\tau_{ss}\) yields \(\|E\|_{C^1}\lesssim\eta\).

Define \(u(y,z,t)=V(y,z,S(y,t))\) and
\(G(y,z,t)=(g+E)(y,z,S(y,t))\).
By the chain rule, \((\partial_t-\Delta)u=-G\) and \(u_t=S_tV_s>0\)
in \(\{u>0\}\). The \(C^1\) smallness of \(E\) ensures that \(G>0\)
and \(G_t<0\). The pressure regularity of \(V\) and
Lemma~\ref{prop:stationary-first} imply that its first derivatives are
continuous with zero trace on the contact set. Combining the chain
rule with the product bounds on the complementary strips yields a
uniform bound on the spatial Hessian of \(u\) in the positive phase.
Along a spatial segment the Hessian estimate bounds the Lipschitz
constant of the gradient on each positive interval. The zero
gradient at the contact endpoints extends that bound across the
contact set. Temporal Lipschitz continuity and monotonicity follow
from the smooth time reparametrization. The resulting pressure
regularity and the zero-set derivative property yield the strong
equation \((\partial_t-\Delta)u=-G\1_{\{u>0\}}\) across the contact
set.

At \(y\in K\) all tangential derivatives of the time change of positive order
vanish, and \(\tau_s(y,0)=0\). Thus at \((y,\tau(y,0))\),
\(S_y=S_{yy}=0\) and \(S_t=1\). On bounded blow-up boxes this gives
\(S(y+rY,\tau(y,0)+r^2T)=r^2T+o(r^2)\).
Hence the first quadratic remains \(z^2/2\) at these points.
At these singular points \(g_s(y,0,0)=-\kappa\) and \(E_s(y,0,0)=0\).
The latter follows by termwise differentiation since the spatial
bump derivatives vanish on \(K\) and each \(\chi_j\) is constant near
zero. Thus the frozen thermal source is \(\kappa>0\).
The function \(\tau(\cdot,0)\) is strictly increasing on \(K\)
because between distinct points of \(K\) there is a complementary
interval across which one \(H_j\) increases from zero to one.
Moreover every positive-order derivative of \(\tau(\cdot,0)\)
vanishes on \(K\). Taylor's formula yields
\(\lvert\tau(y,0)-\tau(y',0)\rvert\le C_m\lvert y-y'\rvert^m\)
on \(K\) for every integer \(m\ge1\). Applying this estimate to an interval cover of \(K\) shows that its
time image has upper box dimension zero. That image is compact and uncountable.
\end{proof}

\begin{corollary}\label{cor:uncountable-prescribed-sink}
Let \(n\ge2\) and let \(q(x,t)>0\) be a prescribed smooth sink
independent of the pressure, defined near an interior point.
There are smooth scalar
coefficients \(A=aI\), \(B=a>0\), with \(b=0\), for which
the rank-one singular times of \eqref{eq:mother-model} with sink
\(q\) contain an uncountable compact subset of upper box dimension zero.
The coefficients
can be chosen so that the total thermal source is bounded below by a
positive constant in the phase near the constructed singular points.
\end{corollary}

\begin{proof}
Extend the planar solution and sink of
Theorem~\ref{thm:uncountable-rank-one-times} constantly in the
additional variables if \(n>2\). This appends zero directions to the
first quadratic and preserves the rank and the set of times. Work on
a compact interior cylinder around the constructed singular set.
Translate and dilate this cylinder into the prescribed neighborhood,
with spatial scale \(\lambda\), time scale \(\lambda^2\),
and pressure multiplier \(\lambda^2\). Denote the resulting
pressure and sink by \(u,G\). On the dilated cylinder,
\(-G_t/G\ge c_0\lambda^{-2}\), because the original sink is
positive and strictly decreasing there.

Multiply the heat equation by \(a=q/G\), allowing \(q\) to depend
on all spatial variables. Since \(q_t/q\) is bounded on the working
neighborhood, we can take \(\lambda\) small enough that
\(a_t/a=q_t/q-G_t/G>0\). The effective sink is \(q/a=G\).
The pressure, ranks, and temperature
sign are unchanged. In the positive phase,
\[
 \mathcal J_u=a_t\Delta u-q_t=a_tu_t-aG_t .
\]
Thus \(\mathcal J_u\ge-aG_t=q(-G_t/G)\), which has a positive
lower bound on the working cylinder.
\end{proof}
\subsection{The source and reaction signs}

\begin{proposition}\label{prop:reaction-sharp}
Let \(A,b_0\) be as in \eqref{eq:stationary-model}. Suppose
a prescribed reaction \(c\) satisfies \(c_t<0\) at an interior point.
For every \(1\le k\le n\) there is a smaller product cylinder
about the point and a smooth positive \(f\) with \(f_t\le0\),
for which the equation with that \(A,b_0,c,f\) has a strictly
positive phase temperature and a rank-\(k\) singular point at every time.
\end{proposition}

\begin{proof}
After shrinking and translating the cylinder, we have \(|t|<1\)
and \(c_t\le-\kappa<0\). With \(x=(y,z)\) and \(z\in\R^k\), define
\[
 u=\frac{|z|^2}{2k}+\epsilon(t+2)|z|^4,\qquad
 f=L_tu-u_t,\qquad L_t=A:D^2+b_0\cdot\nabla+c(x,t).
\]
The contact plane is negligible, \(u_t=\epsilon|z|^4\), and the
blow-up at each contact point is \(|z|^2/(2k)\). Ellipticity ensures
\(f>0\) on the plane and hence in a smaller cylinder.
Because the diffusion and drift are stationary,
\[
 f_t=c_tu+\epsilon L_t(|z|^4)
 \le-\kappa |z|^2/(2k)+C\epsilon |z|^2 .
\]
The right-hand side is nonpositive for sufficiently small
\(\epsilon>0\). Thus \(f\) is nonincreasing in time while the
temperature stays strictly positive off the contact plane.
\end{proof}

\begin{example}
The failure can persist even when the source agrees to infinite order
with a constant on the contact plane. For \(1\le k\le n\), write
\(x=(y,z)\) with \(z\in\R^k\). Put \(q(z)=|z|^2/(2k)\) and
\(\eta(z)=e^{-1/|z|^2}\) for \(z\ne0\), with \(\eta(0)=0\). Then
\[
 u=q+\varepsilon e^t\eta,\qquad
 G=1+\varepsilon e^t(\Delta_z\eta-\eta)
\]
solve \(Hu=-G\1_{\{u>0\}}\) on a bounded cylinder, with \(G>0\)
for small \(\varepsilon>0\). The temperature is
\(\varepsilon e^t\eta>0\) off the contact plane, which consists of
rank-\(k\) singular points at every time. All derivatives of \(G-1\)
vanish there. For \(z\ne0\),
\[
 \frac{G_t}{u_t}=4|z|^{-6}+(2k-8)|z|^{-4}-1
 \longrightarrow +\infty \qquad (z\to0).
\]
On the backward cylinder of radius \(r\) about a contact point
at time zero, the temperature supremum is \(\varepsilon e^{-1/r^2}\).
The relative phase bound in
Lemma~\ref{lem:thermal-dichotomy} controls the source in the positive phase,
where the contact jets alone impose no such bound.

The same pressure has a representation with constant zero-state sink.
Off the contact plane put
\[
 c(x,t)=\frac{\varepsilon e^t(\eta-\Delta_z\eta)}{u(x,t)}
\]
and extend \(c\) by zero on the plane. Dividing numerator and
denominator by \(q\) yields a flat smooth numerator and a smooth
denominator tending to one. Thus \(c\) is smooth and all its jets
vanish on the plane. The pressure satisfies
\((H-c)u=-\1_{\{u>0\}}\), with \(G(x,t,s)=1-c(x,t)s\) and
\(G(x,t,0)=1\) throughout the cylinder. In the positive phase,
\[
 \mathcal J_u=c_tu
  =\varepsilon e^t(\eta-\Delta_z\eta)\frac{q}{u}
  \sim -4u_t|z|^{-6}\qquad(z\to0).
\]
The reaction therefore contributes a negative source of order
\(u_t[\log(1/u_t)]^3\) even with a constant zero-state sink.
\end{example}
\begin{example}\label{ex:r7-remote-freeze}
In two coordinates \((y,z)\) put
\[
 A(y)=\begin{pmatrix}1&\alpha y\\\alpha y&1\end{pmatrix},
 \qquad
 u_\lambda(y,z,t)=\lambda^{-2}\big(e^{\lambda s}-1-\lambda s\big)
                  \1_{\{s>0\}},\qquad  s=z+\lambda t .
\]
Take \(\alpha\ne0\) and restrict to \(|\alpha y|<1/2\).
Write \(u=u_\lambda\) on the box for the chosen \(\lambda\).
Then \((\partial_t-A:D^2)u=-\1_{\{u>0\}}\) distributionally,
with \(u_t>0\) in the positive phase and \(\partial_y u=0\).
Indeed the value and gradient match at \(s=0\) and
\(u_{zz}-u_t=1\) on \(s>0\). Consider one test solution at each
scale \(r\), with \(\lambda=1/(r\log(e/r))\). On a positive box
with \(z\asymp r\) and \(|t|\lesssim r^2\), one has
\(u=O(r^2)\), uniformly bounded spatial Hessian, and
\(\theta=u_t=O(1/\log(e/r))\).
On the same box take \(|y-h|\lesssim r=h^M\), \(h>0\) and \(M>1\).
The linear function \(\ell_0=y-h\) uses the metric dual of the
quiet direction \(e_y\) at \(y=0\). Its product satisfies
\[
 (\partial_t-A:D^2)(\ell_0\theta)
   =-2\alpha y\lambda e^{\lambda s}
   \asymp \frac{h}{r\log(e/r)}
 \quad\text{in absolute value.}
\]
The metric dual at the box center is represented by
\(\ell_h=y-h-\alpha h z\), for which
\(A(h)\nabla\ell_h=(1-\alpha^2h^2)e_y\). Since \(\theta\) is
caloric in the positive phase and independent of \(y\), the
product rule yields
\[
 (\partial_t-A:D^2)(\ell_h\theta)
   =-2\alpha(y-h)\lambda e^{\lambda s}
   =O(1/\log(e/r)).
\]
This example shows the choice of affine slope for the comparison
on a regular positive-side box.
\end{example}
\subsection{An exact change to a nonlinear Hessian law}
\label{sec:contact-shear}

The gradient change below is of Legendre--Lewy type, as in the
transformation of Hessian equations in \cite{CY10}. We track its
effect on the pressure equation, the contact set, and the singular
quadratic.

Let \(C=C^{\mathsf T}\) be constant and let \(f=f(x,t)>0\) be
smooth with \(f_t\le0\). For a pressure \(w\), impose on a
cylinder compactly contained in the pressure domain the bounds
\begin{equation}\label{eq:contact-shear-smallness}
 \|D^2w\|_{L^\infty}\le M,\qquad |Dw|^2\le K w,\qquad
 \|C\|M<1,\qquad \|C\|K<2 ,
\end{equation}
where \(w\ge0\) and \(\|\cdot\|\) is the matrix operator norm.
The constants in these bounds can be taken separately on the
two sides of the change of variables.

\begin{proposition}\label{prop:contact-shear}
Let \(u\) be a pressure for
\[
 u_t-\Delta_xu=-f(x,t)\1_{\{u>0\}}
\]
with the regularity and temperature hypotheses of
Theorem~\ref{thm:flat-all}. If \eqref{eq:contact-shear-smallness}
holds for \(u\), the local change
\begin{equation}\label{eq:contact-shear-map}
 y=x+C D_xu(x,t),\qquad
 v(y,t)=u(x,t)+\tfrac12 D_xu(x,t)^{\mathsf T}C D_xu(x,t)
\end{equation}
produces a pressure solving
\begin{equation}\label{eq:contact-shear-law}
 v_t-\tr\bigl(D_y^2v(I-CD_y^2v)^{-1}\bigr)
   =-f(y-CD_yv,t)\1_{\{v>0\}} .
\end{equation}
Conversely, let \(v\) solve \eqref{eq:contact-shear-law} almost
everywhere, be locally \(C^{1,1}\) in space and Lipschitz in time,
and be smooth in the positive phase with \(v_t>0\) there. If
\eqref{eq:contact-shear-smallness} holds for \(v\), the inverse is
\[
 x=y-CD_yv(y,t),\qquad
 u(x,t)=v(y,t)-\tfrac12 D_yv(y,t)^{\mathsf T}C D_yv(y,t).
\]
On common local patches the contact sets and the singular strata
agree as subsets of spacetime. The geometric conclusions of
Theorem~\ref{thm:flat-all} therefore hold for \(v\), including
quadratic forward clearing and the time-modulus estimates.
\end{proposition}

\begin{proof}
For each time, \(x\mapsto y\) is a bi-Lipschitz perturbation of the
identity on a spatial ball, since \(\|C\|\|D^2u\|_{L^\infty}<1\).
Joint continuity of \(D_xu\) ensures a common spatial image after
localization in space and time. By \eqref{eq:contact-shear-smallness},
\[
 (1-\|C\|K/2)u\le v\le (1+\|C\|K/2)u
\]
at corresponding points. At zero pressure \(D_xu=0\), so the map
fixes every contact point. In the positive phase, writing \(p=D_xu\) and
\(X=D_x^2u\), the differential satisfies
\[
 \dd(u+\tfrac12p^{\mathsf T}Cp)-p\cdot\dd(x+Cp)=u_t\,\dd t.
\]
Thus \(D_yv=p\), \(v_t=u_t\), and, with \(Y=D_y^2v\),
\begin{equation}\label{eq:contact-shear-Hessian}
 Y=X(I+CX)^{-1},\qquad X=Y(I-CY)^{-1}.
\end{equation}
The spatial formula and the Lipschitz bounds for \(p\) and the inverse
map show that \(v\) is spatially Lipschitz. By the zero-set derivative
property the gradient identity holds almost everywhere across the
contact set. Its right-hand side is Lipschitz in \(y\), so \(v\)
has the required spatial \(C^{1,1}\) bound.

For the time bound, fix \(y\) and write \(x_i,p_i\) for its inverse
point and corresponding spatial gradient at time \(t_i\). Spatial
interpolation between the Hessian bound and the time Lipschitz bound
gives
\[
 |\Delta p|\le M|\Delta x|+C_1|\Delta t|^{1/2},\qquad
 \Delta x=-C\Delta p.
\]
Here \(\Delta p=p_1-p_0\), \(\Delta x=x_1-x_0\), and
\(\Delta t=t_1-t_0\). Absorption gives \(|\Delta p|=O(|\Delta
t|^{1/2})\). In the increment of \(v\), the linear Taylor term
\(p_0\cdot\Delta x\) cancels \(p_0^{\mathsf T}C\Delta p\), leaving
an error bounded by \(C_2(|\Delta t|+|\Delta p|^2)\). This proves
the time Lipschitz bound. The time derivative vanishes almost
everywhere on the contact set, and the identity in the positive
phase preserves the temperature signs. The zero-set derivative
property applied to the spatial gradient also makes the Hessian
vanish almost everywhere on the contact set. The phase calculation
therefore establishes
\eqref{eq:contact-shear-law} almost everywhere on the whole patch.
Applying the same argument to \(v\) with \(-C\) proves the inverse
claim and restores the stated heat equation. Its thermal source
is \(-f_t\ge0\).

At a free boundary point \(a=(x_a,t_a)\) the rescaled spatial maps are
\(\xi\mapsto \xi+C D_\xi u_{a,r}\), where
\(u_{a,r}(\xi,T)=r^{-2}u(x_a+r\xi,t_a+r^2T)\).
The uniform Hessian bound and locally uniform pressure convergence
from Lemma~\ref{prop:stationary-first} give locally uniform convergence
of the rescaled spatial gradients by interpolation. The rescaled
maps and their inverses therefore converge on compact subsets, with
uniform inverse Lipschitz bounds. A quadratic limit with Hessian
\(Q\) is taken to one with Hessian
\[
 Q(I+CQ)^{-1}
   =Q^{1/2}(I+Q^{1/2}CQ^{1/2})^{-1}Q^{1/2}.
\]
Since \(\|C\|\|Q\|<1\), this is nonnegative and has the same
kernel as \(Q\). A half-quadratic \(c(\nu\cdot \xi)_+^2/2\)
maps to a half-quadratic with coefficient
\(c/(1+c\,\nu^{\mathsf T}C\nu)\) in the same normal direction.
The first blow-up type and rank are thus preserved. The contact
points themselves have the same spacetime coordinates, which
transfers the geometric conclusions.
\end{proof}

For constant \(f\), the spatial operator in \eqref{eq:contact-shear-law}
is a function of the Hessian alone. Its derivative is
\[
 D\!\left[\tr\bigl(Y(I-CY)^{-1}\bigr)\right][H]
 =\tr\!\left[(I-CY)^{-1}(I-YC)^{-1}H\right].
\]
On the image of the small change, the ellipticity bounds follow
from \((I-CY)^{-1}=I+CX\) and \(\|C\|\|X\|<1\).
One can take \(C\) small enough that the attained Hessians lie in a
bounded neighborhood of zero where the operator is uniformly
elliptic. At \(Y=0\) its second variation in the direction \(H\)
is \(2\tr(CH^2)\). An indefinite \(C\) in dimension at least two
makes this variation take both signs on rank-one directions.
Thus this class includes uniformly elliptic laws for which the
Hessian operator is neither convex nor concave.
\subsection{Point reductions in material coordinates}

Consider the pressure law
\begin{equation}\label{eq:point-law}
 \beta(x,t,u)u_t-\mathsf A(x,t,u):D^2u
 -\mathsf H(x,t,u)[\nabla u,\nabla u]-c(x,t,u)\cdot\nabla u
 =-g(x,t,u)\1_{\{u>0\}}.
\end{equation}
The coefficients are smooth on a local pressure interval containing
zero, \(\beta>0\), \(\mathsf A\) is symmetric positive definite,
\(\mathsf H\) is symmetric, and \(g(x,t,0)>0\).

\begin{proposition}\label{prop:point-reduction}
The allowed changes are multiplication by positive functions of
\((x,t,u)\), pressure changes \(v=K(x,t,u)\) with \(K(x,t,0)=0\)
and \(K_s>0\), pressure-independent spatial diffeomorphisms
\(y=\Phi(x,t)\), and increasing time changes depending only on \(t\).
Under these changes the equation admits an exact local reduction to the form
\eqref{eq:mother-model} as a coefficient identity if and only if
\[
 \mathsf A=aA_0,\qquad \mathsf H/a=\eta A_0,\qquad
 (c_0)_s+B_sW=2A_0\nabla_x\eta,
 \qquad B=\beta/a,\quad c_0=c/a .
\]
Here \(a>0\), \(\eta\) is scalar, and \(A_0=A_0(x,t)\) and
\(W=W(x,t)\) are independent of the pressure variable \(s\).
The spatial derivative of \(\eta\) is taken at fixed \(s\).
\end{proposition}

\begin{proof}
For sufficiency set
\[
 K_s(x,t,s)=\exp\!\left(\int_0^s\eta(x,t,r)\,\dd r\right),
 \qquad K(x,t,s)=\int_0^s K_s(x,t,r)\,\dd r .
\]
With \(D_W=\partial_t+W\cdot\nabla_x\) and
\(b_0=c_0(x,t,0)+B(x,t,0)W\), integration of the last condition yields
\(c_0+BW=b_0+2A_0\nabla_x\log K_s\). Set
\(L_0=A_0:D_x^2+b_0\cdot\nabla_x\) and let \(J\) be the inverse of
\(K\) in pressure. The chain rule transforms \eqref{eq:point-law} into
\[
 (B\circ J)D_W v-L_0v=-\widetilde G(x,t,v)\1_{\{v>0\}},
 \qquad
 \widetilde G\circ K=K_sg/a-BD_W^{\mathrm{exp}}K+L_0^{\mathrm{exp}}K .
\]
The compositions are in the pressure variable. Both operators marked
\(\mathrm{exp}\) act on \((x,t)\) at fixed \(s\). Their contributions
vanish at \(s=0\), and \(\widetilde G(x,t,0)=K_s(x,t,0)g(x,t,0)/a(x,t,0)>0\).
In coordinates following the flow of \(W\), the equation takes the form \eqref{eq:mother-model}.

For necessity, a spatial chart acts on the principal tensor by a
common congruence, and equation and pressure changes act on it by
scalars. Matching the Hessian coefficient therefore gives
\(\mathsf A=aA_0\). Pull the target equation back to the original
spatial variables, with \(D_W\) the resulting time direction after
accounting for the scalar time change. Comparing the coefficients of
the quadratic and linear gradient terms gives
\(\eta=K_{ss}/K_s\) and
\(c_0+BW=b_0+2A_0\nabla_x\log K_s\) for a state-independent \(b_0\).
The pressure derivative of the last identity is the stated condition.
\end{proof}

For example, for
\(\mu(x,t,u)u_t-\operatorname{div}(a(x,t,u)A_0(x,t)\nabla u)
=-g\1_{\{u>0\}}\), one has \(\eta=a_s/a\) and
\((c_0)_s=A_0\nabla_x\eta\). A fixed spatial chart with \(W=0\)
thus requires the local factorization
\(a(x,t,s)=a_0(x,t)a_1(t,s)\). The material condition is
\((\mu/a)_sW=A_0\nabla_x\eta\).

More generally, start with a material law
\(B(x,t,v)D_Wv-L_tv=-G(x,t,v)\1_{\{v>0\}}\),
where \(L_t=A:D_x^2+b\cdot\nabla_x\), and put
\(v=m(x,t)w(\Phi(x,t),\tau(t))\), \(m>0\).
Write \(M=D_x\Phi\), \(\lambda=\tau'>0\), and evaluate the functions
on the right at \((x,t)\) and state \(v=mw\).
The chain rule and division by \(m\lambda\) give mass \(B\), diffusion
\(MAM^{\mathsf T}/\lambda\), and
\[
 b_*(w)=\frac{L_t\Phi+2MA\nabla\log m-BD_W\Phi}{\lambda},
 \qquad
 G_*(w)=\frac{G+(BD_Wm-L_tm)w}{m\lambda}.
\]
The transformed drift is independent of state exactly where
\(B_s D_W\Phi=0\) throughout the pressure interval. In particular,
where the mass varies with state, the chart must satisfy \(D_W\Phi=0\).

For any of these reductions, the geometric conclusions follow for
transformed pressures with the local pressure bounds and the thermal
hypotheses of
Corollary~\ref{cor:material-tensor} or Theorem~\ref{thm:flat-all},
as appropriate. For the pressure change above the temperature is
\(D_Wv=K_sD_Wu+D_W^{\mathrm{exp}}K\), and the source in the
material formulation uses \(D_W^{\mathrm{exp}}\widetilde G\) at
fixed transformed pressure. The pressure change fixes contact and
multiplies the first quadratic at a singular point by \(K_s(x_a,t_a,0)>0\).

The enthalpy and pressure potentials in Corollary~\ref{cor:mother-flux}
also admit material transport. For a law of the form
\[
 D_W\mathcal E(x,t,u)-L_t K(x,t,u)
       =-f(x,t,u)\1_{\{u>0\}}+R(x,t,u),
\]
keep the zero-state conditions and positivity of the state
derivatives of \(\mathcal E\) and \(K\). With \(v=K(x,t,u)\) and
\(a=\mathcal E_s/K_s\), the transformed law is
\((a\circ J)D_Wv-L_tv=-\widehat G\1_{\{v>0\}}\), where
\[
 \widehat G\circ K=f+D_W^{\mathrm{exp}}\mathcal E
                       -R-a D_W^{\mathrm{exp}}K.
\]
Indeed \(D_W\mathcal E=aD_Wv+D_W^{\mathrm{exp}}\mathcal E
-aD_W^{\mathrm{exp}}K\). The explicit terms vanish at zero state.
The hypotheses of Corollary~\ref{cor:material-tensor} are checked
using the source \([D_W,L_t]v-D_W^{\mathrm{exp}}\widehat G\) at
fixed transformed pressure.
\subsection{Null contact slices for fully nonlinear equations}
\label{sec:fully-nonlinear-null-slice}

Write \(J_u=(u,Du,D^2u,u_t)=(s,p,X,q)\). Here a time derivative of
an operator at fixed \(J_u\) means that all four jet entries are held
fixed. The clearing argument uses propagation of a zero within
a connected spatial slice for a nonnegative supersolution. The
viscosity strong maximum principle has a general parabolic
formulation in \cite{DaLio04}. Here the barrier uses the integral
condition of the elliptic strong minimum principle \cite{Vazquez84}.
We use a continuous nondecreasing modulus \(\omega\ge0\) with
\(\omega(0)=0\) and the divergent integral in
\eqref{eq:tensor-osgood}, with \(\omega\) in place of \(F\).

\begin{theorem}\label{thm:fully-nonlinear-null-slice}
Let \(u\ge0\) be continuous and nondecreasing in time on interior
product patches. Assume locally uniform spatial \(C^{1,1}\) and
temporal Lipschitz bounds across the contact set, and suppose
\(\mathcal E(x,t,J_u)=0\) almost everywhere in \(\{u>0\}\).
On every compact interior patch, assume \(\mathcal E\) is \(C^1\)
on a neighborhood of each bounded product box containing the solution
jets and their interpolations, with uniform bounds
\[
 0<\lambda\le\mathcal E_q\le\Lambda,\qquad
 \lambda I\le-\mathcal E_X\le\Lambda I,\qquad
 |\mathcal E_s|+|\mathcal E_p|\le C.
\]
Assume \(\mathcal E_t\) is bounded and uniformly continuous in its
explicit time variable on these boxes and, along the positive-phase
solution, satisfies
\begin{equation}\label{eq:fully-nonlinear-source}
 \mathcal E_t(x,t,J_u)\le C_0u_t+C_1\omega(u_t)
 \quad\text{almost everywhere}.
\end{equation}
Suppose every nonempty open product contained in the positive phase
includes points where \(u\) varies in time. If the contact slice at
\(t_0\) has zero spatial measure in an interior product patch, then
\(u\) is positive throughout the spatial section at every later
time in that patch. The times at which a contact point lies on a
locally null slice form a countable set, as do the spatially
isolated contact events in spacetime.
\end{theorem}

The source assumption includes \(\mathcal E_t\le0\). For the
positive-phase operator of \eqref{eq:mother-model}, its explicit time
derivative is \(B_tu_t-\mathcal J_u\), so the source condition there
has the form \eqref{eq:fully-nonlinear-source}.

\begin{lemma}\label{lem:fully-nonlinear-spatial-minimum}
Let \(v\ge0\) be a continuous viscosity supersolution on an open
spacetime set \(\mathcal Q\) of
\begin{equation}\label{eq:fully-nonlinear-spatial-minimum}
 v_t-\mathcal M^-_{\lambda,\Lambda}(D^2v)
       +L|Dv|+Lv+C\omega(v)\ge0,
 \qquad L,C\ge0,
\end{equation}
where \(\mathcal M^-_{\lambda,\Lambda}(X)
=\inf_{\lambda I\le A\le\Lambda I} A:X\).
At each fixed time \(v\) is either positive throughout or identically
zero on each connected component of the spatial section of
\(\mathcal Q\).
\end{lemma}

\begin{proof}
For \(K>0\) let \(\psi_\eps\) solve
\[
 \psi_\eps''=K\bigl(\psi_\eps'+\psi_\eps+\omega(\psi_\eps)\bigr),
 \qquad \psi_\eps(0)=0,\qquad\psi_\eps'(0)=\eps>0.
\]
The modulus can be extended as a bounded nondecreasing function
outside the range of the integral test. The increasing convex
solutions exist on every fixed finite interval and have uniform
\(C^1\) compactness there for \(0<\eps\le1\), by the at most linear
growth of the ODE. A limit \(\psi\) as \(\eps\downarrow0\) has both
initial data zero. On \([0,R]\) it satisfies \(\psi\le R\psi'\).
Multiplication by \(2\psi'\) and an integrating factor give
\[
 (\psi')^2\le C_R\int_0^{\psi}\omega(s)\,\dd s.
\]
We divide \(\psi'\) by the square root of the integral on the right
plus a positive constant, integrate in the spatial variable and
then let that constant tend to zero. The divergence assumption
forces \(\psi=0\). Consequently
\(\psi_\eps\to0\) in \(C^1([0,R])\).

Set \(Z=\{v=0\}\). Suppose a Euclidean spacetime ball contained in the positive set
is tangent to \(Z\) at an interior point \(z_0\) and its radius vector
there has a nonzero spatial component. A smaller ball internally tangent along that vector has \(z_0\)
as the only point on its closure outside the original ball. For the
smaller ball \(B_r(c)\), set \(d(z)=r-|z-c|\). Near \(z_0\) we have \(|D_xd|\ge a>0\), and
\(d_t,D_xd,D_x^2d\) are bounded. On a cap
\(0<d<\delta\), \(|z-z_0|<\eta\), use \(w=\psi_\eps(d)\). By
superadditivity of \(\mathcal M^-\), the left side of
\eqref{eq:fully-nonlinear-spatial-minimum} for \(w\) is at most
\[
 -\lambda a^2\psi_\eps''+C_*\psi_\eps'
    +L\psi_\eps+C\omega(\psi_\eps).
\]
For sufficiently large \(K\) this expression is strictly negative.
The positive minimum of \(v\) on the inner and lateral faces
implies \(w\le v\) there for small \(\eps\), and \(w=0\) on \(d=0\). A positive maximum
of \(w-v\) in the cap contradicts the lower-test inequality for
\(v\), since subtracting that maximum from \(w\) only decreases the
reaction term at the contact with the test. Thus \(w\le v\) in the
cap. Extend \(\psi_\eps\) to negative arguments near zero by
\(\psi_\eps(d)=\eps d+K\eps d^2/2\). This is \(C^2\) and negative
just outside the ball. The extension of \(w\) is a lower test at
\(z_0\) with strictly negative operator value, a contradiction.

For any zero \(z_*\), choose \(r>0\) with
\(\overline{B_{3r}(z_*)}\subset\mathcal Q\) and let \(D(z)\) be the
distance to \(Z\cap\overline{B_{3r}(z_*)}\). Every closest point to
\(z\in B_r(z_*)\) lies inside \(B_{2r}(z_*)\). When \(D(z)>0\)
the corresponding exterior-ball vector has zero spatial component
by the preceding argument. For a horizontal displacement \(e\) with
both endpoints in \(B_r(z_*)\), using a closest point to \(z\) gives
\(D(z+e)^2\le D(z)^2+|e|^2\). The reverse inequality holds with the
endpoints exchanged. Subdivision along horizontal line segments shows
that \(D^2\) is constant on each spatial section of this ball. The
zero set is therefore relatively open as well as closed on each
spatial section of \(\mathcal Q\).
\end{proof}

\begin{proof}[Proof of Theorem~\ref{thm:fully-nonlinear-null-slice}]
We work on a connected spatial component \(U\) of the patch.
Nesting confines later contact slices in \(U\) to the initial
null set. By Fubini's theorem the phase equation holds almost
everywhere on the whole later cylinder. For \(h>0\) sufficiently
small, the difference quotient \(w_h=(u(x,t+h)-u(x,t))/h\) belongs
to \(W^{2,1}_p\) on compact subcylinders for each finite \(p\).
Subtracting the equations and interpolating the jets at explicit
time \(t+h\) gives a uniformly parabolic linear equation with
bounded measurable coefficients and forcing
\[
 f_h=-\int_0^1\mathcal E_t(x,t+\sigma h,J_u(x,t))\,\dd\sigma
     =-\mathcal E_t(x,t,J_u(x,t))+o(1),
\]
with a uniform error on the compact jet box. The forcing and
\(w_h\) are uniformly bounded. Interior Krylov--Safonov estimates
\cite{KS} give local equicontinuity. Every locally uniform limit is
the distributional derivative \(u_t\), hence the differences converge
locally uniformly to its continuous representative \(\theta\).
Integration on vertical lines identifies the time derivative with
\(\theta\) everywhere on the later cylinder.

We divide the increment equation by its positive time coefficient
and apply the lower Pucci bound and \eqref{eq:fully-nonlinear-source}.
With uniform bounds \(\lambda_0,\Lambda_0,L,C_2,C_3\) we obtain
\[
 (w_h)_t-\mathcal M^-_{\lambda_0,\Lambda_0}(D^2w_h)
   +L|Dw_h|+Lw_h\ge-C_2\theta-C_3\omega(\theta)-o(1).
\]
The strong inequality implies the viscosity inequality. Indeed, a
smooth lower test violating it would be a strict subsolution in a
small cylinder for every allowable principal coefficient and drift.
Select measurable coefficients attaining the Pucci and gradient
terms for \(w_h\) almost everywhere. The linear maximum principle
then excludes the bad contact with the test, after a strict-contact
perturbation and a small upward shift of the test on that cylinder.
Passing to the uniform limit gives
\eqref{eq:fully-nonlinear-spatial-minimum} for \(\theta\), with the
linear reaction increased to \((L+C_2)\theta\).

If \(u(x_*,t_*)=0\) for some \(t_*>t_0\) and \(x_*\in U\), then
\(\theta(x_*,t)=0\) for \(t_0<t<t_*\). The spatial minimum principle
forces \(\theta\equiv0\) on \(U\) at each of those times. Thus \(u\)
is independent of time on \(U\times(t_0,t_*)\), which contains a
nonempty positive open product by nullity and continuity. This
contradicts the hypothesis and proves clearing.

Each box in a countable basis of interior product boxes contains
at most one time with a nonempty null contact slice. For a spatially
isolated event we can take a box in which the point is the only
contact at that time. Isolation excludes another event at the same
time in this box, and clearing excludes another time.
\end{proof}
\subsection{Scope of the argument}

The bound \eqref{eq:tensor-osgood} controls the source along the
given solution in the positive phase. At rank one the two regular
continuations use the same pressure law on their faces. The signed
estimate in the flattened coordinates, followed by comparison of
the pressures in those coordinates, identifies the limiting thermal
slopes at coincidence.

The inner temperature comparison takes place on bounded tangential
similarity windows, where the square of the local contact length is
\(o(\tau)\). The scale ordering can change on the larger logarithmic
windows of Proposition~\ref{prop:normal-charts}. When the active
space \(E\) is nonzero and \(|P_Ey|\asymp\sqrt{\tau s}\), the local
contact length can exceed \(\sqrt\tau\) at ranks \(k\ge5\).
A comparison on those windows must track the variation of the
contact scale over its intrinsic time interval.

\begin{corollary}\label{cor:planar-countability-reduction}
In dimension two, under the hypotheses of Theorem~\ref{thm:flat-all},
fix a countable cover of the rank-one set by smooth coincidence
charts from Proposition~\ref{prop:mother-rank-one}. There is a
countable set of exceptional times for this cover.
Every singular point \(a=(x_a,t_a)\) outside these times has rank one,
and its contact slice at \(t_a\) has positive measure in every spatial
neighborhood of \(x_a\).
On each chart piece containing \(a\), write \(t=T(y)\), let \(K\) be the
horizontal projection of that piece, and write \(y_a\) for the parameter
of \(a\). All positive-order derivatives of \(T\) vanish at \(y_a\). For
every interval about \(y_a\), the time values on its intersection with
\(K\) include values strictly below and strictly above \(t_a\).
\end{corollary}

\begin{proof}
Proposition~\ref{prop:full-rank} and
Corollary~\ref{cor:mother-null-slice} account for the full-rank points
and the locally null contact slices. The proof of
Proposition~\ref{prop:mother-rank-one} gives countably many local
coincidence charts with \(T'(y)=0\) on \(K\). If the first nonzero
derivative of \(T\) at \(y\in K\) has order \(j\ge2\), then
\[
 T'(y+h)=\frac{T^{(j)}(y)}{(j-1)!}h^{j-1}+o(|h|^{j-1}).
\]
Such \(y\) are isolated in the critical set and hence countable. Add
their time values to the exceptional set. If \(y\) is a relative local
extremum on \(K\), choose a rational
interval containing \(y\) and contained in its extremum neighborhood.
Then \(T(y)\) is the supremum or infimum of \(T\) on the part of \(K\)
in this interval. Add these countably many values for each chart as
well. The union over the charts is countable and every point with a
time outside the union satisfies the claimed properties on each of
its chart pieces.
\end{proof}

It would suffice to show that the fixed-time gap
\(D(y,t_a)=g^+(y,t_a)-g^-(y,t_a)\) has a quasianalytic representative
near each remaining parameter \(y_a\). On a smaller product box,
\(D_t\) has fixed sign and \(|D_t|\) is bounded below by a positive
constant, so
\[
 D(y,t_a)=(t_a-T(y))
       \int_0^1 D_t\big(y,T(y)+s(t_a-T(y))\big)\,\dd s .
\]
It suffices that the representative agree with \(D(\cdot,t_a)\) on a
sequence \(y_j\in K\) tending to \(y_a\) with \(T(y_j)\ne t_a\).
The flat time jet implies \(D(y_j,t_a)=O(|y_j-y_a|^m)\) for
every \(m\). Continuity and Taylor's theorem then force the value
and all derivatives of the representative at \(y_a\) to vanish.
Quasianalyticity would make it vanish on a neighborhood, contrary
to the formula at the \(y_j\). This argument would require either
growth estimates for derivatives of all orders in a single
quasianalytic class on a fixed neighborhood or quantitative
continuation to such a neighborhood. Proposition~\ref{prop:mother-rank-one}
provides the fixed-order estimates for smooth Whitney extension.

For the classical equation with \(A=I\), \(B=1\), \(b=0\), and
\(G=f_0>0\), the time projection has Hausdorff and packing dimension
zero by Corollary~\ref{cor:constant-stefan}. In dimension two,
\cite[Theorem~1.1 and Corollary~1.2]{CF} give countability for a
Baire-generic class. Countability for every classical planar solution
remains open here. Theorem~\ref{thm:uncountable-rank-one-times} gives
uncountably many times for fixed heat diffusion with a smooth varying
sink, which rules out the quasianalytic criterion for the whole
smooth-source class. Corollary~\ref{cor:uncountable-prescribed-sink}
also allows the prescribed sink \(G=q=f_0\) by taking \(A=aI\) and
\(B=a\). Dividing by the mass gives the varying effective sink \(q/a\).

The intermediate-rank argument uses relative accuracy in the affine
and capacity comparisons and fixes a finite number of matching steps
for each exponent. In dimension three the only intermediate rank is
two, so the quiet subspace has dimension at most one.
Proposition~\ref{prop:quiet-line-time} then uses one comparison
at a selected time. Pieces with a zero-dimensional quiet subspace
or a nonzero scalar contraction are singletons. Taking these
singletons over the integer depths yields a countable set. On each
remaining piece at a fixed depth the quiet line persists.
In higher dimensions, when the matching retains a nonempty sequence
of subspaces, Proposition~\ref{flag:terminal} compares the residual
twice at the same time.

Simultaneous finite-power bounds on a compact piece still permit
an uncountable time image. The time map in
Theorem~\ref{thm:uncountable-rank-one-times} has this property.
\appendix
\section{The causal fractional obstacle with quadratic load}\label{sec:causal-obstacle}

Let \(h\) be continuous, bounded on every bounded time strip, and
extended by zero to negative times. The fractional heat operator
has the semigroup representation \cite{NS16,ST17}
\begin{equation}\label{eq:causal-heat}
 \mathcal H^s h(Y,T)=\frac{s}{\Gamma(1-s)}
 \int_0^\infty \frac{h(Y,T)-e^{q\Delta_Y}h(Y,T-q)}{q^{1+s}}\,\dd q,
 \qquad 0<s<1,
\end{equation}
whenever the integral converges. Let \(Y\in\R^m\), \(\beta>0\)
and \(B\succeq0\). We seek a solution of the pointwise conditions
\begin{equation}\label{eq:causal-complementarity}
 h\ge0,\qquad \mathcal H^s h\ge \beta T-Y^{\mathsf T}BY,\qquad
 h(\mathcal H^s h-\beta T+Y^{\mathsf T}BY)=0
 \qquad(T>0).
\end{equation}
For uniqueness we work on the effective space \(E=(\ker B)^\perp\).
The solution class is continuous with \(h=0\) for \(T\le0\), bounded for
\(0\le T\le T_*\) for every \(T_*\), and converges to zero as \(|Y|\to\infty\)
uniformly on these strips in \(E\). The integrals in \eqref{eq:causal-heat}
are assumed to exist at all positive times. The solution is extended
constantly in the discarded directions.

\begin{theorem}\label{thm:causal-ellipsoid}
Let \(\xi\sim N(0,I_m)\). For \(C\succeq0\) put
\[
 a=1+2\xi^{\mathsf T}C\xi,\qquad
 M_s(C)=\mathbb E[a^s],\qquad N_s(C)=\mathbb E[a^{s-1}\xi\xi^{\mathsf T}].
\]
There is a unique \(C\succeq0\) satisfying
\begin{equation}\label{eq:causal-matrix}
 B/\beta=C+4s\,C N_s(C) C/M_s(C).
\end{equation}
It commutes with \(B\), has \(\ker C=\ker B\), and satisfies
\(B/((1+2s)\beta)\preceq C\preceq B/\beta\), with strict inequalities
in each positive eigendirection. The solution of \eqref{eq:causal-complementarity} is
\begin{equation}\label{eq:causal-profile}
 h(Y,T)=A_s(T-Y^{\mathsf T}CY)_+^{1+s},\qquad
 A_s=\frac{\beta}{\Gamma(2+s) M_s(C)}.
\end{equation}
The inequality in \eqref{eq:causal-complementarity} is strict for \(0<T<Y^{\mathsf T}CY\).
\end{theorem}

\begin{proof}
Since \(N_s(C)\succeq0\) and \(M_s(C)>0\), the right-hand side of
\eqref{eq:causal-matrix} has kernel \(\ker C\). If \(B=0\), the
choice \(C=0\) solves the equation and the effective space is
zero-dimensional. On the positive eigenspaces we use an eigenbasis
of \(B\), writing \(\rho_i=B_{ii}/\beta>0\) and \(c_i=e^{\eta_i}\).
The diagonal solution is obtained by minimizing
\begin{equation}\label{eq:causal-convex}
 \sum_i(\rho_i e^{-\eta_i}+\eta_i)
 +2\log\mathbb E\left(1+2\sum_i e^{\eta_i}\xi_i^2\right)^s .
\end{equation}
The first sum is strictly convex and coercive. The second term is
nonnegative and convex. Indeed the pointwise logarithm is a
log-sum-exp and H\"older's inequality preserves log-convexity
under expectation. The critical equation is
\(\rho_i/c_i=1+4s c_i(N_s)_{ii}/M_s\). The fixed matrix \(N_s\) is
diagonal in an eigenbasis of \(C\) by reflection invariance.
Thus every root commutes with \(B\) and satisfies the scalar critical
equations. The minimizer is unique and its coordinates agree on
repeated eigenspaces. The bounds follow from
\(0<2c_i\xi_i^2<a\) almost surely when \(c_i>0\).

To verify the profile, set \(D=T-Y^{\mathsf T}CY\) and
\(b=2\sqrt2\,Y^{\mathsf T}C\xi\). Under the change \(q=w^2\) in
\eqref{eq:causal-heat}, the shifted profile has argument
\(D-aw^2-bw=T-w^2-(Y+\sqrt2 w\xi)^{\mathsf T}C(Y+\sqrt2 w\xi)\),
which is nonpositive for \(w^2\ge T\). Averaging over \(\xi\) and
\(-\xi\) converts the half-line integral to the one-dimensional
fractional Laplacian
at \(w=0\) of \((D-aw^2-bw)_+^{1+s}\), up to a positive constant
depending only on \(s\). This interchange is absolute after
symmetrization. For \(0<w\le1\), the numerator is bounded by
\(C_s(D_+^s a w^2+|b|^{1+s}w^{1+s})\). The bound follows from the
\(s\)-H\"older continuity of the derivative of \(x_+^{1+s}\).
For \(w\ge1\), the maximum height is
\((D+b^2/(4a))_+^{1+s}\le T^{1+s}\) by Cauchy--Schwarz for \(C\).

Write \(d_\xi=b^2/(4a)\) and center the quadratic at \(-b/(2a)\).
The interval identity in \cite{Dyda}, with fractional order \(s\) and
power \(1+s\), has interior polynomial proportional to
\(1-(1+2s)x^2\). Scaling yields the interior flux at \(w=0\)
proportional to \(a^s(D-2s d_\xi)\). The same expression holds
at the endpoints by continuity of the symmetrized integral,
using the \(C^{1,s}\) bound for the interval profile. Outside a nonempty support
interval the fractional Laplacian equals the negative integral
of the profile against the decreasing kernel \(|w-y|^{-1-2s}\).
It increases with distance from the interval. Its value is
therefore strictly above the extended, decreasing quadratic.
For an empty support, its value is zero and the quadratic
expression is strictly negative when \(D<0\).
The combined normalization in \eqref{eq:causal-heat} is fixed by \(C=0\),
where the causal derivative of \(T_+^{1+s}\) is
\(\Gamma(2+s)T\) for \(T>0\). Taking the expectation now gives
\[
 \mathcal H^s h\ge
 A_s\Gamma(2+s)\bigl[M_s(C)D-4sY^{\mathsf T}C N_s(C)CY\bigr].
\]
Equality holds when \(D\ge0\) and the inequality is strict when \(D<0\).
Equations \eqref{eq:causal-matrix} and \eqref{eq:causal-profile} identify the
right-hand side with the load in \eqref{eq:causal-complementarity}.

For uniqueness, fix a closed past time strip and let \(d\) be the
difference of two solutions. A positive maximum is attained
by continuity and uniform spatial decay. At its point the first
solution has positive height, so \(\mathcal H^s d\le0\) by
\eqref{eq:causal-complementarity}. Every integrand in \eqref{eq:causal-heat} for \(d\)
is nonnegative at the maximum, and it is strictly positive for
lags \(q>T\). This contradiction,
and the same argument with the two solutions exchanged,
prove uniqueness.
\end{proof}

\begin{remark}
The same algebra at \(s=1\) gives the solution of the local heat
obstacle with \(M_1=1+2\tr C\). The profile and its first
derivatives vanish on the moving edge, so the local equation
has no boundary measure. At \(s\downarrow0\), the eigenvalue
bounds give \(C\to B/\beta\) and the profile tends to
\((\beta T-Y^{\mathsf T}BY)_+\). The stationary fractional Laplacian
on ellipsoids has explicit power formulas \cite{AJS21}, and Kitano
uses them to identify the ellipsoidal profile for the stationary
quadratic obstacle \cite[Theorems~1.1--1.2]{Kitano26}. In the
time-dependent problem the constant term in \(a\) accounts for
the time lag and appears in the matrix equation
\eqref{eq:causal-matrix}.
\end{remark}
\section{A spacetime divergence obstacle after a pressure-dependent change of time}
\label{sec:pressure-clock}

For \(p\in\R^n\) and \(q<1\) put
\[
 \mathcal A(p,q)=\left(p,\frac{|p|^2}{1-q}\right).
\]
Its symmetric derivative is positive semidefinite of rank \(n\).
Indeed, its quadratic form at \((p,q)\) on \((X,T)\) is
\(\bigl|X+pT/(1-q)\bigr|^2\).

\begin{proposition}\label{prop:pressure-clock}
Let \(v\ge0\) be locally Lipschitz on an open set in \((y,\tau)\)
coordinates. Assume \(0\le v_\tau\le1-\delta\) almost everywhere,
with a positive local margin \(\delta\), and assume
\[
 \mu=1-\operatorname{div}_{y,\tau}\mathcal A(D_yv,v_\tau)
\]
is a nonnegative distribution supported on \(\{v=0\}\). Then the
local change \(x=y,\ t=\tau-v(y,\tau),\ u(x,t)=v(y,\tau)\)
yields a nonnegative, nondecreasing pressure with locally uniform
spatial \(C^{1,1}\) and temporal Lipschitz bounds, and
\[
 u_t-\Delta u=-\1_{\{u>0\}},\qquad
 \mu=\1_{\{v=0\}}\,\dd y\,\dd\tau .
\]
Every locally Lipschitz nonnegative nondecreasing pressure solving
this heat equation yields such a \(v\) under the inverse time change
\(\tau=t+u\). If the positive phase of \(v\) contains no open
product on which \(v\) is independent of \(\tau\), the corresponding
singular set has the geometric conclusions of
Theorem~\ref{thm:flat-all} in \((y,\tau)\) coordinates.
\end{proposition}

\begin{proof}
The triangular map is locally bi-Lipschitz by the bound
\(\lambda=1-v_\tau\ge\delta\). Let \(p=D_yv\), \(q=v_\tau\).
Almost everywhere,
\[
 u_t=q/\lambda,\qquad D_xu=p/\lambda,\qquad
 \dd x\,\dd t=\lambda\,\dd y\,\dd\tau .
\]
The pullback of a compactly supported test \(\psi\) is
\(\phi(x,t)=\psi(x,t+u(x,t))\). Its first derivatives are \(\phi_t=\psi_\tau/\lambda\) and
\(D_x\phi=D_y\psi+\psi_\tau p/\lambda\), in the pulled-back variables.
Consequently
\[
 \begin{aligned}
 \langle u_t-\Delta u+1,\phi\rangle
 &=\int\left(-v\psi_\tau+p\cdot D_y\psi+
           \frac{|p|^2}{\lambda}\psi_\tau+\lambda\psi\right)
             \dd y\,\dd\tau\\
 &=\langle\mu,\psi\rangle .
 \end{aligned}
\]
The last equality uses \(q+\lambda=1\). These tests can be Lipschitz.
Smooth approximations converge uniformly with almost everywhere
convergence of their first derivatives under a uniform bound.
This suffices for both the locally bounded fluxes and the Radon
measure. Applying the identity to inverse pairs of tests shows
that \(\nu=u_t-\Delta u+1\) is a nonnegative measure supported on
\(\{u=0\}\).

The heat equation implies that the pressure is smooth in the
positive phase. Let \(M=\|u_t\|_\infty\) on an interior product.
Disintegration against nonnegative spatial tests yields
\(\Delta u\le M+1\) on almost every spatial slice, and continuity
in time extends the bound to every slice. In the positive phase,
\(\Delta u=u_t+1\ge1\). To see that the pressure is subharmonic across
the contact set on each spatial slice, compare the pressure on a ball
with the harmonic extension of its boundary values. This extension
is nonnegative, so any component where the pressure exceeds it
lies in the positive phase. The subharmonic maximum principle
then excludes such a component. Thus \(0\le\Delta u\le M+1\) distributionally
on each spatial slice.

On a slice centered at a zero \(x_0\), the function
\(u(x,t)-(M+1)|x-x_0|^2/(2n)\) is superharmonic and vanishes at
\(x_0\). Its mean inequality and the subharmonic mean estimate yield
\[
 \sup_{B_{r/2}(x_0)}u(\cdot,t)\le Cr^2 .
\]
The Lipschitz bound in time extends the quadratic height estimate to parabolic
boxes about the contact set. Interior heat estimates in the
positive phase at the scale of the parabolic distance \(d\) to
contact yield \(|D_xu|\le Cd\) and \(|D_x^2u|\le C\).
The radius is restricted by the distance to the boundary of the
interior patch. The gradient extends continuously by zero to the
contact set. Its Lipschitz bound
on each positive spatial interval extends across the contact set
by joining the positive intervals using the zero traces
at their contact endpoints. Hence \(u\) has the stated pressure
bounds, and the zero-set derivative property implies
\(u_t-\Delta u=0\) almost everywhere on the contact set.
This proves the full heat obstacle equation.

At each contact point, \(v=0\) and the time coordinate is unchanged.
The heat equation identifies \(\nu=\1_{\{u=0\}}\,\dd x\,\dd t\),
and the test identity yields the asserted formula for \(\mu\). Conversely, under
\(\tau=t+u\) one has \(v_\tau=u_t/(1+u_t)\), with the required
positive margin locally, and the same test identity applies.

Under the hypothesis that there is no open product of time independence, \(u_t>0\) in the positive phase. An
interior zero of the nonnegative caloric temperature in the
positive phase would force vanishing on an earlier open
positive-phase product. The image contains an open product
on which \(v_\tau=0\), contrary to the hypothesis. The pressure
\(u\) now satisfies the hypotheses of
Theorem~\ref{thm:flat-all} with constant sink.
At any free boundary point \((y_0,\tau_0)=(x_0,t_0)\), on bounded
parabolic rescaling boxes for \(v\) the old time differs from
\(t_0\) by at most \(Cr^2\). This follows from the quadratic
height of \(u(x,t_0)\) and the Lipschitz bound for the vertical
inverse time change. Thus the stationary first blow-up of \(u\) is
also the first blow-up of \(v\) in the displayed coordinates.
The contact sets and their time slices agree locally, so the
rank, forward clearing, time modulus and graph conclusions
carry over.
\end{proof}

\par\medskip
\noindent\textbf{Use of artificial intelligence.}\enspace
AI tools were used to assist in the exploration and verification of
mathematical proofs, as well as the translation and linguistic polishing
of the manuscript. The author takes full responsibility for the
mathematical content and the final manuscript.


\begin{thebibliography}{99}
\bibitem{AJS21}
N.~Abatangelo, S.~Jarohs, and A.~Salda\~na,
\emph{Fractional Laplacians on ellipsoids},
Math. Eng. \textbf{3} (2021), no.~5, 1--34.
\href{https://doi.org/10.3934/mine.2021038}{doi:10.3934/mine.2021038}.

\bibitem{AgHR26}
G.~Ageno,
\emph{Stable elliptical melting for the Stefan problem},
public lecture describing joint work in progress with M.~Had\v{z}i\'c
and P.~Rapha\"el, Institut Mittag-Leffler, 23 July 2026.
\href{https://www.mittag-leffler.se/seminar/giacomo-ageno-stable-elliptical-melting-for-the-stefan-problem/}{Lecture abstract}.

\bibitem{ALS}
J.~Andersson, E.~Lindgren, and H.~Shahgholian,
\emph{Optimal regularity for the parabolic no-sign obstacle type problem},
Interfaces Free Bound. \textbf{15} (2013), 477--499.
\href{https://doi.org/10.4171/IFB/311}{doi:10.4171/IFB/311}.

\bibitem{AHV01}
D.~Andreucci, M.~A. Herrero, and J.~J.~L. Vel\'azquez,
\emph{The classical one-phase Stefan problem: a catalogue of interface behaviours},
Surveys Math. Indust. \textbf{9} (2001), 247--337.
\href{https://iris.uniroma1.it/handle/11573/77618}{Publication record}.

\bibitem{AK}
A.~Audrito and T.~Kukuljan,
\emph{Regularity theory for fully nonlinear parabolic obstacle problems},
J. Funct. Anal. \textbf{285} (2023), no.~10, Paper No.~110116.
\href{https://arxiv.org/abs/2208.14791}{arXiv:2208.14791}.

\bibitem{BBC75}
P.~B\'enilan, H.~Br\'ezis, and M.~G. Crandall,
\emph{A semilinear equation in \(L^1(\mathbb R^N)\)},
Ann. Scuola Norm. Sup. Pisa Cl. Sci. (4) \textbf{2} (1975), 523--555.
\href{https://www.numdam.org/item/ASNSP_1975_4_2_4_523_0/}{Numdam}.

\bibitem{Blanchet06}
A.~Blanchet, \emph{On the singular set of the parabolic obstacle problem},
J. Differential Equations \textbf{231} (2006), 656--672.
\href{https://doi.org/10.1016/j.jde.2006.05.013}{doi:10.1016/j.jde.2006.05.013}.

\bibitem{CabreABP}
X.~Cabr\'e,
\emph{On the Alexandroff--Bakelman--Pucci estimate and the reversed
H\"older inequality for solutions of elliptic and parabolic equations},
Comm. Pure Appl. Math. \textbf{48} (1995), 539--570.
\href{https://doi.org/10.1002/cpa.3160480504}{doi:10.1002/cpa.3160480504}.

\bibitem{CafFriedman79}
L.~A. Caffarelli and A.~Friedman,
\emph{Continuity of the temperature in the Stefan problem},
Indiana Univ. Math. J. \textbf{28} (1979), 53--70.
\href{https://iumj.org/article/2782/}{Journal record}.

\bibitem{CPS}
L.~A. Caffarelli, A.~Petrosyan, and H.~Shahgholian,
\emph{Regularity of a free boundary in parabolic potential theory},
J. Amer. Math. Soc. \textbf{17} (2004), 827--869.

\bibitem{CCT26}
M.~Carducci, R.~Colombo, and C.~Torres-Latorre,
\emph{The singular set in the thin Stefan problem}, preprint, 2026.
\href{https://arxiv.org/abs/2610.10751}{arXiv:2610.10751}.

\bibitem{CY10}
S.-Y.~A. Chang and Y.~Yuan,
\emph{A Liouville problem for the \(\sigma_2\) equation},
Discrete Contin. Dyn. Syst. \textbf{28} (2010), no.~2, 659--664.
\href{https://doi.org/10.3934/dcds.2010.28.659}{doi:10.3934/dcds.2010.28.659}.

\bibitem{Col}
G.~Colombo,
\emph{Generic regularity in time for solutions of the Stefan problem
in \(4+1\) dimensions}, preprint, 2025.
\href{https://arxiv.org/abs/2504.11876v1}{arXiv:2504.11876v1}.

\bibitem{ColBerlin26}
G.~Colombo,
\emph{The generic structure of the singular set in the Stefan problem},
lecture at Free Boundary Problems 2026, Berlin, 9 September 2026.
\href{https://events.wias-berlin.de/event/1/contributions/17/}{Program}
and \href{https://people.math.ethz.ch/~gcolom/Berlin26.pdf}{slides}.

\bibitem{CF}
G.~Colombo and A.~Figalli,
\emph{The generic structure of the singular set in the Stefan problem},
preprint, 2026.
\href{https://arxiv.org/abs/2610.35780v1}{arXiv:2610.35780v1}.

\bibitem{DaLio04}
F.~Da Lio,
\emph{Remarks on the strong maximum principle for viscosity solutions to
fully nonlinear parabolic equations},
Commun. Pure Appl. Anal. \textbf{3} (2004), 395--415.
\href{https://doi.org/10.3934/cpaa.2004.3.395}{doi:10.3934/cpaa.2004.3.395}.

\bibitem{Dyda}
B.~Dyda, \emph{Fractional calculus for power functions and eigenvalues of
the fractional Laplacian}, Fract. Calc. Appl. Anal. \textbf{15} (2012),
536--555. \href{https://doi.org/10.2478/s13540-012-0038-8}{doi:10.2478/s13540-012-0038-8}.

\bibitem{EFW}
S.~Eberle, A.~Figalli, and G.~S. Weiss,
\emph{Complete classification of global solutions to the obstacle problem},
Ann. of Math. (2) \textbf{201} (2025), 167--224.
\href{https://doi.org/10.4007/annals.2025.201.1.3}{doi:10.4007/annals.2025.201.1.3}.

\bibitem{EKM26}
M.~Engelstein, I.~Kim, and S.~Munoz,
\emph{Regularity of the free boundary for the supercooled Stefan problem in arbitrary dimensions},
preprint.
\href{https://arxiv.org/abs/2512.10136v1}{arXiv:2512.10136v1} (2025) and
\href{https://arxiv.org/abs/2512.10136v2}{v2} (2026).

\bibitem{FFGL26}
F.~Ferrari, N.~Forcillo, D.~Giovagnoli, and D.~Jesus,
\emph{Free boundary regularity for the inhomogeneous one-phase Stefan problem},
Commun. Contemp. Math. (2026), Paper No.~2650048.
\href{https://doi.org/10.1142/S0219199726500483}{doi:10.1142/S0219199726500483}.
\href{https://arxiv.org/abs/2404.07535v1}{arXiv:2404.07535v1} (2024).

\bibitem{FRS}
A.~Figalli, X.~Ros-Oton, and J.~Serra,
\emph{The singular set in the Stefan problem},
J. Amer. Math. Soc. \textbf{37} (2024), 305--389.
\href{https://arxiv.org/abs/2103.13379}{arXiv:2103.13379}.

\bibitem{FRTL}
G.~Fioravanti, X.~Ros-Oton, and C.~Torres-Latorre,
\emph{Extinction rates for nonradial solutions to the Stefan problem},
Trans. Amer. Math. Soc. (2026).
\href{https://doi.org/10.1090/tran/9630}{doi:10.1090/tran/9630}.

\bibitem{HR19}
M.~Had\v{z}i\'c and P.~Rapha\"el,
\emph{On melting and freezing for the 2D radial Stefan problem},
J. Eur. Math. Soc. (JEMS) \textbf{21} (2019), 3259--3341.
\href{https://doi.org/10.4171/JEMS/904}{doi:10.4171/JEMS/904}.

\bibitem{HV97}
M.~A. Herrero and J.~J.~L. Vel\'azquez,
\emph{On the melting of ice balls},
SIAM J. Math. Anal. \textbf{28} (1997), 1--32.
\href{https://doi.org/10.1137/S0036141095282152}{doi:10.1137/S0036141095282152}.

\bibitem{Kitano26}
S.~Kitano, \emph{Ellipsoidal positivity sets for fractional obstacle
problems with quadratic forcing}, preprint, 2026.
\href{https://arxiv.org/abs/2609.00703}{arXiv:2609.00703}.

\bibitem{KWradial}
D.~Kriventsov and G.~S. Weiss,
\emph{A complete classification of singularities for radial solutions
of the Stefan problem}, preprint, 2026.
\href{https://arxiv.org/abs/2610.05434}{arXiv:2610.05434}.

\bibitem{KrylovOccupation}
N.~V. Krylov, \emph{Some estimates of the probability density of a
stochastic integral}, Math. USSR-Izv. \textbf{8} (1974), 233--254.
\href{https://doi.org/10.1070/IM1974v008n01ABEH002103}{doi:10.1070/IM1974v008n01ABEH002103}.

\bibitem{KrylovDiffusion}
N.~V. Krylov, \emph{Controlled Diffusion Processes}, translated by
A.~B. Aries, Applications of Mathematics 14, Springer-Verlag, New York, 1980.
\href{https://doi.org/10.1007/978-3-540-70914-5}{doi:10.1007/978-3-540-70914-5}.

\bibitem{KS}
N.~V. Krylov and M.~V. Safonov,
\emph{A certain property of solutions of parabolic equations with measurable coefficients},
Math. USSR-Izv. \textbf{16} (1981), 151--164.
\href{https://doi.org/10.1070/IM1981v016n01ABEH001283}{doi:10.1070/IM1981v016n01ABEH001283}.

\bibitem{K}
T.~Kukuljan,
\emph{Higher order parabolic boundary Harnack inequality in
\(C^1\) and \(C^{k,\alpha}\) domains},
Discrete Contin. Dyn. Syst. \textbf{42} (2022), 2667--2698.
\href{https://doi.org/10.3934/dcds.2021207}{doi:10.3934/dcds.2021207}.

\bibitem{Lieberman}
G.~M. Lieberman,
\emph{Second Order Parabolic Differential Equations},
World Scientific, Singapore, 1996.
\href{https://doi.org/10.1142/3302}{doi:10.1142/3302}.

\bibitem{LM}
E.~Lindgren and R.~Monneau,
\emph{Pointwise regularity of the free boundary for the parabolic
obstacle problem}, Calc. Var. Partial Differential Equations
\textbf{54} (2015), 299--347.
\href{https://arxiv.org/abs/1305.7349}{arXiv:1305.7349}.

\bibitem{MRO}
A.~Mart\'inez and X.~Ros-Oton,
\emph{Dimension of the singular set in the parabolic obstacle problem},
preprint, version~2, 2026.
\href{https://arxiv.org/abs/2603.06352v2}{arXiv:2603.06352v2}.

\bibitem{MKR2}
S.~W. McCue, J.~R. King, and D.~S. Riley,
\emph{Extinction behaviour for two-dimensional inward-solidification
problems}, Proc. R. Soc. Lond. Ser. A \textbf{459} (2003), 977--999.
\href{https://doi.org/10.1098/rspa.2002.1059}{doi:10.1098/rspa.2002.1059}.

\bibitem{MKR3}
S.~W. McCue, J.~R. King, and D.~S. Riley,
\emph{The extinction problem for three-dimensional inward solidification},
J. Engrg. Math. \textbf{52} (2005), 389--409.
\href{https://doi.org/10.1007/s10665-005-3501-2}{doi:10.1007/s10665-005-3501-2}.

\bibitem{NS16}
K.~Nystr\"om and O.~Sande,
\emph{Extension properties and boundary estimates for a fractional heat operator},
Nonlinear Anal. \textbf{140} (2016), 29--37.
\href{https://doi.org/10.1016/j.na.2016.02.027}{doi:10.1016/j.na.2016.02.027}.

\bibitem{Stein}
E.~M. Stein, \emph{Singular Integrals and Differentiability Properties
of Functions}, Princeton Mathematical Series 30,
Princeton University Press, Princeton, 1970.

\bibitem{ST17}
P.~R. Stinga and J.~L. Torrea,
\emph{Regularity theory and extension problem for fractional nonlocal parabolic equations and the master equation},
SIAM J. Math. Anal. \textbf{49} (2017), 3893--3924.
\href{https://doi.org/10.1137/16M1104317}{doi:10.1137/16M1104317}.

\bibitem{TL}
C.~Torres-Latorre,
\emph{Parabolic boundary Harnack inequalities with right-hand side},
Arch. Ration. Mech. Anal. \textbf{248} (2024), Paper No.~73.
\href{https://doi.org/10.1007/s00205-024-02017-4}{doi:10.1007/s00205-024-02017-4}.

\bibitem{Vazquez84}
J.~L. V\'azquez,
\emph{A strong maximum principle for some quasilinear elliptic equations},
Appl. Math. Optim. \textbf{12} (1984), 191--202.
\href{https://doi.org/10.1007/BF01449041}{doi:10.1007/BF01449041}.

\bibitem{Wang24}
Y.~Wang, \emph{Free boundary regularity in nonlinear one-phase Stefan problem},
preprint, 2024.
\href{https://arxiv.org/abs/2404.06712}{arXiv:2404.06712}.

\bibitem{Whitney}
H.~Whitney, \emph{Analytic extensions of differentiable functions defined in
closed sets}, Trans. Amer. Math. Soc. \textbf{36} (1934), 63--89.
\href{https://doi.org/10.2307/1989708}{doi:10.2307/1989708}.

\bibitem{ZhangRadial}
C.~Zhang, \emph{On melting for the 3D radial Stefan problem},
Calc. Var. Partial Differential Equations \textbf{64} (2025), Paper No.~101.
\href{https://doi.org/10.1007/s00526-025-02980-0}{doi:10.1007/s00526-025-02980-0}.

\end{thebibliography}
\end{document}